\documentclass[a4paper, 10pt]{article}\date{}\textheight=27.2cm\voffset=-3.6cm\textwidth=18cm\hoffset=-3cm
\usepackage{amsthm,amsmath,amssymb,enumitem,mathrsfs}
\usepackage[colorlinks=true,allcolors=blue]{hyperref}
\usepackage{cleveref}\crefname{claim}{Claim}{Claims}
\title{Two spectral scales of the charge-conserving Poisson--Boltzmann linearization at an electroneutral boundary-layer equilibrium: PNP stability and non-neutral perturbations}
\author{Tai-Chia Lin\thanks{Department of Mathematics, National Taiwan University, Taipei 106319, Taiwan, and National Center for Theoretical Sciences, Mathematics Division, Taipei 106319, Taiwan (tclin@math.ntu.edu.tw).}
\ and Jhih-Hong Lyu\thanks{Corresponding author. National Center for Theoretical Sciences, Mathematics Division, Taipei 106319, Taiwan\newline(jhlyu@ncts.ntu.edu.tw).}}
\newtheorem{theorem}{Theorem} \newtheorem{remark}{Remark} \newtheorem{proposition}{Proposition}[section]
\newtheorem{corollary}{Corollary}\newtheorem{lemma}[proposition]{Lemma}\newtheorem{claim}{Claim}
\numberwithin{equation}{section}
\DeclareMathOperator{\dist}{dist}\DeclareMathOperator{\sgn}{sgn}\DeclareMathOperator{\Var}{Var}\newcommand{\R}{\mathbb{R}}
\begin{document}
\maketitle
\begin{abstract}
We study the spectrum of the linearized charge-conserving Poisson--Boltzmann (CCPB) equation with a small parameter $\epsilon$ at an electroneutral boundary-layer equilibrium in a smooth bounded domain $\Omega\subset\R^d$, $d\geq2$, with at least two boundary components under Robin boundary conditions.
Charge conservation produces a nonlocal mean-subtraction mechanism that cancels the order-one bulk contribution to the second variation along an almost constant direction, yielding a unique soft mode.
We prove that the first eigenvalue satisfies $\lambda_1(\epsilon)=\Lambda_1\sqrt\epsilon+o(\sqrt\epsilon)$ with explicit $\Lambda_1>0$, and derive second-order expansions of the first eigenpair involving the boundary mean curvature.
In contrast, every higher eigenvalue of fixed index converges to the smallest ground-state energy of the associated half-line Robin Schr\"odinger operators.
When this limiting energy lies below the bulk threshold, the $L^2$ mass of the corresponding normalized eigenfunctions tends to zero on every compact subset of $\Omega$.
Motivated by the amplification along the soft mode, we use the Robin flux balance and boundary-layer estimates to study non-neutral perturbations of order $\epsilon^\theta$, with $\theta>0$.
The scale $\sqrt\epsilon$ is critical: for $\theta>1/2$, the difference between the perturbed and unperturbed potentials tends uniformly to zero.
At $\theta=1/2$, the limiting compatibility law between total charge and boundary flux selects an order-one bulk shift, while for $0<\theta<1/2$ the $L^\infty(\partial\Omega)$ norm of the potential tends to infinity.
Finally, for the no-flux Poisson--Nernst--Planck system, the linearized relative free energy decays at an $\epsilon$-independent exponential rate despite the static soft mode, with a conditional nonlinear analogue under uniform two-sided concentration bounds.

{\emergencystretch=1em \noindent\textbf{Keywords.} charge-conserving Poisson--Boltzmann equation, nonlocal linearization, eigenvalue asymptotics, boundary-layer solutions, Poisson--Nernst--Planck system, exponential energy decay\par}

\end{abstract}
\section{Introduction}\label{sec:1}

\subsection{Variational structure and linearization of the CCPB equation}\label{sec:1.1}

The charge-conserving Poisson--Boltzmann (CCPB) equation admits a nonlocal variational formulation in the electrostatic potential, with the mass of each ionic species prescribed (cf. \cite{2014wan}).
The first variation yields the CCPB equation and its Robin boundary condition, while the second variation at equilibrium determines the associated self-adjoint linearized operator.
Normalization of the Boltzmann densities produces weighted mean-subtraction terms, so that the ionic contribution to the second variation vanishes on constant variations.
Only the Robin boundary energy penalizes these variations, with a coefficient proportional to the dimensionless Debye length.

As the Debye length tends to zero, the energy therefore becomes nearly flat along constant variations of the potential.
For the Poisson--Boltzmann-type models considered in \Cref{remark:06}, by contrast, the second variation remains positive on $L^2$-normalized variations, uniformly in the Debye length.
At the same time, the equilibria may develop boundary layers (cf. \cite{2016lee,2025lyu}), and suitable $L^2$-normalized variations concentrated in these layers can still have a second variation of order one.
The question is then along which directions, and at what rates, the second variation degenerates at an electroneutral boundary-layer equilibrium as the Debye length tends to zero.
The answer governs the sensitivity of the equilibrium to a small net charge and enters estimates for potential perturbations under the no-flux Poisson--Nernst--Planck (PNP) flow.

Let $m_i>0$ and $z_i\neq0$ be the prescribed total concentration and the valence of the $i$th species, respectively, for $i=1,\dots,I$, and let $\sqrt\epsilon=\lambda_D/L_\Omega$ denote the dimensionless Debye length, where $\lambda_D$ is the Debye length and $L_\Omega$ is a characteristic length scale of $\Omega$ (cf. \cite{2005bazant}).
The container $\Omega=\Omega_0\setminus\bigcup_{k=1}^{K}\overline{\Omega_k}\subsetneq\R^d$ is assumed to be bounded, smooth, open and connected for $d\geq2$ and $K\geq1$.
As in \cite[(A3)]{2025lyu}, $\Omega_0,\dots,\Omega_K$ are simply connected, $\Omega_k\subset\subset\Omega_0$ for $k=1,\dots,K$, and $\dist(\Omega_i,\Omega_j)>0$ for distinct $i,j\in\{1,\dots,K\}$.
We also assume that each $\partial\Omega_k$ is connected, so that $\partial\Omega_0,\dots,\partial\Omega_K$ are precisely the connected components of $\partial\Omega$.
On each \(\partial\Omega_k\), the applied potential \(\phi_{bd,k}\in\mathbb R\), imposed by the external circuit on the \(k\)th electrode, and the Stern-layer parameter \(\gamma_k>0\), representing the ratio of the effective Stern-layer thickness to the Debye length, are prescribed constants independent of \(\epsilon\) (cf. \cite{2005bazant,2001bonnefont}).

The variational structure of the CCPB equation is given by the energy functional
\begin{align}\label{eq:1.01}
\mathscr E_{\epsilon,m}^{\rho_{\mathrm f}}[\phi]:=\frac\epsilon2\int_\Omega\!|\nabla\phi|^2\,\mathrm dx+\frac{\sqrt\epsilon}{2}\sum_{k=0}^K\frac1{\gamma_k}\int_{\partial\Omega_k}\!(\phi-\phi_{bd,k})^2\,\mathrm dS_x+\sum_{i=1}^Im_i\log\int_\Omega\!e^{-z_i\phi}\,\mathrm dx-\int_\Omega\!\rho_{\mathrm f}\phi\,\mathrm dx.
\end{align}
Here $m:=(m_1,\dots,m_I)$ is the vector of total concentrations and $\rho_{\mathrm f}\in L^\infty(\Omega)$ is the permanent charge density.
For each fixed $\epsilon>0$, it is a strictly convex and coercive functional on $H^1(\Omega)$ with values in $(-\infty,\infty]$, and hence it has a unique minimizer by the direct method (cf. \Cref{prop:4.02}).
At the minimizer, the first variation in every direction in $H^1(\Omega)\cap L^\infty(\Omega)$ vanishes, yielding the CCPB equation
\begin{align}\label{eq:1.02}
-\epsilon\Delta\phi=\rho_{\mathrm f}+\sum_{i=1}^{I}\frac{m_iz_ie^{-z_i\phi}}{\int_\Omega\!e^{-z_i\phi(y)}\,\mathrm dy}\quad\text{in}~\Omega.
\end{align}
The boundary term gives the Robin condition
\begin{align}\label{eq:1.03}
\phi+\gamma_k\sqrt\epsilon\partial_\nu\phi=\phi_{bd,k}\quad\text{on}~\partial\Omega_k~\text{for}~k=0,1,\dots,K.
\end{align}
Here $\nu$ is the unit normal pointing outward from $\Omega$ (for $p\in\partial\Omega$ we write $\nu_p:=\nu(p)$), and the Robin coefficient $\gamma_k\sqrt{\epsilon}$ represents the effective Stern-layer thickness normalized by $L_\Omega$ (cf. \cite{2005bazant}).
Write $A_i[\varphi]:=\int_\Omega\!e^{-z_i\varphi(y)}\,\mathrm dy$ whenever this integral is finite.
The normalized density $c_i[\phi]:=m_ie^{-z_i\phi}/A_i[\phi]$ satisfies $\int_\Omega\!c_i[\phi]\,\mathrm dx=m_i$ for $i=1,\dots,I$.
Moreover, we assume that the electroneutrality condition holds, i.e.,
\begin{align}\label{eq:1.04}
\sum_{i=1}^Im_iz_i=0.
\end{align}
Throughout the paper, we assume that $\phi_{bd,0},\dots,\phi_{bd,K}$ are not all equal and write $\displaystyle\underline{\phi_{bd}}:=\min_{0\leq k\leq K}\phi_{bd,k}$ and $\displaystyle\overline{\phi_{bd}}:=\max_{0\leq k\leq K}\phi_{bd,k}$.
When $\rho_{\mathrm f}=0$ and \eqref{eq:1.04} holds, we denote the unique solution of \eqref{eq:1.02}--\eqref{eq:1.03} by $\phi_\epsilon$, which exhibits boundary-layer behavior on the scale $\sqrt\epsilon$ as $\epsilon\to0^+$ (cf. \cite{2025lyu}).

The second variation of the energy functional $\mathscr E_{\epsilon,m}^{0}$ distinguishes changes in the bulk potential from variations concentrated in boundary layers.
Denote the weighted average of $\psi$ with respect to the probability measure $A_{i,\epsilon}^{-1}e^{-z_i\phi_\epsilon(y)}\,\mathrm dy$ by $\langle\psi\rangle_{i,\epsilon}:=A_{i,\epsilon}^{-1}\int_\Omega\!e^{-z_i\phi_\epsilon(y)}\psi(y)\,\mathrm dy$, where $A_{i,\epsilon}:=A_i[\phi_\epsilon]$.
Then we obtain the quadratic form
\[\left.\frac{\mathrm d^2}{\mathrm dt^2}\mathscr E_{\epsilon,m}^{0}[\phi_\epsilon+t\psi]\right|_{t=0}=Q_\epsilon[\psi]:=\epsilon\|\nabla\psi\|_{L^2(\Omega)}^2+\sum_{k=0}^K\frac{\sqrt\epsilon}{\gamma_k}\|\psi\|_{L^2(\partial\Omega_k)}^2+\sum_{i=1}^Im_iz_i^2\Var_{i,\epsilon}(\psi),\]
where $\Var_{i,\epsilon}(\psi)$ is the variance of $\psi$ with respect to the probability measure $A_{i,\epsilon}^{-1}e^{-z_i\phi_\epsilon(y)}\,\mathrm dy$, i.e.,
\[\Var_{i,\epsilon}(\psi):=\langle\psi^2\rangle_{i,\epsilon}-\langle\psi\rangle_{i,\epsilon}^2=A_{i,\epsilon}^{-1}\int_\Omega\!e^{-z_i\phi_\epsilon(y)}\psi^2(y)\,\mathrm dy-A_{i,\epsilon}^{-2}\left(\int_\Omega\!e^{-z_i\phi_\epsilon(y)}\psi(y)\,\mathrm dy\right)^2\quad\text{for}~i=1,\dots,I.\]
The differentiation is taken for $\psi\in H^1(\Omega)\cap L^\infty(\Omega)$, and $Q_\epsilon$ extends continuously to $H^1(\Omega)$.
Since $Q_\epsilon$ is a densely defined, non-negative and closed form with form domain $H^1(\Omega)$, the first representation theorem gives a unique self-adjoint operator associated with $Q_\epsilon$ (cf. \cite[Theorem~VI.2.1]{1995kato} and \Cref{prop:3.01}), namely the CCPB linearization
\begin{align}\label{eq:1.05}
L_\epsilon\psi:=-\epsilon\Delta\psi+\sum_{i=1}^{I}\frac{m_iz_i^2e^{-z_i\phi_\epsilon}}{A_{i,\epsilon}}(\psi-\langle\psi\rangle_{i,\epsilon})\quad\text{for}~\psi\in \operatorname{dom}(L_\epsilon),
\end{align}
with the homogeneous Robin domain
\begin{align}\label{eq:1.06}
\operatorname{dom}(L_\epsilon):=\{u\in H^2(\Omega)\,:\,u+\gamma_k\sqrt\epsilon\partial_\nu u=0~\text{on}~\partial\Omega_k~\text{for}~k=0,1,\dots,K\}.
\end{align}
Every normalized Boltzmann density is unchanged by a constant shift of the potential, so the variance terms vanish on constant variations.
In fact, stationarity at $\phi_\epsilon$ and electroneutrality give the exact identity
\[\mathscr E_{\epsilon,m}^{0}[\phi_\epsilon+c]-\mathscr E_{\epsilon,m}^{0}[\phi_\epsilon]=\frac{c^2\sqrt\epsilon}{2}\sum_{k=0}^K\frac{|\partial\Omega_k|}{\gamma_k}\quad\text{for}~c\in\R.\]
Hence the normalized constant $|\Omega|^{-1/2}$ has a Rayleigh quotient of order $\sqrt\epsilon$ (cf. \Cref{lemma:3.03}).
Since a nonzero constant does not satisfy the homogeneous Robin condition in \eqref{eq:1.06}, the first eigenfunction cannot be constant.
Moreover, it develops boundary layers of width $\sqrt\epsilon$ near each boundary component (cf. \Cref{theorem:01}(iii)).
On the other hand, suitable variations concentrated in a layer of width $\sqrt\epsilon$ can have Rayleigh quotients of order one, through the order-one coefficient of the local part of \eqref{eq:1.05}.
Therefore, the main spectral questions are whether the first eigenvalue is the only one that tends to zero as $\epsilon\to0^+$, what determines its leading coefficient, and which limiting problems govern the higher eigenvalues of fixed index.

\subsection{The two spectral scales and boundary-layer effects}\label{sec:1.2}
By \cite[Propositions~3.3 and~3.6]{2025lyu}, there exists a constant $\phi_0^*\in(\underline{\phi_{bd}},\overline{\phi_{bd}})$, independent of $\epsilon$, such that $\displaystyle\lim_{\epsilon\to0^+}\phi_\epsilon(x)=\phi_0^*$ for $x\in\Omega$, which we call the reference bulk potential.
Following \cite{2025lyu}, we define the limiting nonlinearity
\begin{align}\label{eq:1.07}
f_0(\phi):=\frac1{|\Omega|}\sum_{i=1}^{I}m_iz_ie^{-z_i(\phi-\phi_0^*)}\quad\text{for}~\phi\in\R.
\end{align}
Clearly, $f_0$ is smooth and strictly decreasing, and \eqref{eq:1.04} gives $f_0(\phi_0^*)=0$, which implies that $\phi_0^*$ is the unique zero of $f_0$.
We also define the positive constants
\begin{equation}\label{eq:1.08}
\underline{\omega}:=\sqrt{-\max_{s\in[\underline{\phi_{bd}},\overline{\phi_{bd}}]}f_0'(s)},\qquad
\omega_0:=\sqrt{-f_0'(\phi_0^*)}=\sqrt{\frac1{|\Omega|}\sum_{i=1}^{I}m_iz_i^2}.
\end{equation}
For $k=0,1,\dots,K$, let $u_k$ be the unique solution of the boundary-layer profile equation
\begin{align}\label{eq:1.09}
u_k''+f_0(u_k)=0~\text{in}~(0,\infty),\qquad u_k(0)-\gamma_ku_k'(0)=\phi_{bd,k},\qquad\lim_{t\to\infty}u_k(t)=\phi_0^*,
\end{align}
whose existence and uniqueness are established in \cite[Appendix~B]{2025lyu}, and which describes $\phi_\epsilon$ near $\partial\Omega_k$ at the layer scale $\sqrt\epsilon$ (cf. \Cref{lemma:2.01}).
If $\phi_{bd,k}=\phi_0^*$, then $u_k\equiv\phi_0^*$ on $[0,\infty)$, and hence $f_0'(u_k)\equiv-\omega_0^2$.
Further properties of these objects and the relevant asymptotic results from \cite{2025lyu} are collected in \Cref{sec:2}.
Unless stated otherwise, $\epsilon^*\in(0,1]$ denotes a sufficiently small quantity depending only on $\Omega$ and the physical data, which can be shrunk finitely many times in all of the proofs.
Here the physical data are the valences $z_1,\dots,z_I$, the total concentrations $m_1,\dots,m_I$, the Stern-layer parameters $\gamma_0,\dots,\gamma_K$ and the applied potentials $\phi_{bd,0},\dots,\phi_{bd,K}$, together with $I$ and $K$.
\begin{theorem}[The two spectral scales]\label{theorem:01}
Let $\phi_\epsilon$ be the solution of \eqref{eq:1.02}--\eqref{eq:1.03} with $\rho_{\mathrm f}=0$.
Let $\lambda_j(\epsilon)$, $j\in\mathbb N$, denote the eigenvalues of $L_\epsilon$ in nondecreasing order, counted with multiplicity.
For each $j$, choose an $L^2(\Omega)$-normalized eigenfunction $\psi_{j,\epsilon}$ associated with $\lambda_j(\epsilon)$, taking $\psi_{1,\epsilon}>0$.
Then $0<\lambda_1(\epsilon)<\lambda_2(\epsilon)\leq\cdots$ and $\psi_{1,\epsilon}\in\mathcal C^\infty(\overline\Omega)$ (cf. \Cref{prop:3.01,prop:3.02}).
Moreover, the following statements hold.
\begin{enumerate}[label=\normalfont(\roman*)]
\item The first eigenvalue satisfies
\begin{align}\label{eq:1.10}
\lambda_1(\epsilon)=\Lambda_1\sqrt\epsilon+\Lambda_2\epsilon+o(\epsilon)\quad\text{as}~\epsilon\to0^+,
\end{align}
where $\Lambda_1>0$ and $\Lambda_2$ are constants independent of $\epsilon$, depending only on $\Omega$ and the physical data, and defined in \eqref{eq:3.22} and \eqref{eq:3.43}, respectively.
\item (Interior estimate of $\psi_{1,\epsilon}$) With $\psi_{1,\epsilon}^*$ and $\mathscr C$ defined in \eqref{eq:3.12} and \eqref{eq:3.23}, respectively, we have
\begin{align}
&\psi_{1,\epsilon}^*=|\Omega|^{-1/2}+\mathscr C\sqrt\epsilon+o(\sqrt\epsilon)\quad\text{as}~\epsilon\to0^+,\label{eq:1.11}\\
&\left|\psi_{1,\epsilon}(x)-\psi_{1,\epsilon}^*\right|+\sqrt\epsilon\,|\nabla\psi_{1,\epsilon}(x)|\leq\mathscr A_{\psi}e^{-\mathscr B_{\psi}\delta(x)/\sqrt\epsilon}\quad\text{for}~x\in\overline\Omega~\text{and}~0<\epsilon<\epsilon^*,\label{eq:1.12}
\end{align}
where $\delta(x):=\dist(x,\partial\Omega)$, and $\mathscr A_{\psi},\mathscr B_{\psi}>0$ are the constants of \Cref{prop:3.05}.
\item (Boundary estimate of $\psi_{1,\epsilon}$) The first eigenfunction and its full vector gradient admit the following second-order expansions: for every $k\in\{0,1,\dots,K\}$ and every fixed $T>0$,
\begin{align}
&\sup_{\substack{p\in\partial\Omega_k\\0\leq t\leq T}}\left|\psi_{1,\epsilon}(p-t\sqrt\epsilon\nu_p)-\mathscr U_k(t)-\sqrt\epsilon\big[(d-1)H(p)\mathscr V_k(t)+\mathscr W_k(t)\big]\right|=o(\sqrt\epsilon),\label{eq:1.13}\\
&\sup_{\substack{p\in\partial\Omega_k\\0\leq t\leq T}}\left|\nabla\psi_{1,\epsilon}(p-t\sqrt\epsilon\nu_p)+\left[\frac{\mathscr U_k'(t)}{\sqrt\epsilon}+(d-1)H(p)\mathscr V_k'(t)+\mathscr W_k'(t)\right]\nu_p\right|=o(1)\label{eq:1.14}
\end{align}
as $\epsilon\to0^+$.
Here $\mathscr U_k$, $\mathscr V_k$ and $\mathscr W_k$ are the unique bounded solutions of the half-line Robin problems \eqref{eq:3.19}, \eqref{eq:3.24} and \eqref{eq:3.25}, respectively, and $H(p)$ is the mean curvature of $\partial\Omega$ at $p$ with respect to $\Omega$.
\item For every fixed $j\geq2$,
\begin{align}\label{eq:1.15}
\lim_{\epsilon\to0^+}\lambda_j(\epsilon)=\underline E:=\min_{0\leq k\leq K}E_k,
\end{align}
where $E_k:=\inf\left\{q_k[\eta]\,:\,\eta\in H^1(0,\infty)~\text{and}~\|\eta\|_{L^2(0,\infty)}=1\right\}$ is the ground-state energy of the half-line Robin Schr\"odinger form $q_k[\eta]:=\int_0^\infty\!\left(|\eta'(t)|^2-f_0'(u_k(t))\eta^2(t)\right)\,\mathrm dt+\gamma_k^{-1}\eta(0)^2$ (cf. \eqref{eq:3.55}--\eqref{eq:3.56} and \Cref{remark:02}).
The limiting energy satisfies $0<\underline{\omega}^2\leq\underline E\leq\omega_0^2:=|\Omega|^{-1}\sum\limits_{i=1}^Im_iz_i^2$ (cf. \Cref{lemma:3.10}).
\item If $\underline E<\omega_0^2$, then for each fixed $j\geq2$ and each open set $\Omega'\subset\subset\Omega$,
\[\|\psi_{j,\epsilon}\|_{L^2(\Omega')}=\mathcal O(\epsilon^{1/4})\qquad\text{as }\epsilon\to0^+,\]
uniformly in the choice of $\psi_{j,\epsilon}$.
\end{enumerate}
\end{theorem}

We call the first eigenfunction $\psi_{1,\epsilon}$ and its span the soft mode.
Here the term ``soft'' refers to the vanishing first eigenvalue $\lambda_1(\epsilon)=\mathcal O(\sqrt\epsilon)$, in contrast to the uniformly positive spectrum on $\{\psi_{1,\epsilon}\}^\perp$ (cf. \Cref{corollary:01}).
The term is borrowed from the soft-mode theory of structural phase transitions (cf. \cite{1960cochran}).
The coefficient $\Lambda_1$ depends on $\Omega$ only through $|\Omega|$ and the areas $|\partial\Omega_k|$, while $\Lambda_2$ contains the total mean curvature $\int_{\partial\Omega_k}H\,\mathrm dS_x$ of each boundary component (cf. \eqref{eq:3.49}).
The positive bulk term $\mathscr C\sqrt\epsilon$ in \eqref{eq:1.11} compensates for the $L^2$-mass deficit of the boundary layers, ensuring the normalization $\|\psi_{1,\epsilon}\|_{L^2(\Omega)}=1$ (cf. \Cref{prop:3.07} and \eqref{eq:3.23}).
The second-order boundary-layer profiles of $\phi_\epsilon$ and $\psi_{1,\epsilon}$ satisfy equations with the same linearized Robin operator and different forcing terms (cf. \cite[Theorem~2(a)]{2025lyu} and \eqref{eq:3.24}--\eqref{eq:3.25}).
The exact flux identity \eqref{eq:3.21}, together with the normalization $\|\psi_{1,\epsilon}\|_{L^2(\Omega)}=1$, determines $\Lambda_1$ and $\Lambda_2$ from the leading- and next-order boundary-layer expansions of $\psi_{1,\epsilon}$, respectively (cf. \eqref{eq:3.22} and \eqref{eq:3.43}).

The convergence in \eqref{eq:1.15} describes fixed-index eigenvalue clustering at $\underline E$: for every fixed $N\geq2$, the eigenvalues $\lambda_2(\epsilon),\dots,\lambda_N(\epsilon)$ converge to $\underline E$ as $\epsilon\to0^+$.
\Cref{remark:01}(a) quantifies this clustering: for every $\sigma\in(0,1]$ and all sufficiently small $\epsilon$, at least $c_{\mathrm{cl}}(\sigma/\epsilon)^{(d-1)/2}$ eigenvalues do not exceed $\underline E+\sigma$, where $c_{\mathrm{cl}}>0$ is independent of $\epsilon$ and $\sigma$.
For each fixed $\epsilon>0$, however, $\lambda_j(\epsilon)\to\infty$ as $j\to\infty$ (cf. \Cref{prop:3.01}).

The infimum $E_k$ in \Cref{theorem:01}(iv) need not be attained, and \Cref{remark:02} characterizes when it is.
If $E_k<\omega_0^2$ for some $k$, the limiting energy $\underline E$ lies below the bulk threshold $\omega_0^2$ and is attained as a ground-state eigenvalue of a half-line Robin operator.
In this case, \Cref{theorem:01}(v) shows that for each fixed $j\geq2$ the $L^2$ mass of the corresponding normalized eigenfunctions concentrates near $\partial\Omega$.
This case occurs for admissible data, as demonstrated in \Cref{sec:C}.
If $\sum_{i=1}^Im_iz_i^3=0$, as for the symmetric binary electrolyte with $I=2$, $z_1=-z_2$ and $m_1=m_2$, then $E_k=\omega_0^2$ for every $k$ and none of these infima is attained.
In that case, $\underline E=\omega_0^2$ is approached by normalized trial functions whose supports escape to infinity, reflecting the bulk threshold rather than a bound state localized near the boundary (cf. \Cref{lemma:3.10}).

The half-line problems determine the order-one limit of the higher eigenvalues, whereas the vanishing first eigenvalue reflects the charge-conserving normalization.
If the normalization factors in \eqref{eq:1.02} are frozen at their equilibrium values $A_{i,\epsilon}$, the linearization at $\phi_\epsilon$ becomes the local Robin Schr\"odinger operator $-\epsilon\Delta-f_\epsilon'(\phi_\epsilon)$, whose quadratic form is $\overline Q_\epsilon$ (cf. \eqref{eq:2.01} and \eqref{eq:3.50}--\eqref{eq:3.51}).
The bounds \eqref{eq:2.02} and \eqref{eq:2.05} imply $-f_\epsilon'(\phi_\epsilon)\geq\omega_*^2>0$ with the constant $\omega_*$ of \eqref{eq:2.04}, so the spectrum of this local operator is bounded below by $\omega_*^2$, independently of $\epsilon$.
In the CCPB form, subtracting the sum of squared weighted means $n_\epsilon[\psi]=\sum_{i=1}^I m_i z_i^2\langle\psi\rangle_{i,\epsilon}^2$ cancels the order-one bulk energy of constant variations, leaving only the Robin boundary energy of order $\sqrt\epsilon$ (cf. \Cref{sec:1.1} and \Cref{remark:06}).
By \Cref{remark:01}(b), at most one eigenvalue of $L_\epsilon$ lies below $\omega_*^2$ for every $\epsilon>0$.

The main difficulty in proving \eqref{eq:1.15} comes from the nonlocal term $n_\epsilon$, which neither admits the usual Ismagilov--Morgan--Simon--Sigal (IMS) localization nor is uniformly small on the whole form domain.
By controlling this nonlocal term on the orthogonal complement of the soft mode, we apply IMS localization across the bulk and all boundary components to obtain the lower bound, while variational quasi-modes \cite{2006helffer,2015pankrashkin} supported near a minimizing boundary component provide the matching upper bound (cf. \Cref{lemma:3.09} and \Cref{prop:3.12,prop:3.13}).
These arguments adapt techniques from the spectral analysis of Schr\"odinger and Robin operators (cf. \cite{1987cycon,2015pankrashkin}) to the nonlocal CCPB setting with boundary-dependent half-line energies.

The two eigenvalue scales in \Cref{theorem:01} yield the following quantitative bounds.
\begin{corollary}[Resolvent bounds and linear response]\label{corollary:01}
For the electroneutral equilibrium and the operator introduced above, the following statements hold.
\begin{enumerate}[label=\normalfont(\alph*)]
\item The first eigenvalue and the resolvent satisfy
\[\frac12\Lambda_1\sqrt\epsilon\leq\lambda_1(\epsilon)\leq2\Lambda_1\sqrt\epsilon\quad\text{and}\quad\|L_\epsilon^{-1}\|_{L^2(\Omega)\to L^2(\Omega)}=\lambda_1(\epsilon)^{-1}\leq\frac{2}{\Lambda_1\sqrt\epsilon}\quad\text{for}~0<\epsilon<\epsilon^*.\]
\item The orthogonal complement $\{\psi_{1,\epsilon}\}^\perp$ is invariant under $L_\epsilon$, and
\[\lambda_2(\epsilon)\geq\frac{\underline E}2\quad\text{and}\quad\left\|\left(\left.L_\epsilon\right|_{\{\psi_{1,\epsilon}\}^\perp}\right)^{-1}\right\|_{\{\psi_{1,\epsilon}\}^\perp\to\{\psi_{1,\epsilon}\}^\perp}\leq\frac{2}{\underline E}\quad\text{for}~0<\epsilon<\epsilon^*.\]
\item For $\rho_{\mathrm f}\in L^2(\Omega)$ and $0<\epsilon<\epsilon^*$, the linearized response $\psi_\rho:=L_\epsilon^{-1}\rho_{\mathrm f}$ satisfies $\|\psi_\rho\|_{L^2(\Omega)}\leq2(\Lambda_1\sqrt\epsilon)^{-1}\|\rho_{\mathrm f}\|_{L^2(\Omega)}$.
If, moreover, $\langle\rho_{\mathrm f},\psi_{1,\epsilon}\rangle_{L^2(\Omega)}=0$, then $\psi_\rho\in\{\psi_{1,\epsilon}\}^\perp$ and $\|\psi_\rho\|_{L^2(\Omega)}\leq(2/\underline E)\|\rho_{\mathrm f}\|_{L^2(\Omega)}$.
\end{enumerate}
\end{corollary}
The resolvent bounds in \Cref{corollary:01} show that the static linear response is amplified in the soft-mode direction but remains uniformly controlled on $\{\psi_{1,\epsilon}\}^\perp$.
However, the orthogonality condition in \Cref{corollary:01}(c) and charge neutrality of the forcing, $\int_\Omega\rho_{\mathrm f}\,\mathrm dx=0$, agree only to leading order.
Indeed, \eqref{eq:3.16} gives
\[\left|\left\langle\rho_{\mathrm f},\psi_{1,\epsilon}\right\rangle_{L^2(\Omega)}-|\Omega|^{-1/2}\int_\Omega\!\rho_{\mathrm f}\,\mathrm dx\right|\leq M\epsilon^{1/4}\|\rho_{\mathrm f}\|_{L^2(\Omega)}.\]
Consequently, exact orthogonality to $\psi_{1,\epsilon}$ implies $|\int_\Omega\rho_{\mathrm f}\,\mathrm dx|\leq M|\Omega|^{1/2}\epsilon^{1/4}\|\rho_{\mathrm f}\|_{L^2(\Omega)}$.
Conversely, exact charge neutrality implies $|\langle\rho_{\mathrm f},\psi_{1,\epsilon}\rangle_{L^2(\Omega)}|\leq M\epsilon^{1/4}\|\rho_{\mathrm f}\|_{L^2(\Omega)}$.
Since $\lambda_1(\epsilon)^{-1}=\mathcal O(\epsilon^{-1/2})$, the soft-mode contribution to the response to a charge-neutral forcing is bounded by $\mathcal O(\epsilon^{-1/4})\|\rho_{\mathrm f}\|_{L^2(\Omega)}$.

\subsection{Non-neutral perturbations and the critical scale}\label{sec:1.3}

The first application concerns the response of CCPB equilibria to non-neutral perturbations.
As the total-charge imbalance tends to zero, we ask whether the change in potential relative to the electroneutral equilibrium also vanishes, or whether an order-one bulk shift or boundary-potential blow-up can occur.
We first set $\rho_{\mathrm f}=0$, fix $i_0\in\{1,\dots,I\}$, $q\in\R\setminus\{0\}$ and $\theta>0$, and perturb only the $i_0$th total concentration by setting $m_{i_0}^\epsilon=m_{i_0}+\epsilon^\theta q$, while $m_i^\epsilon=m_i$ for $i\neq i_0$.
We restrict to $\epsilon>0$ sufficiently small that $m_{i_0}^\epsilon>0$.
The resulting total charge is $z_{i_0}q\epsilon^\theta$ by \eqref{eq:1.04}, whereas the boundary-layer analysis of \cite{2025lyu} assumes exact electroneutrality.
Since \Cref{theorem:01}(i) gives $\lambda_1(\epsilon)\sim\Lambda_1\sqrt\epsilon$, the inverse $L_\epsilon^{-1}$ amplifies the soft-mode component of the forcing by a factor of order $\epsilon^{-1/2}$, suggesting that $\sqrt\epsilon$ is the critical scale for the nonlinear response to the total-charge imbalance.

The following theorem identifies the three regimes of this response and gives second-order bulk and boundary-layer expansions at the critical scale.
\begin{theorem}[Non-neutral mass perturbation across the critical scale]\label{theorem:02}
Let $\rho_{\mathrm f}=0$, fix $i_0\in\{1,\dots,I\}$, $q\in\R\setminus\{0\}$ and $\theta>0$, and set $m^\epsilon:=(m_1^\epsilon,\dots,m_I^\epsilon)$ with $m_{i_0}^\epsilon:=m_{i_0}+\epsilon^\theta q$ and $m_i^\epsilon:=m_i$ for $i\neq i_0$.
Then, for every $\epsilon>0$ with $m_{i_0}^\epsilon>0$, the problem \eqref{eq:1.02}--\eqref{eq:1.03} with the total concentrations $m^\epsilon$ has a unique solution $\phi_{\epsilon,q}\in\mathcal C^\infty(\overline\Omega)$, which satisfies the exact Robin balance
\begin{align}\label{eq:1.16}
\sum_{k=0}^K\frac1{\gamma_k}\int_{\partial\Omega_k}(\phi_{\epsilon,q}-\phi_{bd,k})\,\mathrm dS=z_{i_0}q\,\epsilon^{\theta-1/2}.
\end{align}
Moreover, the following statements hold.
\begin{enumerate}[label=\normalfont(\roman*)]
\item If $\theta=1/2$, then $\phi_{\epsilon,q}$ is uniformly bounded in $L^\infty(\Omega)$ for all sufficiently small $\epsilon$.
Let $\phi_{\epsilon,q}^*$ be the unique zero of the frozen nonlinearity $f_{\epsilon,q}$ defined in \eqref{eq:4.14}.
With $\phi_{0,q}^*$ and $\phi_{1,q}^*$ determined in \eqref{eq:4.24} and \eqref{eq:4.37}, respectively, we have
\begin{align}
&\phi_{\epsilon,q}^*=\phi_{0,q}^*+\sqrt\epsilon\,\phi_{1,q}^*+o(\sqrt\epsilon)\quad\text{as }\epsilon\to0^+,\label{eq:1.17}\\
&|\phi_{\epsilon,q}(x)-\phi_{\epsilon,q}^*|+\sqrt\epsilon\,|\nabla\phi_{\epsilon,q}(x)|
\leq\mathscr A_q e^{-\mathscr B_q\delta(x)/\sqrt\epsilon}\quad\text{for }x\in\overline\Omega,\label{eq:1.18}
\end{align}
where $\mathscr A_q,\mathscr B_q>0$ are independent of $\epsilon$ and \eqref{eq:1.18} holds for all sufficiently small $\epsilon>0$ (cf. \Cref{prop:4.04}).
The boundary layers and the full vector gradient have the following second-order expansions: for every $k\in\{0,1,\dots,K\}$ and every fixed $T>0$,
\begin{align}
&\sup_{\substack{p\in\partial\Omega_k\\0\leq t\leq T}}
\left|\phi_{\epsilon,q}(p-t\sqrt\epsilon\nu_p)-u_{k,q}(t)
-\sqrt\epsilon\big[(d-1)H(p)v_{k,q}(t)+w_{k,q}(t)\big]\right|=o(\sqrt\epsilon),\label{eq:1.19}\\
&\sup_{\substack{p\in\partial\Omega_k\\0\leq t\leq T}}
\left|\nabla\phi_{\epsilon,q}(p-t\sqrt\epsilon\nu_p)
+\left[\frac{u_{k,q}'(t)}{\sqrt\epsilon}+(d-1)H(p)v_{k,q}'(t)+w_{k,q}'(t)\right]\nu_p\right|=o(1)\label{eq:1.20}
\end{align}
as $\epsilon\to0^+$.
Here $u_{k,q}(t):=u_k(t;\phi_{0,q}^*)$ for $k=0,1,\dots,K$ and $t\geq0$, where $u_k(\cdot;s)$ is the unique bounded solution of \eqref{eq:4.04}.
The profiles $v_{k,q}$ and $w_{k,q}$ are defined in \eqref{eq:4.34} and \eqref{eq:4.35}, respectively.
The constants $\phi_{0,q}^*$, $\phi_{1,q}^*$, $\mathscr A_q$, $\mathscr B_q$ and the profiles $u_{k,q}$, $v_{k,q}$, $w_{k,q}$ depend only on $q$, $i_0$, $\Omega$ and the physical data.
Moreover, $\phi_{0,q}^*\neq\phi_0^*$ and\[\lim_{\epsilon\to0^+}\|\phi_{\epsilon,q}-\phi_\epsilon\|_{L^\infty(\Omega')}=|\phi_{0,q}^*-\phi_0^*|>0\]for every $\Omega'\subset\subset\Omega$.
In addition, $\phi_{0,q}^*-\phi_0^*=\frac{z_{i_0}q}{|\Omega|\Lambda_1}+\mathcal O(q^2)$ as $q\to0$.
\item If $\theta>1/2$, then, for all sufficiently small $\epsilon$, the solutions are bounded uniformly in $L^\infty(\Omega)$, and there exists $M_{q,\theta}>0$, independent of $\epsilon$, such that
\begin{align}\label{eq:1.21}
\left\|\phi_{\epsilon,q}-\phi_\epsilon\right\|_{L^\infty(\Omega)}\leq M_{q,\theta}\left(\epsilon^{\theta-1/2}+\sqrt\epsilon\right)\longrightarrow0\quad\text{as }\epsilon\to0^+.
\end{align}
Moreover, if $1/2<\theta<1$, then, for every $\Omega'\subset\subset\Omega$,
\[\left\|\phi_{\epsilon,q}-\phi_\epsilon\right\|_{L^\infty(\Omega')}=\frac{|z_{i_0}q|}{|\Omega|\Lambda_1}\,\epsilon^{\theta-1/2}\left(1+o(1)\right)\quad\text{as }\epsilon\to0^+.\]
\item If $0<\theta<1/2$, then
\begin{align}\label{eq:1.22}
\|\phi_{\epsilon,q}\|_{L^\infty(\partial\Omega)}
\geq\frac{|z_{i_0}q|\epsilon^{\theta-1/2}-\displaystyle\sum_{k=0}^K\frac{|\partial\Omega_k|}{\gamma_k}|\phi_{bd,k}|}{\displaystyle\sum_{k=0}^K\frac{|\partial\Omega_k|}{\gamma_k}}\longrightarrow\infty\quad\text{as }\epsilon\to0^+.
\end{align}
\end{enumerate}
\end{theorem}

For $\theta=1/2$, the critical bulk value $\phi_{0,q}^*$ is selected by the limiting compatibility law $G(\phi_{0,q}^*)=z_{i_0}q$, where $G$ is the total boundary-flux function defined in \eqref{eq:4.05}.
By \Cref{lemma:4.03}(c), $G$ is a smooth, strictly increasing bijection of $\R$ onto $\R$, with $G(\phi_0^*)=0$ and $G'(\phi_0^*)=|\Omega|\Lambda_1$.
For sufficiently large $|q|$, $\phi_{0,q}^*$ lies outside the interval $[\underline{\phi_{bd}},\overline{\phi_{bd}}]$ that contains the electroneutral equilibrium by \eqref{eq:2.02}.
For the second-order expansion \eqref{eq:1.17} of $\phi_{\epsilon,q}^*$, we use the exact Robin balance \eqref{eq:1.16} to determine $\phi_{1,q}^*$ through \eqref{eq:4.37}.
Moreover, in \eqref{eq:1.19}--\eqref{eq:1.20}, the profile $v_{k,q}$ carries the effect of the mean curvature, and $w_{k,q}$ carries the effects of the mass perturbation and of the nonlocal normalization factors.

For $\theta>1/2$, part~(ii) shows that the perturbed potential converges uniformly to the electroneutral equilibrium.
For $1/2<\theta<1$, the leading interior response agrees with the soft-mode prediction
\[\frac{|z_{i_0}q|\epsilon^\theta}{|\Omega|\lambda_1(\epsilon)}\sim\frac{|z_{i_0}q|}{|\Omega|\Lambda_1}\epsilon^{\theta-1/2}.\]
The factor $(|\Omega|\Lambda_1)^{-1}$ also gives the linear response of the critical bulk value $\phi_{0,q}^*$ in part~(i) to the charge amplitude $z_{i_0}q$ at $q=0$.

For $0<\theta<1/2$, the total charge $z_{i_0}q\epsilon^\theta$ tends to zero, yet \eqref{eq:1.22} shows that the boundary supremum norm diverges at least at the rate $\epsilon^{\theta-1/2}$.
For fixed non-electroneutral data, related blow-up phenomena were studied in one dimension in \cite{2011lee} and at the boundaries of general bounded domains in \cite{2018lee}.

Instead of perturbing one total concentration, we next keep the total concentrations fixed at the electroneutral vector $m$ and introduce a permanent charge $\rho_{\mathrm f}$ in \eqref{eq:1.02}.
For $\rho_{\mathrm f}=\epsilon^\theta\bar\rho$ with $\theta>0$ and a constant $\bar\rho\in\R\setminus\{0\}$, we ask whether the same critical scale and the same three regimes persist.
The total charge is now $\epsilon^\theta\bar\rho|\Omega|$, so the exact Robin balance \eqref{eq:1.23} below has the same scaling as \eqref{eq:1.16}.
The following theorem establishes this transition, with $\sqrt\epsilon$ as the critical scale, and gives second-order bulk and boundary-layer expansions at that scale.
\begin{theorem}[Permanent charge across the critical scale]\label{theorem:03}
Let the total concentrations be the electroneutral vector $m$ of \eqref{eq:1.04} and let $\rho_{\mathrm f}\in L^\infty(\Omega)$.
Then, for every $\epsilon>0$, the problem \eqref{eq:1.02}--\eqref{eq:1.03} has a unique solution $\phi_{\epsilon,\rho}\in H^2(\Omega)\cap L^\infty(\Omega)$.
This solution belongs to $\mathcal C^\infty(\overline\Omega)$ when $\rho_{\mathrm f}\in\mathcal C^\infty(\overline\Omega)$ and, in all cases, satisfies the exact Robin balance
\begin{align}\label{eq:1.23}
\sum_{k=0}^K\frac1{\gamma_k}\int_{\partial\Omega_k}\left(\phi_{\epsilon,\rho}-\phi_{bd,k}\right)\mathrm dS=\epsilon^{-1/2}\int_\Omega\!\rho_{\mathrm f}\,\mathrm dx.
\end{align}
Assume in addition that $\rho_{\mathrm f}=\epsilon^\theta\bar\rho$ with $\theta>0$ and a constant $\bar\rho\in\R\setminus\{0\}$.
Then the following statements hold.
\begin{enumerate}[label=\normalfont(\roman*)]
\item If $\theta=1/2$, then $\phi_{\epsilon,\rho}$ is uniformly bounded in $L^\infty(\Omega)$ for all sufficiently small $\epsilon$.
Let $\phi_{\epsilon,\rho}^*$ be the unique zero of the frozen nonlinearity $f_{\epsilon,\rho}$ defined in \eqref{eq:4.42}, which includes the constant permanent charge.
With $\phi_{0,\rho}^*$ and $\phi_{1,\rho}^*$ determined in \eqref{eq:4.41} and \eqref{eq:4.54}, respectively, we have
\begin{align}
&\phi_{\epsilon,\rho}^*=\phi_{0,\rho}^*+\sqrt\epsilon\,\phi_{1,\rho}^*+o(\sqrt\epsilon)\quad\text{as }\epsilon\to0^+,\label{eq:1.24}\\
&|\phi_{\epsilon,\rho}(x)-\phi_{\epsilon,\rho}^*|+\sqrt\epsilon\,|\nabla\phi_{\epsilon,\rho}(x)|
\leq\mathscr A_{\rho}e^{-\mathscr B_{\rho}\delta(x)/\sqrt\epsilon}\quad\text{for }x\in\overline\Omega,\label{eq:1.25}
\end{align}
where $\mathscr A_{\rho},\mathscr B_{\rho}>0$ are independent of $\epsilon$ and \eqref{eq:1.25} holds for all sufficiently small $\epsilon>0$.
The boundary layers and the full vector gradient have the following second-order expansions: for every $k\in\{0,1,\dots,K\}$ and every fixed $T>0$,
\begin{align}
&\sup_{\substack{p\in\partial\Omega_k\\0\leq t\leq T}}
\left|\phi_{\epsilon,\rho}(p-t\sqrt\epsilon\nu_p)-u_{k,\rho}(t)
-\sqrt\epsilon\big[(d-1)H(p)v_{k,\rho}(t)+w_{k,\rho}(t)\big]\right|=o(\sqrt\epsilon),\label{eq:1.26}\\
&\sup_{\substack{p\in\partial\Omega_k\\0\leq t\leq T}}
\left|\nabla\phi_{\epsilon,\rho}(p-t\sqrt\epsilon\nu_p)
+\left[\frac{u_{k,\rho}'(t)}{\sqrt\epsilon}+(d-1)H(p)v_{k,\rho}'(t)+w_{k,\rho}'(t)\right]\nu_p\right|=o(1)\label{eq:1.27}
\end{align}
as $\epsilon\to0^+$.
Here $u_{k,\rho}(t):=u_k(t;\phi_{0,\rho}^*)$ for $k=0,1,\dots,K$ and $t\geq0$, where $u_k(\cdot;s)$ is the unique bounded solution of \eqref{eq:4.04}.
The profiles $v_{k,\rho}$ and $w_{k,\rho}$ are defined in \eqref{eq:4.52} and \eqref{eq:4.53}, respectively.
The constants $\phi_{0,\rho}^*$, $\phi_{1,\rho}^*$, $\mathscr A_{\rho}$, $\mathscr B_{\rho}$ and the profiles $u_{k,\rho}$, $v_{k,\rho}$, $w_{k,\rho}$ depend only on $\bar\rho$, $\Omega$ and the physical data.
Moreover, $\phi_{0,\rho}^*\neq\phi_0^*$ and
\[\lim_{\epsilon\to0^+}\left\|\phi_{\epsilon,\rho}-\phi_\epsilon\right\|_{L^\infty(\Omega')}=|\phi_{0,\rho}^*-\phi_0^*|>0\]
for every $\Omega'\subset\subset\Omega$.
In addition, $\phi_{0,\rho}^*-\phi_0^*=\bar\rho/\Lambda_1+\mathcal O(\bar\rho^2)$ as $\bar\rho\to0$.
\item If $\theta>1/2$, then, for all sufficiently small $\epsilon$, the solutions are bounded uniformly in $L^\infty(\Omega)$, and
\[\left\|\phi_{\epsilon,\rho}-\phi_\epsilon\right\|_{L^\infty(\Omega)}\leq M_{\rho,\theta}\left(\epsilon^{\theta-1/2}+\sqrt\epsilon\right)\longrightarrow0,\]
where $M_{\rho,\theta}$ is independent of $\epsilon$.
Moreover, if $1/2<\theta<1$, then, for every $\Omega'\subset\subset\Omega$,
\[\left\|\phi_{\epsilon,\rho}-\phi_\epsilon\right\|_{L^\infty(\Omega')}=\frac{|\bar\rho|}{\Lambda_1}\,\epsilon^{\theta-1/2}\left(1+o(1)\right)\quad\text{as }\epsilon\to0^+.\]
\item If $0<\theta<1/2$, then
\[\left\|\phi_{\epsilon,\rho}\right\|_{L^\infty(\partial\Omega)}\geq\frac{|\bar\rho||\Omega|\epsilon^{\theta-1/2}-\displaystyle\sum_{k=0}^K\frac{|\partial\Omega_k|}{\gamma_k}|\phi_{bd,k}|}{\displaystyle\sum_{k=0}^K\frac{|\partial\Omega_k|}{\gamma_k}}\longrightarrow\infty.\]
\end{enumerate}
\end{theorem}
At the critical scale $\theta=1/2$, the limiting compatibility law $G(\phi_{0,\rho}^*)=\bar\rho|\Omega|$ selects the bulk value, and the leading layer profiles are $u_{k,\rho}=u_k(\cdot;\phi_{0,\rho}^*)$.
For both perturbations, the first-eigenfunction layer profile $\mathscr U_k$ in \eqref{eq:1.13} also describes the linear response of the limiting equilibrium layers to the charge amplitude.
Indeed, \Cref{lemma:4.03}(c) gives $\partial_su_k(t;\phi_0^*)=|\Omega|^{1/2}\mathscr U_k(t)$ for $t\geq0$ and $k=0,\dots,K$.
The expansions of $\phi_{0,q}^*$ and $\phi_{0,\rho}^*$ at zero charge amplitude in \Cref{theorem:02}(i) and \Cref{theorem:03}(i), together with the smooth dependence in \Cref{lemma:4.03}(a), therefore give
\begin{align*}
u_{k,\rho}(t)-u_k(t)&=\frac{\bar\rho|\Omega|^{1/2}}{\Lambda_1}\mathscr U_k(t)+o(\bar\rho)\quad\text{as }\bar\rho\to0,\\
u_{k,q}(t)-u_k(t)&=\frac{z_{i_0}q}{|\Omega|^{1/2}\Lambda_1}\mathscr U_k(t)+o(q)\quad\text{as }q\to0,
\end{align*}
uniformly for $0\leq t\leq T$, for every fixed $T>0$ and $k=0,1,\dots,K$.

The perturbations in \Cref{theorem:02}(i) and \Cref{theorem:03}(i) have the same leading bulk value and boundary-layer profiles when their total charges agree.
If $z_{i_0}q=\bar\rho|\Omega|$, then \eqref{eq:4.24} and \eqref{eq:4.41} give $\phi_{0,q}^*=\phi_{0,\rho}^*$ and hence $u_{k,q}=u_{k,\rho}$.
The profiles describing the effect of the mean curvature also satisfy $v_{k,q}=v_{k,\rho}$ for $k=0,1,\dots,K$.
The forcing functions in \eqref{eq:4.31} and \eqref{eq:4.49}, however, satisfy
\[\widehat f_{1,\rho}(\phi)-\widehat f_{1,q}(\phi)=\bar\rho\left[1-e^{-z_{i_0}(\phi-\phi_{0,\rho}^*)}\right].\]
To see that this difference can affect the second-order bulk coefficient, choose $z_{i_0}q=\bar\rho|\Omega|>G(\overline{\phi_{bd}})>0$ and write $s=\phi_{0,q}^*=\phi_{0,\rho}^*$.
Since $G$ is strictly increasing, $s>\overline{\phi_{bd}}$.
By \Cref{lemma:4.03}(a), $u_k(t;s)<s$ for all $k$ and $t\geq0$, so the difference above has the same strict sign along every profile.
In \eqref{eq:4.37} and \eqref{eq:4.54}, the curvature terms agree, the weights $1-\partial_su_k(t;s)$ are positive by \eqref{eq:4.10}, and both denominators equal $G'(s)>0$.
Thus $\phi_{1,q}^*\neq\phi_{1,\rho}^*$, and by \eqref{eq:4.35} and \eqref{eq:4.53} the corresponding $w$-profiles have different limits at infinity.
The second-order expansions can therefore distinguish a change in one ionic total concentration from the addition of a constant permanent charge with the ionic total concentrations fixed.

\subsection{Stability under the Poisson--Nernst--Planck flow}\label{sec:1.4}

Another application concerns the stability of the equilibrium under the PNP flow.
For $\epsilon>0$, we consider the Poisson--Nernst--Planck (PNP) system for the ionic concentrations $c_i=c_i(x,t)$ and the electric potential $\phi=\phi(x,t)$:
\begin{align}
\partial_tc_i&=\nabla\cdot\left(\nabla c_i+z_ic_i\nabla\phi\right)\quad\text{in }\Omega\times(0,\infty),\quad i=1,\dots,I,\label{eq:1.28}\\
-\epsilon\Delta\phi&=\rho_{\mathrm f}+\sum_{i=1}^Iz_ic_i\quad\text{in }\Omega\times(0,\infty).\label{eq:1.29}
\end{align}
The concentrations satisfy the no-flux boundary condition
\begin{equation}\label{eq:1.30}
\partial_\nu c_i+z_ic_i\partial_\nu\phi=0\quad\text{on }\partial\Omega\times(0,\infty),\quad i=1,\dots,I,
\end{equation}
and the potential satisfies the Robin condition \eqref{eq:1.03} at every time.
The permanent charge $\rho_{\mathrm f}=\rho_{\mathrm f}(x)$ and the boundary data are independent of time.
In \Cref{theorem:04,theorem:05} we take $\rho_{\mathrm f}=0$ and initial masses $m_1,\dots,m_I$ satisfying \eqref{eq:1.04}.
Integrating the concentration equations over $\Omega$ and using \eqref{eq:1.30}, we obtain
\begin{equation}\label{eq:1.31}
\int_\Omega c_i(x,t)\,\mathrm dx=\int_\Omega c_i(x,0)\,\mathrm dx=m_i\quad\text{for }t\geq0\text{ and }i=1,\dots,I.
\end{equation}
The steady states have the normalized Boltzmann form $c_i=c_i[\phi]$, so their potentials solve \eqref{eq:1.02}--\eqref{eq:1.03} (cf. \Cref{prop:5.01}).

Since $\lambda_1(\epsilon)\to0$ by \eqref{eq:1.10}, we ask whether the relative free energy of the PNP flow still decays exponentially at a rate independent of $\epsilon$.
For the one-dimensional PNP system, Hsieh and Lin \cite[Corollary~1.2]{2015hsieh} proved that mass-preserving concentration perturbations about a boundary-layer equilibrium decay exponentially in $H^{-1}$ under the linearized flow, at a rate independent of $\epsilon$.
Their estimate assumes that the coefficient of the normal derivative in the Robin condition is uniformly bounded above and exceeds a sufficiently large multiple of $\sqrt\epsilon$.
Hsieh \cite[Corollary~1]{2019hsieh} obtained analogous nonlinear $H^{-1}$ decay estimates for mass-preserving radial perturbations in annuli with a smooth positive radial dielectric coefficient.
The result requires similar restrictions on the Robin coefficients and an $\epsilon$-dependent smallness condition on the initial perturbation.
For the linearized flow, \Cref{theorem:04} gives an $\epsilon$-independent energy decay rate without symmetry assumptions and for arbitrary fixed positive parameters $\gamma_0,\dots,\gamma_K$ in \eqref{eq:1.03}.
We use the two spectral scales of $L_\epsilon$ to estimate separately the projections of the potential perturbation onto $\operatorname{span}\{\psi_{1,\epsilon}\}$ and its $L^2(\Omega)$-orthogonal complement.
\Cref{theorem:05} gives corresponding nonlinear energy decay and time-integrated potential estimates for sufficiently regular global solutions whose concentrations are bounded above and away from zero by $\epsilon$-independent constants after an $\epsilon$-independent positive time.

For positive concentrations, set $\mu_i:=\log c_i+z_i\phi$.
The equilibrium potential is $\phi_\epsilon$, and the equilibrium densities are the normalized Boltzmann densities
\begin{equation}\label{eq:1.32}
c_{i,\epsilon}:=c_i[\phi_\epsilon]=\frac{m_i}{A_{i,\epsilon}}e^{-z_i\phi_\epsilon}>0\quad\text{in }\overline\Omega.
\end{equation}
We write $c_\epsilon:=(c_{1,\epsilon},\dots,c_{I,\epsilon})$, so that the equilibrium is the pair $(c_\epsilon,\phi_\epsilon)$.
By \eqref{eq:2.03}, $c_{i,\epsilon}$ satisfies
\begin{equation}\label{eq:1.33}
\underline c_i:=\frac{m_i}{\beta|\Omega|}\leq c_{i,\epsilon}\leq\frac{m_i\beta}{|\Omega|}=:\overline c_i\quad\text{for }i=1,\dots,I,
\end{equation}
where $\beta=\beta_2/\beta_1$ is independent of $\epsilon$.
Let $a_\epsilon[u,v]$ be the Robin form \eqref{eq:3.04}, and write $\displaystyle a_\epsilon[u]:=a_\epsilon[u,u]=\epsilon\|\nabla u\|_{L^2(\Omega)}^2+\sum_{k=0}^K\frac{\sqrt\epsilon}{\gamma_k}\|u\|_{L^2(\partial\Omega_k)}^2$.
The entropy production and the relative free energy of the flow are
\begin{align}
\mathcal D(t)&:=\sum_{i=1}^I\int_\Omega c_i|\nabla\mu_i|^2\,\mathrm dx\geq0\quad\text{for }t>0,\label{eq:1.34}\\
\mathcal E(t)&:=\sum_{i=1}^I\int_\Omega\left(c_i\log\frac{c_i}{c_{i,\epsilon}}-c_i+c_{i,\epsilon}\right)\,\mathrm dx+\frac12a_\epsilon[\phi(t)-\phi_\epsilon]\geq0\quad\text{for }t\geq0.\label{eq:1.35}
\end{align}
At $t=0$ we use the convention $0\log 0=0$ and determine $\phi(0)$ from \eqref{eq:5.03} with $\rho(0)=\sum_{i=1}^I z_i c_i(0)$.

We call the first summand of \eqref{eq:1.35} the entropy part of $\mathcal E$ and the second one, $\frac12a_\epsilon[\phi(t)-\phi_\epsilon]$, its field part.
Thus the entropy part of $\mathcal E$ depends on the concentrations and its field part on the potential, whereas the CCPB functional \eqref{eq:1.01} depends on the potential alone.
Along the PNP flow, $\frac{\mathrm d}{\mathrm dt}\mathcal E=-\mathcal D$ by \eqref{eq:5.20}.

For perturbations preserving the masses, write $c_i=c_{i,\epsilon}(1+\sigma_i)$ and $\phi=\phi_\epsilon+\psi$, and set $c_i^{\mathrm{lin}}:=c_{i,\epsilon}\sigma_i$ and $\mu_i^{\mathrm{lin}}:=\sigma_i+z_i\psi$.
Linearizing \eqref{eq:1.03} and \eqref{eq:1.28}--\eqref{eq:1.30} at the equilibrium gives the system
\begin{align}
&\partial_tc_i^{\mathrm{lin}}=\nabla\cdot\left(c_{i,\epsilon}\nabla\mu_i^{\mathrm{lin}}\right)\quad\text{in }\Omega,\quad i=1,\dots,I,\label{eq:1.36}\\
&-\epsilon\Delta\psi=\sum_{i=1}^Iz_ic_i^{\mathrm{lin}}\quad\text{in }\Omega,\label{eq:1.37}\\
&\partial_\nu\mu_i^{\mathrm{lin}}=0\quad\text{on }\partial\Omega,\quad i=1,\dots,I,\label{eq:1.38}\\
&\psi+\gamma_k\sqrt\epsilon\,\partial_\nu\psi=0\quad\text{on }\partial\Omega_k,\quad k=0,1,\dots,K,\label{eq:1.39}
\end{align}
with $\int_\Omega c_i^{\mathrm{lin}}\,\mathrm dx=0$ for $i=1,\dots,I$.
We write $c^{\mathrm{lin}}:=(c_1^{\mathrm{lin}},\dots,c_I^{\mathrm{lin}})$.
The corresponding energy and entropy production are
\begin{equation}\label{eq:1.40}
\mathcal E^{\mathrm{lin}}(t):=\frac12\sum_{i=1}^I\int_\Omega c_{i,\epsilon}\sigma_i^2\,\mathrm dx+\frac12a_\epsilon[\psi],\qquad \mathcal D^{\mathrm{lin}}(t):=\sum_{i=1}^I\int_\Omega c_{i,\epsilon}\left|\nabla\mu_i^{\mathrm{lin}}\right|^2\,\mathrm dx\quad\text{for }t\geq0.
\end{equation}
At $t=0$, we set $\mathcal D^{\mathrm{lin}}(0)=+\infty$ if $\mu_i^{\mathrm{lin}}(0)\notin H^1(\Omega)$ for some $i$.
Along the linearized flow, $\frac{\mathrm d}{\mathrm dt}\mathcal E^{\mathrm{lin}}=-\mathcal D^{\mathrm{lin}}$ by \eqref{eq:5.15}.
We let $C_P=C_P(\Omega)>0$ denote the Poincar\'e--Wirtinger constant of $\Omega$, i.e., the reciprocal of the first nonzero Neumann eigenvalue of $-\Delta$ on $\Omega$ (cf. \Cref{lemma:5.02}).
We write $P\psi:=\langle\psi,\psi_{1,\epsilon}\rangle_{L^2(\Omega)}\psi_{1,\epsilon}$ and $P^\perp\psi:=\psi-P\psi$ for the projections onto the first eigenfunction and its orthogonal complement, and we call $P\psi$ the soft component and $P^\perp\psi$ the orthogonal component of $\psi$.

For each fixed $\epsilon>0$ and each initial concentration perturbation in $(L^2(\Omega))^I$ with zero mass for every species, \Cref{lemma:5.05}(c) gives a unique global solution of \eqref{eq:1.36}--\eqref{eq:1.39} with the regularity \eqref{eq:1.41}.
The following theorem establishes a priori energy and potential estimates for this solution, with an energy decay rate independent of $\epsilon$.
\begin{theorem}[Linearized PNP stability and the two potential components]\label{theorem:04}
Let $\epsilon>0$ and $\rho_{\mathrm f}=0$, let $\mathcal E^{\mathrm{lin}}$ and $\mathcal D^{\mathrm{lin}}$ be as in \eqref{eq:1.40}, and let $(c^{\mathrm{lin}},\psi)$ be a solution of \eqref{eq:1.36}--\eqref{eq:1.39} with $\langle c_i^{\mathrm{lin}}(0),1\rangle_{L^2(\Omega)}=0$ and the regularity of standard linear parabolic theory, i.e.,
\begin{align}\label{eq:1.41}
c_i^{\mathrm{lin}}\in\mathcal C([0,\infty);L^2(\Omega))\cap\mathcal C^1((0,\infty);L^2(\Omega))\quad\text{with}~c_i^{\mathrm{lin}}(t)\in H^2(\Omega)~\text{for}~t>0~\text{and}~i=1,\dots,I.
\end{align}
Set $\Lambda_{\mathrm{lin}}:=(\beta C_P)^{-1}>0$, where $\beta=\beta_2/\beta_1\geq1$ is the ratio of the constants in \eqref{eq:2.03}, and $C_P$ is the Poincar\'e--Wirtinger constant of $\Omega$.
Then the following statements hold.
\begin{enumerate}[label=\normalfont(\roman*)]
\item The entropy production satisfies
\begin{align}\label{eq:1.42}
\mathcal D^{\mathrm{lin}}\geq\Lambda_{\mathrm{lin}}\left(2\mathcal E^{\mathrm{lin}}+Q_\epsilon[\psi]\right)\geq2\Lambda_{\mathrm{lin}}\mathcal E^{\mathrm{lin}},
\end{align}
and consequently $\mathcal E^{\mathrm{lin}}(t)\leq e^{-2\Lambda_{\mathrm{lin}}t}\mathcal E^{\mathrm{lin}}(0)$ for $t\geq0$.
Moreover,
\[\sum_{i=1}^I\|c_i^{\mathrm{lin}}(t)\|_{L^2(\Omega)}^2\leq2\left(\max_{1\leq i\leq I}\overline c_i\right)e^{-2\Lambda_{\mathrm{lin}}t}\mathcal E^{\mathrm{lin}}(0),\qquad a_\epsilon[\psi(t)]\leq2e^{-2\Lambda_{\mathrm{lin}}t}\mathcal E^{\mathrm{lin}}(0)\quad\text{for }t\geq0,\]
where $\overline c_i=m_i\beta/|\Omega|$ is an upper bound for the equilibrium density $c_{i,\epsilon}$ in \eqref{eq:1.33}.
\item The two potential components satisfy the exponentially weighted time-integrated bound
\begin{equation}\label{eq:1.43}
\int_0^\infty e^{2\Lambda_{\mathrm{lin}}s}\bigl(\lambda_1(\epsilon)\|P\psi(s)\|_{L^2(\Omega)}^2+\lambda_2(\epsilon)\|P^\perp\psi(s)\|_{L^2(\Omega)}^2\bigr)\,\mathrm ds
\leq\int_0^\infty e^{2\Lambda_{\mathrm{lin}}s}Q_\epsilon[\psi(s)]\,\mathrm ds
\leq\frac{\mathcal E^{\mathrm{lin}}(0)}{\Lambda_{\mathrm{lin}}}.
\end{equation}
\item 
For every $0\leq t_0<t$, the two potential components satisfy
\begin{equation}\label{eq:1.44}
\lambda_1(\epsilon)\|P\psi(t)\|_{L^2(\Omega)}^2+\lambda_2(\epsilon)\|P^\perp\psi(t)\|_{L^2(\Omega)}^2\leq Q_\epsilon[\psi(t)]\leq\frac{e^{-2\Lambda_{\mathrm{lin}}(t-t_0)-1}}{\Lambda_{\mathrm{lin}}(t-t_0)}\,\mathcal E^{\mathrm{lin}}(t_0).
\end{equation}
\end{enumerate}
\end{theorem}

The energy decay rate $2\Lambda_{\mathrm{lin}}$ in \Cref{theorem:04}(i) is independent of $\epsilon$, although $\lambda_1(\epsilon)\to0$ by \eqref{eq:1.10}.
This rate comes from the weighted Poincar\'e inequality and the bound $\beta$ on the equilibrium density ratios.
The energy decay uses the term $Q_\epsilon[\psi]$ in \eqref{eq:1.42} only through $Q_\epsilon\geq0$, so no positive lower bound for $\lambda_1(\epsilon)$ is involved.
The operator $L_\epsilon$ represents the Hessian of the CCPB functional \eqref{eq:1.01} at $\phi_\epsilon$, whereas the generator of the linearized PNP flow acts on mass-free concentration perturbations, that is, perturbations with zero integral for each species, and has a spectral gap of at least $\Lambda_{\mathrm{lin}}$ by \eqref{eq:5.17}.

The two spectral scales of $L_\epsilon$ enter parts~(ii) and~(iii) through \eqref{eq:5.06}, which bounds the squared $L^2$-norms of $P\psi$ and $P^\perp\psi$ by $Q_\epsilon[\psi]/\lambda_1(\epsilon)$ and $Q_\epsilon[\psi]/\lambda_2(\epsilon)$, respectively.
For the orthogonal component, \Cref{corollary:01} gives $\lambda_2(\epsilon)^{-1}\leq2/\underline E$ for $0<\epsilon<\epsilon^*$.
For the soft component, \eqref{eq:1.10} gives $\lambda_1(\epsilon)^{-1}\sim(\Lambda_1\sqrt\epsilon)^{-1}$ as $\epsilon\to0^+$.
By \eqref{eq:3.16} with $p=2$, the soft component $P\psi$ differs from the spatial mean of $\psi$ by $\mathcal O(\epsilon^{1/4})\|\psi\|_{L^2(\Omega)}$ in $L^2(\Omega)$.

For the pointwise bounds in \Cref{theorem:04}(iii), the spectral representation gives an upper bound for $\mathcal D^{\mathrm{lin}}-2\Lambda_{\mathrm{lin}}\mathcal E^{\mathrm{lin}}$, which controls $Q_\epsilon[\psi]$ by \eqref{eq:1.42}.
For $t>t_0$, the time dependence in \eqref{eq:1.44} is given by $(t-t_0)^{-1}e^{-2\Lambda_{\mathrm{lin}}(t-t_0)}$.
For any waiting time $s>0$ independent of $\epsilon$, this gives a purely exponential bound for $Q_\epsilon[\psi(t)]$ with the energy decay rate $2\Lambda_{\mathrm{lin}}$ and a constant independent of $\epsilon$ whenever $t-t_0\geq s$.
At the initial time, \Cref{remark:03} shows that neither $\|P\psi(0)\|_{L^2(\Omega)}^2$ nor $\|P^\perp\psi(0)\|_{L^2(\Omega)}^2$ is bounded by the initial energy with a constant independent of $\epsilon$.

For the nonlinear flow, we derive a priori stability estimates under the global existence and regularity hypothesis \ref{A1} and the uniform concentration bounds in \ref{A2}.
These estimates give exponential energy decay at a rate independent of $\epsilon$ and exponentially weighted time-integrated bounds for the two potential components.

We now state the precise hypotheses for the nonlinear results, which are imposed for $\epsilon$ in a given subset of $(0,\infty)$.
\begin{enumerate}[label=\normalfont(A\arabic*)]
\item\label{A1} $(c,\phi)=(c_1,\dots,c_I,\phi)$ is a global solution of \eqref{eq:1.28}--\eqref{eq:1.29} with initial masses $m_1,\dots,m_I$.
The no-flux condition \eqref{eq:1.30} and the Robin condition \eqref{eq:1.03} hold for every $t>0$.
The concentrations satisfy $c_i\in\mathcal C(\overline\Omega\times[0,\infty))\cap\mathcal C^{2,1}(\overline\Omega\times[t_1,t_2])$ for every $0<t_1<t_2<\infty$ and $i=1,\dots,I$, and $c_i>0$ in $\overline\Omega\times(0,\infty)$.
The potential satisfies $\phi(\cdot,t)\in\mathcal C^2(\overline\Omega)$ for $t>0$ and $\phi\in\mathcal C^1((0,\infty);H^1(\Omega))$.
\item\label{A2} There exist $t_0>0$ and $0<\underline c\leq\overline c<\infty$, all independent of $\epsilon$, such that $\underline c\leq c_i(x,t)\leq\overline c$ for $x\in\overline\Omega$, $t\geq t_0$ and $i=1,\dots,I$.
\end{enumerate}

Since $\underline c_i$ and $\overline c_i$ in \eqref{eq:1.33} are independent of $\epsilon$, we enlarge $[\underline c,\overline c]$, if necessary, so that
\begin{equation}\label{eq:1.45}
\underline c\leq\underline c_i\leq c_{i,\epsilon}\leq\overline c_i\leq\overline c\quad\text{in }\overline\Omega\quad\text{for }i=1,\dots,I.
\end{equation}
Let $A_\epsilon$ denote the Robin Laplacian associated with $a_\epsilon$, whose first eigenvalue $\lambda_1(A_\epsilon)$ is the optimal $L^2$-coercivity constant of $a_\epsilon$ (cf. \Cref{lemma:4.01}).
The following theorem states this conditional nonlinear result.
\begin{theorem}[Conditional nonlinear PNP stability]\label{theorem:05}
Let $\epsilon>0$ and $\rho_{\mathrm f}=0$, and let $\mathcal D$ and $\mathcal E$ be as in \eqref{eq:1.34} and \eqref{eq:1.35}.
Assume that \ref{A1} and \ref{A2} hold, with $t_0>0$ as in \ref{A2}.
Write $\psi:=\phi-\phi_\epsilon$ for the potential perturbation.
Set $r:=\underline c/\overline c\in(0,1]$, $\Lambda_{\mathrm{nl}}:=r^2/(2C_P)$ and $\Lambda_Q:=r^5/\bigl(4C_P(3r^3+4)\bigr)$.
Then $\Lambda_{\mathrm{nl}}$ and $\Lambda_Q$ depend only on $r$ and $C_P$ and are independent of $\epsilon$, and the following statements hold.
\begin{enumerate}[label=\normalfont(\roman*)]
\item The entropy production satisfies
\begin{align}\label{eq:1.46}
\mathcal D(t)\geq\Lambda_{\mathrm{nl}}\mathcal E(t)\quad\text{for}~t\geq t_0,
\end{align}
and hence $\mathcal E(t)\leq e^{-\Lambda_{\mathrm{nl}}(t-t_0)}\mathcal E(t_0)$ for $t\geq t_0$.
Consequently, for $t\geq t_0$,
\begin{align}
\label{eq:1.47}
&\sum_{i=1}^I\|c_i(t)-c_{i,\epsilon}\|_{L^2(\Omega)}^2\leq2\overline c\,\mathcal E(t_0)e^{-\Lambda_{\mathrm{nl}}(t-t_0)},\\
\label{eq:1.48}
&\lambda_1(A_\epsilon)\|\psi(t)\|_{L^2(\Omega)}^2\leq a_\epsilon[\psi(t)]\leq2\mathcal E(t_0)e^{-\Lambda_{\mathrm{nl}}(t-t_0)}.
\end{align}
Here $\lambda_1(A_\epsilon)\geq C_5\epsilon$ for $0<\epsilon\leq1$, where $C_5>0$ is independent of $\epsilon$ (cf. \Cref{lemma:4.01}).
\item The two potential components satisfy the exponentially weighted time-integrated bound
\begin{equation}\label{eq:1.49}
\int_{t_0}^\infty e^{\Lambda_{\mathrm{nl}}(s-t_0)/2}\bigl(\lambda_1(\epsilon)\|P\psi(s)\|_{L^2(\Omega)}^2+\lambda_2(\epsilon)\|P^\perp\psi(s)\|_{L^2(\Omega)}^2\bigr)\,\mathrm ds
\leq\int_{t_0}^\infty e^{\Lambda_{\mathrm{nl}}(s-t_0)/2}Q_\epsilon[\psi(s)]\,\mathrm ds
\leq\frac{\mathcal E(t_0)}{\Lambda_Q}.
\end{equation}
\end{enumerate}
\end{theorem}

In \Cref{theorem:05}, the weights in $\mathcal D$ are the evolving concentrations $c_i(t)$, and \ref{A2} provides the uniform bounds needed for the weighted Poincar\'e inequality and comparison with the equilibrium densities.
Under \ref{A1} and \ref{A2}, the nonlinear flow therefore has an energy decay estimate with a rate independent of $\epsilon$, as does the linearized flow.
Dividing \eqref{eq:1.48} by $\lambda_1(A_\epsilon)$ and taking square roots gives the factor $\lambda_1(A_\epsilon)^{-1/2}$, which is of exact order $\epsilon^{-1/2}$ by \eqref{eq:E.05}.
\Cref{remark:05} shows that this order is sharp for bounds on $\|\phi-\phi_\epsilon\|_{L^2(\Omega)}$ in terms of $\mathcal E^{1/2}$ alone.

One way to obtain solutions satisfying \ref{A1} and \ref{A2} is to choose initial data that have the prescribed species masses, satisfy the no-flux condition \eqref{eq:1.30} at $t=0$, and have electrochemical potentials sufficiently close to their equilibrium values in $W^{2,p}(\Omega)$ for some $d<p<\infty$.
The smallness threshold may depend on $\epsilon$.
Related small-data stability results are known for the two-species Debye system with Dirichlet potential data \cite[Theorem~4 and Remark~5]{1994biler} and, under an $\epsilon$-dependent smallness condition, for one-dimensional PNP boundary layers with Robin potential data \cite[Corollary~1.4]{2015hsieh}.
\Cref{remark:04} explains how the spectral gap of the linearized flow, together with H\"older maximal regularity \cite{2009pruess}, yields such solutions for the present Robin problem.

\subsection{Notation and organization}\label{sec:1.5}

We use the following notation throughout the paper.
\begin{itemize}[leftmargin=2.2em]
\item $\Omega=\Omega_0\setminus\bigcup_{k=1}^K\overline{\Omega_k}$ is a bounded smooth domain in $\R^d$ with $K$ holes, and $\partial\Omega=\bigcup_{k=0}^K\partial\Omega_k$ is the disjoint union of its connected components. Here $d\geq2$ is the dimension and $K\geq1$.
\item $|\Omega|$ is the volume of $\Omega$, and $|\partial\Omega_k|$ is the surface area of $\partial\Omega_k$.
\item For $p\in\partial\Omega$, $\nu_p$ is the value at $p$ of the unit normal $\nu$ pointing outward from $\Omega$.
\item $\delta(x):=\dist(x,\partial\Omega)$ and $\delta_k(x):=\dist(x,\partial\Omega_k)$ denote distance functions, so that $\delta(x)=\min\limits_{0\leq k\leq K}\delta_k(x)$.
\item $\mathcal T_k(s)$ is the collar of width $s$ along $\partial\Omega_k$, and $\delta_\Omega$ is the width fixed in \Cref{sec:2.1}, for which the collars $\mathcal T_k(3\delta_\Omega)$ are pairwise disjoint.
\item $H(p)$ is the mean curvature of $\partial\Omega$ at $p$ with respect to $\Omega$, and $\mathscr H_k$ is the integral of $H$ over $\partial\Omega_k$.
\item $\R_+^d:=\{z=(z',z^d)\in\R^{d-1}\times\R\,:\,z^d>0\}$ and $B_r^+:=B_r(0)\cap\R_+^d$.
\item $\phi_\epsilon$ is the electroneutral equilibrium, $\phi_\epsilon^*$ is the unique zero of the frozen nonlinearity $f_\epsilon$ in \eqref{eq:2.01}, and $\phi_0^*$ is the reference bulk potential.
\item $\langle\cdot,\cdot\rangle_{L^2(\Omega)}$ and $\|\cdot\|_{L^2(\Omega)}$ denote the inner product and the norm of $L^2(\Omega)$, and $\langle\cdot\rangle_{i,\epsilon}$ is the weighted average with respect to $e^{-z_i\phi_\epsilon}$.
\item $\lambda_j(\epsilon)$, $j\in\mathbb N$, are the eigenvalues of $L_\epsilon$ in nondecreasing order, counted with multiplicity, and $\psi_{1,\epsilon}$ is the $L^2$-normalized positive first eigenfunction.
\item The physical data and the threshold $\epsilon^*$ are as specified before \Cref{theorem:01}.
\item $\mathcal O$ and $o$ refer to the limit $\epsilon\to0^+$ unless another limit is indicated.
The symbols $M$, $M'$ and $M''$ denote generic positive constants that are independent of $\epsilon$ and may change from line to line.
Unless otherwise stated, they depend only on $\Omega$, the physical data and, where applicable, the fixed perturbation parameters.
The constants $C_1,\dots,C_5$ are numbered in order of definition, and the dependence of each on $\Omega$ and the physical data is stated where it is defined.
\end{itemize}

The rest of the paper is organized as follows.
In \Cref{sec:2}, we recall the boundary normal coordinates and the boundary-layer profiles of $\phi_\epsilon$ from \cite{2025lyu} and derive the collar estimates used in the spectral analysis of $L_\epsilon$.
That analysis occupies \Cref{sec:3} and yields \Cref{theorem:01} and \Cref{corollary:01}.
We then study the equilibrium response to a vanishing net-charge imbalance in \Cref{sec:4} (\Cref{theorem:02,theorem:03}) and apply the spectral results to the PNP flow in \Cref{sec:5} (\Cref{theorem:04,theorem:05}).
\Cref{sec:6} concludes with a summary and further remarks.

\Cref{sec:A} collects auxiliary estimates and results on half-line Robin problems, and \Cref{sec:B} computes the Laplacian in boundary normal coordinates.
An explicit example with $\underline E<\omega_0^2$ is given in \Cref{sec:C}, and \Cref{sec:D} treats the half-line profiles and the limiting compatibility law.
\Cref{sec:E} contains supplementary proofs for the states used in \Cref{remark:03,remark:05}.

\noindent\textbf{Acknowledgment.} The research of T.-C. Lin is partially supported by the National Center for Theoretical Sciences (NCTS) and NSTC grant 115-2115-M-002-013. J.-H. Lyu thanks NCTS, where he is a postdoctoral researcher, for providing an excellent academic research environment.

\section{Preliminaries}\label{sec:2}
For the electroneutral equilibrium with $\rho_{\mathrm f}=0$, we recall the estimates of \cite{2025lyu} in \Cref{sec:2.1} and introduce boundary normal coordinates in \Cref{sec:2.2}.
In \Cref{sec:2.3}, we use these coordinates to describe the boundary-layer expansion of $\phi_\epsilon$ and derive uniform collar estimates.

\subsection{Estimates of \texorpdfstring{$\phi_\epsilon$}{phi.epsilon} and \texorpdfstring{$f_\epsilon$}{f.epsilon}}\label{sec:2.1}

For $\rho_{\mathrm f}=0$, the problem \eqref{eq:1.02}--\eqref{eq:1.03} has a unique solution $\phi_\epsilon\in\mathcal C^\infty(\overline\Omega)$ (cf. \Cref{prop:4.02}).
We rewrite \eqref{eq:1.02} as $-\epsilon\Delta\phi_\epsilon=f_\epsilon(\phi_\epsilon)$ in $\Omega$, where
\begin{align}\label{eq:2.01}
f_\epsilon(\phi):=\sum_{i=1}^{I}\frac{m_iz_i}{A_{i,\epsilon}}e^{-z_i\phi}\quad\text{for}~\phi\in\R,
\end{align}
and $A_{i,\epsilon}=\int_\Omega\!e^{-z_i\phi_\epsilon(y)}\,\mathrm dy$ for $i=1,\dots,I$.
The function $f_\epsilon$ is strictly decreasing on $\R$, since $f_\epsilon'(\phi)=-\sum\limits_{i=1}^{I}\frac{m_iz_i^2}{A_{i,\epsilon}}e^{-z_i\phi}<0$ for $\phi\in\R$ and $\epsilon>0$.
Since $m_i>0$ and \eqref{eq:1.04} holds, both positive and negative valences occur.
Thus $f_\epsilon(\phi)\to\mp\infty$ as $\phi\to\pm\infty$, and strict monotonicity gives a unique zero $\phi_\epsilon^*$.
By \cite[Propositions~3.1 and~3.2]{2025lyu}, we have
\begin{align}\label{eq:2.02}
\underline{\phi_{bd}}\leq\phi_\epsilon(x)\leq\overline{\phi_{bd}}\quad\text{for}~x\in\overline\Omega\qquad\text{and}\qquad\underline{\phi_{bd}}<\phi_\epsilon^*<\overline{\phi_{bd}}\qquad\text{for}~\epsilon>0,
\end{align}
where $\underline{\phi_{bd}}=\min\limits_{0\leq k\leq K}\phi_{bd,k}$ and $\overline{\phi_{bd}}=\max\limits_{0\leq k\leq K}\phi_{bd,k}$.
Thus, there exist positive constants $\beta_1$ and $\beta_2$ independent of $\epsilon$ such that
\begin{align}\label{eq:2.03}
0<\beta_1\leq e^{-z_i\phi}\leq\beta_2\quad\text{for }\phi\in[\underline{\phi_{bd}},\overline{\phi_{bd}}]~\text{and}~i=1,\dots,I,
\end{align}
which implies $\beta_1|\Omega|\leq A_{i,\epsilon}\leq\beta_2|\Omega|$ for $i=1,\dots,I$ and $\epsilon>0$.
We also write $\beta:=\beta_2/\beta_1\geq1$ for the ratio of the two constants.
We set
\begin{align}\label{eq:2.04}
\omega_*:=\sqrt{\frac1{\beta|\Omega|}\sum_{i=1}^Im_iz_i^2}>0,
\end{align}
so that \eqref{eq:2.03} gives
\begin{align}\label{eq:2.05}
f_\epsilon'(\phi)\leq-\omega_*^2\quad\text{for}~\phi\in[\underline{\phi_{bd}},\overline{\phi_{bd}}]~\text{and}~\epsilon>0.
\end{align}

We write $\delta_k(x):=\dist(x,\partial\Omega_k)$ for $k=0,1,\dots,K$ and $\delta(x):=\dist(x,\partial\Omega)=\min\limits_{0\leq k\leq K}\delta_k(x)$ for $x\in\overline\Omega$, and set
\[\mathcal T_k(s):=\{x\in\overline\Omega\,:\,\delta_k(x)\leq s\}\quad\text{for }s>0\text{ and }k=0,1,\dots,K\]
for the closed tubular neighborhood of width $s$ along $\partial\Omega_k$, which we call the collar (one-sided tube) of $\partial\Omega_k$.
Since $\partial\Omega$ is smooth and compact, there exists $\delta_\Omega\in(0,\operatorname{diam}(\Omega)]$ such that the collars $\mathcal T_0(3\delta_\Omega),\dots,\mathcal T_K(3\delta_\Omega)$ are pairwise disjoint and such that $\delta=\delta_k$ is smooth and satisfies $|\nabla\delta|=1$ on $\mathcal T_k(3\delta_\Omega)$ for $k=0,1,\dots,K$ (cf. \cite[Lemma~14.16]{1977gilbarg}).
For $x\in\mathcal T_k(2\delta_\Omega)$ we let $\pi_k(x)\in\partial\Omega_k$ denote the unique nearest boundary point.
Then $x=\pi_k(x)-\delta_k(x)\nu_{\pi_k(x)}$.
Since $\pi_k(x)=x-\delta_k(x)\nabla\delta_k(x)$ and $\delta_k$ is smooth on $\mathcal T_k(2\delta_\Omega)$, the map $\pi_k$ is smooth there.

The global exponential estimate in \cite[(3.36)]{2025lyu} gives constants $\mathscr A_\phi,\mathscr B_\phi>0$, independent of $\epsilon$, such that
\begin{align}\label{eq:2.06}
|\phi_\epsilon(x)-\phi_\epsilon^*|
\leq\mathscr A_\phi e^{-\mathscr B_\phi\delta(x)/\sqrt\epsilon}
\quad\text{for }x\in\overline\Omega\text{ and }0<\epsilon<\epsilon^*.
\end{align}

Let $\phi_\epsilon^*$ be the unique zero of $f_\epsilon$, and $\phi_0^*$ be the reference bulk potential.
By \cite[(3.76)]{2025lyu}, there exists $\phi_1^*\in\R$ such that
\[\phi_\epsilon^*=\phi_0^*+\sqrt\epsilon\,\phi_1^*+o(\sqrt\epsilon)\quad\text{as }\epsilon\to0^+,\]
where $\phi_1^*$ is given explicitly in \eqref{eq:2.22}.
In particular, after shrinking $\epsilon^*$ if necessary, there exists $M>0$, independent of $\epsilon$, such that
\begin{align}\label{eq:2.07}
|\phi_\epsilon^*-\phi_0^*|\leq M\sqrt\epsilon\quad\text{for}~0<\epsilon<\epsilon^*.
\end{align}

\subsection{Boundary normal coordinates}\label{sec:2.2}

To describe the boundary layer of $\phi_\epsilon$ at the scale $\sqrt\epsilon$, we work in local boundary normal coordinates near each boundary component.
From \cite[Section~2.1]{2025lyu}, there exists $b\in(0,\delta_\Omega]$ depending only on $\Omega$ such that for each $k\in\{0,1,\dots,K\}$ and $p\in\partial\Omega_k$ there is a diffeomorphism $\Psi_p$ from $\overline B_b^+$ onto a closed neighborhood of $p$ in $\overline\Omega$ with $\Psi_p(0)=p$ and
\begin{align}\label{eq:2.08}
\delta_k\left(\Psi_p(y)\right)=y^d\quad\text{for}~y=(y',y^d)\in\overline B_b^+,\qquad\Psi_p(se_d)=p-s\nu_p\quad\text{for}~0\leq s\leq b.
\end{align}
Here $e_d$ is the last standard basis vector of $\R^d$, and $\nu_p$ is the unit outer normal at $p$.
Thus $y^d$ is the distance to $\partial\Omega_k$, and the positive $e_d$-direction corresponds to the inward normal at $p$.
After rescaling $y$ by $\sqrt\epsilon$, i.e., setting $u_{p,\epsilon}(z):=\phi(\Psi_p(\sqrt\epsilon z))$ for $\phi\in\mathcal C^2(\overline\Omega)$ and $z\in\overline B_{b/\sqrt\epsilon}^+$, we have (cf. \Cref{lemma:B.01})
\begin{align}
\label{eq:2.09}
&\epsilon\Delta\phi\left(\Psi_p(\sqrt\epsilon z)\right)=\sum_{i,j=1}^da_{ij}(z)\partial_{z^i}\partial_{z^j}u_{p,\epsilon}+\sum_{j=1}^db_j(z)\partial_{z^j}u_{p,\epsilon}\quad\text{for}~z\in B_{b/\sqrt\epsilon}^+,\\
\label{eq:2.10}
&\partial_{z^d}u_{p,\epsilon}(z)=-\sqrt\epsilon\,\nabla\phi\left(\Psi_p(\sqrt\epsilon z)\right)\cdot\nu\left(\sqrt\epsilon z'\right)\quad\text{for}~z=(z',z^d)\in\overline B^+_{b/\sqrt\epsilon},
\end{align}
where
\begin{align}\label{eq:2.11}
a_{ij}(z)=\delta_{ij}+\mathcal O\left(\sqrt\epsilon(1+|z|)\right)\quad\text{and}\quad b_j(z)=\mathcal O\left(\sqrt\epsilon(1+|z|)\right)
\end{align}
uniformly for $p\in\partial\Omega$ and $z\in B_{b/\sqrt\epsilon}^+$.
The dependence of $a_{ij}$ and $b_j$ on $p$ and $\epsilon$ is suppressed in the notation.
Here $\nu(\sqrt\epsilon z')$ denotes the unit outer normal of $\Omega$ at the boundary point $\Psi_p\left((\sqrt\epsilon z',0)\right)$.
It satisfies $\nu(\sqrt\epsilon z')=\nu_p+\mathcal O\left(\sqrt\epsilon\,|z'|\right)$, uniformly for $p\in\partial\Omega$.
The smoothness and compactness of $\partial\Omega$ yield these uniform estimates and, after the scaling $y=\sqrt\epsilon z$, also give
\begin{align}\label{eq:2.12}
\|a_{ij}\|_{\mathcal C^1(\overline B_R^+)}+\|b_j\|_{\mathcal C^1(\overline B_R^+)}\leq M\quad\text{for}~i,j=1,\dots,d,~p\in\partial\Omega,~R>0~\text{and}~0<\epsilon\leq\epsilon_R^*,
\end{align}
where $M>0$ is independent of $p$, $\epsilon$ and $R$, and $\epsilon_R^*:=\min\{\epsilon^*,b^2/R^2\}$.
These properties of the boundary normal coordinates are used in \Cref{sec:3,sec:4}, and their derivation is given in \Cref{sec:B}.

For integration over the collars, it is convenient to express the same normal coordinates directly in terms of the boundary point.
For each $k\in\{0,1,\dots,K\}$, define
\[X_k:\partial\Omega_k\times[0,2\delta_\Omega]\to\mathcal T_k(2\delta_\Omega),\qquad X_k(p,s):=p-s\nu_p.\]
For every $\delta\in(0,\delta_\Omega]$, the restriction of $X_k$ to $\partial\Omega_k\times[0,2\delta]$ is a diffeomorphism onto $\mathcal T_k(2\delta)$, with $\delta_k(X_k(p,s))=s$, and the change-of-variables formula is
\begin{align}\label{eq:2.13}
\,\mathrm dx=J_{k,p}(s)\,\mathrm dS_p\,\mathrm ds,\qquad J_{k,p}(0)=1,\qquad |J_{k,p}(s)-1|\leq C_Js\quad\text{for}~0\leq s\leq2\delta.
\end{align}
Here $J_{k,p}(s)$ is smooth and positive on $\partial\Omega_k\times[0,2\delta_\Omega]$, and $C_J>0$ depends only on $\Omega$ by the mean value theorem on the compact set $\partial\Omega\times[0,2\delta_\Omega]$ (cf. \cite[Section~14.6]{1977gilbarg}).
Moreover, $\nabla\delta_k(X_k(p,s))=-\nu_p$ and $\partial_s(w\circ X_k)(p,s)=-\nu_p\cdot\nabla w(X_k(p,s))$, which implies $|\nabla w|\geq|\partial_s(w\circ X_k)|$ on $\mathcal T_k(2\delta)$ for $w\in\mathcal C^1(\overline\Omega)$.
These tubular coordinates agree with the local boundary normal coordinates above through $\Psi_p(y)=X_k(\Psi_p(y',0),y^d)$ for $y\in\overline B_b^+$.
Thus $X_k$ and $\Psi_p$ share the normal variable $\delta_k$ and the nearest-point projection $\pi_k$ and differ only in the parametrization of $\partial\Omega_k$.

\subsection{Boundary-layer expansions and collar estimates}\label{sec:2.3}

For $\phi=\phi_\epsilon$, the moving-planes argument in \cite[Proposition~3.5]{2025lyu} shows that each limiting profile of $u_{p,\epsilon}$ depends only on the normal variable $z^d$ and solves the half-line problem \eqref{eq:1.09}.
By uniqueness of this problem (cf. \cite[Appendix~B]{2025lyu}), every such profile coincides with $u_k(z^d)$ for $p\in\partial\Omega_k$.
By \cite[Proposition~B.1]{2025lyu}, if $\phi_{bd,k}\neq\phi_0^*$, then $u_k$ is strictly monotone with values between $\phi_{bd,k}$ and $\phi_0^*$, and $u_k'$ has a constant nonzero sign.
If $\phi_{bd,k}=\phi_0^*$, uniqueness gives $u_k\equiv\phi_0^*$ and hence $-f_0'(u_k)\equiv\omega_0^2$.
In either case,
\begin{align}\label{eq:2.14}
u_k([0,\infty))\subseteq[\underline{\phi_{bd}},\overline{\phi_{bd}}]\quad\text{for}~k=0,1,\dots,K.
\end{align}
The profiles satisfy
\begin{align}\label{eq:2.15}
|u_k'(t)|\leq|u_k'(0)|e^{-\underline{\omega}t}\quad\text{and}\quad|u_k(t)-\phi_0^*|\leq\frac{|u_k'(0)|}{\underline{\omega}}e^{-\underline{\omega}t}\quad\text{for}~t\geq0,
\end{align}
where $\underline{\omega}>0$ is defined in \eqref{eq:1.08} and is independent of $k$.
For nonconstant profiles, the first estimate follows from \cite[Proposition~B.2(a)]{2025lyu}, and the second follows by integration over $(t,\infty)$.
For constant profiles, both estimates hold trivially.
If $\phi_{bd,k}\neq\phi_0^*$, we also have
\begin{align}\label{eq:2.16}
\sgn\left(u_k'(0)\right)=\sgn\left(f_0(u_k(0))\right)=\sgn\left(\phi_0^*-\phi_{bd,k}\right)\neq0,\quad\text{and hence}\quad u_k'(0)+\gamma_kf_0(u_k(0))\neq0,
\end{align}
by the monotonicity of $u_k$, the strict decrease of $f_0$ and the identity $f_0(\phi_0^*)=0$.

By \cite[(3.78)]{2025lyu} and the final identity in the proof of \cite[Lemma~3.13]{2025lyu}, we have the expansion
\begin{align}\label{eq:2.17}A_{i,\epsilon}=|\Omega|e^{-z_i\phi_0^*}\left[1-\sqrt\epsilon\left(z_i\phi_1^*+\frac{\widehat m_i}{m_i}\right)+o(\sqrt\epsilon)\right]\quad\text{for }i=1,\dots,I,\end{align}
where
\[\widehat m_i=\frac{m_i}{|\Omega|}\sum_{k=0}^K|\partial\Omega_k|\int_0^\infty\!\left[1-e^{-z_i(u_k(s)-\phi_0^*)}\right]\,\mathrm ds\quad\text{for }i=1,\dots,I.\]
Taking the reciprocal expansions in \eqref{eq:2.17}, substituting into \eqref{eq:2.01}, and differentiating any fixed number of times yield, for every fixed integer $r\geq0$,
\begin{align}\label{eq:2.18}
\left\|f_\epsilon-f_0-\sqrt\epsilon f_1\right\|_{\mathcal C^r([\underline{\phi_{bd}},\overline{\phi_{bd}}])}=o(\sqrt\epsilon).
\end{align}
This holds at every fixed order because these functions are finite linear combinations of the same exponentials.
Here
\[f_1(\phi)=-\phi_1^*f_0'(\phi)+\widehat f_1(\phi)\quad\text{and}\quad\widehat f_1(\phi)=\frac1{|\Omega|}\sum_{i=1}^I\widehat m_iz_ie^{-z_i(\phi-\phi_0^*)}\quad\text{for }\phi\in\R.\]
The identity $f_\epsilon(\phi_\epsilon^*)=0$ and the definition of $\phi_1^*$ imply $f_1(\phi_0^*)=-\phi_1^*f_0'(\phi_0^*)$, and hence $\widehat f_1(\phi_0^*)=0$.
These quantities determine the boundary-layer expansion of $\phi_\epsilon$ stated below.
\begin{lemma}[Boundary-layer expansion]\label{lemma:2.01}
Let $T>0$ and $k\in\{0,1,\dots,K\}$.
\begin{enumerate}[label=\normalfont(\alph*)]
\item The leading layer profile satisfies
\begin{align}\label{eq:2.19}
\lim_{\epsilon\to0^+}\,\sup_{p\in\partial\Omega_k,\,0\leq t\leq T}\left|\phi_\epsilon(p-t\sqrt\epsilon\nu_p)-u_k(t)\right|=0.
\end{align}
Moreover, for every $m\in\mathbb N$, the rescaled functions $\phi_\epsilon\left(\Psi_p(\sqrt\epsilon\,\cdot)\right)$ are bounded in $\mathcal C^1(\overline B_m^+)$, uniformly for $p\in\partial\Omega_k$ and $0<\epsilon<\epsilon_m^*$, where $\epsilon_m^*$ is defined as above with $R=m$.
\item With $\phi_1^*$ defined above, the following second-order boundary-layer expansion holds:
\begin{align}\label{eq:2.20}
\lim_{\epsilon\to0^+}\,\sup_{p\in\partial\Omega_k,\,0\leq t\leq T}\left|\frac{\phi_\epsilon(p-t\sqrt\epsilon\nu_p)-u_k(t)}{\sqrt\epsilon}-(d-1)H(p)v_k(t)-w_k(t)\right|=0,
\end{align}
where $H$ is the mean curvature of $\partial\Omega$ with respect to $\Omega$, normalized so that $\Delta\delta_k(p)=-(d-1)H(p)$ for $p\in\partial\Omega_k$ (cf. \Cref{lemma:B.01}).
The functions $v_k$ and $w_k$ are the unique bounded solutions of
\[v_k''+f_0'(u_k)v_k=u_k'\qquad\text{and}\qquad w_k''+f_0'(u_k)w_k=-f_1(u_k)\quad\text{in}~(0,\infty)\]
with $v_k(0)-\gamma_k v_k'(0)=w_k(0)-\gamma_k w_k'(0)=0$, $\lim\limits_{t\to\infty}v_k(t)=0$ and $\lim\limits_{t\to\infty}w_k(t)=\phi_1^*$.
\end{enumerate}
\end{lemma}

The expansion \eqref{eq:2.20} follows from \cite[(1.17) in Theorem~2(a)]{2025lyu} and implies \eqref{eq:2.19}, since $H$, $v_k$ and $w_k$ are bounded.
Differentiation in the rescaled coordinates contributes a factor of $\sqrt\epsilon$, so \eqref{eq:2.02} and the gradient estimate \cite[(3.37) in Proposition~3.7]{2025lyu} give the uniform $\mathcal C^1$ bound in part~(a).

The next lemma provides a quantitative estimate of the leading boundary-layer profile throughout each collar of fixed small width, together with the resulting convergence of $f_\epsilon'(\phi_\epsilon)$.

\begin{lemma}[Uniform collar estimates]\label{lemma:2.02}
There exists $M>0$, independent of $k$ and $\epsilon$, such that
\begin{align}\label{eq:2.21}
\sup_{x\in\mathcal T_k(2\delta_\Omega)}
\left|\phi_\epsilon(x)-u_k\left(\delta_k(x)/\sqrt\epsilon\right)\right|
\leq M\sqrt\epsilon
\quad\text{for }k=0,1,\dots,K\text{ and }0<\epsilon<\epsilon^*.
\end{align}
Moreover, for $k\in\{0,1,\dots,K\}$ and $\delta\in(0,\delta_\Omega]$, define
\[r_{k,\epsilon}(\delta):=\sup_{x\in\mathcal T_k(2\delta)}\left|f_\epsilon'(\phi_\epsilon(x))-f_0'\left(u_k(\delta_k(x)/\sqrt\epsilon)\right)\right|.\]
Then $\displaystyle\lim_{\epsilon\to0^+}r_{k,\epsilon}(\delta)=0$ for every $\delta\in(0,\delta_\Omega]$.
\end{lemma}
\begin{proof}
Set $\bar\phi_{k,\epsilon}:=\phi_\epsilon-u_k(\delta_k/\sqrt\epsilon)$ on $\mathcal T_k(2\delta_\Omega)$.
By \eqref{eq:1.09} and $|\nabla\delta_k|=1$, we obtain
\[-\epsilon\Delta\bar\phi_{k,\epsilon}+c_{k,\epsilon}\bar\phi_{k,\epsilon}=f_\epsilon(u_k)-f_0(u_k)+\sqrt\epsilon\,(\Delta\delta_k)u_k',\]
where $c_{k,\epsilon}:=-\int_0^1\!f_\epsilon'(u_k+\tau\bar\phi_{k,\epsilon})\,\mathrm d\tau$.
By \eqref{eq:2.02}, \eqref{eq:2.05} and \eqref{eq:2.14}, we have $c_{k,\epsilon}\geq\omega_*^2>0$, while the expansion of $f_\epsilon$ and the boundedness of $u_k'$ and $\Delta\delta_k$ give an $M'\sqrt\epsilon$ bound for the absolute value of the right-hand side.
On $\partial\Omega_k$, \eqref{eq:1.03}, \eqref{eq:1.09} and $\partial_\nu\delta_k=-1$ give
\[\bar\phi_{k,\epsilon}+\gamma_k\sqrt\epsilon\,\partial_\nu\bar\phi_{k,\epsilon}=0.\]
Moreover, \eqref{eq:2.06}, \eqref{eq:2.07} and \eqref{eq:2.15} imply $|\bar\phi_{k,\epsilon}|\leq M'\sqrt\epsilon$ on $\{\delta_k=2\delta_\Omega\}$, after enlarging $M'$ if necessary.
Here $M'$ is independent of $k$ and $\epsilon$.
Choosing $M\geq M'\max\{1,\omega_*^{-2}\}$, we then apply \Cref{lemma:A.01}(c) with the constant barriers $\pm M\sqrt\epsilon$ to obtain \eqref{eq:2.21}.

Let $L$ be a Lipschitz constant for $f_0'$ on $[\underline{\phi_{bd}},\overline{\phi_{bd}}]$.
Since $\mathcal T_k(2\delta)\subseteq\mathcal T_k(2\delta_\Omega)$ for $0<\delta\leq\delta_\Omega$, we use \eqref{eq:2.18} to conclude that
\[r_{k,\epsilon}(\delta)\leq\left\|f_\epsilon'-f_0'\right\|_{\mathcal C([\underline{\phi_{bd}},\overline{\phi_{bd}}])}+LM\sqrt\epsilon\longrightarrow0.\]
Hence the proof of \Cref{lemma:2.02} is complete.
\end{proof}

Finally, we give an explicit representation of $\phi_1^*$.
For $k=0,\dots,K$, write $\mathscr H_k:=\int_{\partial\Omega_k}H\,\mathrm dS_x$.
Let $\Theta_k$ be the unique bounded solution of $\Theta_k''+f_0'(u_k)\Theta_k=f_0'(u_k)$ in $(0,\infty)$ with $\Theta_k(0)-\gamma_k\Theta_k'(0)=0$ and $\displaystyle\lim_{t\to\infty}\Theta_k(t)=1$ (cf. \Cref{lemma:A.04}(a)--(b)).
Then
\begin{align}\label{eq:2.22}
\phi_1^*=\frac{\displaystyle(d-1)\sum_{k=0}^K\mathscr H_k\int_0^\infty\!u_k'\left(1-\Theta_k\right)\mathrm dt-\sum_{k=0}^K|\partial\Omega_k|\int_0^\infty\!\widehat f_1(u_k)\left(1-\Theta_k\right)\mathrm dt}{\displaystyle\sum_{k=0}^K|\partial\Omega_k|\,\Theta_k'(0)}.
\end{align}
The denominator is positive by \Cref{lemma:A.04}(b) and equals $|\Omega|\Lambda_1$ by \eqref{eq:3.19} and \eqref{eq:3.22}.
Formula \eqref{eq:2.22}, including the case that $u_k$ is constant, follows from the flux identity after the proof of \Cref{theorem:02}(i).
\Cref{sec:A} recovers \cite[(1.30)]{2025lyu} when all $u_k$ are nonconstant.

\section{Analysis of the linearized operator \texorpdfstring{$L_\epsilon$}{L.epsilon}}\label{sec:3}

In this section, we prove \Cref{theorem:01}, \Cref{corollary:01} and \Cref{remark:01,remark:02} by studying the linearized operator $L_\epsilon$ through its quadratic form $Q_\epsilon$, introduced in \Cref{sec:1.1}, namely
\begin{align}
\label{eq:3.01}
Q_\epsilon[\psi]=\epsilon\|\nabla\psi\|_{L^2(\Omega)}^2+\sum_{k=0}^K\frac{\sqrt\epsilon}{\gamma_k}\|\psi\|_{L^2(\partial\Omega_k)}^2+\sum_{i=1}^{I}m_iz_i^2\Var_{i,\epsilon}(\psi)\quad\text{for}~\psi\in H^1(\Omega),
\end{align}
where
\[\Var_{i,\epsilon}(\psi):=\langle\psi^2\rangle_{i,\epsilon}-\langle\psi\rangle_{i,\epsilon}^2\quad\text{for}~\psi\in L^2(\Omega)~\text{and}~i=1,\dots,I\]
is the variance of $\psi$ weighted by $A_{i,\epsilon}^{-1}e^{-z_i\phi_\epsilon}$.
Since $\Var_{i,\epsilon}(\psi)=\left\langle\left(\psi-\langle\psi\rangle_{i,\epsilon}\right)^2\right\rangle_{i,\epsilon}$ and the weight $A_{i,\epsilon}^{-1}e^{-z_i\phi_\epsilon}$ is positive, $\Var_{i,\epsilon}(\psi)\geq0$ for $i=1,\dots,I$.
The weighted averages $\langle\cdot\rangle_{i,\epsilon}$ are uniformly bounded linear functionals on $L^2(\Omega)$: by $\Var_{i,\epsilon}(\psi)\geq0$ and \eqref{eq:2.03}, every $\psi\in L^2(\Omega)$ satisfies
\begin{align}\label{eq:3.02}
\left|\langle\psi\rangle_{i,\epsilon}\right|\leq\langle\psi^2\rangle_{i,\epsilon}^{1/2}\leq\sqrt{\frac{\beta}{|\Omega|}}\|\psi\|_{L^2(\Omega)}\quad\text{for}~i=1,\dots,I~\text{and}~\epsilon>0.
\end{align}
Here $\beta=\beta_2/\beta_1$ is the ratio of the constants in \eqref{eq:2.03}.

To prove \Cref{theorem:01}, we first establish the basic properties of $L_\epsilon$ and the simplicity of its first eigenvalue $\lambda_1(\epsilon)$ (cf. \Cref{prop:3.01}), followed by the positivity and regularity of the first eigenfunction $\psi_{1,\epsilon}$ (cf. \Cref{prop:3.02}).
In \Cref{sec:3.1}, the Rayleigh--Ritz characterization with a constant test function gives an upper bound of order $\sqrt\epsilon$ for $\lambda_1(\epsilon)$ (cf. \Cref{lemma:3.03}), while the Robin maximum principle yields a uniform bound for $\psi_{1,\epsilon}$ (cf. \Cref{prop:3.04}).
Using boundary-layer barriers and local elliptic estimates at the scale $\sqrt\epsilon$, we then establish a global exponential estimate for $|\psi_{1,\epsilon}-\psi_{1,\epsilon}^*|+\sqrt\epsilon\,|\nabla\psi_{1,\epsilon}|$ (cf. \Cref{prop:3.05}).
In \Cref{sec:3.2}, we rescale $\psi_{1,\epsilon}$ in the local boundary normal coordinates and identify the limits of the rescaled functions with the one-dimensional profile $\mathscr U_k$ by a maximum-principle uniqueness argument for the limiting half-space problem (cf. \Cref{prop:3.07}).
The flux identity \eqref{eq:3.21} then yields $\lambda_1(\epsilon)/\sqrt\epsilon\to\Lambda_1>0$ as $\epsilon\to0^+$, identifying the leading coefficient in \Cref{theorem:01}(i).
An argument similar to that in \cite[Section~3.4]{2025lyu} gives the second-order expansions of $\lambda_1(\epsilon)$ and $\psi_{1,\epsilon}$ in \Cref{sec:3.3}, completing the proof of \Cref{theorem:01}(i)--(iii).

To prove \Cref{theorem:01}(iv), we decompose the quadratic form $Q_\epsilon$ in \Cref{sec:3.4} as $Q_\epsilon=\overline Q_\epsilon-n_\epsilon$, where $\overline Q_\epsilon$ is a local Robin Schr\"odinger form and $n_\epsilon$ is a non-negative nonlocal form of order $\mathcal O(\sqrt\epsilon)$ on $\{\psi_{1,\epsilon}\}^\perp$ (cf. \Cref{lemma:3.09}).
In the tubular coordinates of the collars, after rescaling the normal variable, $\overline Q_\epsilon$ reduces at leading order to the half-line Robin Schr\"odinger forms $q_k$, whose ground-state energies $E_k$ are studied in \Cref{lemma:3.10}.
In \Cref{sec:3.5}, IMS localization across the boundary collars and the bulk gives $\displaystyle\liminf_{\epsilon\to0^+}\lambda_2(\epsilon)\geq\underline E$ (cf. \Cref{lemma:3.11} and \Cref{prop:3.12}).
The quasi-modes constructed in \Cref{sec:3.6} and supported in a single boundary collar give $\displaystyle\limsup_{\epsilon\to0^+}\lambda_j(\epsilon)\leq\underline E$ for every fixed $j\in\mathbb N$ (cf. \Cref{prop:3.13}).
Since $\lambda_2(\epsilon)\leq\lambda_j(\epsilon)$ for $j\geq2$, these two bounds give the limit \eqref{eq:1.15} in \Cref{theorem:01}(iv).
When $\underline E<\omega_0^2$, this limit and the interior convergence of $-f_\epsilon'(\phi_\epsilon)$ to $\omega_0^2$ imply $-f_\epsilon'(\phi_\epsilon)-\lambda_j(\epsilon)\to\omega_0^2-\underline E>0$ uniformly on compact subsets of $\Omega$.
An interior cutoff argument then yields the $L^2$ estimate in \Cref{theorem:01}(v).

Finally, we prove \Cref{corollary:01} and \Cref{remark:01,remark:02} in \Cref{sec:3.7}.
The corollary follows from \Cref{theorem:01} and the spectral theorem.
The proof of \Cref{remark:01} uses the quasi-modes of \Cref{sec:3.6} and the variance structure of $Q_\epsilon$.
\Cref{remark:02} characterizes attainment for the half-line ground-state energies introduced in \Cref{sec:3.4}.

We begin with the spectrum of $L_\epsilon$.

\begin{proposition}\label{prop:3.01}
For every $\epsilon>0$, $L_\epsilon$ is a non-negative self-adjoint operator on $L^2(\Omega)$ with compact resolvent.
Moreover, the spectrum of $L_\epsilon$ consists only of eigenvalues of finite multiplicity.
Counted with multiplicity, they can be ordered as
\begin{align}\label{eq:3.03}
0<\lambda_1(\epsilon)<\lambda_2(\epsilon)\leq\lambda_3(\epsilon)\leq\cdots\to\infty.
\end{align}
In particular, the first eigenvalue $\lambda_1(\epsilon)$ is positive and simple.
\end{proposition}
\begin{proof}
We first write $L_\epsilon=A_\epsilon+B_\epsilon$, where $A_\epsilon u=-\epsilon\Delta u$ for $u\in\operatorname{dom}(A_\epsilon)=\operatorname{dom}(L_\epsilon)$ and
\[B_\epsilon u:=\sum_{i=1}^{I}\frac{m_iz_i^2}{A_{i,\epsilon}}e^{-z_i\phi_\epsilon}\left(u-\langle u\rangle_{i,\epsilon}\right)\quad\text{for}~u\in\operatorname{dom}(B_\epsilon):=L^2(\Omega).\]
Since $\operatorname{dom}(B_\epsilon)=L^2(\Omega)$, the operator $A_\epsilon+B_\epsilon$ has domain $\operatorname{dom}(A_\epsilon)=\operatorname{dom}(L_\epsilon)$.
The Robin Laplacian $A_\epsilon$ is the non-negative self-adjoint operator on $L^2(\Omega)$ associated with the symmetric form
\begin{align}\label{eq:3.04}
a_\epsilon[u,v]:=\epsilon\int_\Omega\!\nabla u\cdot\nabla v\,\mathrm dx+\sum_{k=0}^K\frac{\sqrt\epsilon}{\gamma_k}\int_{\partial\Omega_k}\!uv\,\mathrm dS_x\quad\text{for}~u,v\in H^1(\Omega)
\end{align}
(cf. \cite[Theorem~VI.2.1]{1995kato} and \cite[Theorem~5.29]{2013lieberman}).
By \eqref{eq:2.03} and \eqref{eq:3.02}, $B_\epsilon$ is bounded on $L^2(\Omega)$, and a direct computation shows that it is symmetric and non-negative.
Hence $L_\epsilon$ is a non-negative self-adjoint operator on $L^2(\Omega)$ (cf. \cite[Theorem~V.4.3]{1995kato}), and integration by parts gives
\begin{align}\label{eq:3.05}
\langle L_\epsilon u,v\rangle_{L^2(\Omega)}=a_\epsilon[u,v]+\sum_{i=1}^{I}m_iz_i^2\left(\langle uv\rangle_{i,\epsilon}-\langle u\rangle_{i,\epsilon}\langle v\rangle_{i,\epsilon}\right)=:Q_\epsilon[u,v]\quad\text{for}~u\in\operatorname{dom}(L_\epsilon)~\text{and}~v\in H^1(\Omega),
\end{align}
where $Q_\epsilon[\psi,\psi]$ agrees with $Q_\epsilon[\psi]$ in \eqref{eq:3.01}.
Since $B_\epsilon$ is bounded and non-negative, the form $Q_\epsilon[u,v]=a_\epsilon[u,v]+\langle B_\epsilon u,v\rangle_{L^2(\Omega)}$ is densely defined, non-negative and closed on $H^1(\Omega)$, with form norm equivalent to that of $a_\epsilon$.
By the first representation theorem (cf. \cite[Theorem~VI.2.1]{1995kato}) and \eqref{eq:3.05}, the self-adjoint operator associated with $Q_\epsilon$ extends $L_\epsilon$ and therefore equals $L_\epsilon$, since both are self-adjoint.

Moreover, $L_\epsilon$ has compact resolvent.
Indeed, taking $v=u$ in \eqref{eq:3.05} and using \eqref{eq:3.01}, every $u\in\operatorname{dom}(L_\epsilon)$ satisfies
\[\epsilon\|\nabla u\|_{L^2(\Omega)}^2\leq Q_\epsilon[u]=\langle L_\epsilon u,u\rangle_{L^2(\Omega)}\leq\|L_\epsilon u\|_{L^2(\Omega)}\|u\|_{L^2(\Omega)},\]
so the bounded operator $(L_\epsilon+1)^{-1}$, which exists because $L_\epsilon$ is non-negative and self-adjoint, maps $L^2(\Omega)$ boundedly into $H^1(\Omega)$, and $H^1(\Omega)$ is compactly embedded in $L^2(\Omega)$ (cf. \cite[Theorem~9.16]{2011brezis}).
Consequently, the spectrum of $L_\epsilon$ consists of eigenvalues of finite multiplicity, which, counted with multiplicity, can be ordered as
\[0\leq\lambda_1(\epsilon)\leq\lambda_2(\epsilon)\leq\lambda_3(\epsilon)\leq\cdots\to\infty.\]
By the Rayleigh--Ritz characterization of $\lambda_1(\epsilon)$ (cf. \cite[Theorem~XIII.2]{1978reed}), we have
\begin{align}\label{eq:3.06}
\lambda_1(\epsilon)=\min\{Q_\epsilon[\psi]\,:\,\psi\in H^1(\Omega)~\text{and}~\|\psi\|_{L^2(\Omega)}=1\}.
\end{align}
We have $\lambda_1(\epsilon)>0$, since $Q_\epsilon[\psi]=0$ forces $\psi$ to be constant with zero boundary trace, i.e., $\psi=0$.

It remains to prove that $\lambda_1(\epsilon)$ is simple, i.e., $\dim\mathcal E_1=1$, where $\mathcal E_1:=\ker\left(L_\epsilon-\lambda_1(\epsilon)\right)$.
\begin{claim}\label{claim:01}
Every $u\in\mathcal E_1\setminus\{0\}$ satisfies either $u\geq0$ almost everywhere in $\Omega$ or $u\leq0$ almost everywhere in $\Omega$.
\end{claim}
\begin{proof}[Proof of \Cref{claim:01}]
Let $u\in\mathcal E_1\setminus\{0\}$ and $u_\pm:=\max\{\pm u,0\}$, so that $|u|\in H^1(\Omega)$ with $|\nabla|u||=|\nabla u|$ almost everywhere in $\Omega$ (cf. \cite[Lemma~7.6]{1977gilbarg}).
The gradient and Robin terms of $Q_\epsilon$ in \eqref{eq:3.01} are therefore unchanged by $u\mapsto|u|$, while $\langle u^2\rangle_{i,\epsilon}=\langle|u|^2\rangle_{i,\epsilon}$, $\langle u\rangle_{i,\epsilon}=\langle u_+\rangle_{i,\epsilon}-\langle u_-\rangle_{i,\epsilon}$ and $\langle|u|\rangle_{i,\epsilon}=\langle u_+\rangle_{i,\epsilon}+\langle u_-\rangle_{i,\epsilon}$ give
\[\Var_{i,\epsilon}(u)-\Var_{i,\epsilon}(|u|)=\langle|u|\rangle_{i,\epsilon}^2-\langle u\rangle_{i,\epsilon}^2=4\langle u_+\rangle_{i,\epsilon}\langle u_-\rangle_{i,\epsilon}\quad\text{for}~i=1,\dots,I.\]
If both $u_+$ and $u_-$ were nonzero on sets of positive measure, the right-hand side would be positive for every $i$, because the weights $A_{i,\epsilon}^{-1}e^{-z_i\phi_\epsilon}$ are positive.
Then $Q_\epsilon[|u|]<Q_\epsilon[u]=\lambda_1(\epsilon)\|u\|_{L^2(\Omega)}^2$ by \eqref{eq:3.05} with $v=u$.
Since $\||u|\|_{L^2(\Omega)}=\|u\|_{L^2(\Omega)}$, this contradicts \eqref{eq:3.06}.
\end{proof}
Suppose that $\dim\mathcal E_1\geq2$.
Then there exists a nonzero $u\in\mathcal E_1$ such that $\int_\Omega u\,\mathrm dx=0$.
By \Cref{claim:01}, $u$ has a fixed sign almost everywhere in $\Omega$, so $u=0$ almost everywhere, a contradiction.
Hence $\lambda_1(\epsilon)$ is simple.
This completes the proof of \Cref{prop:3.01}.
\end{proof}

By \Cref{prop:3.01} and \Cref{claim:01}, there exists a unique non-negative $L^2$-normalized eigenfunction associated with $\lambda_1(\epsilon)$.
We denote this first eigenfunction of $L_\epsilon$ by $\psi_{1,\epsilon}$.
Since $L_\epsilon$ is self-adjoint with compact resolvent, the spectral theorem (cf. \cite[Theorem~XIII.64]{1978reed}) provides an orthonormal basis $\{\psi_{n,\epsilon}\}_{n\in\mathbb N}\subseteq\operatorname{dom}(L_\epsilon)$ of $L^2(\Omega)$ consisting of eigenfunctions satisfying $L_\epsilon\psi_{n,\epsilon}=\lambda_n(\epsilon)\psi_{n,\epsilon}$, with the eigenvalues ordered as in \eqref{eq:3.03}.
We choose this basis so that its first element is $\psi_{1,\epsilon}$.

The following proposition upgrades $\psi_{1,\epsilon}$ from a non-negative $H^2$ eigenfunction to a classical solution that is strictly positive up to the boundary.

\begin{proposition}\label{prop:3.02}
For every $\epsilon>0$, the first eigenfunction $\psi_{1,\epsilon}$ belongs to $\mathcal C^\infty(\overline\Omega)$ and satisfies
\begin{align}
\label{eq:3.07}
&-\epsilon\Delta\psi_{1,\epsilon}+\sum_{i=1}^{I}\frac{m_iz_i^2e^{-z_i\phi_\epsilon}}{A_{i,\epsilon}}\left(\psi_{1,\epsilon}-\langle\psi_{1,\epsilon}\rangle_{i,\epsilon}\right)=\lambda_1(\epsilon)\psi_{1,\epsilon}\quad\text{in}~\Omega,\\
\label{eq:3.08}
&\psi_{1,\epsilon}+\gamma_k\sqrt\epsilon\partial_\nu\psi_{1,\epsilon}=0\quad\text{on}~\partial\Omega_k~\text{for}~k=0,1,\dots,K
\end{align}
in the classical sense.
Moreover, $\psi_{1,\epsilon}>0$ in $\overline\Omega$.
\end{proposition}
\begin{proof}
Since $\psi_{1,\epsilon}\in\operatorname{dom}(L_\epsilon)\subseteq H^2(\Omega)$ and $L_\epsilon\psi_{1,\epsilon}=\lambda_1(\epsilon)\psi_{1,\epsilon}$, the equations \eqref{eq:3.07}--\eqref{eq:3.08} hold almost everywhere in $\Omega$ and on $\partial\Omega$, respectively.
Since the averages $\langle\psi_{1,\epsilon}\rangle_{i,\epsilon}$ are constants, the nonlocal term in \eqref{eq:3.07} can be written as a local term plus a source.
For notational convenience, we set
\begin{align}
\label{eq:3.09}
g_\epsilon:=\sum_{i=1}^{I}\frac{m_iz_i^2}{A_{i,\epsilon}}e^{-z_i\phi_\epsilon}\langle\psi_{1,\epsilon}\rangle_{i,\epsilon}>0\quad\text{in}~\overline\Omega,
\end{align}
where the strict positivity follows from $\langle\psi_{1,\epsilon}\rangle_{i,\epsilon}>0$ for every $i=1,\dots,I$, since $\psi_{1,\epsilon}\geq0$ is not identically zero and the weights $A_{i,\epsilon}^{-1}e^{-z_i\phi_\epsilon}$ are strictly positive.
Hence by \eqref{eq:2.01}, the equation \eqref{eq:3.07} becomes
\begin{align}
\label{eq:3.10}
-\epsilon\Delta\psi_{1,\epsilon}-\left(f_\epsilon'(\phi_\epsilon)+\lambda_1(\epsilon)\right)\psi_{1,\epsilon}=g_\epsilon\quad\text{in}~\Omega.
\end{align}
Since $\phi_\epsilon\in\mathcal C^\infty(\overline\Omega)$, we have $f_\epsilon'(\phi_\epsilon),g_\epsilon\in\mathcal C^\infty(\overline\Omega)$, so the right-hand side of $-\epsilon\Delta\psi_{1,\epsilon}=\left(f_\epsilon'(\phi_\epsilon)+\lambda_1(\epsilon)\right)\psi_{1,\epsilon}+g_\epsilon$ belongs to $H^2(\Omega)$ because $\psi_{1,\epsilon}\in H^2(\Omega)$.
Thus the standard bootstrap in the elliptic regularity theory for the Robin problem (cf. \cite[Theorem~5.29]{2013lieberman} for the $H^2$ theory, \cite[Lemma~6.31]{2013lieberman} for the $W^{2,p}$ theory, and \cite[Theorems~6.30--6.31]{1977gilbarg} for the Schauder theory of oblique derivative problems), together with Sobolev embedding, gives $\psi_{1,\epsilon}\in\mathcal C^\infty(\overline\Omega)$, so that \eqref{eq:3.07}--\eqref{eq:3.08} hold in the classical sense.
To complete the proof, it suffices to show that $\psi_{1,\epsilon}>0$ in $\overline\Omega$.
Suppose to the contrary that there exists $x_0\in\overline\Omega$ such that $\psi_{1,\epsilon}(x_0)=0$.
If $x_0$ is an interior point, then $x_0$ is a minimum point of $\psi_{1,\epsilon}$, so \eqref{eq:3.10} implies $g_\epsilon(x_0)=-\epsilon\Delta\psi_{1,\epsilon}(x_0)\leq0$, contradicting \eqref{eq:3.09}.
If $x_0\in\partial\Omega_k$ for some $k\in\{0,1,\dots,K\}$, then $\psi_{1,\epsilon}>0$ in $\Omega$ by the interior case.
Since $-\psi_{1,\epsilon}$ attains its maximum value $0$ at $x_0$ and satisfies $\epsilon\Delta(-\psi_{1,\epsilon})+\left(f_\epsilon'(\phi_\epsilon)+\lambda_1(\epsilon)\right)(-\psi_{1,\epsilon})=g_\epsilon>0$ in $\Omega$, Hopf's boundary point lemma (cf. \cite[Lemma~3.4]{1977gilbarg}) yields $\partial_\nu\psi_{1,\epsilon}(x_0)<0$, contradicting the homogeneous Robin condition \eqref{eq:3.08}.
This completes the proof of \Cref{prop:3.02}.
\end{proof}

\subsection{A priori bounds and exponential closeness to a constant}\label{sec:3.1}

For the constant function $|\Omega|^{-1/2}$, the gradient and the variances $\Var_{i,\epsilon}$ in $Q_\epsilon$ vanish and only the Robin boundary energy remains.
The Rayleigh--Ritz formula \eqref{eq:3.06} therefore gives the following bound.
\begin{lemma}\label{lemma:3.03}
For every $\epsilon>0$, the first eigenvalue $\lambda_1(\epsilon)$ satisfies
\[\lambda_1(\epsilon)\leq\frac{\sqrt\epsilon}{|\Omega|}\sum_{k=0}^K\frac{|\partial\Omega_k|}{\gamma_k}=:C_1\sqrt\epsilon.\]
\end{lemma}
\Cref{lemma:3.03} and \eqref{eq:2.04} give $\lambda_1(\epsilon)\leq C_1\sqrt\epsilon\leq \omega_*^2/2$ after shrinking $\epsilon^*$ so that $\epsilon^*\leq\min\{1,\omega_*^4/(4C_1^2)\}$.
Combining $\lambda_1(\epsilon)\leq\omega_*^2/2$ with \eqref{eq:2.05}, we obtain
\begin{align}\label{eq:3.11}
f_\epsilon'(\phi)+\lambda_1(\epsilon)\leq-\frac{\omega_*^2}2\quad\text{for}~\phi\in[\underline{\phi_{bd}},\overline{\phi_{bd}}]~\text{and}~0<\epsilon<\epsilon^*.
\end{align}
By \eqref{eq:2.02}--\eqref{eq:2.04}, \eqref{eq:3.02} and \eqref{eq:3.09}, the source $g_\epsilon$ of \eqref{eq:3.10} satisfies $0<g_\epsilon\leq\omega_*^2C_2/2$ in $\overline\Omega$, where $C_2:=2\sqrt{\beta^5/|\Omega|}$ is independent of $\epsilon$.
Then by \eqref{eq:2.02}, \eqref{eq:3.08}, \eqref{eq:3.10} and \eqref{eq:3.11}, the function $w:=C_2-\psi_{1,\epsilon}$ satisfies $-\epsilon\Delta w-\left(f_\epsilon'(\phi_\epsilon)+\lambda_1(\epsilon)\right)w\geq0$ in $\Omega$ and $w+\gamma_k\sqrt\epsilon\partial_\nu w\geq0$ on $\partial\Omega_k$.
Hence \Cref{lemma:A.01}(a) and the positivity of $\psi_{1,\epsilon}$ (cf. \Cref{prop:3.02}) give the following uniform $L^\infty$ bound.
\begin{proposition}\label{prop:3.04}
The first eigenfunction $\psi_{1,\epsilon}$ satisfies
\[\|\psi_{1,\epsilon}\|_{L^\infty(\Omega)}\leq C_2\quad\text{for}~0<\epsilon<\epsilon^*.\]
\end{proposition}

For $0<\epsilon<\epsilon^*$, we define the bulk constant
\begin{align}\label{eq:3.12}
\psi_{1,\epsilon}^*:=-\frac1{f_\epsilon'(\phi_\epsilon^*)+\lambda_1(\epsilon)}\sum_{i=1}^{I}\frac{m_iz_i^2}{A_{i,\epsilon}}e^{-z_i\phi_\epsilon^*}\langle\psi_{1,\epsilon}\rangle_{i,\epsilon},
\end{align}
which is well-defined because $\phi_\epsilon^*\in(\underline{\phi_{bd}},\overline{\phi_{bd}})$ by \eqref{eq:2.02}, so that \eqref{eq:3.11} gives $f_\epsilon'(\phi_\epsilon^*)+\lambda_1(\epsilon)\leq-\omega_*^2/2$.
The definition \eqref{eq:3.12} is motivated by the bulk equation.
By \eqref{eq:2.06}, $\phi_\epsilon$ is exponentially close to $\phi_\epsilon^*$ away from $\partial\Omega$, so in the bulk the equation \eqref{eq:3.10} is a perturbation of
\[-\epsilon\Delta\psi-\left(f_\epsilon'(\phi_\epsilon^*)+\lambda_1(\epsilon)\right)\psi=\sum_{i=1}^{I}\frac{m_iz_i^2}{A_{i,\epsilon}}e^{-z_i\phi_\epsilon^*}\langle\psi_{1,\epsilon}\rangle_{i,\epsilon},\]
whose right-hand side is a positive constant as in \eqref{eq:3.09}.
The constant $\psi_{1,\epsilon}^*$ is the unique constant solution of this equation.
It balances the local term against the nonlocal averages $\langle\psi_{1,\epsilon}\rangle_{i,\epsilon}$, which are determined by the eigenfunction $\psi_{1,\epsilon}$ itself.
By \eqref{eq:2.03} with $\phi=\phi_\epsilon^*$, \eqref{eq:3.02}, \eqref{eq:3.11} and \eqref{eq:3.12}, we have
\begin{align}\label{eq:3.13}
0<\psi_{1,\epsilon}^*\leq\frac2{\omega_*^2}\cdot\frac{\beta}{|\Omega|}\sqrt{\frac{\beta}{|\Omega|}}\sum_{i=1}^Im_iz_i^2=C_2\quad\text{for}~0<\epsilon<\epsilon^*,
\end{align}
which agrees with the bound for $\|\psi_{1,\epsilon}\|_{L^\infty(\Omega)}$ in \Cref{prop:3.04}.

The following proposition establishes the exponential estimate \eqref{eq:1.12} in \Cref{theorem:01}(ii) and gives a preliminary bound on the bulk constant.
\begin{proposition}[Global exponential estimates and convergence of the bulk constant]\label{prop:3.05}
There are constants $\mathscr A_{\psi},\mathscr B_{\psi}>0$ independent of $\epsilon$ such that
\begin{align}\label{eq:3.14}
\left|\psi_{1,\epsilon}(x)-\psi_{1,\epsilon}^*\right|+\sqrt\epsilon\,|\nabla\psi_{1,\epsilon}(x)|\leq\mathscr A_{\psi}e^{-\mathscr B_{\psi}\delta(x)/\sqrt\epsilon}\quad\text{for}~x\in\overline\Omega~\text{and}~0<\epsilon<\epsilon^*.
\end{align}
In addition, there exists $M>0$ independent of $\epsilon$ such that
\begin{align}\label{eq:3.15}
\left|\psi_{1,\epsilon}^*-|\Omega|^{-1/2}\right|\leq M\sqrt\epsilon\quad\text{for}~0<\epsilon<\epsilon^*.
\end{align}
\end{proposition}
\begin{proof}
Set $\bar\psi_\epsilon:=\psi_{1,\epsilon}-\psi_{1,\epsilon}^*$ and $c:=-\left(f_\epsilon'(\phi_\epsilon)+\lambda_1(\epsilon)\right)$.
Using \eqref{eq:3.08}, \eqref{eq:3.10} and \eqref{eq:3.12}, we obtain
\begin{align*}
&-\epsilon\Delta\bar\psi_\epsilon+c\bar\psi_\epsilon=\sum_{i=1}^I\frac{m_iz_i^2}{A_{i,\epsilon}}
\left(e^{-z_i\phi_\epsilon}-e^{-z_i\phi_\epsilon^*}\right)\left(\langle\psi_{1,\epsilon}\rangle_{i,\epsilon}-\psi_{1,\epsilon}^*\right)\mathrel=:S_\epsilon\quad\text{in }\Omega,\\
&\bar\psi_\epsilon+\gamma_k\sqrt\epsilon\,\partial_\nu\bar\psi_\epsilon=-\psi_{1,\epsilon}^*\quad\text{on }\partial\Omega_k,\quad k=0,1,\dots,K.
\end{align*}
The nonlocal term enters only through the constants $\langle\psi_{1,\epsilon}\rangle_{i,\epsilon}-\psi_{1,\epsilon}^*$, which are bounded uniformly in $\epsilon$ by \eqref{eq:3.02} and \eqref{eq:3.13}.
The bounds \eqref{eq:2.02}--\eqref{eq:2.03}, the Lipschitz continuity of $\phi\mapsto e^{-z_i\phi}$ on $[\underline{\phi_{bd}},\overline{\phi_{bd}}]$, and \eqref{eq:2.06} therefore give
\[|S_\epsilon(x)|\leq M|\phi_\epsilon(x)-\phi_\epsilon^*|\leq M\mathscr A_\phi e^{-\mathscr B_\phi\delta(x)/\sqrt\epsilon}\quad\text{for }x\in\overline\Omega\text{ and }0<\epsilon<\epsilon^*.\] 
Moreover, \eqref{eq:2.02}--\eqref{eq:2.03}, \eqref{eq:3.11} and the positivity of $\lambda_1(\epsilon)$ imply $\omega_*^2/2\leq c\leq c_{\max}$, with $c_{\max}$ independent of $\epsilon$.
The Robin data are constant on each boundary component and bounded in absolute value by $C_2$ by \eqref{eq:3.13}, so their tangential gradients vanish.
Since $\bar\psi_\epsilon$ is smooth up to the boundary by \Cref{prop:3.02} and $\epsilon^*\leq1$, all hypotheses of \Cref{lemma:A.02} hold with $c_{\min}=\omega_*^2/2$, the upper bound $c_{\max}$ above, $B=\mathscr B_\phi$, $A=M\mathscr A_\phi$ and $D=C_2$.
Applying that lemma with its constant $C$ and using $\nabla\bar\psi_\epsilon=\nabla\psi_{1,\epsilon}$, we obtain \eqref{eq:3.14} with $\mathscr B_{\psi}:=B_*(\omega_*^2/2,\mathscr B_\phi,\Omega)\in(0,\mathscr B_\phi]$ and $\mathscr A_{\psi}:=C\left(C_2+\frac{4M\mathscr A_\phi}{\omega_*^2}\right)$.
Since $\|\psi_{1,\epsilon}\|_{L^2(\Omega)}=1$, \Cref{prop:3.04}, \eqref{eq:3.13}--\eqref{eq:3.14} and \Cref{lemma:A.03} give
\[\left|(\psi_{1,\epsilon}^*)^2|\Omega|-1\right|=\left|\int_\Omega\!(\psi_{1,\epsilon}^*-\psi_{1,\epsilon})(\psi_{1,\epsilon}^*+\psi_{1,\epsilon})\,\mathrm dx\right|\leq2C_2\|\bar\psi_\epsilon\|_{L^1(\Omega)}\leq M\sqrt\epsilon.\]
Since $\psi_{1,\epsilon}^*>0$, we have
\[\left|\psi_{1,\epsilon}^*-|\Omega|^{-1/2}\right|=\frac{\left|(\psi_{1,\epsilon}^*)^2|\Omega|-1\right|}{|\Omega|^{1/2}\left(\psi_{1,\epsilon}^*|\Omega|^{1/2}+1\right)}\leq M\sqrt\epsilon,\]
which proves \eqref{eq:3.15}.
\end{proof}

Combining the exponential estimate \eqref{eq:3.14} with \eqref{eq:3.15}, we obtain quantitative convergence of $\psi_{1,\epsilon}$ to $|\Omega|^{-1/2}$ in $L^p(\Omega)$ for every finite $p\geq1$.
\begin{lemma}\label{lemma:3.06}
For every $p\in[1,\infty)$, there exists $M_p>0$ independent of $\epsilon$ such that
\begin{align}\label{eq:3.16}
\left\|\psi_{1,\epsilon}-|\Omega|^{-1/2}\right\|_{L^p(\Omega)}\leq M_p\epsilon^{1/(2p)}\quad\text{for}~0<\epsilon<\epsilon^*.
\end{align}
In particular, $\|\psi_{1,\epsilon}-|\Omega|^{-1/2}\|_{L^1(\Omega)}=\mathcal O(\sqrt\epsilon)$ and $\|\psi_{1,\epsilon}-|\Omega|^{-1/2}\|_{L^2(\Omega)}=\mathcal O(\epsilon^{1/4})$ as $\epsilon\to0^+$.
\end{lemma}
This follows from \eqref{eq:3.14}--\eqref{eq:3.15}, Minkowski's inequality, \Cref{lemma:A.03} and $\epsilon^{1/2}\leq\epsilon^{1/(2p)}$ for $0<\epsilon\leq1$.

\subsection{Leading first-eigenpair asymptotics}\label{sec:3.2}

To describe the boundary-layer structure of $\psi_{1,\epsilon}$ near $\partial\Omega_k$, we rescale $\psi_{1,\epsilon}$ in the local boundary normal coordinates of \Cref{sec:2.2}.
Local compactness and a maximum principle for the limiting half-space problem identify the limits of the rescaled functions with the one-dimensional profile $\mathscr U_k(z^d)$ (cf. \Cref{prop:3.07}).

Using the local boundary normal coordinates \eqref{eq:2.08}, we define
\begin{align}\label{eq:3.17}
\mathscr U_{k,p,\epsilon}(z):=\psi_{1,\epsilon}\left(\Psi_p(\sqrt\epsilon z)\right)\quad\text{for}~z\in\overline B^+_{b/\sqrt\epsilon},~p\in\partial\Omega_k~\text{and}~k=0,1,\dots,K,
\end{align}
where $\psi_{1,\epsilon}$ is the unique non-negative solution of \eqref{eq:3.07}--\eqref{eq:3.08} with normalization $\|\psi_{1,\epsilon}\|_{L^2(\Omega)}=1$ (cf. \Cref{prop:3.01,prop:3.02}).
The following proposition identifies the leading boundary profile of $\psi_{1,\epsilon}$ near $\partial\Omega_k$.
\begin{proposition}\label{prop:3.07}
For every $k\in\{0,1,\dots,K\}$, $m\in\mathbb N$ and $\alpha\in(0,1)$, the function $\mathscr U_{k,p,\epsilon}$ defined in \eqref{eq:3.17} satisfies
\begin{align}\label{eq:3.18}
\lim_{\epsilon\to0^+}\sup_{p\in\partial\Omega_k}\left\|\mathscr U_{k,p,\epsilon}-\mathscr U_k\right\|_{\mathcal C^{2,\alpha}(\overline B^+_m)}=0,
\end{align}
where $\mathscr U_k(z)=\mathscr U_k(z^d)$ for $z=(z',z^d)\in\overline\R^d_+$, and $\mathscr U_k$ is the unique solution of the ordinary differential equation
\begin{align}\label{eq:3.19}
\mathscr U_k''+f_0'(u_k)\left(\mathscr U_k-|\Omega|^{-1/2}\right)=0~\text{in}~(0,\infty),\qquad\mathscr U_k(0)-\gamma_k\mathscr U_k'(0)=0,\qquad\lim_{t\to\infty}\mathscr U_k(t)=|\Omega|^{-1/2}.
\end{align}
In addition, the solution $\mathscr U_k$ can be written explicitly in terms of $u_k$ and $f_0$ as
\begin{align}\label{eq:3.20}
\mathscr U_k(t)=
\begin{cases}
\displaystyle|\Omega|^{-1/2}\left(1-\frac{u_k'(t)}{u_k'(0)+\gamma_kf_0(u_k(0))}\right)&\text{if}~\phi_{bd,k}\neq\phi_0^*,\\[2ex]
\displaystyle|\Omega|^{-1/2}\left(1-\frac{e^{-\omega_0t}}{1+\gamma_k\omega_0}\right)&\text{if}~\phi_{bd,k}=\phi_0^*,
\end{cases}
\qquad t\geq0,
\end{align}
where the denominator in the first case is nonzero by \eqref{eq:2.16}.
Moreover, $0<\mathscr U_k(t)<|\Omega|^{-1/2}$ for $t\geq0$ and $k=0,1,\dots,K$.
\end{proposition}
\begin{proof}
By \eqref{eq:2.09}--\eqref{eq:2.10}, \eqref{eq:3.08} and \eqref{eq:3.10}, the function $\mathscr U_{k,p,\epsilon}$ satisfies
\begin{align*}
&\sum_{i,j=1}^da_{ij}\partial_{z^i}\partial_{z^j}\mathscr U_{k,p,\epsilon}+\sum_{j=1}^db_j\partial_{z^j}\mathscr U_{k,p,\epsilon}+\left(f_\epsilon'(\phi_\epsilon)+\lambda_1(\epsilon)\right)\circ\Psi_p(\sqrt\epsilon\,\cdot)\,\mathscr U_{k,p,\epsilon}+g_\epsilon\circ\Psi_p(\sqrt\epsilon\,\cdot)=0\quad\text{in}~B^+_{b/\sqrt\epsilon},\\
&\mathscr U_{k,p,\epsilon}-\gamma_k\partial_{z^d}\mathscr U_{k,p,\epsilon}=0\quad\text{on}~\overline B^+_{b/\sqrt\epsilon}\cap\partial\R^d_+,
\end{align*}
where the Robin condition is exact because $\partial_{z^d}\mathscr U_{k,p,\epsilon}=-\sqrt\epsilon\,\partial_\nu\psi_{1,\epsilon}\circ\Psi_p(\sqrt\epsilon\,\cdot)$ on $\overline B^+_{b/\sqrt\epsilon}\cap\partial\R^d_+$ by \eqref{eq:2.10}.
The equation is uniformly elliptic, and \eqref{eq:2.12} bounds $a_{ij}$ and $b_j$ in $\mathcal C^1$.
On every fixed half-ball, the coefficient of $\mathscr U_{k,p,\epsilon}$ and the source are also uniformly bounded in $\mathcal C^1$ by \eqref{eq:2.01}--\eqref{eq:2.03}, \eqref{eq:3.02}, \eqref{eq:3.09}, \Cref{lemma:2.01}(a) and \Cref{lemma:3.03}.
As $\epsilon\to0^+$, the coefficients and the source converge, uniformly for $p\in\partial\Omega_k$ and on compact subsets of $\overline\R^d_+$, to those of the half-space problem
\[\Delta\mathscr U+f_0'\left(u_k(z^d)\right)\left(\mathscr U-|\Omega|^{-1/2}\right)=0~\text{in}~\R^d_+,\qquad\mathscr U-\gamma_k\partial_{z^d}\mathscr U=0~\text{on}~\partial\R^d_+.\]
Here we have used the fact that $a_{ij}\to\delta_{ij}$ and $b_j\to0$ by \eqref{eq:2.11} and $0<\lambda_1(\epsilon)\leq C_1\sqrt\epsilon\to0$ by \Cref{prop:3.01} and \Cref{lemma:3.03}.
Moreover, $f_\epsilon'(\phi_\epsilon)\circ\Psi_p(\sqrt\epsilon z)\to f_0'(u_k(z^d))$ uniformly for $p\in\partial\Omega_k$ and $z$ in compact subsets of $\overline\R^d_+$ by \Cref{lemma:2.02}, since $\delta_k(\Psi_p(\sqrt\epsilon z))=\sqrt\epsilon z^d$ by \eqref{eq:2.08}.
Finally, each term of \eqref{eq:3.09} converges because $\langle\psi_{1,\epsilon}\rangle_{i,\epsilon}\to|\Omega|^{-1/2}$ by the $L^1$ estimate \eqref{eq:3.16} and \eqref{eq:2.03}, $A_{i,\epsilon}\to|\Omega|e^{-z_i\phi_0^*}$ by \eqref{eq:2.17}, and $\phi_\epsilon\circ\Psi_p(\sqrt\epsilon z)\to u_k(z^d)$ by \eqref{eq:2.21}, so that
\[g_\epsilon\circ\Psi_p(\sqrt\epsilon z)\to\frac1{|\Omega|^{1/2}}\sum_{i=1}^I\frac{m_iz_i^2}{|\Omega|}e^{-z_i(u_k(z^d)-\phi_0^*)}=-f_0'\left(u_k(z^d)\right)|\Omega|^{-1/2}\]
by \eqref{eq:1.07}.
The Schauder estimate for the oblique derivative problem (cf. \cite[Lemma~6.29]{1977gilbarg}), together with \eqref{eq:2.12}, \Cref{prop:3.04} and \Cref{lemma:2.01}(a), gives a uniform $\mathcal C^{2,\beta}$ bound on every fixed half-ball for every $0<\beta<1$ and sufficiently small $\epsilon$, uniformly in $p\in\partial\Omega_k$.
Take $\beta\in(\alpha,1)$.
By a diagonal subsequence argument, the rescaled functions converge locally in $\mathcal C^{2,\alpha}(\overline\R^d_+)$ along a subsequence to a bounded solution $\mathscr U$ of the limiting half-space problem.
By \eqref{eq:3.14}--\eqref{eq:3.15}, every such limit satisfies $\left|\mathscr U(z)-|\Omega|^{-1/2}\right|\leq\mathscr A_{\psi}e^{-\mathscr B_{\psi}z^d}$ for $z\in\overline\R^d_+$.
Since $f_0'(u_k(z^d))\leq-\underline{\omega}^2$ by the definition of $\underline{\omega}$ and \eqref{eq:2.14}, the limiting half-space problem has at most one bounded solution tending to $|\Omega|^{-1/2}$ as $z^d\to\infty$ uniformly in $z'$.
Indeed, let $\overline{\mathscr U}$ be the difference of two such solutions and set $\Phi_\eta(z):=\eta\sum_{j=1}^{d-1}\cosh(\underline{\omega}z^j/2)$ for $\eta>0$, so that $\Delta\Phi_\eta=\frac{\underline{\omega}^2}{4}\Phi_\eta$, $\partial_{z^d}\Phi_\eta=0$, $\Phi_\eta>0$ and $\Phi_\eta\to\infty$ as $|z'|\to\infty$.
Since $\overline{\mathscr U}\to0$ as $z^d\to\infty$ uniformly in $z'$ and $\Phi_\eta\geq\eta(d-1)>0$, the function $\overline{\mathscr U}-\Phi_\eta$ attains its supremum whenever this supremum is positive.
Such a positive maximum is excluded in the interior by the differential equation, since $\Delta(\overline{\mathscr U}-\Phi_\eta)\geq \underline{\omega}^2\overline{\mathscr U}-\frac{\underline{\omega}^2}{4}\Phi_\eta>0$, and on the boundary by the Robin condition, which gives $\overline{\mathscr U}-\Phi_\eta=\gamma_k\partial_{z^d}(\overline{\mathscr U}-\Phi_\eta)-\Phi_\eta<0$ at a boundary maximum point.
Hence $\overline{\mathscr U}\leq\Phi_\eta$, and letting $\eta\to0^+$ and applying the same argument to $-\overline{\mathscr U}$ gives $\overline{\mathscr U}\equiv0$.
The function defined in \eqref{eq:3.20} solves \eqref{eq:3.19}.
In the first case, differentiating \eqref{eq:1.09} gives $(u_k')''+f_0'(u_k)u_k'=0$, the Robin condition follows from $u_k''(0)=-f_0(u_k(0))$, and $u_k'(t)\to0$ by \eqref{eq:2.15}.
In the second case, $f_0'(u_k)\equiv-\omega_0^2$ and the verification is direct.
The uniqueness for the limiting half-space problem, applied to functions of $z^d$ alone, gives the uniqueness in \eqref{eq:3.19}.
Hence every limit equals $\mathscr U_k(z^d)$, independently of the subsequence and of $p$, and a contradiction argument along sequences $\{(\epsilon_n,p_n)\}_{n=1}^\infty$ makes the convergence uniform in $p\in\partial\Omega_k$, which gives \eqref{eq:3.18}.
Finally, if $\phi_{bd,k}\neq\phi_0^*$, then the constant nonzero sign of $u_k'$ and \eqref{eq:2.15}--\eqref{eq:2.16} give
\[0<\frac{u_k'(t)}{u_k'(0)+\gamma_kf_0(u_k(0))}\leq\frac{|u_k'(0)|}{|u_k'(0)|+\gamma_k|f_0(u_k(0))|}<1\quad\text{for }t\geq0.\]
The asserted bounds on $\mathscr U_k$ now follow from \eqref{eq:3.20}, with the second case being immediate.
\end{proof}

We now establish the leading-order asymptotics of the first eigenpair in \Cref{theorem:01}(i)--(iii).
Integrating \eqref{eq:3.07} over $\Omega$, applying the divergence theorem and using \eqref{eq:3.08}, we obtain the identity
\begin{align}\label{eq:3.21}
\lambda_1(\epsilon)\int_\Omega\!\psi_{1,\epsilon}\,\mathrm dx=-\epsilon\int_{\partial\Omega}\!\partial_\nu\psi_{1,\epsilon}\,\mathrm dS_x=\sqrt\epsilon\sum_{k=0}^K\frac1{\gamma_k}\int_{\partial\Omega_k}\!\psi_{1,\epsilon}\,\mathrm dS_x\quad\text{for}~\epsilon>0.
\end{align}
Here we have used the fact that the nonlocal term of \eqref{eq:3.07} integrates to zero by the definition of the averages $\langle\psi_{1,\epsilon}\rangle_{i,\epsilon}$.
Since $\psi_{1,\epsilon}>0$ in $\overline\Omega$ (cf. \Cref{prop:3.02}), \eqref{eq:3.21} implies
\[\frac{\lambda_1(\epsilon)}{\sqrt\epsilon}=\frac{\displaystyle\sum_{k=0}^K\frac1{\gamma_k}\int_{\partial\Omega_k}\!\psi_{1,\epsilon}\,\mathrm dS_x}{\displaystyle\int_\Omega\!\psi_{1,\epsilon}\,\mathrm dx}\quad\text{for}~\epsilon>0.\]
 Using the $L^1$ estimate \eqref{eq:3.16}, \eqref{eq:3.18} and the identity $\psi_{1,\epsilon}(p)=\mathscr U_{k,p,\epsilon}(0)$, we obtain
\begin{align}\label{eq:3.22}
\Lambda_1:=\frac1{|\Omega|^{1/2}}\sum_{k=0}^K\frac{|\partial\Omega_k|}{\gamma_k}\mathscr U_k(0),\qquad\lim_{\epsilon\to0^+}\frac{\lambda_1(\epsilon)}{\sqrt\epsilon}=\Lambda_1,
\end{align}
which establishes the leading-order term in \Cref{theorem:01}(i).
Since $\mathscr U_k(0)>0$ by \Cref{prop:3.07}, \eqref{eq:3.22} yields $\Lambda_1>0$.
By \eqref{eq:3.14}--\eqref{eq:3.15}, $\psi_{1,\epsilon}\to|\Omega|^{-1/2}$ locally uniformly in $\Omega$ as $\epsilon\to0^+$.
For a matrix $A$, let $A^\top$ denote its transpose and, when $A$ is invertible, write $A^{-\top}:=(A^{-1})^\top=(A^\top)^{-1}$.
For the boundary-layer limits, fix $T>0$, choose an integer $m>T$ and use the identities
\[\psi_{1,\epsilon}(p-t\sqrt\epsilon\nu_p)=\mathscr U_{k,p,\epsilon}(te_d),\qquad\sqrt\epsilon\,\nabla\psi_{1,\epsilon}(p-t\sqrt\epsilon\nu_p)=[D\Psi_p(0,t\sqrt\epsilon)]^{-\top}\nabla_z\mathscr U_{k,p,\epsilon}(te_d)\]
for $0\leq t\leq T$ and $0<\epsilon<\min\{\epsilon^*,b^2/T^2\}$.
By \eqref{eq:B.01}--\eqref{eq:B.03}, $[D\Psi_p(0,t\sqrt\epsilon)]^{-\top}e_d=-\nu_p$, and the inverse transpose matrices are uniformly bounded for the indicated $p,t,\epsilon$.
The uniform $\mathcal C^{2,\alpha}$ convergence in \eqref{eq:3.18} therefore gives
\[\psi_{1,\epsilon}(p-t\sqrt\epsilon\nu_p)\longrightarrow\mathscr U_k(t),\qquad\sqrt\epsilon\,\nabla\psi_{1,\epsilon}(p-t\sqrt\epsilon\nu_p)+\mathscr U_k'(t)\nu_p\longrightarrow0\]
uniformly for $p\in\partial\Omega_k$ and $0\leq t\leq T$ as $\epsilon\to0^+$, for each $k\in\{0,1,\dots,K\}$.
This completes the leading-order analysis of the first eigenpair.

\subsection{Second-order first-eigenpair asymptotics}\label{sec:3.3}

We first determine the coefficient $\mathscr C$ in the bulk expansion of \Cref{theorem:01}(ii) using the $L^2$-normalization and the leading boundary profile.
Define
\begin{equation}\label{eq:3.23}
\mathscr C:=-\frac1{2|\Omega|^{1/2}}\sum_{k=0}^K|\partial\Omega_k|\int_0^\infty\left(\mathscr U_k^2-|\Omega|^{-1}\right)\,\mathrm dt.
\end{equation}
These integrals converge absolutely because $\mathscr U_k-|\Omega|^{-1/2}$ decays exponentially by \eqref{eq:2.15} and \eqref{eq:3.20}.
The bounds $0<\mathscr U_k<|\Omega|^{-1/2}$ in \Cref{prop:3.07} imply $\mathscr C>0$.
Set $\widetilde\psi_\epsilon:=\psi_{1,\epsilon}/\psi_{1,\epsilon}^*$.

\begin{proof}[Proof of \Cref{theorem:01}(ii)]
By \eqref{eq:3.14}--\eqref{eq:3.15}, we have $|\widetilde\psi_\epsilon(x)-1|\leq Me^{-\mathscr B_{\psi}\delta(x)/\sqrt\epsilon}$ for $x\in\overline\Omega$, while \eqref{eq:3.15} and \eqref{eq:3.18} imply $\displaystyle\lim_{\epsilon\to0^+}\widetilde\psi_\epsilon(p-t\sqrt\epsilon\nu_p)=|\Omega|^{1/2}\mathscr U_k(t)$ for every $p\in\partial\Omega_k$ and each fixed $t\geq0$.
Using \eqref{eq:2.13} with $s=\sqrt\epsilon t$, we find that the integrands $\bigl(\widetilde\psi_\epsilon(X_k(p,\sqrt\epsilon t))^2-1\bigr)J_{k,p}(\sqrt\epsilon t)$, extended by zero beyond the rescaled intervals, are bounded in absolute value by $Me^{-\mathscr B_{\psi}t}$.
The dominated convergence theorem, together with an $o(\sqrt\epsilon)$ contribution outside fixed collars, then yields
\[\int_\Omega\left(\widetilde\psi_\epsilon^2-1\right)\,\mathrm dx=\sqrt\epsilon\,|\Omega|\sum_{k=0}^K|\partial\Omega_k|\int_0^\infty\left(\mathscr U_k^2-|\Omega|^{-1}\right)\,\mathrm dt+o(\sqrt\epsilon).\]
By \eqref{eq:3.23} and $\|\psi_{1,\epsilon}\|_{L^2(\Omega)}=1$, we have
\[1=(\psi_{1,\epsilon}^*)^2\int_\Omega\widetilde\psi_\epsilon^2\,\mathrm dx=(\psi_{1,\epsilon}^*)^2\left[|\Omega|-2|\Omega|^{3/2}\mathscr C\sqrt\epsilon+o(\sqrt\epsilon)\right].\]
Since $\psi_{1,\epsilon}^*>0$, taking the inverse square root and expanding gives
\[\psi_{1,\epsilon}^*=|\Omega|^{-1/2}\left[1-2|\Omega|^{1/2}\mathscr C\sqrt\epsilon+o(\sqrt\epsilon)\right]^{-1/2}=|\Omega|^{-1/2}+\mathscr C\sqrt\epsilon+o(\sqrt\epsilon),\]
which is \eqref{eq:1.11}.
Together with \eqref{eq:1.12}, proved in \Cref{prop:3.05}, this completes the proof of \Cref{theorem:01}(ii).
\end{proof}

To obtain the second-order boundary-layer expansion of $\psi_{1,\epsilon}$ in \Cref{theorem:01}(iii), we use $v_k$ and $w_k$ from \Cref{lemma:2.01}(b) to define the profiles $\mathscr V_k$ and $\mathscr W_k$ as the unique bounded solutions of
\begin{align}
\label{eq:3.24}
\mathscr V_k''+f_0'(u_k)\mathscr V_k&=\mathscr U_k'-f_0''(u_k)v_k\left(\mathscr U_k-|\Omega|^{-1/2}\right),\\
\label{eq:3.25}
\mathscr W_k''+f_0'(u_k)\mathscr W_k&=-\Lambda_1\mathscr U_k-\left[f_0''(u_k)w_k+f_1'(u_k)\right]\left(\mathscr U_k-|\Omega|^{-1/2}\right)+\mathscr Cf_0'(u_k)-\sum_{i=1}^I\frac{m_iz_i^2}{|\Omega|}e^{-z_i(u_k-\phi_0^*)}\mathscr N_i
\end{align}
in $(0,\infty)$, with the homogeneous Robin conditions $\mathscr V_k(0)-\gamma_k\mathscr V_k'(0)=\mathscr W_k(0)-\gamma_k\mathscr W_k'(0)=0$.
Here the coefficients $\mathscr N_i$ are defined by
\begin{equation}\label{eq:3.26}
\mathscr N_i:=\frac1{|\Omega|}\sum_{k=0}^K|\partial\Omega_k|\int_0^\infty e^{-z_i(u_k-\phi_0^*)}\left(\mathscr U_k-|\Omega|^{-1/2}\right)\,\mathrm dt,\qquad i=1,\dots,I.
\end{equation}
These integrals converge absolutely by the boundedness of $u_k$ and the exponential decay of $\mathscr U_k-|\Omega|^{-1/2}$.
The coefficients $\mathscr N_i$ describe the boundary-layer contribution to the weighted averages.
Together with $\mathscr C$, they determine the order-$\sqrt\epsilon$ term in \eqref{eq:3.29} below.

\begin{lemma}[Properties of $\mathscr V_k$ and $\mathscr W_k$]\label{lemma:3.08}
For $k=0,1,\dots,K$, the problems \eqref{eq:3.24} and \eqref{eq:3.25} have unique bounded solutions $\mathscr V_k$ and $\mathscr W_k$ in $\mathcal C^2([0,\infty))$.
Moreover, $\lim\limits_{t\to\infty}\mathscr V_k(t)=0$ and $\lim\limits_{t\to\infty}\mathscr W_k(t)=\mathscr C$.
\end{lemma}
\begin{proof}
By \eqref{eq:1.09}, \eqref{eq:2.14}--\eqref{eq:2.15} and \eqref{eq:3.20}, both $\mathscr U_k-|\Omega|^{-1/2}$ and $\mathscr U_k'$ are $\mathcal O(e^{-\underline{\omega}t})$ as $t\to\infty$.
The sources in \eqref{eq:3.24} and \eqref{eq:3.25} are bounded and continuous by \Cref{lemma:2.01}(b) and \eqref{eq:2.14}, so \Cref{lemma:A.04}(a) gives unique bounded solutions $\mathscr V_k$ and $\mathscr W_k$.
Since $v_k$ is bounded, the source in \eqref{eq:3.24} is $\mathcal O(e^{-\underline{\omega}t})$, and hence \Cref{lemma:A.04}(b), applied with $\ell=0$, gives $\mathscr V_k(t)\to0$ as $t\to\infty$.

By \eqref{eq:1.07}, \eqref{eq:3.19}, \eqref{eq:3.22} and \eqref{eq:3.26}, using $\mathscr U_k'(t)\to0$ as $t\to\infty$, we obtain
\begin{align*}
\sum_{i=1}^Im_iz_i^2\mathscr N_i
&=-\sum_{k=0}^K|\partial\Omega_k|\int_0^\infty\!f_0'(u_k)\left(\mathscr U_k-|\Omega|^{-1/2}\right)\,\mathrm dt\\
&=\sum_{k=0}^K|\partial\Omega_k|\int_0^\infty\!\mathscr U_k''\,\mathrm dt
=-\sum_{k=0}^K|\partial\Omega_k|\mathscr U_k'(0)\\
&=-\sum_{k=0}^K\frac{|\partial\Omega_k|}{\gamma_k}\mathscr U_k(0)
=-\Lambda_1|\Omega|^{1/2}.
\end{align*}
Let $S_{\mathscr W_k}$ denote the right-hand side of \eqref{eq:3.25}.
Using $\sum_{i=1}^Im_iz_i^2\mathscr N_i=-\Lambda_1|\Omega|^{1/2}$, we obtain
\[S_{\mathscr W_k}-\mathscr C f_0'(u_k)=-\left[\Lambda_1+f_0''(u_k)w_k+f_1'(u_k)\right]\left(\mathscr U_k-|\Omega|^{-1/2}\right)-\sum_{i=1}^I\frac{m_iz_i^2}{|\Omega|}\left(e^{-z_i(u_k-\phi_0^*)}-1\right)\mathscr N_i.\]
By \eqref{eq:2.14}--\eqref{eq:2.15} and \eqref{eq:3.20}, together with the boundedness of $w_k$, we obtain $|S_{\mathscr W_k}-\mathscr C f_0'(u_k)|\leq Me^{-\underline{\omega}t}$.
Therefore, \Cref{lemma:A.04}(b), applied with $\ell=\mathscr C$, gives $\mathscr W_k(t)\to\mathscr C$ as $t\to\infty$.
This completes the proof of \Cref{lemma:3.08}.
\end{proof}

\begin{proof}[Proof of \Cref{theorem:01}(iii)]
As in \cite[Section~3.4]{2025lyu}, we fix $k\in\{0,1,\dots,K\}$ and define
\begin{equation}\label{eq:3.27}
\mathscr R_{k,\epsilon}(x):=\frac{\psi_{1,\epsilon}(x)-\mathscr U_k(\delta_k(x)/\sqrt\epsilon)}{\sqrt\epsilon}\quad\text{for }x\in\overline{\mathcal T_k(2\delta_\Omega)}.
\end{equation}
To prove \eqref{eq:1.13}, we will show that, for every $T>0$,
\[\mathscr R_{k,\epsilon}(p-t\sqrt\epsilon\nu_p)\to(d-1)H(p)\mathscr V_k(t)+\mathscr W_k(t)\quad\text{uniformly for }p\in\partial\Omega_k\text{ and }0\leq t\leq T.\]
To analyze the equation satisfied by $\mathscr R_{k,\epsilon}$, we first expand the weighted averages $\langle\widetilde\psi_\epsilon\rangle_{i,\epsilon}$ through order $\sqrt\epsilon$.
By definition,
\[\langle\widetilde\psi_\epsilon\rangle_{i,\epsilon}-1=A_{i,\epsilon}^{-1}\int_\Omega e^{-z_i\phi_\epsilon}\left(\widetilde\psi_\epsilon-1\right)\,\mathrm dx\quad\text{for }i=1,\dots,I.\]
The change-of-variables argument in the proof of \Cref{theorem:01}(ii), together with \Cref{lemma:2.01}(a) and \eqref{eq:2.17}, gives
\begin{equation}\label{eq:3.28}
\lim_{\epsilon\to0^+}\frac{\langle\widetilde\psi_\epsilon\rangle_{i,\epsilon}-1}{\sqrt\epsilon}=\frac1{|\Omega|^{1/2}}\sum_{\ell=0}^K|\partial\Omega_\ell|\int_0^\infty e^{-z_i(u_\ell-\phi_0^*)}\left(\mathscr U_\ell-|\Omega|^{-1/2}\right)\,\mathrm dt=|\Omega|^{1/2}\mathscr N_i.
\end{equation}
Combining \eqref{eq:3.28} with \eqref{eq:1.11}, we obtain
\begin{align}\label{eq:3.29}
\langle\psi_{1,\epsilon}\rangle_{i,\epsilon}=\psi_{1,\epsilon}^*\langle\widetilde\psi_\epsilon\rangle_{i,\epsilon}=|\Omega|^{-1/2}+\sqrt\epsilon\,(\mathscr C+\mathscr N_i)+o(\sqrt\epsilon).
\end{align}

With \eqref{eq:3.29} at hand, we now derive the equation satisfied by $\mathscr R_{k,\epsilon}$.
The source term $g_\epsilon$ in \eqref{eq:3.09} can be written as
\[g_\epsilon=-f_\epsilon'(\phi_\epsilon)|\Omega|^{-1/2}+\sum_{i=1}^I\frac{m_iz_i^2}{A_{i,\epsilon}}e^{-z_i\phi_\epsilon}\left(\langle\psi_{1,\epsilon}\rangle_{i,\epsilon}-|\Omega|^{-1/2}\right).\]
Since $|\nabla\delta_k|=1$, the chain rule gives the exact identity
\[\epsilon\Delta\left[\mathscr U_k(\delta_k/\sqrt\epsilon)\right]=\mathscr U_k''(\delta_k/\sqrt\epsilon)+\sqrt\epsilon\,(\Delta\delta_k)\mathscr U_k'(\delta_k/\sqrt\epsilon).\]
Substituting \eqref{eq:3.27} into \eqref{eq:3.08} and \eqref{eq:3.10}, and using \eqref{eq:3.19} and $\partial_\nu\delta_k=-1$ on $\partial\Omega_k$, we obtain
\begin{align}\label{eq:3.30}
&\epsilon\Delta\mathscr R_{k,\epsilon}+\left(f_\epsilon'(\phi_\epsilon)+\lambda_1(\epsilon)\right)\mathscr R_{k,\epsilon}=\mathscr S_{k,\epsilon}\quad\text{in }\mathcal T_k(2\delta_\Omega),\\
&\mathscr R_{k,\epsilon}+\gamma_k\sqrt\epsilon\,\partial_\nu\mathscr R_{k,\epsilon}=0\quad\text{on }\partial\Omega_k,\nonumber
\end{align}
where, for $x\in\mathcal T_k(2\delta_\Omega)$,
\begin{align}\label{eq:3.31}
\begin{split}
\mathscr S_{k,\epsilon}(x)=&-\frac{f_\epsilon'(\phi_\epsilon(x))-f_0'\!\left(u_k(\delta_k(x)/\sqrt\epsilon)\right)}{\sqrt\epsilon}
\left(\mathscr U_k\!(\delta_k(x)/\sqrt\epsilon)-|\Omega|^{-1/2}\right)\\
&-\frac{\lambda_1(\epsilon)}{\sqrt\epsilon}\mathscr U_k\!(\delta_k(x)/\sqrt\epsilon)
-(\Delta\delta_k)(x)\mathscr U_k'\!(\delta_k(x)/\sqrt\epsilon)-\sum_{i=1}^I\frac{m_iz_i^2}{A_{i,\epsilon}}e^{-z_i\phi_\epsilon(x)}
\frac{\langle\psi_{1,\epsilon}\rangle_{i,\epsilon}-|\Omega|^{-1/2}}{\sqrt\epsilon}.
\end{split}
\end{align}
By \eqref{eq:2.18} with $r=1$, \eqref{eq:2.21} and the Lipschitz continuity of $f_0'$, we have
\begin{equation}\label{eq:3.32}
\sup_{x\in\mathcal T_k(2\delta_\Omega)}\left|\frac{f_\epsilon'(\phi_\epsilon(x))-f_0'\!\left(u_k(\delta_k(x)/\sqrt\epsilon)\right)}{\sqrt\epsilon}\right|\leq M.
\end{equation}
In addition, since $\mathscr U_k$, $\mathscr U_k'$ and $\Delta\delta_k$ are bounded, combining \eqref{eq:3.32} with \Cref{lemma:3.03}, \eqref{eq:2.02}--\eqref{eq:2.03} and \eqref{eq:3.29} yields $\|\mathscr S_{k,\epsilon}\|_{L^\infty(\mathcal T_k(2\delta_\Omega))}\leq M$ for $0<\epsilon<\epsilon^*$, where $M$ is independent of $\epsilon$.
On $\{\delta_k=2\delta_\Omega\}$, we also have $|\mathscr R_{k,\epsilon}|\leq M$ by \eqref{eq:3.14}--\eqref{eq:3.15}, \eqref{eq:2.15} and \eqref{eq:3.20}.
By \eqref{eq:3.11} and \Cref{lemma:A.01}(c), comparison with sufficiently large constant barriers $\pm M$ in \eqref{eq:3.30} yields
\begin{equation}\label{eq:3.33}
\|\mathscr R_{k,\epsilon}\|_{L^\infty(\mathcal T_k(2\delta_\Omega))}\leq M\quad\text{for }0<\epsilon<\epsilon^*.
\end{equation}

We now express $\mathscr R_{k,\epsilon}$ in the boundary normal coordinates of \Cref{sec:2.2}.
For $p\in\partial\Omega_k$, set
\begin{equation}\label{eq:3.34}
\mathscr R_{k,p,\epsilon}(z):=\mathscr R_{k,\epsilon}(\Psi_p(\sqrt\epsilon z))=\frac{\mathscr U_{k,p,\epsilon}(z)-\mathscr U_k(z^d)}{\sqrt\epsilon}\quad\text{for }z\in\overline B^+_{b/\sqrt\epsilon},
\end{equation}
where we have used \eqref{eq:2.08} and \eqref{eq:3.17}.
By \eqref{eq:3.33}, \eqref{eq:3.34} and $b\leq\delta_\Omega$, we have $\|\mathscr R_{k,p,\epsilon}\|_{L^\infty(B^+_{b/\sqrt\epsilon})}\leq M$, uniformly for $p\in\partial\Omega_k$ and $0<\epsilon<\epsilon^*$.
The coordinate identities \eqref{eq:2.09}--\eqref{eq:2.10} transform \eqref{eq:3.30} into
\begin{equation}\label{eq:3.35}
\begin{aligned}
&\sum_{i,j=1}^da_{ij}\partial_{z^i}\partial_{z^j}\mathscr R_{k,p,\epsilon}+\sum_{j=1}^db_j\partial_{z^j}\mathscr R_{k,p,\epsilon}+\left[\left(f_\epsilon'(\phi_\epsilon)+\lambda_1(\epsilon)\right)\circ\Psi_p(\sqrt\epsilon\,\cdot)\right]\mathscr R_{k,p,\epsilon}=\mathscr S_{k,\epsilon}\circ\Psi_p(\sqrt\epsilon\,\cdot)\quad\text{in }B^+_{b/\sqrt\epsilon},\\
&\mathscr R_{k,p,\epsilon}-\gamma_k\partial_{z^d}\mathscr R_{k,p,\epsilon}=0\quad\text{on }\overline B^+_{b/\sqrt\epsilon}\cap\partial\R^d_+.
\end{aligned}
\end{equation}
Fix an integer $m\geq1$ and take $0<\epsilon<\epsilon^*$ sufficiently small that $m+1<b/\sqrt\epsilon$.
For $z=(z',z^d)\in\overline B_m^+$, \eqref{eq:B.01} gives $\Psi_p(\sqrt\epsilon z)=\Psi_p(\sqrt\epsilon z',0)-\sqrt\epsilon z^d\nu(\sqrt\epsilon z')$.
Since $H(\Psi_p(\sqrt\epsilon z',0))-H(p)=\mathcal O(\sqrt\epsilon|z'|)$ uniformly in $p$, \Cref{lemma:2.01}(b) and \eqref{eq:2.18} yield
\begin{equation}\label{eq:3.36}
\frac{f_\epsilon'(\phi_\epsilon(\Psi_p(\sqrt\epsilon z)))-f_0'(u_k(z^d))}{\sqrt\epsilon}\to f_0''(u_k(z^d))\left[(d-1)H(p)v_k(z^d)+w_k(z^d)\right]+f_1'(u_k(z^d)).
\end{equation}
By \Cref{lemma:B.01}, \Cref{lemma:2.01}(a) and \eqref{eq:2.17}, we also have
\begin{equation}\label{eq:3.37}
\begin{aligned}
\Delta\delta_k(\Psi_p(\sqrt\epsilon z))&\to-(d-1)H(p),\\
\frac{m_iz_i^2}{A_{i,\epsilon}}e^{-z_i\phi_\epsilon(\Psi_p(\sqrt\epsilon z))}&\to\frac{m_iz_i^2}{|\Omega|}e^{-z_i(u_k(z^d)-\phi_0^*)}\quad\text{for }i=1,\dots,I.
\end{aligned}
\end{equation}
Substituting \eqref{eq:3.36}--\eqref{eq:3.37}, \eqref{eq:3.22} and \eqref{eq:3.29} into \eqref{eq:3.31}, and using $f_0'(u_k)=-\sum_{i=1}^Im_iz_i^2|\Omega|^{-1}e^{-z_i(u_k-\phi_0^*)}$ to collect the terms involving $\mathscr C$, we obtain
\begin{equation}\label{eq:3.38}
\mathscr S_{k,\epsilon}(\Psi_p(\sqrt\epsilon z))\to(d-1)H(p)S_{\mathscr V_k}(z^d)+S_{\mathscr W_k}(z^d),
\end{equation}
where $S_{\mathscr V_k}$ and $S_{\mathscr W_k}$ are the right-hand sides of \eqref{eq:3.24} and \eqref{eq:3.25}.
The limits in \eqref{eq:3.36}--\eqref{eq:3.38} hold uniformly for $p\in\partial\Omega_k$ and $z\in\overline B_m^+$.

Fix $0<\alpha<1$ and choose $r>d/(1-\alpha)$.
The coefficient bounds \eqref{eq:2.11}--\eqref{eq:2.12} and the local Robin $W^{2,r}$ estimate on nested half-balls (cf. \cite[Theorems~6.23 and~6.26]{2013lieberman}), applied to \eqref{eq:3.35}, give
\begin{equation}\label{eq:3.39}
\|\mathscr R_{k,p,\epsilon}\|_{W^{2,r}(B_m^+)}\leq C_m\left(\|\mathscr R_{k,p,\epsilon}\|_{L^\infty(B_{m+1}^+)}+\|\mathscr S_{k,\epsilon}\|_{L^\infty(\mathcal T_k(2\delta_\Omega))}\right)\leq C_m,
\end{equation}
uniformly in $p$ for sufficiently small $\epsilon$.
By \eqref{eq:3.39} and the compact embedding $W^{2,r}(B_m^+)\hookrightarrow\mathcal C^{1,\alpha}(\overline B_m^+)$, every sequence $\epsilon_n\to0^+$ and $p_n\to p\in\partial\Omega_k$ admits a diagonal subsequence along which $\mathscr R_{k,p_n,\epsilon_n}$ converges weakly in $W^{2,r}(B_m^+)$ and strongly in $\mathcal C^{1,\alpha}(\overline B_m^+)$ for each $m$.
The limit $\mathscr R$ is bounded by \eqref{eq:3.33}.
Using \eqref{eq:2.11}, \eqref{eq:3.36} and \eqref{eq:3.38}, we pass to the limit in \eqref{eq:3.35} weakly in the equation and uniformly in the Robin condition.
Local elliptic regularity then gives
\begin{equation}\label{eq:3.40}
\Delta\mathscr R+f_0'(u_k(z^d))\mathscr R=(d-1)H(p)S_{\mathscr V_k}(z^d)+S_{\mathscr W_k}(z^d)\quad\text{in }\R^d_+,\qquad\mathscr R-\gamma_k\partial_{z^d}\mathscr R=0\quad\text{on }\partial\R^d_+.
\end{equation}
The maximum-principle argument in the proof of \Cref{prop:3.07}, using the barrier $\eta\sum_{j=1}^d\cosh(\underline{\omega}z^j/2)$ with $\eta>0$, gives uniqueness among bounded solutions of \eqref{eq:3.40}.
This barrier tends to infinity as $|z|\to\infty$ and has zero normal derivative on $\partial\R^d_+$, so no prescribed limit as $z^d\to\infty$ is required.
Since $z\mapsto(d-1)H(p)\mathscr V_k(z^d)+\mathscr W_k(z^d)$ is a bounded solution by \Cref{lemma:3.08}, uniqueness, compactness of $\partial\Omega_k$ and \eqref{eq:3.39} yield, for every fixed integer $m\geq1$,
\begin{equation}\label{eq:3.41}
\lim_{\epsilon\to0^+}\sup_{p\in\partial\Omega_k}\left\|\mathscr R_{k,p,\epsilon}-\left[(d-1)H(p)\mathscr V_k(z^d)+\mathscr W_k(z^d)\right]\right\|_{\mathcal C^{1,\alpha}(\overline B_m^+)}=0.
\end{equation}
For $T>0$, choose an integer $m>T$ and restrict the convergence \eqref{eq:3.41} to $z=te_d$, $0\leq t\leq T$.
Equations \eqref{eq:3.34} and \eqref{eq:3.27} then yield \eqref{eq:1.13}.

As established in \Cref{sec:3.2}, the matrices $[D\Psi_p(0,t\sqrt\epsilon)]^{-\top}$ are uniformly bounded and satisfy $[D\Psi_p(0,t\sqrt\epsilon)]^{-\top}e_d=-\nu_p$.
Combining these properties with \eqref{eq:3.41} and the chain rule applied to \eqref{eq:3.34}, we obtain
\begin{equation}\label{eq:3.42}
\sqrt\epsilon\,\nabla\mathscr R_{k,\epsilon}(p-t\sqrt\epsilon\nu_p)=-\left[(d-1)H(p)\mathscr V_k'(t)+\mathscr W_k'(t)\right]\nu_p+o(1).
\end{equation}
The $o(1)$ term is uniform for $p\in\partial\Omega_k$ and $0\leq t\leq T$.
Combining \eqref{eq:3.42} with \eqref{eq:3.27} and $\nabla\delta_k(p-t\sqrt\epsilon\nu_p)=-\nu_p$ proves \eqref{eq:1.14}.
This completes the proof of \Cref{theorem:01}(iii).
\end{proof}

To determine the second-order eigenvalue coefficient, define
\begin{equation}\label{eq:3.43}
\Lambda_2:=\frac1{|\Omega|^{1/2}}\sum_{k=0}^K\frac{(d-1)\mathscr H_k\mathscr V_k(0)+|\partial\Omega_k|\mathscr W_k(0)}{\gamma_k}+\frac{\Lambda_1}{2}\sum_{k=0}^K|\partial\Omega_k|\int_0^\infty\left(\mathscr U_k-|\Omega|^{-1/2}\right)^2\,\mathrm dt.
\end{equation}
The first term comes from the order-$\epsilon$ contribution to the boundary flux in \eqref{eq:3.21}, while the second accounts for the order-$\sqrt\epsilon$ term in the expansion of $\int_\Omega\psi_{1,\epsilon}\,\mathrm dx$ when solving this identity for $\lambda_1(\epsilon)$.
\begin{proof}[Proof of \Cref{theorem:01}(i)]
Integrating \eqref{eq:1.13} at $t=0$ over each boundary component and using the definition of $\Lambda_1$ in \eqref{eq:3.22}, we obtain
\begin{equation}\label{eq:3.44}
\sqrt\epsilon\sum_{k=0}^K\frac1{\gamma_k}\int_{\partial\Omega_k}\psi_{1,\epsilon}\,\mathrm dS_x=\sqrt\epsilon\,|\Omega|^{1/2}\Lambda_1+\epsilon\sum_{k=0}^K\frac{(d-1)\mathscr H_k\mathscr V_k(0)+|\partial\Omega_k|\mathscr W_k(0)}{\gamma_k}+o(\epsilon).
\end{equation}
Applying the collar integration argument from the proof of part~(ii) to $\psi_{1,\epsilon}-\psi_{1,\epsilon}^*$ and using \eqref{eq:1.11}, we obtain
\begin{equation}\label{eq:3.45}
\begin{aligned}
\int_\Omega\psi_{1,\epsilon}\,\mathrm dx
&=|\Omega|^{1/2}+\sqrt\epsilon\left[\mathscr C|\Omega|+\sum_{k=0}^K|\partial\Omega_k|\int_0^\infty\left(\mathscr U_k-|\Omega|^{-1/2}\right)\,\mathrm dt\right]+o(\sqrt\epsilon)\\
&=|\Omega|^{1/2}-\frac{\sqrt\epsilon\,|\Omega|^{1/2}}2\sum_{k=0}^K|\partial\Omega_k|\int_0^\infty\left(\mathscr U_k-|\Omega|^{-1/2}\right)^2\,\mathrm dt+o(\sqrt\epsilon),
\end{aligned}
\end{equation}
where the second equality follows from \eqref{eq:3.23} and $\mathscr U_k^2-|\Omega|^{-1}=(\mathscr U_k-|\Omega|^{-1/2})^2+2|\Omega|^{-1/2}(\mathscr U_k-|\Omega|^{-1/2})$.
Dividing \eqref{eq:3.21} by $\int_\Omega\psi_{1,\epsilon}\,\mathrm dx$ and expanding the quotient through order $\epsilon$ using \eqref{eq:3.44}--\eqref{eq:3.45}, we obtain \eqref{eq:1.10} with $\Lambda_2$ as defined in \eqref{eq:3.43}.
This completes the proof of \Cref{theorem:01}(i).
\end{proof}

Before concluding this subsection, we give an equivalent integral expression for $\Lambda_2$ that makes the curvature and nonlocal contributions explicit.
Take $c=-f_0'(u_k)$ and $\gamma=\gamma_k$ in \Cref{lemma:A.04}(b), so that $\Theta=\Theta_k$.
By \eqref{eq:3.19}, $|\Omega|^{1/2}\mathscr U_k$ satisfies the same equation and Robin condition as $\Theta_k$, so uniqueness in \Cref{lemma:A.04}(a) gives $\Theta_k=|\Omega|^{1/2}\mathscr U_k$.
Integrating \eqref{eq:3.19} and applying \Cref{lemma:A.04}(c) to \eqref{eq:3.24} and \eqref{eq:3.25}, we obtain the boundary identities
\begin{align}
\frac{\mathscr U_k(0)}{\gamma_k}
&=\int_0^\infty f_0'(u_k)\left(\mathscr U_k-|\Omega|^{-1/2}\right)\,\mathrm dt,\label{eq:3.46}\\
\frac{\mathscr V_k(0)}{\gamma_k}
&=-|\Omega|^{1/2}\left[\frac12\left(\mathscr U_k(0)-|\Omega|^{-1/2}\right)^2+\int_0^\infty f_0''(u_k)v_k\left(\mathscr U_k-|\Omega|^{-1/2}\right)^2\,\mathrm dt\right],\label{eq:3.47}
\end{align}
and, using \eqref{eq:3.46} to evaluate the term involving $\mathscr C$,
\begin{equation}\label{eq:3.48}
\begin{aligned}
\frac{\mathscr W_k(0)}{\gamma_k}=|\Omega|^{1/2}\Bigg\{&
\mathscr C\frac{\mathscr U_k(0)}{\gamma_k}
-\Lambda_1\int_0^\infty\mathscr U_k\left(\mathscr U_k-|\Omega|^{-1/2}\right)\,\mathrm dt\\
&-\int_0^\infty\left[f_0''(u_k)w_k+f_1'(u_k)\right]\left(\mathscr U_k-|\Omega|^{-1/2}\right)^2\,\mathrm dt\\
&-\frac1{|\Omega|}\sum_{i=1}^I m_i z_i^2\mathscr N_i\int_0^\infty e^{-z_i(u_k-\phi_0^*)}\left(\mathscr U_k-|\Omega|^{-1/2}\right)\,\mathrm dt
\Bigg\}.
\end{aligned}
\end{equation}
Substituting \eqref{eq:3.47} and \eqref{eq:3.48} into \eqref{eq:3.43}, and using \eqref{eq:3.22}, \eqref{eq:3.26} and \eqref{eq:3.23}, gives
\begin{equation}\label{eq:3.49}
\begin{aligned}
\Lambda_2={}&-(d-1)\sum_{k=0}^K\mathscr H_k\left[\frac12\left(\mathscr U_k(0)-|\Omega|^{-1/2}\right)^2+\int_0^\infty f_0''(u_k)v_k\left(\mathscr U_k-|\Omega|^{-1/2}\right)^2\,\mathrm dt\right]\\
&-\sum_{k=0}^K|\partial\Omega_k|\int_0^\infty\left[f_0''(u_k)w_k+f_1'(u_k)\right]\left(\mathscr U_k-|\Omega|^{-1/2}\right)^2\,\mathrm dt+2\Lambda_1|\Omega|^{1/2}\mathscr C-\sum_{i=1}^I m_i z_i^2\mathscr N_i^2.
\end{aligned}
\end{equation}
\subsection{\texorpdfstring{The decomposition of $Q_\epsilon$ and the half-line ground-state energies}{The decomposition of Q.epsilon and the half-line ground-state energies}}\label{sec:3.4}

To prove \Cref{theorem:01}(iv), we decompose $Q_\epsilon$ into its local and nonlocal parts, control the latter on the orthogonal complement of the soft mode, and introduce the half-line ground-state energies needed for the lower and upper bounds.

Expanding the variances in \eqref{eq:3.01} and using \eqref{eq:2.01}, we obtain the decomposition
\begin{align}\label{eq:3.50}
Q_\epsilon[\psi]=\overline Q_\epsilon[\psi]-n_\epsilon[\psi]\quad\text{for}~\psi\in H^1(\Omega),
\end{align}
where
\begin{align}\label{eq:3.51}
\overline Q_\epsilon[\psi]:=\epsilon\|\nabla\psi\|_{L^2(\Omega)}^2+\sum_{k=0}^K\frac{\sqrt\epsilon}{\gamma_k}\|\psi\|_{L^2(\partial\Omega_k)}^2-\int_\Omega\!f_\epsilon'(\phi_\epsilon)\psi^2\,\mathrm dx
\quad\text{and}\quad
n_\epsilon[\psi]:=\sum_{i=1}^{I}m_iz_i^2\langle\psi\rangle_{i,\epsilon}^2\geq0.
\end{align}
Here $\overline Q_\epsilon$ is the quadratic form of the local Robin Schr\"odinger operator $-\epsilon\Delta-f_\epsilon'(\phi_\epsilon)$ on the Robin domain \eqref{eq:1.06}, and $n_\epsilon$ is a non-negative quadratic form of rank at most $I$.

By the proof of \Cref{prop:3.01}, $Q_\epsilon$ is a densely defined, non-negative and closed form with form domain $H^1(\Omega)$, whose associated self-adjoint operator is $L_\epsilon$.
The Courant--Fischer min--max principle (cf. \cite[Theorem~XIII.2]{1978reed}), together with the discreteness of the spectrum established in \Cref{prop:3.01}, shows that the eigenvalues in \eqref{eq:3.03} satisfy
\begin{align}\label{eq:3.52}
\lambda_j(\epsilon)=\min_{\substack{V\subseteq H^1(\Omega)\\ \dim V=j}}\,\max_{\psi\in V\setminus\{0\}}\frac{Q_\epsilon[\psi]}{\|\psi\|_{L^2(\Omega)}^2}\quad\text{for}~j\in\mathbb N.
\end{align}
Moreover, since $\lambda_1(\epsilon)$ is simple and its eigenspace is spanned by $\psi_{1,\epsilon}$ (cf. \Cref{prop:3.01}), the min--max principle also gives
\begin{align}\label{eq:3.53}
\lambda_2(\epsilon)=\inf\left\{Q_\epsilon[\psi]\,:\,\psi\in H^1(\Omega),~\|\psi\|_{L^2(\Omega)}=1~\text{and}~\langle\psi,\psi_{1,\epsilon}\rangle_{L^2(\Omega)}=0\right\}.
\end{align}

Orthogonality to the first eigenfunction and \eqref{eq:3.16} with $p=2$ yield the following $\mathcal O(\sqrt\epsilon)$ bound for $n_\epsilon$.

\begin{lemma}[The nonlocal form on $\{\psi_{1,\epsilon}\}^\perp$]\label{lemma:3.09}
There exists a constant $C_3>0$, depending only on $\Omega$ and the physical data, such that
\[n_\epsilon[\psi]\leq C_3\sqrt\epsilon\,\|\psi\|_{L^2(\Omega)}^2\quad\text{for}~0<\epsilon<\epsilon^*~\text{and}~\psi\in L^2(\Omega)~\text{with}~\langle\psi,\psi_{1,\epsilon}\rangle_{L^2(\Omega)}=0.\]
\end{lemma}
\begin{proof}
Let $\psi\in L^2(\Omega)$ satisfy $\langle\psi,\psi_{1,\epsilon}\rangle_{L^2(\Omega)}=0$.
For each $i=1,\dots,I$, orthogonality, the Cauchy--Schwarz inequality and the triangle inequality give
\begin{equation}\label{eq:3.54}
\begin{aligned}
A_{i,\epsilon}\left|\langle\psi\rangle_{i,\epsilon}\right|
&=\left|\int_\Omega\!\left(e^{-z_i\phi_\epsilon}-|\Omega|^{1/2}e^{-z_i\phi_0^*}\psi_{1,\epsilon}\right)\psi\,\mathrm dx\right|\\
&\leq\left[\left\|e^{-z_i\phi_\epsilon}-e^{-z_i\phi_0^*}\right\|_{L^2(\Omega)}+|\Omega|^{1/2}e^{-z_i\phi_0^*}\left\|\psi_{1,\epsilon}-|\Omega|^{-1/2}\right\|_{L^2(\Omega)}\right]\|\psi\|_{L^2(\Omega)}.
\end{aligned}
\end{equation}
The bound $\|e^{-z_i\phi_\epsilon}-e^{-z_i\phi_0^*}\|_{L^2(\Omega)}=\mathcal O(\epsilon^{1/4})$ follows from \eqref{eq:2.06}--\eqref{eq:2.07}, \Cref{lemma:A.03} and the Lipschitz continuity of $s\mapsto e^{-z_is}$ on $[\underline{\phi_{bd}},\overline{\phi_{bd}}]$, which contains the values of $\phi_\epsilon$ and $\phi_0^*$.
Also, $\|\psi_{1,\epsilon}-|\Omega|^{-1/2}\|_{L^2(\Omega)}=\mathcal O(\epsilon^{1/4})$ by \eqref{eq:3.16} with $p=2$.
By \eqref{eq:2.03}, we have $A_{i,\epsilon}\geq\beta_1|\Omega|$.
Substituting these three bounds into \eqref{eq:3.54}, we obtain
\[\left|\langle\psi\rangle_{i,\epsilon}\right|\leq\frac{M'\epsilon^{1/4}}{\beta_1|\Omega|}\|\psi\|_{L^2(\Omega)}\quad\text{for }i=1,\dots,I\text{ and }0<\epsilon<\epsilon^*,\]
where $M'>0$ is independent of $\epsilon$ and $\psi$.
Squaring and summing with weights $m_iz_i^2$ gives the desired bound with $C_3:=(M')^2(\beta_1|\Omega|)^{-2}\sum_{i=1}^Im_iz_i^2$.
This completes the proof of \Cref{lemma:3.09}.
\end{proof}

To identify the limit in \Cref{theorem:01}(iv), we introduce the half-line Robin Schr\"odinger form that describes the leading normal energy of $\overline Q_\epsilon$ near $\partial\Omega_k$ at the scale $\sqrt\epsilon$:
\begin{align}\label{eq:3.55}
q_k[\eta]:=\int_0^\infty\!\left(|\eta'(t)|^2-f_0'(u_k(t))\eta^2(t)\right)\,\mathrm dt+\frac1{\gamma_k}\eta(0)^2\quad\text{for}~\eta\in H^1(0,\infty).
\end{align}
Its ground-state energy is defined by
\begin{align}\label{eq:3.56}
E_k:=\inf\left\{q_k[\eta]\,:\,\eta\in H^1(0,\infty)~\text{and}~\|\eta\|_{L^2(0,\infty)}=1\right\}\quad\text{and}\quad\underline E:=\min_{0\leq k\leq K}E_k.
\end{align}
Here $\eta(0)$ denotes the value at $0$ of the continuous representative of $\eta$, which exists because $H^1(0,\infty)$ is continuously embedded in $\mathcal C([0,\infty))\cap L^\infty(0,\infty)$ (cf. \cite[Theorems~8.2 and~8.8]{2011brezis}).
The self-adjoint operator in $L^2(0,\infty)$ associated with $q_k$ is the Robin realization of $-\partial_t^2-f_0'(u_k)$ with the boundary condition $\eta(0)-\gamma_k\eta'(0)=0$ (cf. \cite[Theorem~VI.2.1]{1995kato}).
The same differential expression and Robin condition occur in the inhomogeneous profile problem \eqref{eq:3.19} for $\mathscr U_k$.
By the Rayleigh--Ritz characterization (cf. \cite[Theorem~XIII.2]{1978reed}), $E_k$ is the bottom of the spectrum of this operator.
Here ``ground-state energy'' denotes this infimum whether or not it is attained (cf. \cite[Section~11.2]{2001lieb}).
\Cref{remark:02} characterizes its attainment.

\begin{lemma}[Properties of $E_k$]\label{lemma:3.10}
For each $k\in\{0,1,\dots,K\}$,
\begin{align}\label{eq:3.57}
0<\underline{\omega}^2\leq E_k\leq\omega_0^2=-f_0'(\phi_0^*).
\end{align}
Moreover, $E_k=\inf\left\{q_k[\eta]\,:\,\eta\in\mathcal C^\infty([0,\infty))~\text{with compact support and}~\|\eta\|_{L^2(0,\infty)}=1\right\}$.
\end{lemma}
\begin{proof}
By \eqref{eq:1.08} and \eqref{eq:2.14}, we have $-f_0'(u_k(t))\geq \underline{\omega}^2$ for $t\geq0$.
Since $\gamma_k>0$, \eqref{eq:3.55} gives
\[q_k[\eta]\geq\|\eta'\|_{L^2(0,\infty)}^2+\underline{\omega}^2\|\eta\|_{L^2(0,\infty)}^2\quad\text{for }\eta\in H^1(0,\infty).\]
Taking the infimum over functions with unit $L^2$-norm gives $E_k\geq \underline{\omega}^2$.
To show $E_k\leq\omega_0^2$, fix $\chi\in\mathcal C_c^\infty(0,1)$ with $\|\chi\|_{L^2(0,1)}=1$ and set $\eta_n(t):=n^{-1/2}\chi\left((t-n^2)/n\right)$ for $n\in\mathbb N$, so that $\|\eta_n\|_{L^2(0,\infty)}=1$, $\eta_n(0)=0$ and $\operatorname{supp}\eta_n\subseteq[n^2,n^2+n]$.
Since $u_k(t)\to\phi_0^*$ by \eqref{eq:1.09} and $f_0'(\phi_0^*)=-\omega_0^2$, the continuity of $f_0'$ and the support of $\eta_n$ give
\[q_k[\eta_n]=n^{-2}\|\chi'\|_{L^2(0,1)}^2-\int_0^\infty\!f_0'(u_k)\eta_n^2\,\mathrm dt\longrightarrow\omega_0^2\quad\text{as }n\to\infty,\]
which implies $E_k\leq\omega_0^2$.

Finally, functions in $\mathcal C^\infty([0,\infty))$ with compact support are dense in $H^1(0,\infty)$ by truncation and mollification.
Since $f_0'(u_k)$ is bounded and the trace map $\eta\mapsto\eta(0)$ is continuous on $H^1(0,\infty)$, both $q_k$ and the $L^2$-norm are continuous there, so normalizing the approximating functions gives the stated characterization of $E_k$.
This completes the proof of \Cref{lemma:3.10}.
\end{proof}
Taking the minimum over $k$ in \eqref{eq:3.57} gives the bounds on $\underline E$ stated in \Cref{theorem:01}(iv).

\subsection{Lower bound via IMS localization}\label{sec:3.5}

Although the IMS localization method is classical in the spectral analysis of Schr\"odinger operators (cf. \cite{1987cycon,1983simon}), its direct application to the CCPB quadratic form is obstructed by the nonlocal structure of the linearization.
More precisely, the nonlocal form $n_\epsilon$ (defined in \eqref{eq:3.51}) does not split into a sum of localized contributions under a partition of unity and is not uniformly small on the whole form domain.
However, \Cref{lemma:3.09} shows that $n_\epsilon[\psi]\leq C_3\sqrt\epsilon\|\psi\|_{L^2(\Omega)}^2$ for $\psi\in\{\psi_{1,\epsilon}\}^\perp$.
This allows us to apply IMS localization to the local Robin Schr\"odinger form $\overline Q_\epsilon$ and then obtain a lower bound for $Q_\epsilon$ on the orthogonal complement of the soft mode.

The localization argument proceeds as follows.
We first construct a quadratic partition of unity separating the bulk from disjoint collars around the $K+1$ boundary components.
The bulk contribution is controlled by the limiting potential $\omega_0^2$, while normal rescaling allows us to compare each collar contribution with the corresponding half-line quadratic form $q_k$ and its ground-state energy $E_k$.
After controlling the localization and geometric errors, we combine these estimates to obtain the lower bound governed by $\displaystyle\underline E=\min_{0\leq k\leq K}E_k$, first letting $\epsilon\to0^+$ for fixed collar width $\delta>0$ and then letting $\delta\to0^+$.

We use the constant $\delta_\Omega$ of \Cref{sec:2.1}, for which the collars $\mathcal T_0(3\delta_\Omega),\dots,\mathcal T_K(3\delta_\Omega)$ are pairwise disjoint and, on each $\mathcal T_k(3\delta_\Omega)$, $\delta_k$ is smooth with $|\nabla\delta_k|=1$ and equals the distance to $\partial\Omega$.
Let $\delta\in(0,\delta_\Omega]$.
Choose $h_1,h_2\in\mathcal C^\infty([0,\infty);[0,1])$ such that $h_1^2+h_2^2\equiv1$ on $[0,\infty)$, $h_1=1$ on $[0,1]$, $h_1=0$ on $[2,\infty)$ and $|h_1'|+|h_2'|\leq C_h$ for a constant $C_h>0$ (for instance, $h_1(s)=\cos(h(s))$ and $h_2(s)=\sin(h(s))$ for a suitable nondecreasing $h\in\mathcal C^\infty([0,\infty);[0,\pi/2])$), and set
\begin{align}\label{eq:3.58}
\chi_k:=h_1(\delta_k/\delta)\quad\text{for}~k=0,1,\dots,K\quad\text{and}\quad\chi_{K+1}:=\prod_{k=0}^Kh_2(\delta_k/\delta).
\end{align}
Since the collars $\mathcal T_0(2\delta),\dots,\mathcal T_K(2\delta)$ are pairwise disjoint, near every $x\in\overline\Omega$ at most one factor $h_2(\delta_k/\delta)$ of $\chi_{K+1}$ takes values strictly between $0$ and $1$.
Each factor $h_1(\delta_k/\delta)$ and $h_2(\delta_k/\delta)$ is smooth on $\{\delta_k<3\delta_\Omega\}$ and locally constant on $\{\delta_k>2\delta\}$.
Since $2\delta<3\delta_\Omega$, these sets cover $\overline\Omega$.
Together with the disjointness of the collars, these properties give
\begin{align}\label{eq:3.59}
\chi_j\in\mathcal C^\infty(\overline\Omega),\qquad\sum_{j=0}^{K+1}\chi_j^2\equiv1~\text{in}~\overline\Omega,\qquad\sum_{j=0}^{K+1}|\nabla\chi_j|^2\leq\frac{2C_h^2}{\delta^2}~\text{in}~\overline\Omega.
\end{align}
We also have $\operatorname{supp}\chi_k\subseteq\mathcal T_k(2\delta)$ for $k=0,1,\dots,K$ and $\chi_{K+1}=0$ on $\bigcup_{k=0}^K\mathcal T_k(\delta)$.

Using \eqref{eq:3.58}, \eqref{eq:3.59} and \eqref{eq:2.13}, we now bound $\overline Q_\epsilon$ from below.
\begin{lemma}[Local-form lower bound]\label{lemma:3.11}
Set $\delta_*:=\min\{\delta_\Omega,(4C_J)^{-1}\}$, which is independent of $\epsilon$.
For every $\delta\in(0,\delta_*]$, there exists a function $\varrho(\cdot\,;\delta):(0,\epsilon^*)\to[0,\infty)$ with $\displaystyle\lim_{\epsilon\to0^+}\varrho(\epsilon;\delta)=0$ such that
\begin{align}\label{eq:3.60}
\overline Q_\epsilon[\psi]\geq\left(\underline E-4C_J\omega_0^2\delta-\varrho(\epsilon;\delta)\right)\|\psi\|_{L^2(\Omega)}^2\quad\text{for}~\psi\in H^1(\Omega)~\text{and}~0<\epsilon<\epsilon^*.
\end{align}
\end{lemma}
\begin{proof}
Since $\mathcal C^1(\overline\Omega)$ is dense in $H^1(\Omega)$ (cf. \cite[Corollary~9.8]{2011brezis}) and $\overline Q_\epsilon$ is continuous on $H^1(\Omega)$ for each fixed $\epsilon>0$, it suffices to prove \eqref{eq:3.60} for $\psi\in\mathcal C^1(\overline\Omega)$, so that the normal slices $\eta_p$ used below are defined pointwise for every $p\in\partial\Omega_k$.
The potential and Robin boundary terms split exactly under the quadratic partition \eqref{eq:3.59}.
Applying the IMS localization formula to the gradient term (cf. \cite[(4.1)]{2016kachmar}), we obtain
\begin{align}\label{eq:3.61}
\overline Q_\epsilon[\psi]=\sum_{j=0}^{K+1}\overline Q_\epsilon[\chi_j\psi]-\epsilon\int_\Omega\!\left(\sum_{j=0}^{K+1}|\nabla\chi_j|^2\right)\psi^2\,\mathrm dx.
\end{align}
Substituting the gradient bound \eqref{eq:3.59} into \eqref{eq:3.61} gives
\begin{align}\label{eq:3.62}
\overline Q_\epsilon[\psi]\geq\sum_{j=0}^{K+1}\overline Q_\epsilon[\chi_j\psi]-\frac{2C_h^2\epsilon}{\delta^2}\|\psi\|_{L^2(\Omega)}^2.
\end{align}
It remains to estimate $\overline Q_\epsilon[\chi_j\psi]$ for $j=0,1,\dots,K+1$.
On $\operatorname{supp}\chi_{K+1}$, we have $\delta(x)\geq\delta$.
By \eqref{eq:2.02}, the values of $\phi_\epsilon$ lie in $[\underline{\phi_{bd}},\overline{\phi_{bd}}]$, where $f_0'$ is Lipschitz continuous.
Using \eqref{eq:2.06}--\eqref{eq:2.07} and \eqref{eq:2.18} with $r=1$, we obtain
\begin{align}\label{eq:3.63}
f_\epsilon'(\phi_\epsilon(x))\leq-\omega_0^2+\varrho_1(\epsilon;\delta)\quad\text{for }x\in\operatorname{supp}\chi_{K+1},
\end{align}
where $\varrho_1(\epsilon;\delta):=C\left(e^{-\mathscr B_\phi\delta/\sqrt\epsilon}+\sqrt\epsilon\right)$ and $C>0$ is independent of $\epsilon$ and $\delta$.
For each fixed $\delta>0$, we have $\varrho_1(\epsilon;\delta)\to0$ as $\epsilon\to0^+$.
Since $\chi_{K+1}=0$ on $\partial\Omega$, the Robin boundary term in $\overline Q_\epsilon[\chi_{K+1}\psi]$ vanishes.
Discarding the non-negative gradient term and using \eqref{eq:3.57} and \eqref{eq:3.63}, we obtain
\begin{align}\label{eq:3.64}
\overline Q_\epsilon[\chi_{K+1}\psi]\geq\left(\omega_0^2-\varrho_1(\epsilon;\delta)\right)\|\chi_{K+1}\psi\|_{L^2(\Omega)}^2\geq\left(\underline E-\varrho_1(\epsilon;\delta)\right)\|\chi_{K+1}\psi\|_{L^2(\Omega)}^2.
\end{align}

For $\overline Q_\epsilon[\chi_k\psi]$, we fix $k\in\{0,1,\dots,K\}$ and set $w:=\chi_k\psi\in\mathcal C^1(\overline\Omega)$, which is supported in $\mathcal T_k(2\delta)$ and vanishes on $\partial\Omega_l$ for $l\neq k$.
Using \eqref{eq:2.13} and $|\nabla w|\geq|\partial_s(w\circ X_k)|$ to discard the tangential part of the gradient, we obtain
\begin{align}\label{eq:3.65}
\overline Q_\epsilon[w]\geq\int_{\partial\Omega_k}\!\int_0^{2\delta}\left(\epsilon|\partial_s(w\circ X_k)|^2-f_\epsilon'(\phi_\epsilon)(w\circ X_k)^2\right)J_{k,p}(s)\,\mathrm ds\,\mathrm dS_p+\frac{\sqrt\epsilon}{\gamma_k}\int_{\partial\Omega_k}\!w^2\,\mathrm dS_x.
\end{align}
To estimate \eqref{eq:3.65}, we use the following claim.
\begin{claim}\label{claim:02}
For $p\in\partial\Omega_k$ and $0\leq s\leq2\delta$, we have
\begin{align}\label{eq:3.66}
\begin{aligned}
&\epsilon|\partial_s(w\circ X_k)|^2J_{k,p}\geq(1-2C_J\delta)\epsilon|\partial_s(w\circ X_k)|^2,\\
&f_\epsilon'\left(\phi_\epsilon(X_k(p,s))\right)J_{k,p}\leq(1-2C_J\delta)f_0'\left(u_k(s/\sqrt\epsilon)\right)+r_{k,\epsilon}(\delta)J_{k,p}.
\end{aligned}
\end{align}
\end{claim}
\begin{proof}[Proof of \Cref{claim:02}]
By \eqref{eq:2.13} and $\delta\leq\delta_*$, we have $1/2\leq1-2C_J\delta\leq J_{k,p}\leq1+2C_J\delta$, which proves the first inequality.
The second follows from the definition of $r_{k,\epsilon}(\delta)$ in \Cref{lemma:2.02}, the inequality $f_0'(u_k)<0$ and the lower bound $J_{k,p}\geq1-2C_J\delta$.
This proves \Cref{claim:02}.
\end{proof}
For $p\in\partial\Omega_k$, define $\eta_p(t):=w(X_k(p,\sqrt\epsilon t))$ for $0\leq t\leq2\delta/\sqrt\epsilon$ and $\eta_p(t):=0$ for $t>2\delta/\sqrt\epsilon$.
Since $w(X_k(p,2\delta))=0$, this zero extension belongs to $H^1(0,\infty)$ and satisfies $\eta_p(0)=w(p)$.
For $0<t<2\delta/\sqrt\epsilon$, we have $\eta_p'(t)=\sqrt\epsilon\,\partial_s(w\circ X_k)(p,\sqrt\epsilon t)$.
By \eqref{eq:2.13},
\begin{align}\label{eq:3.67}
\|w\|_{L^2(\Omega)}^2\leq(1+2C_J\delta)\sqrt\epsilon\int_{\partial\Omega_k}\!\|\eta_p\|_{L^2(0,\infty)}^2\,\mathrm dS_p.
\end{align}
We apply \eqref{eq:3.66} in \eqref{eq:3.65} and substitute $s=\sqrt\epsilon t$.
The Robin term is bounded below by $\frac{(1-2C_J\delta)\sqrt\epsilon}{\gamma_k}\int_{\partial\Omega_k}\eta_p(0)^2\,\mathrm dS_p$.
Using \eqref{eq:3.55}, we obtain
\begin{align*}
\overline Q_\epsilon[w]+r_{k,\epsilon}(\delta)\|w\|_{L^2(\Omega)}^2
&\geq(1-2C_J\delta)\sqrt\epsilon\int_{\partial\Omega_k}\!q_k[\eta_p]\,\mathrm dS_p\\
&\geq(1-2C_J\delta)E_k\sqrt\epsilon\int_{\partial\Omega_k}\!\|\eta_p\|_{L^2(0,\infty)}^2\,\mathrm dS_p\\
&\geq\frac{1-2C_J\delta}{1+2C_J\delta}E_k\|w\|_{L^2(\Omega)}^2.
\end{align*}
Here the coefficient error integrates to $r_{k,\epsilon}(\delta)\|w\|_{L^2(\Omega)}^2$ by \eqref{eq:2.13}.
The second inequality follows from \eqref{eq:3.56} and homogeneity.
The last inequality uses \eqref{eq:3.67} and $(1-2C_J\delta)E_k>0$.
Since $0<\underline E\leq E_k\leq\omega_0^2$ by \eqref{eq:3.57}, we have
\[\frac{1-2C_J\delta}{1+2C_J\delta}E_k=E_k-\frac{4C_J\delta}{1+2C_J\delta}E_k\geq\underline E-4C_J\omega_0^2\delta.\]
Consequently,
\begin{align}\label{eq:3.68}
\overline Q_\epsilon[\chi_k\psi]\geq\left(\underline E-4C_J\omega_0^2\delta-r_{k,\epsilon}(\delta)\right)\|\chi_k\psi\|_{L^2(\Omega)}^2.
\end{align}
Finally, we set
\[\varrho(\epsilon;\delta):=\varrho_1(\epsilon;\delta)+\max_{0\leq k\leq K}r_{k,\epsilon}(\delta)+\frac{2C_h^2\epsilon}{\delta^2}.\]
For each fixed $\delta\in(0,\delta_*]$, we have $\varrho(\epsilon;\delta)\to0$ as $\epsilon\to0^+$, since $\varrho_1(\epsilon;\delta)\to0$ and $r_{k,\epsilon}(\delta)\to0$ for each $k$ by \Cref{lemma:2.02}, and $\epsilon/\delta^2\to0$.
By \eqref{eq:3.64} and \eqref{eq:3.68}, each localized form satisfies
\[\overline Q_\epsilon[\chi_j\psi]\geq\left(\underline E-4C_J\omega_0^2\delta-\varrho_1(\epsilon;\delta)-\max_{0\leq k\leq K}r_{k,\epsilon}(\delta)\right)\|\chi_j\psi\|_{L^2(\Omega)}^2.\]
Summing over $j$ and using \eqref{eq:3.59} and \eqref{eq:3.62}, we obtain \eqref{eq:3.60}, which completes the proof of \Cref{lemma:3.11}.
\end{proof}

\begin{proposition}[Spectral lower bound]\label{prop:3.12}
$\displaystyle\liminf_{\epsilon\to0^+}\lambda_2(\epsilon)\geq\underline E$.
\end{proposition}
\begin{proof}
Let $\delta\in(0,\delta_*]$ be arbitrary.
For $\psi\in H^1(\Omega)$ with $\|\psi\|_{L^2(\Omega)}=1$ and $\langle\psi,\psi_{1,\epsilon}\rangle_{L^2(\Omega)}=0$, by \eqref{eq:3.50}, \Cref{lemma:3.09} and \Cref{lemma:3.11}, we obtain
\[Q_\epsilon[\psi]=\overline Q_\epsilon[\psi]-n_\epsilon[\psi]\geq\underline E-4C_J\omega_0^2\delta-\varrho(\epsilon;\delta)-C_3\sqrt\epsilon\quad\text{for}~0<\epsilon<\epsilon^*.\]
Taking the infimum over such $\psi$ and using \eqref{eq:3.53}, we obtain $\lambda_2(\epsilon)\geq\underline E-4C_J\omega_0^2\delta-\varrho(\epsilon;\delta)-C_3\sqrt\epsilon$ for $0<\epsilon<\epsilon^*$, which implies $\displaystyle\liminf_{\epsilon\to0^+}\lambda_2(\epsilon)\geq\underline E-4C_J\omega_0^2\delta$.
Letting $\delta\to0^+$ gives $\displaystyle\liminf_{\epsilon\to0^+}\lambda_2(\epsilon)\geq\underline E$.
This completes the proof of \Cref{prop:3.12}.
\end{proof}

\subsection{Eigenvalue upper bound and interior eigenfunction estimate}\label{sec:3.6}

We use variational quasi-modes in the form domain $H^1(\Omega)$ (cf. \cite[Remark~6.3(b)]{2006helffer} and \cite[Section~2.5]{2015pankrashkin}) to construct a trial space for the min--max principle \eqref{eq:3.52}.
For each fixed $j\in\mathbb N$ and $\sigma>0$, we seek a $j$-dimensional space on which the Rayleigh quotient is uniformly bounded above by $\underline E+\sigma+o(1)$ as $\epsilon\to0^+$.
Since $Q_\epsilon\leq\overline Q_\epsilon$ by \eqref{eq:3.50}--\eqref{eq:3.51}, it suffices to estimate the local form on this space.

Choose a boundary component $k^*$ with $E_{k^*}=\underline E$.
By \Cref{lemma:3.10}, we choose a normalized smooth normal profile with compact support and energy at most $\underline E+\sigma$, whether or not the infimum is attained.
After the normal rescaling $s=\sqrt\epsilon t$, we multiply this profile by $j$ smooth tangential factors with pairwise disjoint supports.
Compact support allows the resulting collar functions to be extended smoothly by zero for sufficiently small $\epsilon$.

Disjointness eliminates cross terms in both the local form and the squared $L^2$-norm.
For fixed tangential factors, their gradient contribution to the Rayleigh quotient is $\mathcal O(\epsilon)$, so any fixed number of trial directions share the same limiting normal energy.

\begin{proposition}[Quasi-mode upper bound]\label{prop:3.13}
For every fixed $j\in\mathbb N$, $\displaystyle\limsup_{\epsilon\to0^+}\lambda_j(\epsilon)\leq\underline E$.
\end{proposition}
\begin{proof}
Let $\sigma>0$, and choose $k^*\in\{0,1,\dots,K\}$ such that $E_{k^*}=\underline E$.
By \Cref{lemma:3.10}, there exist $R>0$ and $\eta\in\mathcal C^\infty([0,\infty))$ with $\operatorname{supp}\eta\subseteq[0,R]$ such that $\|\eta\|_{L^2(0,\infty)}=1$ and $q_{k^*}[\eta]\leq E_{k^*}+\sigma=\underline E+\sigma$.
Next, choose functions $g_1,\dots,g_j\in\mathcal C^\infty(\partial\Omega_{k^*})$ with pairwise disjoint supports such that $\|g_l\|_{L^2(\partial\Omega_{k^*})}=1$ for $l=1,\dots,j$, so that $g_lg_m\equiv0$ on $\partial\Omega_{k^*}$ for $l\neq m$.
Such functions exist because $\partial\Omega_{k^*}$ is a smooth compact manifold of dimension $d-1\geq1$, which contains $j$ pairwise disjoint geodesic balls, and we take $g_l$ to be a normalized smooth bump supported in the $l$th of them.
For $0<\epsilon<\min\{\epsilon^*,(\delta_\Omega/R)^2,(C_JR)^{-2}\}$, we define the quasi-modes
\[w_l:=\eta(\delta_{k^*}/\sqrt\epsilon)\,(g_l\circ\pi_{k^*})~\text{in}~\mathcal T_{k^*}(2\delta_\Omega)\quad\text{and}\quad w_l:=0~\text{in}~\overline\Omega\setminus\mathcal T_{k^*}(2\delta_\Omega)\]
for $l=1,\dots,j$, where $\pi_{k^*}$ is the nearest-point projection onto $\partial\Omega_{k^*}$ (cf. \Cref{sec:2.1}).
Here $\operatorname{supp}w_l\subseteq\mathcal T_{k^*}(R\sqrt\epsilon)$ because $\operatorname{supp}\eta\subseteq[0,R]$.
Since $w_l$ is smooth on the open collar $\{\delta_{k^*}<2\delta_\Omega\}$, vanishes identically on the open set $\{\delta_{k^*}>R\sqrt\epsilon\}$, and these two sets cover $\overline\Omega$ by $R\sqrt\epsilon<\delta_\Omega$, we have $w_l\in\mathcal C^\infty(\overline\Omega)\subseteq H^1(\Omega)$.
Moreover, $w_lw_m\equiv0$ in $\overline\Omega$ and $\nabla w_l\cdot\nabla w_m\equiv0$ in $\Omega$ for $l\neq m$ because $\operatorname{supp}g_l\cap\operatorname{supp}g_m=\emptyset$.
By \eqref{eq:2.13} with the substitution $s=\sqrt\epsilon t$, together with $\|\eta\|_{L^2(0,\infty)}=\|g_l\|_{L^2(\partial\Omega_{k^*})}=1$ and $|J_{k^*,p}(\sqrt\epsilon t)-1|\leq C_JR\sqrt\epsilon$ for $0\leq t\leq R$, we obtain
\begin{align}\label{eq:3.69}
\sqrt\epsilon\left(1-C_JR\sqrt\epsilon\right)\leq\|w_l\|_{L^2(\Omega)}^2\leq\sqrt\epsilon\left(1+C_JR\sqrt\epsilon\right)\quad\text{for }l=1,\dots,j.
\end{align}
In particular, for $\epsilon$ sufficiently small, the functions $w_1,\dots,w_j$ are nonzero and pairwise orthogonal in $L^2(\Omega)$, and hence $V_j:=\operatorname{span}\{w_l\}_{l=1}^j\subseteq H^1(\Omega)$ satisfies $\dim V_j=j$.

Now we estimate the local form $\overline Q_\epsilon[w_l]$.
Since $g_l\circ\pi_{k^*}$ is constant along each normal segment $s\mapsto X_{k^*}(p,s)$ and $\nabla\delta_{k^*}(X_{k^*}(p,s))=-\nu_p$, we have $\nabla\delta_{k^*}\cdot\nabla(g_l\circ\pi_{k^*})=0$ in $\mathcal T_{k^*}(2\delta_\Omega)$, which gives
\begin{align}\label{eq:3.70}
|\nabla w_l|^2=\frac1\epsilon\,\eta'(\delta_{k^*}/\sqrt\epsilon)^2(g_l\circ\pi_{k^*})^2+\eta(\delta_{k^*}/\sqrt\epsilon)^2|\nabla(g_l\circ\pi_{k^*})|^2\quad\text{in}~\mathcal T_{k^*}(2\delta_\Omega).
\end{align}
Here $\nabla g_l$ denotes the tangential gradient on $\partial\Omega_{k^*}$.
Since the differential of $\pi_{k^*}$ is bounded on $\mathcal T_{k^*}(2\delta_\Omega)$, we have $|\nabla(g_l\circ\pi_{k^*})|\leq M_\pi|(\nabla g_l)\circ\pi_{k^*}|$ there, where $M_\pi>0$ depends only on $\Omega$.
Moreover, $J_{k^*\!,p}\leq2$ on $\operatorname{supp}w_l$ by \eqref{eq:2.13}.
Using \eqref{eq:2.13}, \eqref{eq:3.70} and the substitution $s=\sqrt\epsilon t$, we obtain
\begin{align}\label{eq:3.71}
\epsilon\int_\Omega\!|\nabla w_l|^2\,\mathrm dx\leq\sqrt\epsilon\left(\|\eta'\|_{L^2(0,\infty)}^2+M\sqrt\epsilon\right)+2M_\pi^2\epsilon\sqrt\epsilon\,\|\nabla g_l\|_{L^2(\partial\Omega_{k^*})}^2\leq\sqrt\epsilon\left(\|\eta'\|_{L^2(0,\infty)}^2+M'\sqrt\epsilon\right),
\end{align}
where $M>0$ depends only on $\Omega$, $R$ and $\eta$.
The constant $M'>0$ may also depend on $g_1,\dots,g_j$.
Both constants are independent of $\epsilon$.
For the potential term, \eqref{eq:2.01}--\eqref{eq:2.03} give a bound on $|f_\epsilon'(\phi_\epsilon)|$ independent of $\epsilon$.
Using \Cref{lemma:2.02}, \eqref{eq:2.13} and the substitution $s=\sqrt\epsilon t$, we obtain
\begin{align}\label{eq:3.72}
\int_\Omega\!f_\epsilon'(\phi_\epsilon)w_l^2\,\mathrm dx\geq\sqrt\epsilon\left(\int_0^\infty\!f_0'(u_{k^*}(t))\eta(t)^2\,\mathrm dt-r_{k^*\!,\epsilon}(\delta_\Omega)-M\sqrt\epsilon\right).
\end{align}
Here $M>0$ depends only on $R$, $\Omega$ and the physical data.
For the boundary term, $w_l=\eta(0)g_l$ on $\partial\Omega_{k^*}$ and $w_l=0$ on $\partial\Omega_k$ for $k\neq k^*$, so
\begin{align}\label{eq:3.73}
\sum_{k=0}^K\frac{\sqrt\epsilon}{\gamma_k}\int_{\partial\Omega_k}\!w_l^2\,\mathrm dS_x=\frac{\sqrt\epsilon}{\gamma_{k^*}}\,\eta(0)^2.
\end{align}
By \eqref{eq:3.55} with $k=k^*$ and \eqref{eq:3.71}--\eqref{eq:3.73}, we obtain
\begin{align}\label{eq:3.74}
\overline Q_\epsilon[w_l]\leq\sqrt\epsilon\left(q_{k^*}[\eta]+r_{k^*\!,\epsilon}(\delta_\Omega)+M''\sqrt\epsilon\right)\quad\text{for}~l=1,\dots,j.
\end{align}
Here $M''>0$ is independent of $\epsilon$ and $l$, but may depend on $\Omega$, the physical data, $R$, $\eta$ and $g_1,\dots,g_j$.

We now estimate the Rayleigh quotient on $V_j$.
For nonzero $\psi\in V_j$, we write $\displaystyle\psi=\sum_{l=1}^jc_lw_l$ with $c=(c_1,\dots,c_j)\in\R^j\setminus\{0\}$.
Since $w_lw_m\equiv0$ in $\overline\Omega$ and $\nabla w_l\cdot\nabla w_m\equiv0$ in $\Omega$ for $l\neq m$, all cross terms in the three integrals defining $\overline Q_\epsilon$ vanish, so the local form diagonalizes on $V_j$.
Hence \eqref{eq:3.69} and \eqref{eq:3.74} give
\begin{align*}
&\overline Q_\epsilon[\psi]=\sum_{l=1}^jc_l^2\overline Q_\epsilon[w_l]\leq\sqrt\epsilon\left(q_{k^*}[\eta]+r_{k^*\!,\epsilon}(\delta_\Omega)+M''\sqrt\epsilon\right)\|c\|_{\ell^2}^2,\\
&\|\psi\|_{L^2(\Omega)}^2=\sum_{l=1}^jc_l^2\|w_l\|_{L^2(\Omega)}^2\geq\sqrt\epsilon\left(1-C_JR\sqrt\epsilon\right)\|c\|_{\ell^2}^2.
\end{align*}
Dividing these two bounds and using \eqref{eq:3.50}--\eqref{eq:3.51}, we obtain
\[\frac{Q_\epsilon[\psi]}{\|\psi\|_{L^2(\Omega)}^2}\leq\frac{\overline Q_\epsilon[\psi]}{\|\psi\|_{L^2(\Omega)}^2}\leq\frac{q_{k^*}[\eta]+r_{k^*\!,\epsilon}(\delta_\Omega)+M''\sqrt\epsilon}{1-C_JR\sqrt\epsilon}\quad\text{for}~\psi\in V_j\setminus\{0\}.\]
Applying \eqref{eq:3.52} to $V_j$ and letting $\epsilon\to0^+$, we obtain
\[\limsup_{\epsilon\to0^+}\lambda_j(\epsilon)\leq q_{k^*}[\eta]\leq\underline E+\sigma.\]
Since $\sigma>0$ is arbitrary, the desired upper bound follows.
This completes the proof of \Cref{prop:3.13}.
\end{proof}

\begin{proof}[Proof of \Cref{theorem:01}(iv) and~(v)]
For fixed $j\geq2$, by the ordering \eqref{eq:3.03} and \Cref{prop:3.12,prop:3.13}, we have
\[\underline E\leq\liminf_{\epsilon\to0^+}\lambda_2(\epsilon)\leq\liminf_{\epsilon\to0^+}\lambda_j(\epsilon)\leq\limsup_{\epsilon\to0^+}\lambda_j(\epsilon)\leq\underline E,\]
which gives \eqref{eq:1.15}.
Together with the bounds on $\underline E$ from \Cref{lemma:3.10}, this proves part~(iv).

For part~(v), assume $\underline E<\omega_0^2$ and fix an open set $\Omega'\subset\subset\Omega$.
Choose $\chi\in\mathcal C_c^\infty(\Omega)$ with $0\leq\chi\leq1$ and $\chi=1$ on $\Omega'$.
By \eqref{eq:2.06}--\eqref{eq:2.07} and \eqref{eq:2.18} with $r=1$, $-f_\epsilon'(\phi_\epsilon)\to\omega_0^2$ uniformly on $\operatorname{supp}\chi$.
Since $\lambda_j(\epsilon)\to\underline E$ by \eqref{eq:1.15}, the difference $-f_\epsilon'(\phi_\epsilon)-\lambda_j(\epsilon)$ converges uniformly there to $\omega_0^2-\underline E>0$.
Write $u=\psi_{j,\epsilon}$.
Since $\lambda_j(\epsilon)>\lambda_1(\epsilon)$, we have $u\perp\psi_{1,\epsilon}$, so \Cref{lemma:3.09} and \eqref{eq:3.51} give $m_i z_i^2|\langle u\rangle_{i,\epsilon}|^2\leq C_3\sqrt\epsilon$.
The weight bounds \eqref{eq:3.02} and the Cauchy--Schwarz inequality give $|\langle\chi^2u\rangle_{i,\epsilon}|\leq(\beta/|\Omega|)^{1/2}\|\chi u\|_{L^2(\Omega)}$.
For all sufficiently small $\epsilon$, testing the eigenvalue equation with $\chi^2u$ and discarding $\epsilon\|\nabla(\chi u)\|_{L^2(\Omega)}^2$ gives
\begin{align*}
\frac{\omega_0^2-\underline E}{2}\|\chi u\|_{L^2(\Omega)}^2
&\leq \epsilon\int_\Omega |\nabla\chi|^2|u|^2\,\mathrm dx
+\sum_{i=1}^I m_i z_i^2|\langle u\rangle_{i,\epsilon}|\,|\langle\chi^2u\rangle_{i,\epsilon}|\\
&\leq \epsilon\|\nabla\chi\|_{L^\infty(\Omega)}^2+C\epsilon^{1/4}\|\chi u\|_{L^2(\Omega)},
\end{align*}
where $C$ is independent of $\epsilon$ and $u$.
Young's inequality gives $\|u\|_{L^2(\Omega')}^2\leq\|\chi u\|_{L^2(\Omega)}^2\leq C_{\Omega'}\sqrt\epsilon$, as claimed.
\end{proof}

\subsection{Proof of \texorpdfstring{\Cref{corollary:01}}{Corollary 1} and further spectral properties}\label{sec:3.7}

\Cref{corollary:01} follows from the spectral expansion and the eigenvalue estimates in \Cref{theorem:01}.
\begin{proof}[Proof of \Cref{corollary:01}]
Expansion in the orthonormal eigenbasis introduced after \Cref{prop:3.01} shows that $L_\epsilon^{-1}$ has operator norm $\lambda_1(\epsilon)^{-1}$ on $L^2(\Omega)$.
By the same expansion, the subspace $\{\psi_{1,\epsilon}\}^\perp$ is invariant under both $L_\epsilon$ and $L_\epsilon^{-1}$.
The inverse of the restriction of $L_\epsilon$ to this subspace has norm $\lambda_2(\epsilon)^{-1}$.
The bounds on $\lambda_1(\epsilon)$ in part~(a) follow from \eqref{eq:1.10}.
Since $\underline E>0$ by \eqref{eq:3.57}, the limit \eqref{eq:1.15} with $j=2$ gives $\lambda_2(\epsilon)\geq\underline E/2$ for sufficiently small $\epsilon>0$.
After shrinking $\epsilon^*$ if necessary, this proves parts~(a) and~(b).

For part~(c), the identity $\psi_\rho=L_\epsilon^{-1}\rho_{\mathrm f}$ and part~(a) give
\[\|\psi_\rho\|_{L^2(\Omega)}\leq\left\|L_\epsilon^{-1}\right\|_{L^2(\Omega)\to L^2(\Omega)}\|\rho_{\mathrm f}\|_{L^2(\Omega)}\leq\frac{2}{\Lambda_1\sqrt\epsilon}\|\rho_{\mathrm f}\|_{L^2(\Omega)}.\]
If $\langle\rho_{\mathrm f},\psi_{1,\epsilon}\rangle_{L^2(\Omega)}=0$, then $\psi_\rho\in\{\psi_{1,\epsilon}\}^\perp$ by invariance under $L_\epsilon^{-1}$.
The restricted resolvent bound in part~(b) therefore gives the second estimate in part~(c).
This completes the proof of \Cref{corollary:01}.
\end{proof}

The following remark gives a count of the eigenvalues near $\underline E$ and a lower bound for the higher eigenvalues.
\begin{remark}\label{remark:01}
\begin{enumerate}[label=\normalfont(\alph*)]
\item There exists a constant $c_{\mathrm{cl}}>0$, independent of $\epsilon$, such that for every $\sigma\in(0,1]$ there exists $\epsilon_\sigma\in(0,\epsilon^*]$ with
\[\#\left\{j\in\mathbb N\,: \,\lambda_j(\epsilon)\leq\underline E+\sigma\right\}\geq c_{\mathrm{cl}}\left(\frac\sigma\epsilon\right)^{(d-1)/2}\quad\text{for}~0<\epsilon<\epsilon_\sigma,\]
where the eigenvalues are counted with multiplicity as in \eqref{eq:3.03}.
\item At most one eigenvalue of $L_\epsilon$, counted with multiplicity, lies below $\omega_*^2$, i.e.,
\[\lambda_j(\epsilon)\geq\omega_*^2\quad\text{for}~j\geq2~\text{and}~\epsilon>0,\]
where $\omega_*>0$ is a constant, independent of $\epsilon$, given in \eqref{eq:2.04}.
\end{enumerate}
\end{remark}

For \Cref{remark:01}(a), we refine the quasi-mode construction of \Cref{sec:3.6} by using tangential factors whose supports shrink as $\epsilon\to0^+$.
For part~(b), we combine a uniform lower bound for the weighted variances with the min--max principle.
\begin{proof}[Proof of \Cref{remark:01}]
We first prove the counting bound in part~(a).
Fix $k^*\in\{0,1,\dots,K\}$ with $E_{k^*}=\underline E$ and let $\sigma\in(0,1]$.
By \Cref{lemma:3.10}, choose $R_\sigma>0$ and $\eta\in\mathcal C^\infty([0,\infty))$ with $\operatorname{supp}\eta\subseteq[0,R_\sigma]$, $\|\eta\|_{L^2(0,\infty)}=1$ and $q_{k^*}[\eta]\leq\underline E+\sigma/4$.

We construct tangential factors with pairwise disjoint supports at a small scale $\ell$, to be chosen below.
\begin{claim}\label{claim:03}
There exist constants $\ell_0\in(0,1]$ and $c_\partial,C_\partial>0$, depending only on $\partial\Omega_{k^*}$, with the following property.
For every $\ell\in(0,\ell_0]$, there exist $N\geq c_\partial\ell^{-(d-1)}$ smooth functions $g_1,\dots,g_N$ on $\partial\Omega_{k^*}$ with pairwise disjoint supports such that
\[\|g_l\|_{L^2(\partial\Omega_{k^*})}=1,\qquad \|\nabla g_l\|_{L^2(\partial\Omega_{k^*})}\leq C_\partial\ell^{-1}\quad\text{for }l=1,\dots,N,\]
where $\nabla$ denotes the tangential gradient.
\end{claim}
\begin{proof}[Proof of \Cref{claim:03}]
The boundary component $\partial\Omega_{k^*}$ is a smooth compact manifold of dimension $d-1\geq1$.
Choose $\ell_0\in(0,1]$ smaller than its injectivity radius.
After reducing $\ell_0$ if necessary, the surface measure of every geodesic ball of radius $r\in(0,4\ell_0]$ lies between two fixed positive multiples of $r^{d-1}$, uniformly in its center.
Fix $\ell\in(0,\ell_0]$ and let $\{p_1,\dots,p_N\}$ be a maximal subset of $\partial\Omega_{k^*}$ with pairwise geodesic distances exceeding $2\ell$.
Write $\dist_{\partial\Omega_{k^*}}$ for the geodesic distance.
By maximality, the closed geodesic balls of radius $2\ell$ centered at $p_1,\dots,p_N$ cover $\partial\Omega_{k^*}$.
Applying the upper surface measure bound to this covering gives $N\geq c_\partial\ell^{-(d-1)}$.

To construct the functions, fix $\mathscr G\in\mathcal C^\infty([0,\infty);[0,1])$ with $\mathscr G=1$ on $[0,1/2]$ and $\mathscr G=0$ on $[1,\infty)$.
For $l=1,\dots,N$, define $\mathscr G_\ell(q;p_l):=\mathscr G\left(\dist_{\partial\Omega_{k^*}}(q,p_l)/\ell\right)$.
These cutoffs are smooth by the choice of $\ell_0$ and because $\mathscr G_\ell(\cdot\,;p_l)$ is constant near $p_l$.
Set $g_l:=\mathscr G_\ell(\cdot\,;p_l)/\|\mathscr G_\ell(\cdot\,;p_l)\|_{L^2(\partial\Omega_{k^*})}$ for $l=1,\dots,N$.
Then $\|g_l\|_{L^2(\partial\Omega_{k^*})}=1$ and $\operatorname{supp}g_l\subseteq\{q\in\partial\Omega_{k^*}\,:\,\dist_{\partial\Omega_{k^*}}(q,p_l)\leq\ell\}$ for $l=1,\dots,N$.
These supports are pairwise disjoint because the centers are more than $2\ell$ apart.
The same surface measure bounds give $\|\mathscr G_\ell(\cdot\,;p_l)\|_{L^2(\partial\Omega_{k^*})}^2\geq\ell^{d-1}/M$.
Since $|\nabla\mathscr G_\ell|\leq\|\mathscr G'\|_{L^\infty(0,\infty)}\ell^{-1}$ and the support has surface measure at most $M\ell^{d-1}$, normalization gives $\|\nabla g_l\|_{L^2(\partial\Omega_{k^*})}\leq C_\partial\ell^{-1}$.
This completes the proof of \Cref{claim:03}.
\end{proof}

Choose $\epsilon_\sigma\in(0,\epsilon^*]$ so that $R_\sigma\sqrt\epsilon<\delta_\Omega$ and $C_JR_\sigma\sqrt\epsilon\leq1/2$ for $0<\epsilon<\epsilon_\sigma$.
For $\ell\in(0,\ell_0]$ and $0<\epsilon<\epsilon_\sigma$, define $w_l:=\eta(\delta_{k^*}/\sqrt\epsilon)\,(g_l\circ\pi_{k^*})$ in $\mathcal T_{k^*}(2\delta_\Omega)$ for $l=1,\dots,N$, and extend each $w_l$ by zero to $\overline\Omega$.
As in the proof of \Cref{prop:3.13}, these functions are smooth on $\overline\Omega$.
By \eqref{eq:2.13}, we have $1/2\leq J_{k^*\!,p}\leq2$ on the support of every $w_l$.
Since $\|\eta\|_{L^2(0,\infty)}=\|g_l\|_{L^2(\partial\Omega_{k^*})}=1$, the estimates \eqref{eq:3.69}, \eqref{eq:3.72}--\eqref{eq:3.73} and the normal part of \eqref{eq:3.71} remain valid with $R_\sigma$ in place of $R$.
We estimate the tangential part of \eqref{eq:3.71} separately.
As in the proof of \Cref{prop:3.13}, $|\nabla(g_l\circ\pi_{k^*})|\leq M_\pi|(\nabla g_l)\circ\pi_{k^*}|$ on $\mathcal T_{k^*}(2\delta_\Omega)$.
Then by \eqref{eq:2.13}, \eqref{eq:3.70}, $\pi_{k^*}(X_{k^*}(p,s))=p$ and the substitution $s=\sqrt\epsilon t$, we obtain
\begin{equation}\label{eq:3.75}\begin{aligned}
\epsilon\int_\Omega\!|\nabla w_l|^2\,\mathrm dx&\leq\sqrt\epsilon\left(\|\eta'\|_{L^2(0,\infty)}^2+M_\sigma\sqrt\epsilon\right)+2M_\pi^2\epsilon\sqrt\epsilon\,\|\nabla g_l\|_{L^2(\partial\Omega_{k^*})}^2\\
&\leq\sqrt\epsilon\left(\|\eta'\|_{L^2(0,\infty)}^2+M_\sigma\sqrt\epsilon\right)+\frac{2M_\pi^2C_\partial^2\,\epsilon}{\ell^2}\sqrt\epsilon.
\end{aligned}\end{equation}
The second inequality uses the gradient bound in \Cref{claim:03}.
Here $M_\sigma$ is a generic positive constant that may depend only on $\sigma$, $R_\sigma$, $\eta$, $\Omega$ and the physical data, but is independent of $\epsilon$, $\ell$, $l$ and $N$.
Set $\ell:=C_4\sqrt{\epsilon/\sigma}$ with $C_4:=\max\{1,2M_\pi C_\partial\}$.
Since $M_\pi$ is a bound for the derivatives of the nearest-point projection and $C_\partial$ comes from \Cref{claim:03}, $C_4$ depends only on the geometry of $\Omega$.
We shrink $\epsilon_\sigma$ further so that $\ell\leq\ell_0$ for $0<\epsilon<\epsilon_\sigma$.
With this choice, $2M_\pi^2C_\partial^2\epsilon^{3/2}/\ell^2=2M_\pi^2C_\partial^2\sigma\sqrt\epsilon/C_4^2\leq\sigma\sqrt\epsilon/2$.
Combining \eqref{eq:3.75} with \eqref{eq:3.72}--\eqref{eq:3.73} and the definition \eqref{eq:3.55} of $q_{k^*}$, we obtain
\begin{align}\label{eq:3.76}
\overline Q_\epsilon[w_l]\leq\sqrt\epsilon\left(q_{k^*}[\eta]+\frac\sigma2+r_{k^*\!,\epsilon}(\delta_\Omega)+M_\sigma\sqrt\epsilon\right)\quad\text{for}~l=1,\dots,N.
\end{align}
Set $V_N:=\operatorname{span}\{w_l\}_{l=1}^N$.
Disjointness of the supports eliminates cross terms in both the local form $\overline Q_\epsilon$ and the squared $L^2$-norm on this span.
Since each $w_l$ is nonzero by \eqref{eq:3.69}, we have $\dim V_N=N$.
By \eqref{eq:3.50}--\eqref{eq:3.51}, $Q_\epsilon\leq\overline Q_\epsilon$.
Using \eqref{eq:3.76}, \eqref{eq:3.69} and $q_{k^*}[\eta]\leq\underline E+\sigma/4$, we obtain
\[\frac{Q_\epsilon[\psi]}{\|\psi\|_{L^2(\Omega)}^2}\leq\frac{\underline E+\frac{3\sigma}4+r_{k^*\!,\epsilon}(\delta_\Omega)+M_\sigma\sqrt\epsilon}{1-C_JR_\sigma\sqrt\epsilon}\leq\underline E+\sigma\quad\text{for}~\psi\in V_N\setminus\{0\}~\text{and}~0<\epsilon<\epsilon_\sigma,\]
after further shrinking $\epsilon_\sigma$ so that $r_{k^*\!,\epsilon}(\delta_\Omega)+M_\sigma\sqrt\epsilon+C_JR_\sigma\sqrt\epsilon\,(\underline E+1)\leq\sigma/8$.
Then \eqref{eq:3.52} with the $N$-dimensional trial space $V_N$ gives $\lambda_N(\epsilon)\leq\underline E+\sigma$, so the ordering \eqref{eq:3.03} and \Cref{claim:03} yield
\[\#\left\{j\in\mathbb N\,: \,\lambda_j(\epsilon)\leq\underline E+\sigma\right\}\geq N\geq c_\partial\ell^{-(d-1)}=c_\partial C_4^{-(d-1)}\left(\frac\sigma\epsilon\right)^{(d-1)/2}=:c_{\mathrm{cl}}\left(\frac\sigma\epsilon\right)^{(d-1)/2},\]
which gives part~(a).

We then prove part~(b).
By \eqref{eq:2.02}--\eqref{eq:2.03}, $e^{-z_i\phi_\epsilon}/A_{i,\epsilon}\geq(\beta|\Omega|)^{-1}$ in $\Omega$ for $i=1,\dots,I$ and $\epsilon>0$.
For every $\psi\in H^1(\Omega)$, we have $\displaystyle\Var_{i,\epsilon}(\psi)=\min_{c\in\R}\langle(\psi-c)^2\rangle_{i,\epsilon}$ for $i=1,\dots,I$.
Together with $e^{-z_i\phi_\epsilon}/A_{i,\epsilon}\geq(\beta|\Omega|)^{-1}$ and \eqref{eq:3.01}, this gives
\begin{align}\label{eq:3.77}
Q_\epsilon[\psi]\geq\sum_{i=1}^Im_iz_i^2\min_{c\in\R}\frac1{A_{i,\epsilon}}\int_\Omega\!e^{-z_i\phi_\epsilon}(\psi-c)^2\,\mathrm dx\geq\frac1{\beta|\Omega|}\sum_{i=1}^Im_iz_i^2\min_{c\in\R}\|\psi-c\|_{L^2(\Omega)}^2=\omega_*^2\left\|\psi-\frac1{|\Omega|}\int_\Omega\!\psi\,\mathrm dx\right\|_{L^2(\Omega)}^2.
\end{align}
The last equality uses the fact that $\|\psi-c\|_{L^2(\Omega)}^2$ is minimized at $c=|\Omega|^{-1}\int_\Omega\psi\,\mathrm dx$, together with the definition \eqref{eq:2.04} of $\omega_*$.
Every two-dimensional subspace of $H^1(\Omega)$ contains a nonzero function $\psi$ with zero Lebesgue mean, for which \eqref{eq:3.77} gives $Q_\epsilon[\psi]\geq\omega_*^2\|\psi\|_{L^2(\Omega)}^2$.
Thus \eqref{eq:3.52} with $j=2$ gives $\lambda_2(\epsilon)\geq\omega_*^2$ for every $\epsilon>0$.
The ordering \eqref{eq:3.03} then proves part~(b).
This completes the proof of \Cref{remark:01}.
\end{proof}

The ground-state energies $E_k$ of \Cref{lemma:3.10} are infima that need not be attained, and the following remark characterizes their attainment.
\begin{remark}[Attainment of half-line ground-state energies]\label{remark:02}
Let $k\in\{0,1,\dots,K\}$ and let $E_k$ be defined by \eqref{eq:3.56}.
\begin{enumerate}[label=\normalfont(\alph*)]
\item If $E_k<\omega_0^2$, then the infimum is attained at a unique positive function $\eta_k\in H^1(0,\infty)$ with $\|\eta_k\|_{L^2(0,\infty)}=1$, and $\eta_k$ is a classical solution of
\[-\eta_k''-f_0'(u_k)\eta_k=E_k\eta_k~\text{in}~(0,\infty),\qquad \eta_k(0)-\gamma_k\eta_k'(0)=0,\qquad \lim_{t\to\infty}\eta_k(t)=0.\]
\item If $E_k=\omega_0^2$, then the infimum is not attained.
\item If $\sum_{i=1}^I m_i z_i^3=0$, i.e., $f_0''(\phi_0^*)=0$, then $E_k=\omega_0^2$ for every $k$.
By part~(b), none of these infima is attained.
\item If $\displaystyle\int_0^\infty\bigl(\omega_0^2+f_0'(u_k(t))\bigr)\,\mathrm dt>1/\gamma_k$, then $E_k<\omega_0^2$.
\end{enumerate}
In \Cref{sec:C}, we apply part~(d) to exhibit an electrolyte for which $E_1<\omega_0^2$.
\end{remark}

By \eqref{eq:2.14}--\eqref{eq:2.15} and the Lipschitz continuity of $f_0'$ on $[\underline{\phi_{bd}},\overline{\phi_{bd}}]$, there exists $M_k\geq0$ such that $|f_0'(u_k(t))+\omega_0^2|\leq M_ke^{-\underline{\omega}t}$ for $t\geq0$.
We prove part~(a) of \Cref{remark:02} by the direct method.
The strict inequality $E_k<\omega_0^2$ prevents a minimizing sequence from losing $L^2$ mass at infinity, where $-f_0'(u_k(t))$ tends to $\omega_0^2$ as $t\to\infty$.

\begin{proof}[Proof of \Cref{remark:02}]
We first prove part~(a).
Let $E_k<\omega_0^2$, and let $\{\eta_n\}_{n=1}^\infty\subseteq H^1(0,\infty)$ satisfy $\|\eta_n\|_{L^2(0,\infty)}=1$ and $q_k[\eta_n]\to E_k$.
By \eqref{eq:1.08}, \eqref{eq:2.14} and \eqref{eq:3.55}, we have $q_k[\eta_n]\geq\|\eta_n'\|_{L^2(0,\infty)}^2+\underline{\omega}^2$.
Since $q_k[\eta_n]\to E_k$ and $\|\eta_n\|_{L^2(0,\infty)}=1$, the sequence $\{\eta_n\}_{n=1}^\infty$ is bounded in $H^1(0,\infty)$.
After passing to a subsequence, $\eta_n\rightharpoonup\eta$ weakly in $H^1(0,\infty)$, $\eta_n\to\eta$ strongly in $L^2(0,R)$ for every $R>0$ by the Rellich--Kondrachov theorem, and $\eta_n(0)\to\eta(0)$, because the point evaluation at $0$ is a bounded linear functional on $H^1(0,\infty)$.
Set $r_n:=\eta_n-\eta$, so that $r_n\rightharpoonup0$ weakly in $H^1(0,\infty)$, $r_n(0)\to0$ and $\|r_n\|_{L^2(0,\infty)}^2\to1-\|\eta\|_{L^2(0,\infty)}^2$, where $\|\eta\|_{L^2(0,\infty)}^2\in[0,1]$.
By \eqref{eq:2.14} and the continuity of $f_0'$, the function $f_0'(u_k)$ is bounded, so the bilinear form associated with $q_k$ is bounded on $H^1(0,\infty)$.
Then the cross terms vanish in the limit because $r_n\rightharpoonup0$ weakly in $H^1(0,\infty)$, which implies
\[q_k[\eta_n]=q_k[\eta]+q_k[r_n]+o(1)\quad\text{as}~n\to\infty.\]
Let $R>0$ and $\delta_R:=\sup\limits_{t\geq R}|f_0'(u_k(t))+\omega_0^2|$, so that $-f_0'(u_k)\geq\omega_0^2-\delta_R$ on $[R,\infty)$ and $\delta_R\to0$ as $R\to\infty$.
Using \eqref{eq:3.55} and $r_n\to0$ in $L^2(0,R)$, we get
\[\liminf_{n\to\infty}q_k[r_n]\geq\left(\omega_0^2-\delta_R\right)\lim_{n\to\infty}\int_R^\infty r_n^2\,\mathrm dt=\left(\omega_0^2-\delta_R\right)\left(1-\|\eta\|_{L^2(0,\infty)}^2\right),\]
and letting $R\to\infty$ yields $\displaystyle\liminf_{n\to\infty}q_k[r_n]\geq\omega_0^2\left(1-\|\eta\|_{L^2(0,\infty)}^2\right)$.
By \eqref{eq:3.56} and the homogeneity of $q_k$, we have $q_k[\eta]\geq E_k\|\eta\|_{L^2(0,\infty)}^2$.
Combining $q_k[\eta]\geq E_k\|\eta\|_{L^2(0,\infty)}^2$ with $q_k[\eta_n]=q_k[\eta]+q_k[r_n]+o(1)$ and $\displaystyle\liminf_{n\to\infty}q_k[r_n]\geq\omega_0^2\left(1-\|\eta\|_{L^2(0,\infty)}^2\right)$, we obtain
\[E_k\geq E_k\|\eta\|_{L^2(0,\infty)}^2+\omega_0^2\left(1-\|\eta\|_{L^2(0,\infty)}^2\right)=E_k+\left(\omega_0^2-E_k\right)\left(1-\|\eta\|_{L^2(0,\infty)}^2\right),\]
which implies $\|\eta\|_{L^2(0,\infty)}=1$ because $E_k<\omega_0^2$.
The weak $L^2$-convergence and equality of the norms then give $\eta_n\to\eta$ strongly in $L^2(0,\infty)$.
Since $f_0'(u_k)$ is bounded, this strong convergence also implies convergence of the potential term.
The convergence of the potential and boundary terms, together with the weak lower semicontinuity of the derivative term, yields $\displaystyle q_k[\eta]\leq\liminf_{n\to\infty}q_k[\eta_n]=E_k$.
The reverse inequality follows from \eqref{eq:3.56} and $\|\eta\|_{L^2(0,\infty)}=1$, so $q_k[\eta]=E_k$.
Since $q_k[|\eta|]=q_k[\eta]$, we may take $\eta\geq0$.
The Euler--Lagrange equation and one-dimensional regularity give $\eta\in\mathcal C^2([0,\infty))$ satisfying
\[-\eta''-f_0'(u_k)\eta=E_k\eta~\text{in}~(0,\infty),\qquad\eta(0)-\gamma_k\eta'(0)=0.\]
Since $\eta\in H^1(0,\infty)$, we also have $\eta(t)\to0$ as $t\to\infty$.
The inequality $\eta\geq0$, the Robin condition and uniqueness for the linear initial-value problem imply $\eta>0$ on $[0,\infty)$ and show that any other positive minimizer is proportional to $\eta$.
Normalization then gives uniqueness, completing the proof of part~(a).

To prove part~(b), suppose by contradiction that $E_k=\omega_0^2$ and the infimum is attained at some $\eta\in H^1(0,\infty)$ with $\|\eta\|_{L^2(0,\infty)}=1$.
As in part~(a), $\eta$ is a bounded classical solution of $\eta''+(f_0'(u_k)+\omega_0^2)\eta=0$ and satisfies $\eta(t)\to0$ as $t\to\infty$.
The bound $|f_0'(u_k(t))+\omega_0^2|\leq M_ke^{-\underline{\omega}t}$ implies $\eta''\in L^1(0,\infty)$, so $\eta'$ has a limit at infinity, which is zero because $\eta'\in L^2(0,\infty)$.
Integrating the equation twice over $(t,\infty)$ gives
\[\eta(t)=-\int_t^\infty(s-t)(f_0'(u_k(s))+\omega_0^2)\eta(s)\,\mathrm ds\quad\text{for}~t\geq0.\]
Taking absolute values and using $\int_t^\infty(s-t)e^{-\underline{\omega}s}\,\mathrm ds=\underline{\omega}^{-2}e^{-\underline{\omega}t}$ gives
\[\sup_{s\geq t}|\eta(s)|\leq M_k\underline{\omega}^{-2}e^{-\underline{\omega}t}\sup_{s\geq t}|\eta(s)|.\]
Since $\eta$ is bounded and $M_k\underline{\omega}^{-2}e^{-\underline{\omega}t}<1$ for sufficiently large $t$, we obtain $\eta=0$ on $[t,\infty)$.
Uniqueness for the linear equation then implies $\eta\equiv0$, contradicting normalization.

For part~(c), assume that $\sum\limits_{i=1}^I m_i z_i^3=0$.
By \eqref{eq:1.07}, we have $f_0''(\phi_0^*)=0$ and $f_0'''<0$ on $\R$.
Hence $f_0'(u_k(t))\leq f_0'(\phi_0^*)=-\omega_0^2$ for $t\geq0$.
Thus \eqref{eq:3.55} and \Cref{lemma:3.10} give $E_k=\omega_0^2$ for every $k$, and none of these infima is attained by part~(b).

For part~(d), let $\eta_T$ equal $1$ on $[0,T]$, decrease linearly to $0$ on $[T,2T]$ and vanish on $[2T,\infty)$.
Then $\eta_T\in H^1(0,\infty)$, $\eta_T(0)=1$ and $\int_0^\infty|\eta_T'|^2\,\mathrm dt=1/T$, so \eqref{eq:3.55} gives
\[q_k[\eta_T]-\omega_0^2\|\eta_T\|_{L^2(0,\infty)}^2=\frac1T+\frac1{\gamma_k}-\int_0^\infty\bigl(\omega_0^2+f_0'(u_k(t))\bigr)\eta_T(t)^2\,\mathrm dt.\]
Since $|\omega_0^2+f_0'(u_k(t))|\leq M_ke^{-\underline{\omega}t}$ and $0\leq\eta_T\leq1$, dominated convergence gives the limit $1/\gamma_k-\int_0^\infty(\omega_0^2+f_0'(u_k(t)))\,\mathrm dt<0$.
For all sufficiently large $T$, the Rayleigh quotient of $\eta_T$ is therefore strictly below $\omega_0^2$, which proves part~(d) by \eqref{eq:3.56}.
This completes the proof of \Cref{remark:02}.
\end{proof}

\section{Perturbed total charges and the transition to blow-up}\label{sec:4}

In this section, we prove \Cref{theorem:02,theorem:03}, which describe how the equilibrium response to a vanishing net-charge imbalance changes from bounded behavior to boundary-potential blow-up as the imbalance exceeds the boundary-layer scale $\sqrt\epsilon$.
In the mass-perturbation analysis we take $\rho_{\mathrm f}=0$, while \Cref{prop:4.02} also allows a bounded permanent charge for use in \Cref{sec:4.4}.
We fix $i_0\in\{1,\dots,I\}$, $q\in\R\setminus\{0\}$ and $\theta>0$, and set $m^\epsilon:=(m_1^\epsilon,\dots,m_I^\epsilon)$ with
\begin{align}\label{eq:4.01}
m_{i_0}^\epsilon:=m_{i_0}+\epsilon^\theta q,\qquad m_i^\epsilon:=m_i\quad\text{for }i\neq i_0.
\end{align}
The three regimes are those of \Cref{sec:1.3}: the critical exponent $\theta=1/2$, the subcritical range $\theta>1/2$, in which the total-charge magnitude $|z_{i_0}q|\epsilon^\theta$ is asymptotically smaller than the boundary-layer scale $\sqrt\epsilon$, and the supercritical range $0<\theta<1/2$, in which it is asymptotically larger.
For the mass-perturbation problem, we restrict $\epsilon$ to values such that $m_{i_0}^\epsilon>0$.
The corresponding CCPB potential $\phi_{\epsilon,q}$ solves
\begin{align}\label{eq:4.02}
-\epsilon\Delta\phi_{\epsilon,q}&=\sum_{i=1}^I\frac{m_i^\epsilon z_i e^{-z_i\phi_{\epsilon,q}}}{A_{i,\epsilon,q}}\quad\text{in}~\Omega,\qquad A_{i,\epsilon,q}:=\int_\Omega e^{-z_i\phi_{\epsilon,q}(y)}\,\mathrm dy,
\end{align}
together with the Robin condition \eqref{eq:1.03}.
Since the reference masses satisfy \eqref{eq:1.04}, the perturbed total charge is $\sum_{i=1}^I m_i^\epsilon z_i=\epsilon^\theta z_{i_0}q$.
By the divergence theorem and the Robin condition \eqref{eq:1.03}, the weighted boundary integral on the left-hand side of \eqref{eq:1.16} equals $z_{i_0}q\,\epsilon^{\theta-1/2}$.
Its magnitude therefore diverges for $0<\theta<1/2$, remains constant for $\theta=1/2$, and tends to zero for $\theta>1/2$.

For $s\in\R$, we generalize the limiting nonlinearity \eqref{eq:1.07} to the reference value $s$ by setting
\begin{align}\label{eq:4.03}
F_s(\phi):=f_0(\phi-s+\phi_0^*)\mathrel=\frac1{|\Omega|}\sum_{i=1}^Im_iz_ie^{-z_i(\phi-s)}\quad\text{for}~\phi\in\R,
\end{align}
which is smooth and strictly decreasing.
Electroneutrality \eqref{eq:1.04} gives $F_s(s)=|\Omega|^{-1}\sum_{i=1}^Im_iz_i=0$, so $s$ is its unique zero.
We generalize the boundary-layer profiles \eqref{eq:1.09} by letting $u_k(\cdot;s)$ be the unique bounded solution of
\begin{align}\label{eq:4.04}
u_k''+F_s(u_k)=0~\text{in}~(0,\infty),\qquad u_k(0;s)-\gamma_ku_k'(0;s)=\phi_{bd,k},\qquad\lim_{t\to\infty}u_k(t;s)=s
\end{align}
for $k=0,1,\dots,K$.
Since $F_s(\phi)=F_0(\phi-s)$, existence and uniqueness follow by translation from \cite[Appendix~B]{2025lyu}.
When $s=\phi_{bd,k}$, the solution is the constant $\phi_{bd,k}$.
Comparing \eqref{eq:4.03} with \eqref{eq:1.07} gives $F_{\phi_0^*}=f_0$, so \eqref{eq:4.04} reduces to \eqref{eq:1.09} at $s=\phi_0^*$ and $u_k(\cdot;\phi_0^*)=u_k$.
The boundary-layer profiles define the total boundary-flux function
\begin{align}\label{eq:4.05}
G(s):=\sum_{k=0}^K|\partial\Omega_k|u_k'(0;s)\quad\text{for }s\in\R.
\end{align}
The identity $\partial_su_k(\cdot;\phi_0^*)=|\Omega|^{1/2}\mathscr U_k$ in \Cref{lemma:4.03}(c) links $G$ to the spectral flux identity \eqref{eq:3.21} and yields $G'(\phi_0^*)=|\Omega|\Lambda_1$.

Suppose that $\phi_{\epsilon,q}$ has the bulk limit $s$ and that $\phi_{\epsilon,q}\to u_k(0;s)$ uniformly on $\partial\Omega_k$ for every $k$.
Using the uniform boundary convergence, the Robin condition in \eqref{eq:4.04} and the definition \eqref{eq:4.05} of $G$, we obtain
\[\lim_{\epsilon\to0^+}\sum_{k=0}^K\frac1{\gamma_k}\int_{\partial\Omega_k}(\phi_{\epsilon,q}-\phi_{bd,k})\,\mathrm dS=\sum_{k=0}^K\frac{|\partial\Omega_k|}{\gamma_k}(u_k(0;s)-\phi_{bd,k})=G(s).\]
At the critical scale $\theta=1/2$, \eqref{eq:1.16} and the limit of the weighted boundary integral give the limiting compatibility law $G(s)=z_{i_0}q$.
For $0<\theta<1/2$, the exact balance alone forces $\|\phi_{\epsilon,q}\|_{L^\infty(\partial\Omega)}\to\infty$, whereas boundedness for $\theta\geq1/2$ requires the a priori estimates of \Cref{sec:4.2}.

In \Cref{sec:4.1}, we establish the existence and uniqueness of $\phi_{\epsilon,q}$ for each fixed $\epsilon$ and derive the exact Robin balance \eqref{eq:1.16}.
The uniform estimates and the limiting compatibility law in \Cref{sec:4.2} give the leading bulk value and layer profiles at the critical scale.
We use these results in \Cref{sec:4.3} to prove \Cref{theorem:02} for a perturbation of one species mass, then adapt the argument in \Cref{sec:4.4} to prove \Cref{theorem:03} for a permanent charge with the species masses fixed.

\subsection{Existence, uniqueness and the exact Robin balance}\label{sec:4.1}

We establish existence and uniqueness for both the mass-perturbation and permanent-charge problems at fixed $\epsilon>0$, together with the corresponding exact Robin balance.
Lee \cite[Theorem~1.1]{2014lee} established existence and uniqueness for multispecies CCPB equations with a common Robin coefficient, without imposing electroneutrality.
We give a brief adaptation of his variational argument to the Robin coefficients in \eqref{eq:1.03} and a bounded permanent charge.

We begin with a coercivity estimate for the Robin quadratic form $a_\epsilon[u]=a_\epsilon[u,u]$ associated with \eqref{eq:3.04}.
This estimate will also be used in \Cref{sec:5}.
\begin{lemma}[Coercivity of the Robin form]\label{lemma:4.01}
There exists $C_5>0$, depending only on $\Omega$ and $\gamma_0,\dots,\gamma_K$, such that
\begin{align}\label{eq:4.06}
\lambda_1(A_\epsilon)=\inf\left\{a_\epsilon[u]\,:\,u\in H^1(\Omega)~\text{and}~\|u\|_{L^2(\Omega)}=1\right\}\geq C_5\min\{\epsilon,\sqrt\epsilon\}>0\quad\text{for}~\epsilon>0.
\end{align}
In particular, $\lambda_1(A_\epsilon)\geq C_5\epsilon$ for $0<\epsilon\leq1$.
\end{lemma}
\begin{proof}
By the Friedrichs inequality (cf. \cite[(2.8)]{2014lee}), $\|u\|_{L^2(\Omega)}^2\leq M(\|\nabla u\|_{L^2(\Omega)}^2+\|u\|_{L^2(\partial\Omega)}^2)$ for $u\in H^1(\Omega)$, where $M$ is a constant depending only on $\Omega$.
Combining this with \eqref{eq:3.04} and taking $C_5:=M^{-1}\min\{1,\min\limits_{0\leq k\leq K}\gamma_k^{-1}\}>0$, we obtain
\[a_\epsilon[u]\geq C_5\min\{\epsilon,\sqrt\epsilon\}\|u\|_{L^2(\Omega)}^2\quad\text{for }u\in H^1(\Omega)~\text{and}~\epsilon>0.\]
Taking the infimum over $\|u\|_{L^2(\Omega)}=1$ and using the Rayleigh--Ritz characterization of $\lambda_1(A_\epsilon)$ proves \eqref{eq:4.06}.
\end{proof}

\begin{proposition}[Existence and uniqueness]\label{prop:4.02}
Let $\epsilon>0$ and $\widetilde m=(\widetilde m_1,\dots,\widetilde m_I)\in(0,\infty)^I$.
For every $\rho_{\mathrm f}\in L^\infty(\Omega)$, the problem \eqref{eq:1.02}--\eqref{eq:1.03}, with $m$ replaced by $\widetilde m$, has a unique solution $\phi\in H^2(\Omega)\cap L^\infty(\Omega)$, which is the unique minimizer over $H^1(\Omega)$ of the functional $\mathscr E_{\epsilon,\widetilde m}^{\rho_{\mathrm f}}$ defined in \eqref{eq:1.01}.
If $\rho_{\mathrm f}\in\mathcal C^\infty(\overline\Omega)$, then $\phi\in\mathcal C^\infty(\overline\Omega)$.
Moreover, $\phi$ satisfies the exact Robin balance
\begin{equation}\label{eq:4.07}
\sum_{k=0}^K\frac1{\gamma_k}\int_{\partial\Omega_k}(\phi-\phi_{bd,k})\,\mathrm dS=\frac1{\sqrt\epsilon}\left(\sum_{i=1}^I\widetilde m_i z_i+\int_\Omega\rho_{\mathrm f}\,\mathrm dx\right).
\end{equation}
\end{proposition}
\begin{proof}
Following the variational argument of \cite[Theorem~2.2]{2014lee}, we consider $\mathscr E_{\epsilon,\widetilde m}^{\rho_{\mathrm f}}[\psi]$ from \eqref{eq:1.01} as an extended-valued functional of $\psi\in H^1(\Omega)$, with value $+\infty$ if any exponential integral is infinite.
After expanding the boundary squares, the quadratic part is $a_\epsilon[\psi]/2$, which is positive definite by \Cref{lemma:4.01}.
Jensen's inequality gives affine lower bounds for the logarithmic terms, and Young's inequality absorbs all linear terms into a portion of this quadratic part, yielding coercivity on $H^1(\Omega)$ for fixed $\epsilon>0$.
The logarithmic terms are convex by H\"older's inequality, so the functional is strictly convex.
The logarithmic terms are weakly lower semicontinuous by the Rellich--Kondrachov theorem and Fatou's lemma.
The quadratic part is weakly lower semicontinuous, and the affine part is weakly continuous.
Since the functional is finite at $\psi=0$, the direct method gives a unique minimizer $\phi$ of finite energy.

To prove that $\phi$ is bounded, write $A_i[\varphi]:=\int_\Omega e^{-z_i\varphi}\,\mathrm dx$ whenever this integral is finite.
Since $\phi$ has finite energy, all $A_i[\phi]$ are finite and positive.
Define the frozen nonlinearity
\[f_\phi(r):=\sum_{i=1}^I\frac{\widetilde m_i z_i}{A_i[\phi]}e^{-z_ir}\quad\text{for }r\in\R.\]
For any $v\in H^1(\Omega)\cap L^\infty(\Omega)$, we differentiate $\mathscr E_{\epsilon,\widetilde m}^{\rho_{\mathrm f}}[\phi+tv]$ at $t=0$, where dominated convergence justifies differentiation under the integral sign.
Since $\phi$ is the minimizer, this derivative vanishes and we obtain the variational identity
\begin{equation}\label{eq:4.08}
\epsilon\int_\Omega\nabla\phi\cdot\nabla v\,\mathrm dx+\sqrt\epsilon\sum_{k=0}^K\frac1{\gamma_k}\int_{\partial\Omega_k}(\phi-\phi_{bd,k})v\,\mathrm dS=\int_\Omega\bigl(\rho_{\mathrm f}+f_\phi(\phi)\bigr)v\,\mathrm dx.
\end{equation}
Both positive and negative $z_i$ occur because $m_i>0$ satisfy \eqref{eq:1.04}.
Thus, $f_\phi$ is strictly decreasing from $+\infty$ to $-\infty$.
Choose $\overline\phi\geq\overline{\phi_{bd}}$ and $\underline\phi\leq\underline{\phi_{bd}}$ such that
\[f_\phi(\overline\phi)+\|\rho_{\mathrm f}\|_{L^\infty(\Omega)}\leq0,\qquad f_\phi(\underline\phi)-\|\rho_{\mathrm f}\|_{L^\infty(\Omega)}\geq0.\]
For $N>0$, we test \eqref{eq:4.08} with $v_N:=\min\{(\phi-\overline\phi)_+,N\}\in H^1(\Omega)\cap L^\infty(\Omega)$.
Since $v_N>0$ only where $\phi>\overline\phi$, the monotonicity of $f_\phi$ and the choice of $\overline\phi$ give $(\rho_{\mathrm f}+f_\phi(\phi))v_N\leq0$ almost everywhere in $\Omega$.
Moreover, $\overline\phi\geq\overline{\phi_{bd}}$ gives $(\phi-\phi_{bd,k})v_N\geq v_N^2$ on $\partial\Omega_k$, while the chain rule yields $\nabla\phi\cdot\nabla v_N=|\nabla v_N|^2$ almost everywhere in $\Omega$.
Consequently, \eqref{eq:3.04} and \eqref{eq:4.08} give
\[a_\epsilon[v_N]=\epsilon\|\nabla v_N\|_{L^2(\Omega)}^2+\sqrt\epsilon\sum_{k=0}^K\frac1{\gamma_k}\|v_N\|_{L^2(\partial\Omega_k)}^2\leq\int_\Omega\bigl(\rho_{\mathrm f}+f_\phi(\phi)\bigr)v_N\,\mathrm dx\leq0.\]
By \Cref{lemma:4.01}, $v_N=0$, so $\phi\leq\overline\phi$ almost everywhere.
Testing with $-\min\{(\underline\phi-\phi)_+,N\}$ similarly implies $\phi\geq\underline\phi$, so $\phi\in L^\infty(\Omega)$.

 Since $\rho_{\mathrm f}+f_\phi(\phi)\in L^\infty(\Omega)$, both sides of \eqref{eq:4.08} depend continuously on $v$ in the $H^1(\Omega)$ norm, so the identity extends by density to every $v\in H^1(\Omega)$.
This is the weak formulation of \eqref{eq:1.02}--\eqref{eq:1.03} with $m$ replaced by $\widetilde m$.
Robin regularity (cf. \cite[Theorem~5.29 and Lemma~6.31]{2013lieberman}) gives $\phi\in W^{2,p}(\Omega)$ for every $1<p<\infty$, in particular $\phi\in H^2(\Omega)$.
If $\rho_{\mathrm f}\in\mathcal C^\infty(\overline\Omega)$, elliptic bootstrapping gives $\phi\in\mathcal C^\infty(\overline\Omega)$ because $f_\phi\in\mathcal C^\infty(\R)$ and the Robin coefficients and boundary data are smooth.
As for uniqueness, testing the weak formulations of two bounded weak solutions with their difference shows that the derivative of $\mathscr E_{\epsilon,\widetilde m}^{\rho_{\mathrm f}}$ along the segment joining them vanishes at both endpoints, so strict convexity forces the two solutions to coincide.

Finally, we take $v=1$ in \eqref{eq:4.08} and use $\int_\Omega f_\phi(\phi)\,\mathrm dx=\sum_{i=1}^I\widetilde m_i z_i$ to obtain
\[\sqrt\epsilon\sum_{k=0}^K\frac1{\gamma_k}\int_{\partial\Omega_k}(\phi-\phi_{bd,k})\,\mathrm dS=\sum_{i=1}^I\widetilde m_i z_i+\int_\Omega\rho_{\mathrm f}\,\mathrm dx,\]
which gives \eqref{eq:4.07}.
Therefore, we complete the proof of \Cref{prop:4.02}.
\end{proof}
Applied with $\widetilde m=m^\epsilon$ and $\rho_{\mathrm f}=0$, \Cref{prop:4.02} yields the unique solution $\phi_{\epsilon,q}\in\mathcal C^\infty(\overline\Omega)$ of \eqref{eq:4.02} and \eqref{eq:1.03}.
Since $\sum_{i=1}^Im_i^\epsilon z_i=\epsilon^\theta z_{i_0}q$, the balance \eqref{eq:4.07} reduces to \eqref{eq:1.16}.
This proves the existence, uniqueness and exact Robin balance asserted in \Cref{theorem:02}.

\subsection{Uniform estimates and the limiting compatibility law}\label{sec:4.2}

We begin with the properties of the half-line profiles and the flux function $G$ in \Cref{lemma:4.03}.
We then introduce the frozen nonlinearity $f_{\epsilon,q}$ and its unique zero $\phi_{\epsilon,q}^*$.
For $\theta\geq1/2$, the maximum principle, a Robin barrier and the exact Robin balance give uniform bounds, from which we derive the global exponential estimates for the potential and its gradient in \Cref{prop:4.04}.
A comparison with the shifted profiles then turns the exact Robin balance into an estimate for $G(\phi_{\epsilon,q}^*)$ in \Cref{lemma:4.05}.
At the critical scale $\theta=1/2$, this estimate identifies the bulk value and the leading layer profiles, with the bulk convergence rate $\sqrt\epsilon$, in \Cref{prop:4.06}.
\begin{lemma}[Profiles and the limiting compatibility law]\label{lemma:4.03}
For $s\in\R$ and $k=0,1,\dots,K$, let $F_s$ and $u_k(\cdot;s)$ be defined in \eqref{eq:4.03}--\eqref{eq:4.04}.
Then the following statements hold.
\begin{enumerate}[label=\normalfont(\alph*)]
\item If $s=\phi_{bd,k}$, then $u_k(\cdot;s)\equiv s$.
If $s\neq\phi_{bd,k}$, then $u_k(\cdot;s)$ is strictly monotone on $[0,\infty)$ and takes values strictly between $s$ and $\phi_{bd,k}$.
The map $(t,s)\mapsto u_k(t;s)$ is smooth on $[0,\infty)\times\R$.
For every fixed compact interval $\mathcal I\subset\R$, there exist constants $\mathscr A_{\mathcal I},\mathscr B_{\mathcal I}>0$, depending only on $\mathcal I$, $\Omega$ and the physical data, such that
\begin{align}\label{eq:4.09}
|u_k(t;s)-s|+|u_k'(t;s)|+|u_k''(t;s)|\leq\mathscr A_{\mathcal I}e^{-\mathscr B_{\mathcal I}t}\quad\text{for }t\geq0,\quad s\in\mathcal I,\quad k=0,\dots,K.
\end{align}
\item The function $\partial_su_k(\cdot;s)$ is the unique bounded solution of
\[y''+F_s'(u_k(t;s))(y-1)=0\quad\text{in }(0,\infty),\qquad y(0)-\gamma_ky'(0)=0,\]
and satisfies
\begin{align}\label{eq:4.10}
0<\partial_su_k(t;s)<1\quad\text{for }t\geq0.
\end{align}
Moreover, $\partial_su_k'(0;s)>0$, and $\displaystyle\lim_{t\to\infty}\partial_su_k(t;s)=1$ for fixed $s\in\R$ and $k$.
\item The function $G:\R\to\R$ is a smooth bijection with $G'(s)>0$ for $s\in\R$.
Moreover, $G(\phi_0^*)=0$.
At the reference bulk value, we have
\begin{equation}\label{eq:4.11}
\partial_su_k(t;\phi_0^*)=|\Omega|^{1/2}\mathscr U_k(t)\quad\text{for }t\geq0,\quad k=0,\dots,K,
\end{equation}
where $\mathscr U_k$ is the solution of \eqref{eq:3.19}.
Consequently, by \eqref{eq:3.22}, we have
\begin{align}\label{eq:4.12}
G'(\phi_0^*)=\sum_{k=0}^K|\partial\Omega_k|\,\partial_su_k'(0;\phi_0^*)=|\Omega|^{1/2}\sum_{k=0}^K\frac{|\partial\Omega_k|}{\gamma_k}\mathscr U_k(0)=|\Omega|\Lambda_1>0.
\end{align}
\item For every $c\in\R$, the following system has a unique solution $(s,b_0,\dots,b_K)\in\R^{K+2}$:
\begin{align}\label{eq:4.13}
\left\{\begin{aligned}
&b_k+\gamma_k\sgn(b_k-s)\sqrt{\frac{2}{|\Omega|}\sum_{i=1}^I m_i\left[e^{-z_i(b_k-s)}-1\right]}=\phi_{bd,k}\qquad\text{for }k=0,\dots,K,\\
&\sum_{k=0}^K\frac{|\partial\Omega_k|}{\gamma_k}(b_k-\phi_{bd,k})=c.
\end{aligned}\right.
\end{align}
Here $\sgn(0)=0$, and the solution is given by $s=G^{-1}(c)$ and $b_k=u_k(0;s)$ for $k=0,\dots,K$.
\end{enumerate}
\end{lemma}
\noindent The proof of \Cref{lemma:4.03} is given in \Cref{sec:D}.
For $c=0$, the system in part~(d) reduces to the electroneutral characterization in \cite[(3.26)--(3.27)]{2025lyu}, with $s=\phi_0^*$.

Unless stated otherwise, we assume $\theta\geq1/2$ in the rest of this subsection.
Since $m_i^\epsilon\to m_i>0$, we take $0<\epsilon\leq1$ sufficiently small that $m_i/2\leq m_i^\epsilon\leq2m_i$ for $i=1,\dots,I$.
For such $\epsilon$, let $\phi_{\epsilon,q}\in\mathcal C^\infty(\overline\Omega)$ be the solution of \eqref{eq:4.02} and \eqref{eq:1.03} given by \Cref{prop:4.02}.
With the normalization factors $A_{i,\epsilon,q}$ defined in \eqref{eq:4.02}, we define the frozen nonlinearity
\begin{align}\label{eq:4.14}
f_{\epsilon,q}(\phi):=\sum_{i=1}^I\frac{m_i^\epsilon z_i}{A_{i,\epsilon,q}}e^{-z_i\phi}\quad\text{for }\phi\in\R.
\end{align}
Then \eqref{eq:4.02} reads $-\epsilon\Delta\phi_{\epsilon,q}=f_{\epsilon,q}(\phi_{\epsilon,q})$ in $\Omega$.
Each $A_{i,\epsilon,q}$ is finite and positive because $\phi_{\epsilon,q}$ is bounded, and
\[f_{\epsilon,q}'(\phi)=-\sum_{i=1}^I\frac{m_i^\epsilon z_i^2}{A_{i,\epsilon,q}}e^{-z_i\phi}<0\quad\text{for }\phi\in\R.\]
Since the positive masses $m_i$ satisfy \eqref{eq:1.04}, both positive and negative valences occur.
Hence $\displaystyle\lim_{\phi\to\pm\infty}f_{\epsilon,q}(\phi)=\mp\infty$ and $f_{\epsilon,q}$ has a unique zero, which we denote by $\phi_{\epsilon,q}^*$.

\begin{proposition}[Uniform estimates]\label{prop:4.04}
Let $\theta\geq1/2$ be fixed.
There exist constants $M_q,\mathscr A_q,\mathscr B_q>0$, independent of $\epsilon$, such that, for all sufficiently small $\epsilon$, we have $|\phi_{\epsilon,q}^*|\leq M_q$, $\|\phi_{\epsilon,q}\|_{L^\infty(\Omega)}\leq M_q$ and
\begin{align}\label{eq:4.15}
|\phi_{\epsilon,q}(x)-\phi_{\epsilon,q}^*|+\sqrt\epsilon\,|\nabla\phi_{\epsilon,q}(x)|\leq\mathscr A_qe^{-\mathscr B_q\delta(x)/\sqrt\epsilon}\quad\text{for }x\in\overline\Omega.
\end{align}
\end{proposition}
\begin{proof}
Since $f_{\epsilon,q}$ is strictly decreasing with $f_{\epsilon,q}(\phi_{\epsilon,q}^*)=0$, the maximum principle for \eqref{eq:4.02} with the Robin condition \eqref{eq:1.03} gives
\begin{align}\label{eq:4.16}
\min\{\phi_{\epsilon,q}^*,\underline{\phi_{bd}}\}\leq\phi_{\epsilon,q}\leq\max\{\phi_{\epsilon,q}^*,\overline{\phi_{bd}}\}\quad\text{in }\overline\Omega.
\end{align}
To prove the uniform boundedness, it therefore suffices to bound $|\phi_{\epsilon,q}^*|$ independently of $\epsilon$.

Suppose first that $\phi_{\epsilon,q}^*>\overline{\phi_{bd}}$, so that $\phi_{\epsilon,q}\leq\phi_{\epsilon,q}^*$ in $\overline\Omega$ by \eqref{eq:4.16}.
Set
\[a_{i,\epsilon,q}:=\frac{m_i^\epsilon e^{-z_i\phi_{\epsilon,q}^*}}{A_{i,\epsilon,q}}=\frac{m_i^\epsilon}{\displaystyle\int_\Omega e^{-z_i(\phi_{\epsilon,q}-\phi_{\epsilon,q}^*)}\,\mathrm dx}\quad\text{for }i=1,\dots,I.\]
Since $f_{\epsilon,q}(\phi_{\epsilon,q}^*)=0$, we have $\displaystyle\sum_{z_i>0}a_{i,\epsilon,q}z_i=\sum_{z_i<0}a_{i,\epsilon,q}|z_i|$.
Moreover, for $z_i<0$, the inequality $\phi_{\epsilon,q}\leq\phi_{\epsilon,q}^*$ implies $e^{-z_i(\phi_{\epsilon,q}-\phi_{\epsilon,q}^*)}\leq1$, and hence $a_{i,\epsilon,q}\geq\frac{m_i^\epsilon}{|\Omega|}\geq\frac{m_i}{2|\Omega|}$.
With $z_+:=\min\{z_i:z_i>0\}$, the inequality $e^{-z_i(\phi-\phi_{\epsilon,q}^*)}\geq1$ for $z_i>0$ and $\phi\leq\phi_{\epsilon,q}^*$ gives
\begin{align}\label{eq:4.17}
-f_{\epsilon,q}'(\phi)&=\sum_{i=1}^Ia_{i,\epsilon,q}z_i^2e^{-z_i(\phi-\phi_{\epsilon,q}^*)}\geq z_+\sum_{z_i>0}a_{i,\epsilon,q}z_i\notag\\
&=z_+\sum_{z_i<0}a_{i,\epsilon,q}|z_i|\geq\frac{z_+}{2|\Omega|}\sum_{z_i<0}m_i|z_i|\quad\text{for }\phi\leq\phi_{\epsilon,q}^*.
\end{align}
If $\phi_{\epsilon,q}^*<\underline{\phi_{bd}}$, the same argument with $z_-:=\min\{|z_i|:z_i<0\}$ gives
\begin{equation}\label{eq:4.18}
-f_{\epsilon,q}'(\phi)\geq\frac{z_-}{2|\Omega|}\sum_{z_i>0}m_iz_i\quad\text{for }\phi\geq\phi_{\epsilon,q}^*.
\end{equation}
By \eqref{eq:1.04}, $\sum\limits_{z_i<0}m_i|z_i|=\sum\limits_{z_i>0}m_i z_i$, so \eqref{eq:4.17} and \eqref{eq:4.18} give the common lower bound $\omega_{\mathrm m}^2$, where
\begin{equation}\label{eq:4.19}
\omega_{\mathrm m}:=\left(\frac{\min\{z_+,z_-\}}{2|\Omega|}\sum_{z_i>0}m_i z_i\right)^{1/2}>0,
\end{equation}
which depends only on the valences, the masses and $|\Omega|$.
By \eqref{eq:4.02} and \eqref{eq:1.03}, the function $w_{\epsilon,q}:=\phi_{\epsilon,q}-\phi_{\epsilon,q}^*$ satisfies
\begin{align*}
&\epsilon\Delta w_{\epsilon,q}+c_{\epsilon,q}w_{\epsilon,q}=0\quad\text{in }\Omega,\\
&w_{\epsilon,q}+\gamma_k\sqrt\epsilon\,\partial_\nu w_{\epsilon,q}=\phi_{bd,k}-\phi_{\epsilon,q}^*\quad\text{on }\partial\Omega_k\quad\text{for }k=0,\dots,K,
\end{align*}
where $c_{\epsilon,q}(x):=\int_0^1f_{\epsilon,q}'(\phi_{\epsilon,q}^*+tw_{\epsilon,q}(x))\,\mathrm dt$ is continuous and negative on $\overline\Omega$.
By \eqref{eq:4.17}--\eqref{eq:4.19}, we obtain $c_{\epsilon,q}(x)\leq-\omega_{\mathrm m}^2$ for $x\in\overline\Omega$ whenever $\phi_{\epsilon,q}^*\notin[\underline{\phi_{bd}},\overline{\phi_{bd}}]$.
Choose a non-negative smooth truncation $\widetilde\delta$ of $\delta$ that equals $\delta$ near $\partial\Omega$, with $|\nabla\widetilde\delta|\leq1$ and $\Delta\widetilde\delta$ bounded in $\Omega$.
With $\mathscr B_h:=\omega_{\mathrm m}/\sqrt2$ and $\mathscr A_h:=(1+\mathscr B_h\min\limits_k\gamma_k)^{-1}\in(0,1)$, set
\[h(x):=\mathscr A_he^{-\mathscr B_h\widetilde\delta(x)/\sqrt\epsilon}\quad\text{for }x\in\overline\Omega.\]
Since $\widetilde\delta=0$ and $\partial_\nu\widetilde\delta=-1$ on $\partial\Omega$, we have $h=\mathscr A_h$ on $\partial\Omega$.
For $\phi_{\epsilon,q}^*\notin[\underline{\phi_{bd}},\overline{\phi_{bd}}]$, we have $c_{\epsilon,q}\leq-\omega_{\mathrm m}^2$, so a direct computation gives
\begin{align*}
\epsilon\Delta h+c_{\epsilon,q}h&=h\left(c_{\epsilon,q}+\mathscr B_h^2|\nabla\widetilde\delta|^2-\mathscr B_h\sqrt\epsilon\,\Delta\widetilde\delta\right)\leq0\quad\text{in }\Omega,\\
h+\gamma_k\sqrt\epsilon\,\partial_\nu h&=\mathscr A_h(1+\mathscr B_h\gamma_k)\geq1\quad\text{on }\partial\Omega_k\quad\text{for }k=0,\dots,K,
\end{align*}
for all sufficiently small $\epsilon$.
By \eqref{eq:1.16}, we have
\[\sum_{k=0}^K\frac1{\gamma_k}\int_{\partial\Omega_k}\phi_{\epsilon,q}\,\mathrm dS=\sum_{k=0}^K\frac{|\partial\Omega_k|}{\gamma_k}\phi_{bd,k}+z_{i_0}q\,\epsilon^{\theta-1/2}.\]
If $\phi_{\epsilon,q}^*>\overline{\phi_{bd}}$, applying \Cref{lemma:A.01}(a) with $c=-c_{\epsilon,q}>0$ to $(\phi_{\epsilon,q}^*-\underline{\phi_{bd}})h+w_{\epsilon,q}$ gives
\[\phi_{\epsilon,q}\geq(1-\mathscr A_h)\phi_{\epsilon,q}^*+\mathscr A_h\underline{\phi_{bd}}\quad\text{on }\partial\Omega.\]
Since $1-\mathscr A_h>0$ and $|z_{i_0}q\,\epsilon^{\theta-1/2}|\leq|z_{i_0}q|$ for $\theta\geq1/2$ and $0<\epsilon\leq1$, \eqref{eq:1.16} gives an upper bound for $\phi_{\epsilon,q}^*$ independent of $\epsilon$.
If $\phi_{\epsilon,q}^*<\underline{\phi_{bd}}$, applying \Cref{lemma:A.01}(a) to $(\overline{\phi_{bd}}-\phi_{\epsilon,q}^*)h-w_{\epsilon,q}$ gives
\[\phi_{\epsilon,q}\leq(1-\mathscr A_h)\phi_{\epsilon,q}^*+\mathscr A_h\overline{\phi_{bd}}\quad\text{on }\partial\Omega,\]
which, together with \eqref{eq:1.16}, gives a lower bound for $\phi_{\epsilon,q}^*$ independent of $\epsilon$.
Including the case $\phi_{\epsilon,q}^*\in[\underline{\phi_{bd}},\overline{\phi_{bd}}]$ and using $\min\{\phi_{\epsilon,q}^*,\underline{\phi_{bd}}\}\leq\phi_{\epsilon,q}\leq\max\{\phi_{\epsilon,q}^*,\overline{\phi_{bd}}\}$, we obtain $|\phi_{\epsilon,q}^*|\leq M_q$ and $\|\phi_{\epsilon,q}\|_{L^\infty(\Omega)}\leq M_q$ for all sufficiently small $\epsilon$, where $M_q\geq\max\limits_k|\phi_{bd,k}|>0$ depends only on $q$, $i_0$, $\Omega$ and the physical data.
Hereafter, we write $\mathcal I_q:=[-M_q,M_q]$.
Since $\|\phi_{\epsilon,q}\|_{L^\infty(\Omega)}\leq M_q$, we have $|\Omega|e^{-|z_i|M_q}\leq A_{i,\epsilon,q}\leq|\Omega|e^{|z_i|M_q}$ for $i=1,\dots,I$.
Together with $m_i/2\leq m_i^\epsilon\leq2m_i$ and \eqref{eq:4.14}, this gives
\begin{align}\label{eq:4.20}
0<c_*\leq-f_{\epsilon,q}'(\phi)\leq C_*\quad\text{for }\phi\in\mathcal I_q,
\end{align}
where $c_*$ and $C_*$ are independent of $\epsilon$.
Hence $-C_*\leq c_{\epsilon,q}\leq-c_*$ in $\overline\Omega$, and the Robin data $\phi_{bd,k}-\phi_{\epsilon,q}^*$ for $w_{\epsilon,q}$ are constant on each boundary component and bounded in absolute value by $2M_q$.
Applying \Cref{lemma:A.02} with $c=-c_{\epsilon,q}$, $c_{\min}=c_*$, $c_{\max}=C_*$, $A=0$, $B=1$ and $D=2M_q$, and using $\nabla w_{\epsilon,q}=\nabla\phi_{\epsilon,q}$, we obtain \eqref{eq:4.15} with $\mathscr A_q:=2CM_q$ and $\mathscr B_q:=B_*(c_*,1,\Omega)\in(0,1]$, where $C>0$ is the constant supplied by \Cref{lemma:A.02} and depends only on $c_*$, $C_*$, $\Omega$ and $\gamma_0,\dots,\gamma_K$.
Therefore, the proof of \Cref{prop:4.04} is complete.
\end{proof}

The next lemma compares $\phi_{\epsilon,q}$ with the shifted profiles $u_k(\cdot;\phi_{\epsilon,q}^*)$ throughout each collar, which turns the exact Robin balance \eqref{eq:1.16} into an estimate for $G(\phi_{\epsilon,q}^*)$.
\begin{lemma}[Comparison with the shifted profiles]\label{lemma:4.05}
Let $\theta\geq1/2$ be fixed.
There exists a constant $M>0$, independent of $\epsilon$, such that the following estimates hold for all sufficiently small $\epsilon$.
\begin{enumerate}[label=\normalfont(\alph*)]
\item For $i=1,\dots,I$, we have $A_{i,\epsilon,q}=|\Omega|e^{-z_i\phi_{\epsilon,q}^*}(1+\mathcal O(\sqrt\epsilon))$ as $\epsilon\to0^+$, and
\begin{equation}\label{eq:4.21}
\|f_{\epsilon,q}-F_{\phi_{\epsilon,q}^*}\|_{\mathcal C^1(\mathcal I_q)}\leq M\sqrt\epsilon.
\end{equation}
\item For $k=0,1,\dots,K$, we have
\begin{align}\label{eq:4.22}
\left\|\phi_{\epsilon,q}-u_k\bigl(\delta_k/\sqrt\epsilon;\phi_{\epsilon,q}^*\bigr)\right\|_{L^\infty(\mathcal T_k(2\delta_\Omega))}\leq M\sqrt\epsilon.
\end{align}
\item The zero $\phi_{\epsilon,q}^*$ of $f_{\epsilon,q}$ satisfies
\begin{align}\label{eq:4.23}
\left|G(\phi_{\epsilon,q}^*)-z_{i_0}q\,\epsilon^{\theta-1/2}\right|\leq M\sqrt\epsilon.
\end{align}
\end{enumerate}
Here $\mathcal I_q=[-M_q,M_q]$.
\end{lemma}
\begin{proof}
By \eqref{eq:4.15} and \Cref{lemma:A.03}, we have $\int_\Omega|\phi_{\epsilon,q}-\phi_{\epsilon,q}^*|\,\mathrm dx\leq M\sqrt\epsilon$, which implies
\[A_{i,\epsilon,q}=\int_\Omega\!e^{-z_i\phi_{\epsilon,q}}\,\mathrm dx=e^{-z_i\phi_{\epsilon,q}^*}\int_\Omega\!e^{-z_i(\phi_{\epsilon,q}-\phi_{\epsilon,q}^*)}\,\mathrm dx=|\Omega|e^{-z_i\phi_{\epsilon,q}^*}(1+\mathcal O(\sqrt\epsilon)).\]
Here we have used \Cref{prop:4.04} and the fact that $\phi\mapsto e^{-z_i\phi}$ is Lipschitz continuous on $[-2M_q,2M_q]$.
Combining this expansion with $m_i^\epsilon-m_i=\mathcal O(\epsilon^\theta)=\mathcal O(\sqrt\epsilon)$ and the definitions \eqref{eq:4.03} and \eqref{eq:4.14}, we obtain \eqref{eq:4.21}.

For part~(b), we define
\[\bar\phi_{k,\epsilon,q}(x):=\phi_{\epsilon,q}(x)-u_k\bigl(\delta_k(x)/\sqrt\epsilon;\phi_{\epsilon,q}^*\bigr)\quad\text{for }x\in\mathcal T_k(2\delta_\Omega)\text{ and }k=0,1,\dots,K.\]
By \eqref{eq:4.02} and \eqref{eq:4.04}, $\bar\phi_{k,\epsilon,q}$ satisfies
\begin{align*}
&\epsilon\Delta\bar\phi_{k,\epsilon,q}+\bar c_{k,\epsilon,q}\bar\phi_{k,\epsilon,q}=\bar g_{k,\epsilon,q}\quad\text{in }\mathcal T_k(2\delta_\Omega),\\
&\bar\phi_{k,\epsilon,q}+\gamma_k\sqrt\epsilon\,\partial_\nu\bar\phi_{k,\epsilon,q}=0\quad\text{on }\partial\Omega_k,
\end{align*}
where
\begin{align*}
&\bar c_{k,\epsilon,q}:=\int_0^1f_{\epsilon,q}'\left(u_k(\delta_k/\sqrt\epsilon;\phi_{\epsilon,q}^*)+\tau\bar\phi_{k,\epsilon,q}\right)\,\mathrm d\tau,\\
&\bar g_{k,\epsilon,q}:=\left(F_{\phi_{\epsilon,q}^*}-f_{\epsilon,q}\right)\left(u_k(\delta_k/\sqrt\epsilon;\phi_{\epsilon,q}^*)\right)-\sqrt\epsilon\,(\Delta\delta_k)u_k'(\delta_k/\sqrt\epsilon;\phi_{\epsilon,q}^*).
\end{align*}
For $s\in\mathcal I_q$, both $s$ and $\phi_{bd,k}$ belong to $\mathcal I_q$, so \Cref{lemma:4.03}(a) gives $u_k(t;s)\in\mathcal I_q$ for $t\geq0$.
Taking $s=\phi_{\epsilon,q}^*$, we obtain $\bar c_{k,\epsilon,q}\leq-c_*<0$ by \eqref{eq:4.20}.
The boundedness of $\Delta\delta_k$, \eqref{eq:4.09} and \eqref{eq:4.21} give $|\bar g_{k,\epsilon,q}|\leq M\sqrt\epsilon$.
On $\{\delta_k=2\delta_\Omega\}$, the exponential estimates \eqref{eq:4.09} and \eqref{eq:4.15} imply $|\bar\phi_{k,\epsilon,q}|\leq M\sqrt\epsilon$.
Applying the maximum principle in \Cref{lemma:A.01}(c) with $c=-\bar c_{k,\epsilon,q}$ to $M\sqrt\epsilon\pm\bar\phi_{k,\epsilon,q}$ for a sufficiently large constant $M$ independent of $\epsilon$, we obtain \eqref{eq:4.22}.

Finally, we substitute $\phi_{\epsilon,q}=u_k(0;\phi_{\epsilon,q}^*)+\bar\phi_{k,\epsilon,q}$ on $\partial\Omega_k$ into \eqref{eq:1.16}.
Using the Robin condition in \eqref{eq:4.04}, the definition \eqref{eq:4.05} of $G$ and \eqref{eq:4.22}, we obtain
\[\left|G(\phi_{\epsilon,q}^*)-z_{i_0}q\,\epsilon^{\theta-1/2}\right|\leq\sum_{k=0}^K\frac1{\gamma_k}\int_{\partial\Omega_k}|\bar\phi_{k,\epsilon,q}|\,\mathrm dS\leq M\sqrt\epsilon.\]
Therefore, the proof of \Cref{lemma:4.05} is complete.
\end{proof}

At the critical scale $\theta=1/2$, \eqref{eq:4.23} determines the bulk value and the leading layer profiles.
We set
\begin{align}\label{eq:4.24}
\phi_{0,q}^*:=G^{-1}(z_{i_0}q),
\end{align}
which is the unique value of $s$ determined by \eqref{eq:4.13} with $c=z_{i_0}q$.
\begin{proposition}[Leading asymptotics at the critical scale]\label{prop:4.06}
Let $\theta=1/2$, and let $\phi_{0,q}^*$ be given by \eqref{eq:4.24}.
Then there exists a constant $M>0$, independent of $\epsilon$, such that
\begin{align}\label{eq:4.25}
|\phi_{\epsilon,q}^*-\phi_{0,q}^*|\leq M\sqrt\epsilon\quad\text{for all sufficiently small }\epsilon.
\end{align}
Moreover, for every $k=0,1,\dots,K$ and every fixed $T>0$, we have
\begin{align}\label{eq:4.26}
\phi_{\epsilon,q}(p-t\sqrt\epsilon\nu_p)\longrightarrow u_k(t;\phi_{0,q}^*)=:u_{k,q}(t)\quad\text{as }\epsilon\to0^+,
\end{align}
uniformly for $p\in\partial\Omega_k$ and $0\leq t\leq T$.
\end{proposition}
\begin{proof}
By \eqref{eq:4.23} with $\theta=1/2$ and \eqref{eq:4.24}, we have $|G(\phi_{\epsilon,q}^*)-G(\phi_{0,q}^*)|\leq M\sqrt\epsilon$, which implies $\phi_{\epsilon,q}^*\to\phi_{0,q}^*$ as $\epsilon\to0^+$ by the continuity of $G^{-1}$ (cf. \Cref{lemma:4.03}(c)).
In particular, $\phi_{0,q}^*\in\mathcal I_q$.
Since $G'$ is continuous and positive on the compact interval $\mathcal I_q$ by \Cref{lemma:4.03}(c), the mean value theorem gives \eqref{eq:4.25}.
For $p\in\partial\Omega_k$, $0\leq t\leq T$ and $x=p-t\sqrt\epsilon\nu_p$, we have $\delta_k(x)=t\sqrt\epsilon$ by \eqref{eq:2.08} for all sufficiently small $\epsilon$, so \eqref{eq:4.10}, \eqref{eq:4.22} and \eqref{eq:4.25} give
\[\left|\phi_{\epsilon,q}(x)-u_k(t;\phi_{0,q}^*)\right|\leq\left|\phi_{\epsilon,q}(x)-u_k(t;\phi_{\epsilon,q}^*)\right|+|\phi_{\epsilon,q}^*-\phi_{0,q}^*|\leq M\sqrt\epsilon,\]
which implies \eqref{eq:4.26}.
Therefore, the proof of \Cref{prop:4.06} is complete.
\end{proof}

\subsection{\texorpdfstring{Proof of \Cref{theorem:02}}{Proof of Theorem 2}}\label{sec:4.3}

In what follows, we write $f_{0,q}:=F_{\phi_{0,q}^*}$ for the nonlinearity \eqref{eq:4.03} at $s=\phi_{0,q}^*$.
\begin{proof}[Proof of \Cref{theorem:02}(i)]
\Cref{prop:4.04} gives the uniform bound in $L^\infty(\Omega)$ and the global exponential estimate \eqref{eq:1.18}.
With \eqref{eq:4.25} established, we now derive the second-order bulk and boundary-layer expansions and the full gradient expansion under the assumption $\theta=1/2$.
For the second-order terms of $\phi_{\epsilon,q}$, we define
\begin{equation}\label{eq:4.27}
\psi_{k,\epsilon,q}(x):=\frac{\phi_{\epsilon,q}(x)-u_{k,q}(\delta_k(x)/\sqrt\epsilon)}{\sqrt\epsilon}\quad\text{for }x\in\mathcal T_k(2\delta_\Omega)\text{ and }k=0,1,\dots,K.
\end{equation}
By \eqref{eq:4.02} and \eqref{eq:4.04}, $\psi_{k,\epsilon,q}$ satisfies
\begin{align*}
&\epsilon\Delta\psi_{k,\epsilon,q}+c_{k,\epsilon,q}\psi_{k,\epsilon,q}=g_{k,\epsilon,q}\quad\text{in }\mathcal T_k(2\delta_\Omega),\\
&\psi_{k,\epsilon,q}+\gamma_k\sqrt\epsilon\,\partial_\nu\psi_{k,\epsilon,q}=0\quad\text{on }\partial\Omega_k,
\end{align*}
where
\begin{align*}
&c_{k,\epsilon,q}:=\int_0^1f_{\epsilon,q}'\left(u_{k,q}(\delta_k/\sqrt\epsilon)+\tau\sqrt\epsilon\,\psi_{k,\epsilon,q}\right)\,\mathrm d\tau,\\
&g_{k,\epsilon,q}:=\frac{f_{0,q}(u_{k,q}(\delta_k/\sqrt\epsilon))-f_{\epsilon,q}(u_{k,q}(\delta_k/\sqrt\epsilon))}{\sqrt\epsilon}-(\Delta\delta_k)u_{k,q}'(\delta_k/\sqrt\epsilon)\quad\text{in }\mathcal T_k(2\delta_\Omega).
\end{align*}
By \eqref{eq:4.10}, \eqref{eq:4.22} and \eqref{eq:4.25}, we have $\|\psi_{k,\epsilon,q}\|_{L^\infty(\mathcal T_k(2\delta_\Omega))}\leq M$.

To prove \eqref{eq:1.17}, \eqref{eq:1.19} and \eqref{eq:1.20}, we pass to the limit in the equation for $\psi_{k,\epsilon,q}$, which requires an expansion of $f_{\epsilon,q}$ to the order $\sqrt\epsilon$.
By \eqref{eq:4.25}, every sequence tending to zero has a subsequence, still denoted by $\epsilon$, such that
\begin{align}\label{eq:4.28}
\lim_{\epsilon\to0^+}\frac{\phi_{\epsilon,q}^*-\phi_{0,q}^*}{\sqrt\epsilon}=\phi_{1,q}^*,
\end{align}
where $\phi_{1,q}^*\in\R$ may depend on the chosen subsequence.
We will show in \Cref{claim:06} that $\phi_{1,q}^*$ is independent of the choice of the sequence and is given by \eqref{eq:4.37}, which implies \eqref{eq:1.17}.
Now we first expand the normalization factors $A_{i,\epsilon,q}$.
By \eqref{eq:4.02}, \eqref{eq:2.13} with $s=\sqrt\epsilon\,t$ and the disjointness of the collars $\mathcal T_k(2\delta_\Omega)$, we have
\begin{align*}
\frac{e^{z_i\phi_{\epsilon,q}^*}A_{i,\epsilon,q}-|\Omega|}{\sqrt\epsilon}&=\int_\Omega\frac{e^{-z_i(\phi_{\epsilon,q}(x)-\phi_{\epsilon,q}^*)}-1}{\sqrt\epsilon}\,\mathrm dx\\
&=\sum_{k=0}^K\int_{\partial\Omega_k}\int_0^{2\delta_\Omega/\sqrt\epsilon}\left[e^{-z_i(\phi_{\epsilon,q}(p-t\sqrt\epsilon\,\nu_p)-\phi_{\epsilon,q}^*)}-1\right]J_{k,p}(\sqrt\epsilon\,t)\,\mathrm dt\,\mathrm dS_p\\
&\quad+\int_{\Omega\setminus\bigcup_{k=0}^K\mathcal T_k(2\delta_\Omega)}\frac{e^{-z_i(\phi_{\epsilon,q}(x)-\phi_{\epsilon,q}^*)}-1}{\sqrt\epsilon}\,\mathrm dx.
\end{align*}
By \Cref{prop:4.04}, we have
\[\left|e^{-z_i(\phi_{\epsilon,q}(x)-\phi_{\epsilon,q}^*)}-1\right|\leq Me^{-\mathscr B_q\delta(x)/\sqrt\epsilon}\quad\text{for }x\in\overline\Omega.\]
Hence the last integral is bounded by $M|\Omega|\epsilon^{-1/2}e^{-2\mathscr B_q\delta_\Omega/\sqrt\epsilon}$, which tends to zero as $\epsilon\to0^+$, and the integrands of the collar integrals, extended by zero for $t>2\delta_\Omega/\sqrt\epsilon$, are bounded by $Me^{-\mathscr B_qt}$.
By \eqref{eq:4.26}, \eqref{eq:4.25} and $J_{k,p}(0)=1$, these integrands converge to $e^{-z_i(u_{k,q}(t)-\phi_{0,q}^*)}-1$ for each fixed $t\geq0$, uniformly for $p\in\partial\Omega_k$.
Dominated convergence gives
\[\lim_{\epsilon\to0^+}\frac{e^{z_i\phi_{\epsilon,q}^*}A_{i,\epsilon,q}-|\Omega|}{\sqrt\epsilon}=\sum_{k=0}^K|\partial\Omega_k|\int_0^\infty\left[e^{-z_i(u_{k,q}(t)-\phi_{0,q}^*)}-1\right]\,\mathrm dt.\]
Together with \eqref{eq:4.28}, we obtain
\[A_{i,\epsilon,q}=|\Omega|e^{-z_i\phi_{0,q}^*}\left[1-\sqrt\epsilon\left(z_i\phi_{1,q}^*+\frac1{|\Omega|}\sum_{k=0}^K|\partial\Omega_k|\int_0^\infty\left[1-e^{-z_i(u_{k,q}(t)-\phi_{0,q}^*)}\right]\,\mathrm dt\right)+o(\sqrt\epsilon)\right],\]
where the integrals converge absolutely by \eqref{eq:4.09}.
Taking reciprocals and substituting \eqref{eq:4.01} at $\theta=1/2$ into \eqref{eq:4.14}, we have
\begin{align}\label{eq:4.29}
f_{\epsilon,q}=f_{0,q}+\sqrt\epsilon\,f_{1,q}+o(\sqrt\epsilon)\quad\text{in }\mathcal C^1(\mathcal I_q)\text{ as }\epsilon\to0^+,
\end{align}
where
\begin{align}
f_{1,q}(\phi)&:=-\phi_{1,q}^*f_{0,q}'(\phi)+\widehat f_{1,q}(\phi),\label{eq:4.30}\\
\widehat f_{1,q}(\phi)&:=\frac1{|\Omega|}\left[z_{i_0}q\,e^{-z_{i_0}(\phi-\phi_{0,q}^*)}+\sum_{i=1}^I\widehat m_{i,q}z_ie^{-z_i(\phi-\phi_{0,q}^*)}\right],\label{eq:4.31}\\
\widehat m_{i,q}&:=\frac{m_i}{|\Omega|}\sum_{k=0}^K|\partial\Omega_k|\int_0^\infty\left[1-e^{-z_i(u_{k,q}(t)-\phi_{0,q}^*)}\right]\,\mathrm dt\quad\text{for }i=1,\dots,I.\label{eq:4.32}
\end{align}
To determine the limits of the second-order profiles at infinity, we need the following claim.
\begin{claim}\label{claim:04}$\widehat f_{1,q}(\phi_{0,q}^*)=0$.
\end{claim}
\begin{proof}[Proof of \Cref{claim:04}]
By \eqref{eq:1.04}, \eqref{eq:4.03}--\eqref{eq:4.05}, \eqref{eq:4.09} and \eqref{eq:4.31}--\eqref{eq:4.32}, we have
\begin{align*}
\widehat f_{1,q}(\phi_{0,q}^*)&=\frac1{|\Omega|}\left[z_{i_0}q+\sum_{k=0}^K|\partial\Omega_k|\int_0^\infty\frac1{|\Omega|}\sum_{i=1}^Im_iz_i\left[1-e^{-z_i(u_{k,q}(t)-\phi_{0,q}^*)}\right]\,\mathrm dt\right]\\
&=\frac1{|\Omega|}\left[z_{i_0}q-\sum_{k=0}^K|\partial\Omega_k|\int_0^\infty f_{0,q}(u_{k,q}(t))\,\mathrm dt\right]\\
&=\frac1{|\Omega|}\left[z_{i_0}q+\sum_{k=0}^K|\partial\Omega_k|\int_0^\infty u_{k,q}''(t)\,\mathrm dt\right]\\
&=\frac1{|\Omega|}\left[z_{i_0}q-\sum_{k=0}^K|\partial\Omega_k|u_{k,q}'(0)\right]=\frac{z_{i_0}q-G(\phi_{0,q}^*)}{|\Omega|}=0.
\end{align*}
The last equality follows from \eqref{eq:4.24}.
Hence this completes the proof.
\end{proof}

For $p\in\partial\Omega_k$, we use \eqref{eq:2.08} and set $\mathscr W_{k,p,\epsilon,q}(z):=\psi_{k,\epsilon,q}(\Psi_p(\sqrt\epsilon\,z))$ for $z\in\overline B^+_{b/\sqrt\epsilon}$.
By \eqref{eq:2.09}--\eqref{eq:2.10}, $\mathscr W_{k,p,\epsilon,q}$ satisfies
\begin{equation}\label{eq:4.33}
\begin{aligned}
&\sum_{i,j=1}^da_{ij}(z)\partial_{z^i}\partial_{z^j}\mathscr W_{k,p,\epsilon,q}+\sum_{j=1}^db_j(z)\partial_{z^j}\mathscr W_{k,p,\epsilon,q}+\left(c_{k,\epsilon,q}\circ\Psi_p(\sqrt\epsilon\,\cdot)\right)\mathscr W_{k,p,\epsilon,q}=g_{k,\epsilon,q}\circ\Psi_p(\sqrt\epsilon\,\cdot)\quad\text{in }B^+_{b/\sqrt\epsilon},\\
&\mathscr W_{k,p,\epsilon,q}-\gamma_k\partial_{z^d}\mathscr W_{k,p,\epsilon,q}=0\quad\text{on }\overline B^+_{b/\sqrt\epsilon}\cap\partial\R^d_+.
\end{aligned}
\end{equation}
By \eqref{eq:4.25}, $\phi_{0,q}^*$ is the limit of points in the closed interval $\mathcal I_q$, so the profile $u_{k,q}=u_k(\cdot;\phi_{0,q}^*)$ also takes values in $\mathcal I_q$.
In the rescaled variables, the gradient estimate \eqref{eq:4.15} bounds the first derivatives of $\phi_{\epsilon,q}\circ\Psi_p(\sqrt\epsilon\,\cdot)$ uniformly on each fixed half-ball.
The exponential formula \eqref{eq:4.14} bounds $f_{\epsilon,q}''$ uniformly on $\mathcal I_q$, and \eqref{eq:4.29} bounds $(f_{\epsilon,q}-f_{0,q})/\sqrt\epsilon$ in $\mathcal C^1(\mathcal I_q)$ along the chosen subsequence.
Together with \eqref{eq:4.09} and the smoothness of $\delta_k$ in the collar, these bounds give uniform Lipschitz bounds for the rescaled coefficients $c_{k,\epsilon,q}$ and sources $g_{k,\epsilon,q}$ on each fixed half-ball.
Thus \eqref{eq:2.11}--\eqref{eq:2.12}, the uniform bound for $\mathscr W_{k,p,\epsilon,q}$ and the local Robin Schauder estimate applied to \eqref{eq:4.33} give uniform $\mathcal C^{2,\beta}$ bounds there for every $0<\beta<1$ (cf. the corresponding second-order profile in \cite[Lemma~3.14]{2025lyu}).
Fix $0<\alpha<1$ and take $\beta\in(\alpha,1)$.
For each fixed $p\in\partial\Omega_k$, a diagonal argument gives a further subsequence, still denoted by $\epsilon$, along which $\mathscr W_{k,p,\epsilon,q}$ converges in $\mathcal C^{2,\alpha}(\overline B_R^+)$ for every fixed $R>0$.
By \eqref{eq:4.09}, \eqref{eq:4.29} and \Cref{lemma:B.01}, we have, uniformly on compact subsets of $\overline\R^d_+$,
\begin{align*}
&c_{k,\epsilon,q}\circ\Psi_p(\sqrt\epsilon\,\cdot)\longrightarrow f_{0,q}'(u_{k,q}(z^d)),\\
&g_{k,\epsilon,q}\circ\Psi_p(\sqrt\epsilon\,\cdot)\longrightarrow(d-1)H(p)u_{k,q}'(z^d)-f_{1,q}(u_{k,q}(z^d)).
\end{align*}
Each limit $\mathscr W_{k,p,q}$ is bounded and satisfies
\begin{align*}
&\Delta\mathscr W_{k,p,q}+f_{0,q}'(u_{k,q}(z^d))\mathscr W_{k,p,q}=(d-1)H(p)u_{k,q}'(z^d)-f_{1,q}(u_{k,q}(z^d))\quad\text{in }\R_+^d,\\
&\mathscr W_{k,p,q}-\gamma_k\partial_{z^d}\mathscr W_{k,p,q}=0\quad\text{on }\partial\R_+^d.
\end{align*}
In the sum for $-f_{0,q}'(\phi)$ from \eqref{eq:4.03}, retaining the positive-valence terms for $\phi\leq\phi_{0,q}^*$ and the negative-valence terms for $\phi\geq\phi_{0,q}^*$ gives $-f_{0,q}'(\phi)\geq2\omega_{\mathrm m}^2$ by \eqref{eq:1.04} and \eqref{eq:4.19}.
Uniqueness among bounded solutions now follows from the barrier argument after \eqref{eq:3.40}, using $\eta\sum_{\ell=1}^d\cosh(\omega_{\mathrm m}z^\ell)$ with $\eta>0$.
This barrier grows in every direction, so boundedness suffices in the maximum principle on expanding half-balls.
Every tangential translate of $\mathscr W_{k,p,q}$ solves the same problem, so $\mathscr W_{k,p,q}$ depends only on $z^d$ and is independent of the further subsequence.
Writing $t=z^d$, we obtain
\begin{align*}
&\mathscr W_{k,p,q}''+f_{0,q}'(u_{k,q})\mathscr W_{k,p,q}=(d-1)H(p)u_{k,q}'-f_{1,q}(u_{k,q})\quad\text{for }t>0,\\
&\mathscr W_{k,p,q}(0)-\gamma_k\mathscr W_{k,p,q}'(0)=0,\\
&\lim_{t\to\infty}\mathscr W_{k,p,q}(t)=\phi_{1,q}^*.
\end{align*}
By \eqref{eq:4.30}, we have $(d-1)H(p)u_{k,q}'-f_{1,q}(u_{k,q})=\phi_{1,q}^*f_{0,q}'(u_{k,q})+R_{k,p,q}$ with $R_{k,p,q}:=(d-1)H(p)u_{k,q}'-\widehat f_{1,q}(u_{k,q})$.
By \eqref{eq:4.09} and \Cref{claim:04}, $R_{k,p,q}$ decays exponentially as $t\to\infty$.
Since $\mathscr W_{k,p,q}$ is bounded, \Cref{lemma:A.04}(b) with $\ell=\phi_{1,q}^*$ gives the limit at infinity.

To identify $\mathscr W_{k,p,q}$, for $k=0,1,\dots,K$, let $v_{k,q}$ and $w_{k,q}$ be the unique bounded solutions of
\begin{align}
&v_{k,q}''+f_{0,q}'(u_{k,q})v_{k,q}=u_{k,q}'\quad\text{for }t>0,\qquad v_{k,q}(0)-\gamma_kv_{k,q}'(0)=0,\qquad\lim_{t\to\infty}v_{k,q}(t)=0,\label{eq:4.34}\\
&w_{k,q}''+f_{0,q}'(u_{k,q})w_{k,q}=-f_{1,q}(u_{k,q})\quad\text{for }t>0,\qquad w_{k,q}(0)-\gamma_kw_{k,q}'(0)=0,\qquad\lim_{t\to\infty}w_{k,q}(t)=\phi_{1,q}^*,\label{eq:4.35}
\end{align}
where existence, uniqueness and the limits at infinity follow from \Cref{lemma:A.04}, \eqref{eq:4.30} and \Cref{claim:04}, since $u_{k,q}$ takes values in a compact interval on which $-f_{0,q}'$ is bounded below by a positive constant.
\begin{claim}\label{claim:05}
For $k=0,\dots,K$ and $p\in\partial\Omega_k$, we have
\[\mathscr W_{k,p,q}(t)=(d-1)H(p)v_{k,q}(t)+w_{k,q}(t)\quad\text{for }t\geq0.\]
\end{claim}
\begin{proof}[Proof of \Cref{claim:05}]
By linearity, $(d-1)H(p)v_{k,q}+w_{k,q}$ satisfies the three conditions imposed on $\mathscr W_{k,p,q}$, so the uniqueness in \Cref{lemma:A.04}(a) gives the identity.
This completes the proof of \Cref{claim:05}.
\end{proof}
Since every subsequential limit along the sequence in \eqref{eq:4.28} has been identified, the same compactness argument with varying boundary points, together with the continuity of $H$, gives, for every fixed $R>0$,
\begin{equation}\label{eq:4.36}
\sup_{p\in\partial\Omega_k}\left\|\mathscr W_{k,p,\epsilon,q}-(d-1)H(p)v_{k,q}(z^d)-w_{k,q}(z^d)\right\|_{\mathcal C^{2,\alpha}(\overline B_R^+)}\longrightarrow0.
\end{equation}
Restricting \eqref{eq:4.36} to $z=te_d$, we obtain \eqref{eq:1.19} along the chosen sequence.
Moreover, \eqref{eq:4.36} gives
\[\nabla_z\mathscr W_{k,p,\epsilon,q}(te_d)=\big[(d-1)H(p)v_{k,q}'(t)+w_{k,q}'(t)\big]e_d+o(1)\]
uniformly in $p$ and $0\leq t\leq T$, and the chain-rule argument for \eqref{eq:1.14} in \Cref{sec:3.3}, with $D\Psi_p(0,t\sqrt\epsilon)^{-\top}e_d=-\nu_p$, proves \eqref{eq:1.20} along the chosen sequence, including the tangential $o(1)$ remainder.

It remains to show that $\phi_{1,q}^*$ does not depend on the chosen sequence.
For this purpose, set $\Theta_{k,q}(t):=\partial_su_k(t;\phi_{0,q}^*)$ for $k=0,\dots,K$ and $t\geq0$, and let $\widehat w_{k,q}$ be the unique bounded solution of
\[\widehat w_{k,q}''(t)+f_{0,q}'(u_{k,q}(t))\widehat w_{k,q}(t)=-\widehat f_{1,q}(u_{k,q}(t))\quad\text{for }t>0,\qquad\widehat w_{k,q}(0)-\gamma_k\widehat w_{k,q}'(0)=0,\qquad\lim_{t\to\infty}\widehat w_{k,q}(t)=0,\]
where existence, uniqueness and the limit at infinity follow from \Cref{lemma:A.04} and \Cref{claim:04}.
\begin{claim}\label{claim:06}
We have
\begin{align}\label{eq:4.37}
\phi_{1,q}^*=\frac{\displaystyle(d-1)\sum_{k=0}^K\mathscr H_k\int_0^\infty\!u_{k,q}'\left(1-\Theta_{k,q}\right)\mathrm dt-\sum_{k=0}^K|\partial\Omega_k|\int_0^\infty\!\widehat f_{1,q}(u_{k,q})\left(1-\Theta_{k,q}\right)\mathrm dt}{\displaystyle\sum_{k=0}^K|\partial\Omega_k|\,\Theta_{k,q}'(0)}.
\end{align}
\end{claim}
\begin{proof}[Proof of \Cref{claim:06}]
By \eqref{eq:1.16}, \eqref{eq:4.04}, \eqref{eq:4.27} with $\delta_k=0$ on $\partial\Omega_k$, and \eqref{eq:4.24}, we have
\[\sum_{k=0}^K\frac1{\gamma_k}\int_{\partial\Omega_k}\psi_{k,\epsilon,q}\,\mathrm dS=\frac1{\sqrt\epsilon}\left[\sum_{k=0}^K\frac1{\gamma_k}\int_{\partial\Omega_k}(\phi_{\epsilon,q}-\phi_{bd,k})\,\mathrm dS-\sum_{k=0}^K|\partial\Omega_k|u_{k,q}'(0)\right]=\frac{z_{i_0}q-G(\phi_{0,q}^*)}{\sqrt\epsilon}=0.\]
Passing to the limit along the chosen sequence by \eqref{eq:4.36}, and using the homogeneous Robin conditions of $v_{k,q}$ and $w_{k,q}$ at $t=0$ and $\int_{\partial\Omega_k}H\,\mathrm dS=\mathscr H_k$, we obtain
\begin{align}\label{eq:4.38}
(d-1)\sum_{k=0}^K\mathscr H_kv_{k,q}'(0)+\sum_{k=0}^K|\partial\Omega_k|w_{k,q}'(0)=0.
\end{align}
By \Cref{lemma:4.03}(b), the parameter derivative $\Theta_{k,q}$ satisfies
\[\Theta_{k,q}''+f_{0,q}'(u_{k,q})\Theta_{k,q}=f_{0,q}'(u_{k,q})\quad\text{for }t>0,\qquad\Theta_{k,q}(0)-\gamma_k\Theta_{k,q}'(0)=0,\qquad\lim_{t\to\infty}\Theta_{k,q}(t)=1,\]
so, by \eqref{eq:4.30}, linearity and the uniqueness in \Cref{lemma:A.04}(a), we have
\begin{align}\label{eq:4.39}
w_{k,q}=\phi_{1,q}^*\,\Theta_{k,q}+\widehat w_{k,q}\quad\text{for }k=0,\dots,K.
\end{align}
Differentiating \eqref{eq:4.05} gives $\displaystyle G'(\phi_{0,q}^*)=\sum_{k=0}^K|\partial\Omega_k|\Theta_{k,q}'(0)$, which is positive by \Cref{lemma:4.03}(c).
Substituting \eqref{eq:4.39} into \eqref{eq:4.38} therefore gives
\[(d-1)\sum_{k=0}^K\mathscr H_kv_{k,q}'(0)+\phi_{1,q}^*G'(\phi_{0,q}^*)+\sum_{k=0}^K|\partial\Omega_k|\widehat w_{k,q}'(0)=0.\]
By \eqref{eq:A.02} with $S=u_{k,q}'$ and $S=-\widehat f_{1,q}(u_{k,q})$, we have
\[v_{k,q}'(0)=-\int_0^\infty\!u_{k,q}'\left(1-\Theta_{k,q}\right)\mathrm dt\quad\text{and}\quad\widehat w_{k,q}'(0)=\int_0^\infty\!\widehat f_{1,q}(u_{k,q})\left(1-\Theta_{k,q}\right)\mathrm dt,\]
which gives \eqref{eq:4.37}.
Hence we complete the proof of \Cref{claim:06}.
\end{proof}

We are now in a position to complete the proof of \Cref{theorem:02}(i).
The quotient $(\phi_{\epsilon,q}^*-\phi_{0,q}^*)/\sqrt\epsilon$ is bounded by \eqref{eq:4.25}, and by \Cref{claim:06}, its limit along any convergent subsequence is the right-hand side of \eqref{eq:4.37}, which does not depend on the subsequence.
Hence the limit \eqref{eq:4.28} holds along every sequence tending to zero, which gives \eqref{eq:1.17}.
Since \eqref{eq:1.19}--\eqref{eq:1.20} hold along any sequence satisfying \eqref{eq:4.28}, they also hold along every sequence tending to zero.

Since $G(\phi_{0,q}^*)=z_{i_0}q\neq0=G(\phi_0^*)$, we have $\phi_{0,q}^*\neq\phi_0^*$.
The estimates \eqref{eq:4.15} and \eqref{eq:4.25} imply that $\phi_{\epsilon,q}\to\phi_{0,q}^*$ locally uniformly in $\Omega$.
Combining this with \eqref{eq:2.06}--\eqref{eq:2.07}, we obtain $\displaystyle\lim_{\epsilon\to0^+}\|\phi_{\epsilon,q}-\phi_\epsilon\|_{L^\infty(\Omega')}=|\phi_{0,q}^*-\phi_0^*|>0$ for every $\Omega'\subset\subset\Omega$.
By \Cref{lemma:4.03}(c), $G$ is a smooth bijection of $\R$ onto $\R$ with $G'>0$ and $G(\phi_0^*)=0$.
By \eqref{eq:4.24}, \eqref{eq:4.12} and the inverse function theorem, we have
\[\phi_{0,q}^*-\phi_0^*=\frac{z_{i_0}q}{|\Omega|\Lambda_1}+\mathcal O(q^2)\quad\text{as }q\to0.\]
Therefore, the proof of \Cref{theorem:02}(i) is complete.
\end{proof}
With \eqref{eq:2.20} at $t=0$ in place of \eqref{eq:4.36}, the flux identity \eqref{eq:4.38} and the decomposition \eqref{eq:4.39} also hold at $q=0$, where $\phi_{0,q}^*=\phi_0^*$, $u_{k,q}=u_k$, $\Theta_{k,q}=\Theta_k$ and $\widehat f_{1,q}=\widehat f_1$.
Substitution into \eqref{eq:4.38} and use of \eqref{eq:A.02} give \eqref{eq:2.22}, since $\sum_{k=0}^K|\partial\Omega_k|\Theta_k'(0)>0$ by \Cref{lemma:A.04}(b), including when some $u_k$ are constant.

We next prove \Cref{theorem:02}(ii).
On each collar, the proof compares $\phi_{\epsilon,q}$ and $\phi_\epsilon$ with the profiles $u_k(\cdot;\phi_{\epsilon,q}^*)$ and $u_k$ through \eqref{eq:4.22} and \eqref{eq:2.21}, and outside the collars it compares them with the bulk values $\phi_{\epsilon,q}^*$ and $\phi_\epsilon^*$ through \eqref{eq:4.15} and \eqref{eq:2.06}.
The estimate \eqref{eq:4.23} determines $\phi_{\epsilon,q}^*-\phi_0^*$, and \eqref{eq:4.10} gives $|u_k(\cdot;\phi_{\epsilon,q}^*)-u_k|\leq|\phi_{\epsilon,q}^*-\phi_0^*|$.

\begin{proof}[Proof of \Cref{theorem:02}(ii)]
Let $\theta>1/2$ be fixed.
The uniform bound in $L^\infty(\Omega)$ follows from \Cref{prop:4.04}.
By \eqref{eq:4.23}, we have $G(\phi_{\epsilon,q}^*)=\epsilon^{\theta-1/2}z_{i_0}q+\mathcal O(\sqrt\epsilon)\to0=G(\phi_0^*)$ as $\epsilon\to0^+$, which implies $\phi_{\epsilon,q}^*\to\phi_0^*$ by \Cref{lemma:4.03}(c).
Since $G'(\phi_0^*)=|\Omega|\Lambda_1>0$ by \eqref{eq:4.12}, the mean value theorem gives
\begin{align}\label{eq:4.40}
\phi_{\epsilon,q}^*-\phi_0^*=\frac{\epsilon^{\theta-1/2}z_{i_0}q+\mathcal O(\sqrt\epsilon)}{|\Omega|\Lambda_1}\left(1+o(1)\right).
\end{align}
On each collar $\mathcal T_k(2\delta_\Omega)$, the estimates \eqref{eq:2.21}, \eqref{eq:4.10} and \eqref{eq:4.22} give
\[|\phi_{\epsilon,q}-\phi_\epsilon|\leq\left|\phi_{\epsilon,q}-u_k\bigl(\delta_k/\sqrt\epsilon;\phi_{\epsilon,q}^*\bigr)\right|+\left|\phi_{\epsilon,q}^*-\phi_0^*\right|+\left|u_k\bigl(\delta_k/\sqrt\epsilon\bigr)-\phi_\epsilon\right|\leq\left|\phi_{\epsilon,q}^*-\phi_0^*\right|+M\sqrt\epsilon.\]
In $\Omega\setminus\bigcup_{k=0}^K\mathcal T_k(2\delta_\Omega)$, we have $\delta>2\delta_\Omega$, so \eqref{eq:2.06}--\eqref{eq:2.07} and \eqref{eq:4.15} give $|\phi_{\epsilon,q}-\phi_\epsilon|\leq|\phi_{\epsilon,q}^*-\phi_0^*|+M\sqrt\epsilon$ for all sufficiently small $\epsilon$.
Together with \eqref{eq:4.40}, we obtain
\[\left\|\phi_{\epsilon,q}-\phi_\epsilon\right\|_{L^\infty(\Omega)}\leq\left|\phi_{\epsilon,q}^*-\phi_0^*\right|+M\sqrt\epsilon\leq M_{q,\theta}\left(\epsilon^{\theta-1/2}+\sqrt\epsilon\right)\]
for some constant $M_{q,\theta}>0$ independent of $\epsilon$, which is \eqref{eq:1.21}.
For $1/2<\theta<1$, we have $\sqrt\epsilon=o(\epsilon^{\theta-1/2})$, and \eqref{eq:4.40} gives $\phi_{\epsilon,q}^*-\phi_0^*=\frac{z_{i_0}q}{|\Omega|\Lambda_1}\,\epsilon^{\theta-1/2}\left(1+o(1)\right)$.
By \eqref{eq:2.06}--\eqref{eq:2.07} and \eqref{eq:4.15}, we have $\phi_{\epsilon,q}-\phi_\epsilon=\phi_{\epsilon,q}^*-\phi_0^*+\mathcal O(\sqrt\epsilon)$ uniformly on every $\Omega'\subset\subset\Omega$, which implies the interior asymptotics in part~(ii).
Therefore, the proof of \Cref{theorem:02}(ii) is complete.
\end{proof}

Finally, we deduce \Cref{theorem:02}(iii) for $0<\theta<1/2$ directly from the exact Robin balance \eqref{eq:1.16} established in \Cref{prop:4.02}.
\begin{proof}[Proof of \Cref{theorem:02}(iii)]
Here we let $0<\theta<1/2$ be fixed.
By \eqref{eq:1.16} and the triangle inequality, we have
\[|z_{i_0}q|\epsilon^{\theta-1/2}\leq\sum_{k=0}^K\frac{|\partial\Omega_k|}{\gamma_k}\left(|\phi_{bd,k}|+\|\phi_{\epsilon,q}\|_{L^\infty(\partial\Omega)}\right),\]
which implies \eqref{eq:1.22}, since $\epsilon^{\theta-1/2}\to\infty$ as $\epsilon\to0^+$.
Therefore, the proof of \Cref{theorem:02}(iii) is complete.
\end{proof}

\subsection{\texorpdfstring{Proof of \Cref{theorem:03}}{Proof of Theorem 3}}\label{sec:4.4}

In this subsection, we restore the permanent charge $\rho_{\mathrm f}$ in \eqref{eq:1.02}, keep the total concentrations $m$ electroneutral, and prove \Cref{theorem:03}.
For every $\rho_{\mathrm f}\in L^\infty(\Omega)$, the existence and uniqueness of $\phi_{\epsilon,\rho}$ and the exact Robin balance \eqref{eq:1.23} follow from \Cref{prop:4.02}.
For part~(i), where $\rho_{\mathrm f}=\sqrt\epsilon\,\bar\rho$, we set
\begin{align}\label{eq:4.41}
\phi_{0,\rho}^*:=G^{-1}(\bar\rho|\Omega|),
\end{align}
which is the unique value of $s$ determined by \eqref{eq:4.13} with $c=\bar\rho|\Omega|$.
We write $f_{0,\rho}:=F_{\phi_{0,\rho}^*}$ for the nonlinearity \eqref{eq:4.03} at $s=\phi_{0,\rho}^*$.
The frozen nonlinearity includes the permanent charge:
\begin{align}\label{eq:4.42}
f_{\epsilon,\rho}(\phi):=\sqrt\epsilon\,\bar\rho+\sum_{i=1}^I\frac{m_iz_i}{A_{i,\epsilon,\rho}}e^{-z_i\phi}\quad\text{for }\phi\in\R,
\end{align}
where $\displaystyle A_{i,\epsilon,\rho}:=\int_\Omega\!e^{-z_i\phi_{\epsilon,\rho}}\,\mathrm dx$ for $i=1,\dots,I$.
The proofs of \Cref{prop:4.04} and \Cref{lemma:4.05} apply to $f_{\epsilon,\rho}$, with \eqref{eq:1.23} in place of \eqref{eq:1.16}, and give the uniform bound, the exponential estimate \eqref{eq:1.25}, the rate \eqref{eq:4.45} for the bulk value and the collar estimates \eqref{eq:4.46}.
The second-order expansions then follow as in the proof of \Cref{theorem:02}(i), where the constant charge enters through the additive term $\bar\rho$ of the forcing function \eqref{eq:4.49}, and the coefficient $\phi_{1,\rho}^*$ is given by \eqref{eq:4.54}.
Parts~(ii) and~(iii) are proved as in the proofs of \Cref{theorem:02}(ii) and~(iii).

\begin{proof}[Proof of \Cref{theorem:03}]
Applying \Cref{prop:4.02} with $\widetilde m=m$ and the given permanent charge $\rho_{\mathrm f}$ gives the unique solution $\phi_{\epsilon,\rho}\in H^2(\Omega)\cap L^\infty(\Omega)$ for every $\epsilon>0$.
If $\rho_{\mathrm f}\in\mathcal C^\infty(\overline\Omega)$, then $\phi_{\epsilon,\rho}\in\mathcal C^\infty(\overline\Omega)$.
Since $\sum_{i=1}^Im_iz_i=0$ by \eqref{eq:1.04}, \eqref{eq:4.07} reduces to \eqref{eq:1.23}.

Hereafter, we assume that $\rho_{\mathrm f}=\epsilon^\theta\bar\rho$ with $\theta>0$ and a constant $\bar\rho\in\R\setminus\{0\}$.
For part~(i), the solution $\phi_{\epsilon,\rho}$ satisfies $-\epsilon\Delta\phi_{\epsilon,\rho}=f_{\epsilon,\rho}(\phi_{\epsilon,\rho})$ in $\Omega$ with the frozen nonlinearity of \eqref{eq:4.42}, which includes the constant $\sqrt\epsilon\,\bar\rho$.
Since \eqref{eq:1.04} and $m_i>0$ imply that both positive and negative $z_i$ occur, $f_{\epsilon,\rho}$ is smooth and strictly decreasing with limits $\mp\infty$ at $\pm\infty$, and $\phi_{\epsilon,\rho}^*$ denotes its unique zero.
The proof of \Cref{prop:4.04} applies to $\phi_{\epsilon,\rho}$, with $\phi_{\epsilon,\rho}^*$, $f_{\epsilon,\rho}$, $m$ and \eqref{eq:1.23} in place of $\phi_{\epsilon,q}^*$, $f_{\epsilon,q}$, $m^\epsilon$ and \eqref{eq:1.16}.
The constant $\sqrt\epsilon\,\bar\rho$ does not appear in $f_{\epsilon,\rho}'$, and the right-hand side of \eqref{eq:1.23} is $\bar\rho|\Omega|$, which is independent of $\epsilon$.
Hence the only step that changes is the use of the relation $f_{\epsilon,\rho}(\phi_{\epsilon,\rho}^*)=0$ in the derivation of \eqref{eq:4.17}--\eqref{eq:4.18}.
With $a_{i,\epsilon,\rho}:=m_ie^{-z_i\phi_{\epsilon,\rho}^*}/A_{i,\epsilon,\rho}$, this relation reads $\displaystyle\sum_{z_i>0}a_{i,\epsilon,\rho}z_i=\sum_{z_i<0}a_{i,\epsilon,\rho}|z_i|-\sqrt\epsilon\,\bar\rho$.
If $\phi_{\epsilon,\rho}^*>\overline{\phi_{bd}}$, then $a_{i,\epsilon,\rho}\geq m_i/|\Omega|$ for $z_i<0$, as in the proof of \Cref{prop:4.04}, which implies
\[\sum_{z_i>0}a_{i,\epsilon,\rho}z_i\geq\frac1{|\Omega|}\sum_{z_i<0}m_i|z_i|-\sqrt\epsilon\,|\bar\rho|\geq\frac1{2|\Omega|}\sum_{z_i<0}m_i|z_i|\]
for all sufficiently small $\epsilon$, and hence the lower bound in \eqref{eq:4.17} holds for $f_{\epsilon,\rho}$.
The case $\phi_{\epsilon,\rho}^*<\underline{\phi_{bd}}$ is similar and gives \eqref{eq:4.18}.
Hence there exists $M_\rho\geq\max\limits_k|\phi_{bd,k}|$, independent of $\epsilon$, such that $|\phi_{\epsilon,\rho}^*|+\|\phi_{\epsilon,\rho}\|_{L^\infty(\Omega)}\leq M_\rho$ for all sufficiently small $\epsilon$, and the global exponential estimate \eqref{eq:1.25} holds.
We set $\mathcal I_\rho:=[-M_\rho,M_\rho]$.
The proof of \Cref{lemma:4.05} applies with the same replacements and with $\mathcal I_\rho$ in place of $\mathcal I_q$.
In part~(a), the difference $f_{\epsilon,\rho}-F_{\phi_{\epsilon,\rho}^*}$ contains the additional constant $\sqrt\epsilon\,\bar\rho$, whose $\mathcal C^1(\mathcal I_\rho)$ norm is $\sqrt\epsilon\,|\bar\rho|$ since its derivative vanishes, so \eqref{eq:4.21} holds for $f_{\epsilon,\rho}$.
Parts~(b) and~(c) then give
\begin{align}
&\left\|\phi_{\epsilon,\rho}-u_k\bigl(\delta_k/\sqrt\epsilon;\phi_{\epsilon,\rho}^*\bigr)\right\|_{L^\infty(\mathcal T_k(2\delta_\Omega))}\leq M\sqrt\epsilon\quad\text{for }k=0,1,\dots,K,\label{eq:4.43}\\
&\left|G(\phi_{\epsilon,\rho}^*)-\bar\rho|\Omega|\right|\leq M\sqrt\epsilon.\label{eq:4.44}
\end{align}
As in the proof of \Cref{prop:4.06}, \eqref{eq:4.41} and \eqref{eq:4.44} give $\phi_{\epsilon,\rho}^*\to\phi_{0,\rho}^*$ and
\begin{align}\label{eq:4.45}
|\phi_{\epsilon,\rho}^*-\phi_{0,\rho}^*|\leq M\sqrt\epsilon.
\end{align}
Writing $u_{k,\rho}(t):=u_k(t;\phi_{0,\rho}^*)$ and using \eqref{eq:4.10}, \eqref{eq:4.43} and \eqref{eq:4.45}, we obtain
\begin{align}\label{eq:4.46}
\left\|\phi_{\epsilon,\rho}-u_{k,\rho}\bigl(\delta_k/\sqrt\epsilon\bigr)\right\|_{L^\infty(\mathcal T_k(2\delta_\Omega))}\leq M\sqrt\epsilon\quad\text{for }k=0,1,\dots,K,
\end{align}
which gives the leading layer profiles $u_{k,\rho}$ stated in part~(i).

By \eqref{eq:4.45}, every sequence $\epsilon\to0^+$ has a subsequence along which $(\phi_{\epsilon,\rho}^*-\phi_{0,\rho}^*)/\sqrt\epsilon$ converges to some $\phi_{1,\rho}^*\in\R$.
Along this subsequence, the collar integration argument for \eqref{eq:4.29}, applied to the normalization factors in \eqref{eq:4.42} using \eqref{eq:1.25} and \eqref{eq:4.45}--\eqref{eq:4.46}, gives
\begin{equation}\label{eq:4.47}
f_{\epsilon,\rho}=f_{0,\rho}+\sqrt\epsilon\,f_{1,\rho}+o(\sqrt\epsilon)\quad\text{in }\mathcal C^1(\mathcal I_\rho).
\end{equation}
The masses in \eqref{eq:4.42} are fixed and the permanent charge contributes $\sqrt\epsilon\,\bar\rho$, so the coefficients are
\begin{align}
f_{1,\rho}(\phi)&:=-\phi_{1,\rho}^*f_{0,\rho}'(\phi)+\widehat f_{1,\rho}(\phi),\label{eq:4.48}\\
\widehat f_{1,\rho}(\phi)&:=\bar\rho+\frac1{|\Omega|}\sum_{i=1}^I\widehat m_{i,\rho}z_ie^{-z_i(\phi-\phi_{0,\rho}^*)},\label{eq:4.49}\\
\widehat m_{i,\rho}&:=\frac{m_i}{|\Omega|}\sum_{k=0}^K|\partial\Omega_k|\int_0^\infty\!\left[1-e^{-z_i(u_{k,\rho}(t)-\phi_{0,\rho}^*)}\right]\,\mathrm dt\quad\text{for }i=1,\dots,I.\label{eq:4.50}
\end{align}
By electroneutrality \eqref{eq:1.04}, the profile equation \eqref{eq:4.04} and the decay in \eqref{eq:4.09}, evaluation at the bulk value gives
\begin{equation}\label{eq:4.51}
\widehat f_{1,\rho}(\phi_{0,\rho}^*)=\bar\rho+\frac1{|\Omega|}\sum_{k=0}^K|\partial\Omega_k|\int_0^\infty\!u_{k,\rho}''(t)\,\mathrm dt
=\bar\rho-\frac{G(\phi_{0,\rho}^*)}{|\Omega|}=0,
\end{equation}
where the last equality follows from \eqref{eq:4.41}.

For each $k$, let $v_{k,\rho}$ and $w_{k,\rho}$ be the unique bounded solutions of
\begin{align}
&v_{k,\rho}''+f_{0,\rho}'(u_{k,\rho})v_{k,\rho}=u_{k,\rho}'\quad\text{for }t>0,\qquad v_{k,\rho}(0)-\gamma_kv_{k,\rho}'(0)=0,\qquad\lim_{t\to\infty}v_{k,\rho}(t)=0,\label{eq:4.52}\\
&w_{k,\rho}''+f_{0,\rho}'(u_{k,\rho})w_{k,\rho}=-f_{1,\rho}(u_{k,\rho})\quad\text{for }t>0,\qquad w_{k,\rho}(0)-\gamma_kw_{k,\rho}'(0)=0,\qquad\lim_{t\to\infty}w_{k,\rho}(t)=\phi_{1,\rho}^*.\label{eq:4.53}
\end{align}
Existence, uniqueness and the limits at infinity follow from \Cref{lemma:A.04}, \eqref{eq:4.09}, \eqref{eq:4.48} and \eqref{eq:4.51}.
By \eqref{eq:4.45} and \Cref{lemma:4.03}(a), $\mathcal I_\rho$ contains the ranges of the profiles $u_{k,\rho}$.
On the collar $\mathcal T_k(2\delta_\Omega)$, set $\psi_{k,\epsilon,\rho}:=(\phi_{\epsilon,\rho}-u_{k,\rho}(\delta_k/\sqrt\epsilon))/\sqrt\epsilon$.
By \eqref{eq:4.46}, $\psi_{k,\epsilon,\rho}$ is uniformly bounded, and \eqref{eq:1.25} and \eqref{eq:4.47} give the coefficient and source bounds used in the compactness argument for \eqref{eq:4.36}.
The same uniqueness argument identifies the rescaled limit of $\psi_{k,\epsilon,\rho}$ as $(d-1)H(p)v_{k,\rho}(z^d)+w_{k,\rho}(z^d)$, with convergence in $\mathcal C^1$ on each fixed closed half-ball uniformly for $p\in\partial\Omega_k$.
Restriction to $z=te_d$ and the chain rule for the coordinates in \eqref{eq:2.08} therefore give both \eqref{eq:1.26} and the full gradient expansion \eqref{eq:1.27} uniformly for $p\in\partial\Omega_k$ and $0\leq t\leq T$ along the chosen subsequence, for every fixed $T>0$.

To determine $\phi_{1,\rho}^*$, set $\Theta_{k,\rho}(t):=\partial_su_k(t;\phi_{0,\rho}^*)$.
By the Robin conditions in \eqref{eq:4.04}, the leading profiles contribute $G(\phi_{0,\rho}^*)$ to the boundary integral in \eqref{eq:1.23}, so \eqref{eq:4.41} gives
\[
\sum_{k=0}^K\frac1{\gamma_k}\int_{\partial\Omega_k}\psi_{k,\epsilon,\rho}\,\mathrm dS
=\frac{\bar\rho|\Omega|-G(\phi_{0,\rho}^*)}{\sqrt\epsilon}=0.
\]
Passing to the limit and applying the trace identity \eqref{eq:A.02} to $v_{k,\rho}$ and $w_{k,\rho}-\phi_{1,\rho}^*\Theta_{k,\rho}$ as in the proof of \Cref{claim:06}, we obtain
\begin{equation}\label{eq:4.54}
\phi_{1,\rho}^*=\frac{\displaystyle(d-1)\sum_{k=0}^K\mathscr H_k\int_0^\infty\!u_{k,\rho}'\left(1-\Theta_{k,\rho}\right)\,\mathrm dt-\sum_{k=0}^K|\partial\Omega_k|\int_0^\infty\!\widehat f_{1,\rho}(u_{k,\rho})\left(1-\Theta_{k,\rho}\right)\,\mathrm dt}{\displaystyle\sum_{k=0}^K|\partial\Omega_k|\,\Theta_{k,\rho}'(0)}.
\end{equation}
The denominator is $G'(\phi_{0,\rho}^*)>0$ by \eqref{eq:4.05} and \Cref{lemma:4.03}(c), and every term on the right is independent of the subsequence.
Thus all subsequential limits of the bounded bulk quotient coincide, which proves \eqref{eq:1.24} and shows that the profiles in \eqref{eq:4.52}--\eqref{eq:4.53} do not depend on the subsequence.
Since every sequence tending to zero has a subsequence with these same uniform expansions, \eqref{eq:1.26}--\eqref{eq:1.27} hold as $\epsilon\to0^+$.

Since $G(\phi_{0,\rho}^*)=\bar\rho|\Omega|\neq0=G(\phi_0^*)$, we have $\phi_{0,\rho}^*\neq\phi_0^*$.
The estimates \eqref{eq:1.25} and \eqref{eq:4.45} imply that $\phi_{\epsilon,\rho}\to\phi_{0,\rho}^*$ locally uniformly in $\Omega$.
Combining this with \eqref{eq:2.06}--\eqref{eq:2.07}, we obtain $\displaystyle\lim_{\epsilon\to0^+}\|\phi_{\epsilon,\rho}-\phi_\epsilon\|_{L^\infty(\Omega')}=|\phi_{0,\rho}^*-\phi_0^*|>0$ for every $\Omega'\subset\subset\Omega$.
Moreover, $G$ is smooth on $\R$ with $G'(\phi_0^*)=|\Omega|\Lambda_1>0$ by \Cref{lemma:4.03}(c) and \eqref{eq:4.12}.
The inverse function theorem then gives $\phi_{0,\rho}^*-\phi_0^*=\bar\rho/\Lambda_1+\mathcal O(\bar\rho^2)$ as $\bar\rho\to0$.
Hence this finalizes the proof of part~(i).

For part~(ii), let $\theta>1/2$ and let $\phi_{\epsilon,\rho}^*$ now denote the unique zero of the frozen nonlinearity of \eqref{eq:4.42} with $\epsilon^\theta\bar\rho$ in place of $\sqrt\epsilon\,\bar\rho$.
The proofs of \Cref{prop:4.04} and \Cref{lemma:4.05} apply as in part~(i), since $|\epsilon^\theta\bar\rho|\leq\sqrt\epsilon\,|\bar\rho|$ and the right-hand side $\epsilon^{\theta-1/2}\bar\rho|\Omega|$ of \eqref{eq:1.23} is bounded for $0<\epsilon\leq1$.
Hence the solutions are bounded uniformly in $L^\infty(\Omega)$, the estimates \eqref{eq:1.25} and \eqref{eq:4.43} hold, and
\begin{align}\label{eq:4.55}
\left|G(\phi_{\epsilon,\rho}^*)-\epsilon^{\theta-1/2}\bar\rho|\Omega|\right|\leq M\sqrt\epsilon.
\end{align}
As in the proof of \Cref{theorem:02}(ii), with \eqref{eq:1.25}, \eqref{eq:4.43} and \eqref{eq:4.55} in place of \eqref{eq:4.15}, \eqref{eq:4.22} and \eqref{eq:4.23}, we obtain
\[\left\|\phi_{\epsilon,\rho}-\phi_\epsilon\right\|_{L^\infty(\Omega)}\leq\left|\phi_{\epsilon,\rho}^*-\phi_0^*\right|+M\sqrt\epsilon\leq M_{\rho,\theta}\left(\epsilon^{\theta-1/2}+\sqrt\epsilon\right)\]
for some constant $M_{\rho,\theta}>0$ independent of $\epsilon$.
For $1/2<\theta<1$, the same argument gives $\phi_{\epsilon,\rho}^*-\phi_0^*=\frac{\bar\rho}{\Lambda_1}\,\epsilon^{\theta-1/2}\left(1+o(1)\right)$ and $\phi_{\epsilon,\rho}-\phi_\epsilon=\phi_{\epsilon,\rho}^*-\phi_0^*+\mathcal O(\sqrt\epsilon)$ uniformly on every $\Omega'\subset\subset\Omega$, which implies the interior asymptotics in part~(ii).
Thus, the proof of part~(ii) is complete.

For part~(iii), let $0<\theta<1/2$.
By \eqref{eq:1.23} and the triangle inequality, we have
\[|\bar\rho||\Omega|\epsilon^{\theta-1/2}\leq\sum_{k=0}^K\frac{|\partial\Omega_k|}{\gamma_k}\left(|\phi_{bd,k}|+\|\phi_{\epsilon,\rho}\|_{L^\infty(\partial\Omega)}\right),\]
as in the proof of \Cref{theorem:02}(iii).
Subtracting the boundary-data term and dividing by $\sum_{k=0}^K|\partial\Omega_k|/\gamma_k>0$ gives the lower bound in part~(iii), which tends to infinity since $\theta<1/2$ and $\bar\rho\neq0$.
Therefore, the proof of \Cref{theorem:03} is complete.
\end{proof}

\section{Application to the Poisson--Nernst--Planck system}\label{sec:5}

We prove \Cref{theorem:04,theorem:05} for the Poisson--Nernst--Planck (PNP) system \eqref{eq:1.28}--\eqref{eq:1.30} with the Robin condition \eqref{eq:1.03}, using the notation of \Cref{sec:1.4}.
We return to the equilibrium with potential $\phi_\epsilon$, taking $\rho_{\mathrm f}=0$ and prescribing species masses that satisfy \eqref{eq:1.04}.
The no-flux flow preserves these masses by \eqref{eq:1.31}, and we use the two spectral scales of $L_\epsilon$ at this equilibrium to estimate the soft and orthogonal components of the potential perturbation separately.

For the linearized flow, the mass constraints and the Poisson equation yield \eqref{eq:5.16}, which identifies $2\mathcal E^{\mathrm{lin}}+Q_\epsilon[\psi]$ with the weighted variance of the electrochemical potentials.
Since the equilibrium density ratios are bounded by $\beta$, the weighted Poincar\'e inequality then gives \eqref{eq:1.42}.
The energy identity $\frac{\mathrm d}{\mathrm dt}\mathcal E^{\mathrm{lin}}=-\mathcal D^{\mathrm{lin}}$ converts this estimate into exponential energy decay and an exponentially weighted time-integrated bound for $Q_\epsilon[\psi]$.
For the pointwise estimate in \Cref{theorem:04}(iii), we use the spectral representation of the linearized flow.

For the nonlinear flow under \ref{A1} and \ref{A2}, the inequalities \eqref{eq:5.32} and \eqref{eq:5.33} replace the variance identity and yield the entropy-production bounds \eqref{eq:1.46} and \eqref{eq:5.30}.
The same argument using $\frac{\mathrm d}{\mathrm dt}\mathcal E=-\mathcal D$ gives the nonlinear energy and time-integrated estimates.
For both flows, \eqref{eq:5.06} gives the bounds for the two potential components.
After introducing the setting and common estimates in \Cref{sec:5.1,sec:5.2}, we prove \Cref{theorem:04,theorem:05} in \Cref{sec:5.3,sec:5.4}, respectively.

\subsection{Weak formulation and steady states}\label{sec:5.1}

In terms of the electrochemical potentials $\mu_i=\log c_i+z_i\phi$, \eqref{eq:1.28} and \eqref{eq:1.30} become
\begin{equation}\label{eq:5.01}
\partial_tc_i=\nabla\cdot\left(c_i\nabla\mu_i\right)\quad\text{in }\Omega,\qquad c_i\partial_\nu\mu_i=0\quad\text{on }\partial\Omega,\quad i=1,\dots,I.
\end{equation}
The equilibrium electrochemical potentials are $\mu_i^\circ:=\log c_{i,\epsilon}+z_i\phi_\epsilon=\log(m_i/A_{i,\epsilon})$ by \eqref{eq:1.32}.
For each species, $\max\limits_{\overline\Omega}c_{i,\epsilon}/\min\limits_{\overline\Omega}c_{i,\epsilon}\leq\beta$, since the normalization factor cancels in this ratio.
By \eqref{eq:1.32}, the averages in \eqref{eq:1.05} are the means weighted by the equilibrium densities:
\begin{align}\label{eq:5.02}
\langle v\rangle_{i,\epsilon}=A_{i,\epsilon}^{-1}\int_\Omega e^{-z_i\phi_\epsilon}v\,\mathrm dx=m_i^{-1}\int_\Omega c_{i,\epsilon}v\,\mathrm dx\quad\text{for }v\in L^2(\Omega).
\end{align}
We write $\displaystyle\rho:=\sum_{i=1}^Iz_ic_i$ for the ionic charge density and put the Poisson equation \eqref{eq:1.29} and the Robin condition \eqref{eq:1.03} in weak form at each time $t>0$:
\begin{equation}\label{eq:5.03}
a_\epsilon[\phi,v]=\langle\rho,v\rangle_{L^2(\Omega)}+\sum_{k=0}^K\frac{\sqrt\epsilon}{\gamma_k}\phi_{bd,k}\int_{\partial\Omega_k}\!v\,\mathrm dS_x\quad\text{for }v\in H^1(\Omega).
\end{equation}
For each fixed $\epsilon>0$, the Lax--Milgram theorem and \Cref{lemma:4.01} give a unique solution for every $\rho\in L^2(\Omega)$, and the map $\rho\mapsto\phi$ is affine.
In \eqref{eq:5.03}, only $\phi$ and $\rho$ depend on $t$, since the boundary data $\phi_{bd,k}$ are independent of time.

The linearized system \eqref{eq:1.36}--\eqref{eq:1.39} follows from \eqref{eq:5.01} and \eqref{eq:5.03}, since $\nabla\mu_i^\circ=0$ and the boundary term in \eqref{eq:5.03} is fixed.
Its Poisson equation \eqref{eq:1.37} and Robin condition \eqref{eq:1.39} are understood in the weak form
\begin{align}\label{eq:5.04}
a_\epsilon[\psi,v]=\left\langle\sum_{i=1}^Iz_ic_i^{\mathrm{lin}},v\right\rangle_{L^2(\Omega)}\quad\text{for }v\in H^1(\Omega),
\end{align}
and the variational form of \eqref{eq:1.36} and \eqref{eq:1.38} is specified in \Cref{sec:5.3}.

\begin{proposition}[Steady states and nondegeneracy]\label{prop:5.01}
Let $\epsilon>0$.
\begin{enumerate}[label=\normalfont(\alph*)]
\item Let $c_i,\phi\in\mathcal C^2(\overline\Omega)$ with $c_i>0$ in $\overline\Omega$ and $\int_\Omega c_i\,\mathrm dx=m_i$ for $i=1,\dots,I$.
Then $(c,\phi)$ is a steady state of \eqref{eq:1.28}--\eqref{eq:1.30} and \eqref{eq:1.03} if and only if $\phi=\phi_\epsilon$ and $c_i=c_{i,\epsilon}$, where $\phi_\epsilon$ is the solution of the CCPB problem \eqref{eq:1.02}--\eqref{eq:1.03} and $c_{i,\epsilon}$ is the normalized Boltzmann density \eqref{eq:1.32}.
\item The stationary form of the linearized system \eqref{eq:1.36}--\eqref{eq:1.39} at $(c_\epsilon,\phi_\epsilon)$, under the mass constraints $\langle c_{i,\epsilon}\sigma_i,1\rangle_{L^2(\Omega)}=0$ for $i=1,\dots,I$, has trivial kernel.
Thus the steady state is nondegenerate.
Under these constraints, the stationary linearized system \eqref{eq:1.36}--\eqref{eq:1.39} reduces to $L_\epsilon\psi=0$, and $L_\epsilon$ is invertible because $\lambda_1(\epsilon)>0$ by \Cref{prop:3.01}.
\end{enumerate}
\end{proposition}
\begin{proof}For part~(a), suppose that $(c,\phi)$ is a steady state.
Testing the stationary equation $\nabla\cdot(c_i\nabla\mu_i)=0$ with $\mu_i$ and using the boundary condition in \eqref{eq:5.01} gives $\int_\Omega c_i|\nabla\mu_i|^2\,\mathrm dx=0$.
Since $c_i>0$ in $\overline\Omega$ and $\Omega$ is connected, $\mu_i$ is a constant.
Hence $c_i=a_ie^{-z_i\phi}$ with $a_i>0$, and $\int_\Omega c_i\,\mathrm dx=m_i$ forces $a_i=m_i/A_i[\phi]$.
Substituting into the Poisson equation \eqref{eq:1.29}, we find that $\phi$ solves \eqref{eq:1.02}--\eqref{eq:1.03} with $\rho_{\mathrm f}=0$, so \Cref{prop:4.02} gives $\phi=\phi_\epsilon$ and hence $c_i=c_{i,\epsilon}$.
The converse is immediate, since $\mu_i^\circ$ is constant and therefore $c_{i,\epsilon}\nabla\mu_i^\circ=0$ in \eqref{eq:5.01}.
This completes the proof of part~(a).

For part~(b), write $c_i=c_{i,\epsilon}(1+\sigma_i)$ and $\phi=\phi_\epsilon+\psi$.
Then the stationary form of \eqref{eq:1.36} and the boundary condition \eqref{eq:1.38} give
\[\nabla\cdot\left(c_{i,\epsilon}\nabla\mu_i^{\mathrm{lin}}\right)=0\quad\text{in }\Omega,\qquad\partial_\nu\mu_i^{\mathrm{lin}}=0\quad\text{on }\partial\Omega,\quad i=1,\dots,I.\]
Testing with $\mu_i^{\mathrm{lin}}$ gives $\int_\Omega c_{i,\epsilon}|\nabla\mu_i^{\mathrm{lin}}|^2\,\mathrm dx=0$.
Since $c_{i,\epsilon}>0$ in $\overline\Omega$ by \eqref{eq:1.32} and $\Omega$ is connected, $\mu_i^{\mathrm{lin}}=\sigma_i+z_i\psi$ is a constant.
Taking the $c_{i,\epsilon}$-weighted mean of $\mu_i^{\mathrm{lin}}=\sigma_i+z_i\psi$, we obtain $\mu_i^{\mathrm{lin}}=z_i\langle\psi\rangle_{i,\epsilon}$ by \eqref{eq:5.02} and the constraint $\langle c_{i,\epsilon}\sigma_i,1\rangle_{L^2(\Omega)}=0$, and hence $\sigma_i=z_i(\langle\psi\rangle_{i,\epsilon}-\psi)$.
Thus $c_i^{\mathrm{lin}}=c_{i,\epsilon}\sigma_i=-z_ic_{i,\epsilon}\left(\psi-\langle\psi\rangle_{i,\epsilon}\right)$, so that \eqref{eq:5.02} and \eqref{eq:5.04} give
\[0=a_\epsilon[\psi,v]+\sum_{i=1}^Iz_i^2\int_\Omega\!c_{i,\epsilon}\left(\psi-\langle\psi\rangle_{i,\epsilon}\right)v\,\mathrm dx=a_\epsilon[\psi,v]+\sum_{i=1}^Im_iz_i^2\left(\langle\psi v\rangle_{i,\epsilon}-\langle\psi\rangle_{i,\epsilon}\langle v\rangle_{i,\epsilon}\right)\quad\text{for}~v\in H^1(\Omega),\]
which by \eqref{eq:3.05} is the weak form of $L_\epsilon\psi=0$.
Taking $v=\psi$ gives $Q_\epsilon[\psi]=0$, and hence $\psi=0$, since $\lambda_1(\epsilon)>0$ by \Cref{prop:3.01} and \eqref{eq:3.52}.
Then $\sigma_i=z_i(\langle\psi\rangle_{i,\epsilon}-\psi)=0$ for $i=1,\dots,I$.
Therefore the stationary form of \eqref{eq:1.36}--\eqref{eq:1.39} under the mass constraints has only the solution $\sigma_i=\psi=0$, which completes the proof of part~(b).
\end{proof}

\subsection{Poincar\'e, spectral and decay estimates}\label{sec:5.2}

We collect the weighted Poincar\'e inequality, the spectral estimate and the differential inequality used in the proofs of \Cref{theorem:04,theorem:05}.
By \eqref{eq:5.02}, the quadratic form \eqref{eq:3.01} can be written as
\begin{equation}\label{eq:5.05}
Q_\epsilon[\psi]=a_\epsilon[\psi]+\sum_{i=1}^Iz_i^2\int_\Omega c_{i,\epsilon}\left(\psi-\langle\psi\rangle_{i,\epsilon}\right)^2\,\mathrm dx\quad\text{for }\psi\in H^1(\Omega).
\end{equation}

\begin{lemma}[Weighted Poincar\'e inequality]\label{lemma:5.02}
Let $w\in L^\infty(\Omega)$ satisfy $0<\underline w\leq w\leq\overline w$ in $\Omega$, and let $u\in H^1(\Omega)$ have the $w$-weighted mean $\bar u_w:=\langle wu,1\rangle_{L^2(\Omega)}/\langle w,1\rangle_{L^2(\Omega)}$.
Then
\[\int_\Omega\!w|\nabla u|^2\,\mathrm dx\geq\frac{\underline w}{C_P\overline w}\int_\Omega\!w(u-\bar u_w)^2\,\mathrm dx.\]
\end{lemma}
\begin{proof}Writing $\displaystyle u_\Omega:=|\Omega|^{-1}\int_\Omega u\,\mathrm dx$ and using the Poincar\'e--Wirtinger inequality $\|u-u_\Omega\|_{L^2(\Omega)}^2\leq C_P\|\nabla u\|_{L^2(\Omega)}^2$, whose smallest constant is the constant $C_P$ of \Cref{sec:1.4}, we get
\[\int_\Omega\!w|\nabla u|^2\,\mathrm dx\geq\underline w\|\nabla u\|_{L^2(\Omega)}^2\geq\frac{\underline w}{C_P}\|u-u_\Omega\|_{L^2(\Omega)}^2\geq\frac{\underline w}{C_P\overline w}\int_\Omega\!w(u-u_\Omega)^2\,\mathrm dx\geq\frac{\underline w}{C_P\overline w}\int_\Omega\!w(u-\bar u_w)^2\,\mathrm dx.\]
Here the last inequality follows from the fact that the $w$-weighted mean minimizes $\kappa\mapsto\int_\Omega w(u-\kappa)^2\,\mathrm dx$.
This completes the proof.
\end{proof}

\begin{lemma}[Spectral estimate for $Q_\epsilon$]\label{lemma:5.03}
For $\psi\in H^1(\Omega)$, the soft and orthogonal components $P\psi:=\langle\psi,\psi_{1,\epsilon}\rangle_{L^2(\Omega)}\psi_{1,\epsilon}$ and $P^\perp\psi:=\psi-P\psi$ satisfy
\begin{align}\label{eq:5.06}
Q_\epsilon[\psi]\geq\lambda_1(\epsilon)\|P\psi\|_{L^2(\Omega)}^2+\lambda_2(\epsilon)\|P^\perp\psi\|_{L^2(\Omega)}^2.
\end{align}
\end{lemma}
\begin{proof}We have $P\psi,P^\perp\psi\in H^1(\Omega)$, since $\psi_{1,\epsilon}\in\mathcal C^\infty(\overline\Omega)$ by \Cref{prop:3.02}.
By \eqref{eq:3.05} with $u=\psi_{1,\epsilon}$, we have $Q_\epsilon[\psi_{1,\epsilon},v]=\lambda_1(\epsilon)\langle\psi_{1,\epsilon},v\rangle_{L^2(\Omega)}$ for $v\in H^1(\Omega)$.
Taking $v=P^\perp\psi$ and $v=\psi_{1,\epsilon}$, where $\|\psi_{1,\epsilon}\|_{L^2(\Omega)}=1$, we obtain $Q_\epsilon[P\psi,P^\perp\psi]=0$ and $Q_\epsilon[P\psi]=\lambda_1(\epsilon)\|P\psi\|_{L^2(\Omega)}^2$.
Hence the bilinearity of $Q_\epsilon$ gives $Q_\epsilon[\psi]=\lambda_1(\epsilon)\|P\psi\|_{L^2(\Omega)}^2+Q_\epsilon[P^\perp\psi]$.
The characterization \eqref{eq:3.53} of $\lambda_2(\epsilon)$, applied to $P^\perp\psi$, and the homogeneity of $Q_\epsilon$ give $Q_\epsilon[P^\perp\psi]\geq\lambda_2(\epsilon)\|P^\perp\psi\|_{L^2(\Omega)}^2$, which implies \eqref{eq:5.06}.
This completes the proof of \Cref{lemma:5.03}.
\end{proof}

\begin{lemma}[Decay from an entropy-production inequality]\label{lemma:5.04}
Let $t_0\geq0$, $a>0$, $b\geq0$ and $\psi\in\mathcal C((t_0,\infty);H^1(\Omega))$.
Suppose that $y:[t_0,\infty)\to[0,\infty)$ is continuous on $[t_0,\infty)$ and differentiable on $(t_0,\infty)$.
If
\begin{align}\label{eq:5.07}
\frac{\mathrm d}{\mathrm dt}y(t)\leq-ay(t)-bQ_\epsilon[\psi(t)]\quad\text{for}~t>t_0,
\end{align}
then
\begin{align}
&y(t)\leq e^{-a(t-t_0)}y(t_0)\quad\text{for}~t\geq t_0,\label{eq:5.08}\\
&\int_{t_0}^\infty\!b\,e^{a(s-t_0)}\bigl(\lambda_1(\epsilon)\|P\psi(s)\|_{L^2(\Omega)}^2+\lambda_2(\epsilon)\|P^\perp\psi(s)\|_{L^2(\Omega)}^2\bigr)\,\mathrm ds\leq\int_{t_0}^\infty\!b\,e^{a(s-t_0)}Q_\epsilon[\psi(s)]\,\mathrm ds\leq y(t_0).\label{eq:5.09}
\end{align}
\end{lemma}
\begin{proof}The function $s\mapsto Q_\epsilon[\psi(s)]$ is continuous on $(t_0,\infty)$, since $Q_\epsilon$ is continuous on $H^1(\Omega)$.
By \eqref{eq:5.07} and Gronwall's inequality, for $t_0<\tau<T$, we obtain
\[e^{a(T-t_0)}y(T)+\int_\tau^T\!b\,e^{a(s-t_0)}Q_\epsilon[\psi(s)]\,\mathrm ds\leq e^{a(\tau-t_0)}y(\tau).\]
Letting $\tau\to t_0^+$, by the continuity of $y$ at $t_0$ and monotone convergence, we have
\begin{align}\label{eq:5.10}
e^{a(T-t_0)}y(T)+\int_{t_0}^T\!b\,e^{a(s-t_0)}Q_\epsilon[\psi(s)]\,\mathrm ds\leq y(t_0)\quad\text{for}~T>t_0.
\end{align}
Both terms on the left-hand side of \eqref{eq:5.10} are non-negative, since $y\geq0$ and $Q_\epsilon\geq0$.
Discarding the second term gives \eqref{eq:5.08}, and discarding the first term and letting $T\to\infty$ by monotone convergence gives the second inequality in \eqref{eq:5.09}.
The first inequality in \eqref{eq:5.09} follows from \eqref{eq:5.06} with $\psi(s)$ in place of $\psi$.
Hence the proof of \Cref{lemma:5.04} is complete.
\end{proof}

\subsection{Proof of \texorpdfstring{\Cref{theorem:04}}{Theorem 4}}\label{sec:5.3}

For each fixed $\epsilon>0$, we construct the linearized flow \eqref{eq:1.36}--\eqref{eq:1.39} as a semigroup, using the linearized energy to define the state-space inner product and the dissipation to define the generator.
This gives existence and uniqueness in \Cref{lemma:5.05}, after which we derive the energy and potential estimates of \Cref{theorem:04} with an energy decay rate independent of $\epsilon$.

The concentration equations \eqref{eq:1.36} with the boundary condition \eqref{eq:1.38} have the variational form
\begin{align}\label{eq:5.11}
\frac{\mathrm d}{\mathrm dt}\langle c_i^{\mathrm{lin}},v\rangle_{L^2(\Omega)}=-\left\langle c_{i,\epsilon}\nabla\mu_i^{\mathrm{lin}},\nabla v\right\rangle_{L^2(\Omega)}\quad\text{for }v\in H^1(\Omega),~t>0~\text{and }i=1,\dots,I,
\end{align}
with initial data satisfying $\langle c_i^{\mathrm{lin}}(0),1\rangle_{L^2(\Omega)}=0$ for $i=1,\dots,I$.
Taking $v=1$ in \eqref{eq:5.11}, we have $\langle c_i^{\mathrm{lin}}(t),1\rangle_{L^2(\Omega)}=0$ for $t\geq0$ and $i=1,\dots,I$ for every solution with the regularity \eqref{eq:1.41}.
We therefore work in the mass-free space
\[\mathcal H:=\left\{h=(h_1,\dots,h_I)\in(L^2(\Omega))^I:\langle h_i,1\rangle_{L^2(\Omega)}=0~\text{for}~i=1,\dots,I\right\}.\]
For $h\in\mathcal H$, let $\psi[h]\in H^1(\Omega)$ be the solution of \eqref{eq:5.04} with $h$ in place of $c^{\mathrm{lin}}$, and set $\sigma_i[h]:=h_i/c_{i,\epsilon}$ and $\mu_i^{\mathrm{lin}}[h]:=\sigma_i[h]+z_i\psi[h]$.

The linearized energy \eqref{eq:1.40} induces on $\mathcal H$ the inner product
\[\langle h,\tilde h\rangle_{\mathcal H}:=\sum_{i=1}^I\int_\Omega\!c_{i,\epsilon}\sigma_i[h]\sigma_i[\tilde h]\,\mathrm dx+a_\epsilon[\psi[h],\psi[\tilde h]].\]
We write $\mathcal E^{\mathrm{lin}}(h):=\frac12\|h\|_{\mathcal H}^2$, which is the value of $\mathcal E^{\mathrm{lin}}$ in \eqref{eq:1.40} at the state $h$.
Taking $v=\psi[h]$ in \eqref{eq:5.04} and using \Cref{lemma:4.01}, we have $a_\epsilon[\psi[h]]\leq\lambda_1(A_\epsilon)^{-1}\left\|\sum_{i=1}^Iz_ih_i\right\|_{L^2(\Omega)}^2$.
Hence for each fixed $\epsilon>0$, the norm $\|\cdot\|_{\mathcal H}$ is equivalent to the product $L^2$-norm by \eqref{eq:1.33}, and $h\mapsto\mu_i^{\mathrm{lin}}[h]$ is bounded from $\mathcal H$ into $L^2(\Omega)$.
For $g,\tilde h\in\mathcal H$, testing \eqref{eq:5.04} for $\psi[g]$ with $v=\psi[\tilde h]$ gives $a_\epsilon[\psi[g],\psi[\tilde h]]=\sum_{i=1}^Iz_i\langle g_i,\psi[\tilde h]\rangle_{L^2(\Omega)}$.
Substituting this identity into the inner product and using the definitions of $\sigma_i$ and $\mu_i^{\mathrm{lin}}$, we obtain
\begin{align}\label{eq:5.12}
\langle g,\tilde h\rangle_{\mathcal H}=\sum_{i=1}^I\langle g_i,\mu_i^{\mathrm{lin}}[\tilde h]\rangle_{L^2(\Omega)}.
\end{align}

To construct the generator of the linearized flow, we define the dissipation form by
\begin{align}\label{eq:5.13}
\mathcal D^{\mathrm{lin}}(h,\tilde h):=\sum_{i=1}^I\int_\Omega\!c_{i,\epsilon}\nabla\mu_i^{\mathrm{lin}}[h]\cdot\nabla\mu_i^{\mathrm{lin}}[\tilde h]\,\mathrm dx,
\end{align}
on the space $\mathcal V:=\left\{h\in\mathcal H:\mu_i^{\mathrm{lin}}[h]\in H^1(\Omega)\text{ for }i=1,\dots,I\right\}$.
For $h\in\mathcal V$, we write $\mathcal D^{\mathrm{lin}}(h):=\mathcal D^{\mathrm{lin}}(h,h)$, which is the value of $\mathcal D^{\mathrm{lin}}$ in \eqref{eq:1.40} at the state $h$.
The form is symmetric and non-negative, and $\mathcal V$ is dense in $\mathcal H$ because it contains the smooth mass-free vectors.
It is also closed: if $h_n$ is Cauchy in the form norm, then $h_n\to h$ in $\mathcal H$ and hence $\mu_i^{\mathrm{lin}}[h_n]\to\mu_i^{\mathrm{lin}}[h]$ in $L^2(\Omega)$, while \eqref{eq:1.33} and the convergence $\mathcal D^{\mathrm{lin}}(h_n-h_m)\to0$ as $m,n\to\infty$ show that the gradients of $\mu_i^{\mathrm{lin}}[h_n]$ are Cauchy in $L^2(\Omega)$.
Thus $\mu_i^{\mathrm{lin}}[h]\in H^1(\Omega)$ and $\mathcal D^{\mathrm{lin}}(h_n-h)\to0$.

The first representation theorem (cf. \cite[Theorem~VI.2.1]{1995kato}) therefore gives a non-negative self-adjoint operator $-\mathcal A$ on $\mathcal H$ such that $\mathcal D^{\mathrm{lin}}(h,\tilde h)=\langle-\mathcal Ah,\tilde h\rangle_{\mathcal H}$ for $h\in\operatorname{dom}(\mathcal A)$ and $\tilde h\in\mathcal V$.
The following lemma shows that the linearized system \eqref{eq:1.36}--\eqref{eq:1.39} is equivalent to the evolution equation $\partial_tc^{\mathrm{lin}}=\mathcal Ac^{\mathrm{lin}}$ on $\mathcal H$ and that its unique global solutions with the regularity \eqref{eq:1.41} are the orbits of $e^{t\mathcal A}$.
\begin{lemma}[Semigroup representation of the linearized flow]\label{lemma:5.05}
Fix $\epsilon>0$ and let $-\mathcal A$ be the non-negative self-adjoint operator on $\mathcal H$ associated with the form \eqref{eq:5.13}.
\begin{enumerate}[label=\normalfont(\alph*)]
\item The family $\{e^{t\mathcal A}\}_{t\geq0}$ is a strongly continuous semigroup of self-adjoint contractions on $\mathcal H$.
For every $g\in\mathcal H$, the orbit $t\mapsto e^{t\mathcal A}g$ belongs to $\mathcal C([0,\infty);\mathcal H)\cap\mathcal C^1((0,\infty);\mathcal H)$.
For $t>0$, we have $e^{t\mathcal A}g\in\operatorname{dom}(\mathcal A)$ and $\frac{\mathrm d}{\mathrm dt}e^{t\mathcal A}g=\mathcal Ae^{t\mathcal A}g$.
\item Let $(c^{\mathrm{lin}},\psi)$ be a solution of \eqref{eq:1.36}--\eqref{eq:1.39} with $c^{\mathrm{lin}}(0)\in\mathcal H$ and the regularity \eqref{eq:1.41}.
Then $c^{\mathrm{lin}}(t)\in\operatorname{dom}(\mathcal A)$ and $\partial_tc^{\mathrm{lin}}(t)=\mathcal Ac^{\mathrm{lin}}(t)$ for $t>0$.
Moreover, $c^{\mathrm{lin}}(t)=e^{(t-t_0)\mathcal A}c^{\mathrm{lin}}(t_0)$ for $t\geq t_0\geq0$.
\item For every $g\in\mathcal H$, the system \eqref{eq:1.36}--\eqref{eq:1.39} has a unique global solution $(c^{\mathrm{lin}},\psi)$ with $c^{\mathrm{lin}}(0)=g$ and the regularity \eqref{eq:1.41}.
This solution is given by $c^{\mathrm{lin}}(t)=e^{t\mathcal A}g$ and $\psi(t)=\psi[c^{\mathrm{lin}}(t)]$ for $t\geq0$.
\end{enumerate}\end{lemma}
\begin{proof}
For part~(a), we use the functional calculus for non-negative self-adjoint operators (cf. \cite{1995kato,1980reed}) to define $e^{t\mathcal A}$ for $t\geq0$ by applying $\lambda\mapsto e^{-t\lambda}$ to $-\mathcal A$.
These operators form a strongly continuous semigroup of self-adjoint contractions on $\mathcal H$.
For each fixed $t\geq0$, $(1+t\lambda/n)^{-n}$ converges pointwise to $e^{-t\lambda}$ as $n\to\infty$ and is bounded by $1$ on $[0,\infty)$, so bounded convergence in the functional calculus shows that $e^{t\mathcal A}$ is the strong limit of $(1-t\mathcal A/n)^{-n}$, which is the implicit Euler approximation of the semigroup generated by $\mathcal A$.
Since $-\mathcal A$ is non-negative and self-adjoint, this semigroup is analytic, and the assertions concerning the operator domain and time regularity follow from the standard theory of analytic semigroups.
Thus, this finishes the proof of part~(a).

For part~(b), let $(c^{\mathrm{lin}},\psi)$ be a solution as in the statement.
Taking $v=1$ in \eqref{eq:5.11} gives $c^{\mathrm{lin}}(t)\in\mathcal H$ for $t\geq0$.
Since $\mathcal H$ is a closed subspace of $(L^2(\Omega))^I$ and its norm is equivalent to the product $L^2$-norm for fixed $\epsilon>0$, \eqref{eq:1.41} gives $c^{\mathrm{lin}}\in\mathcal C([0,\infty);\mathcal H)\cap\mathcal C^1((0,\infty);\mathcal H)$.
Fix $t>0$.
The weak Poisson equation \eqref{eq:5.04} and the coercivity in \Cref{lemma:4.01} give $\psi(t)=\psi[c^{\mathrm{lin}}(t)]$.
By \eqref{eq:1.41} and Robin elliptic regularity (cf. \cite[Theorem~5.29]{2013lieberman}), we have $\psi(t)\in H^2(\Omega)$ and $\mu_i^{\mathrm{lin}}(t)=\mu_i^{\mathrm{lin}}[c^{\mathrm{lin}}(t)]\in H^2(\Omega)$ for $i=1,\dots,I$.
Thus $c^{\mathrm{lin}}(t)\in\mathcal V$.
For $\tilde h\in\mathcal V$, we test \eqref{eq:5.11} with $v=\mu_i^{\mathrm{lin}}[\tilde h]$ and sum over $i=1,\dots,I$.
Using \eqref{eq:5.12} with $g=\partial_tc^{\mathrm{lin}}(t)$ and the definition \eqref{eq:5.13}, we obtain
\[\langle\partial_tc^{\mathrm{lin}}(t),\tilde h\rangle_{\mathcal H}=\sum_{i=1}^I\left\langle\partial_tc_i^{\mathrm{lin}}(t),\mu_i^{\mathrm{lin}}[\tilde h]\right\rangle_{L^2(\Omega)}=-\sum_{i=1}^I\int_\Omega c_{i,\epsilon}\nabla\mu_i^{\mathrm{lin}}[c^{\mathrm{lin}}(t)]\cdot\nabla\mu_i^{\mathrm{lin}}[\tilde h]\,\mathrm dx=-\mathcal D^{\mathrm{lin}}(c^{\mathrm{lin}}(t),\tilde h).\]
Since $\partial_tc^{\mathrm{lin}}(t)\in\mathcal H$, the characterization of the operator domain in \cite[Theorem~VI.2.1]{1995kato} gives $c^{\mathrm{lin}}(t)\in\operatorname{dom}(\mathcal A)$ and $\partial_tc^{\mathrm{lin}}(t)=\mathcal Ac^{\mathrm{lin}}(t)$.
To prove the semigroup representation, fix $t_0\geq0$ and set $\hat h(t):=c^{\mathrm{lin}}(t)-e^{(t-t_0)\mathcal A}c^{\mathrm{lin}}(t_0)$ for $t\geq t_0$.
The time regularity of $c^{\mathrm{lin}}$ and part~(a) give $\hat h\in\mathcal C([t_0,\infty);\mathcal H)\cap\mathcal C^1((t_0,\infty);\mathcal H)$ and $\hat h(t_0)=0$.
Moreover, $\hat h(t)\in\operatorname{dom}(\mathcal A)$ and $\partial_t\hat h=\mathcal A\hat h$ for $t>t_0$.
Hence
\[\frac{\mathrm d}{\mathrm dt}\|\hat h(t)\|_{\mathcal H}^2=2\langle\mathcal A\hat h(t),\hat h(t)\rangle_{\mathcal H}=-2\mathcal D^{\mathrm{lin}}(\hat h(t))\leq0\quad\text{for }t>t_0.\]
Since $\hat h$ is continuous at $t_0$ and $\hat h(t_0)=0$, this inequality implies $\hat h\equiv0$ on $[t_0,\infty)$.
This completes the proof of part~(b).

For part~(c), let $g\in\mathcal H$ and set $c^{\mathrm{lin}}(t):=e^{t\mathcal A}g$ and $\psi(t):=\psi[c^{\mathrm{lin}}(t)]$ for $t\geq0$.
To verify the concentration equations and no-flux conditions, fix $t>0$ and write $h:=c^{\mathrm{lin}}(t)$.
By part~(a), we have $h\in\operatorname{dom}(\mathcal A)$ and $\mathcal Ah=\partial_tc^{\mathrm{lin}}(t)$.
For $v\in(H^1(\Omega))^I$, the Riesz representation theorem in $\mathcal H$ gives $\tilde h\in\mathcal H$ such that $\langle\tilde g,\tilde h\rangle_{\mathcal H}=\sum_{i=1}^I\langle\tilde g_i,v_i\rangle_{L^2(\Omega)}$ for every $\tilde g\in\mathcal H$.
By \eqref{eq:5.12} and the definition of $\mathcal H$, each $\mu_i^{\mathrm{lin}}[\tilde h]-v_i$ is constant.
Thus $\tilde h\in\mathcal V$ and $\nabla\mu_i^{\mathrm{lin}}[\tilde h]=\nabla v_i$ for $i=1,\dots,I$.
Taking $\tilde g=\mathcal Ah$ and using $\langle\mathcal Ah,\tilde h\rangle_{\mathcal H}=-\mathcal D^{\mathrm{lin}}(h,\tilde h)$, we obtain
\[\sum_{i=1}^I\langle(\mathcal Ah)_i,v_i\rangle_{L^2(\Omega)}=-\sum_{i=1}^I\langle c_{i,\epsilon}\nabla\mu_i^{\mathrm{lin}}[h],\nabla v_i\rangle_{L^2(\Omega)}.\]
Since $v$ is arbitrary and the coefficients $c_{i,\epsilon}$ are smooth and strictly positive, elliptic regularity for the weak Neumann problem satisfied by each $\mu_i^{\mathrm{lin}}[h]$ gives $\mu_i^{\mathrm{lin}}[h]\in H^2(\Omega)$ and
\[(\mathcal Ah)_i=\nabla\cdot(c_{i,\epsilon}\nabla\mu_i^{\mathrm{lin}}[h])\quad\text{in }\Omega,\qquad\partial_\nu\mu_i^{\mathrm{lin}}[h]=0\quad\text{on }\partial\Omega,\quad i=1,\dots,I.\]
Since $\mathcal Ah=\partial_tc^{\mathrm{lin}}(t)$, these are \eqref{eq:1.36} and \eqref{eq:1.38} at time $t$.
The Poisson equation and Robin condition hold in the weak form \eqref{eq:5.04} by the definition of $\psi[\cdot]$.
Robin elliptic regularity gives $\psi(t)=\psi[h]\in H^2(\Omega)$, and hence $c_i^{\mathrm{lin}}(t)=c_{i,\epsilon}(\mu_i^{\mathrm{lin}}[h]-z_i\psi[h])\in H^2(\Omega)$.
Together with part~(a) and the equivalence of the $\mathcal H$-norm and the product $L^2$-norm, this proves \eqref{eq:1.41}.
We have $c^{\mathrm{lin}}(0)=g$ by definition.
Uniqueness of $c^{\mathrm{lin}}$ follows from part~(b) with $t_0=0$, and $\psi$ is then uniquely determined by the weak Robin problem \eqref{eq:5.04}.
Therefore, we complete the proof of \Cref{lemma:5.05}.
\end{proof}

\begin{proof}[Proof of \Cref{theorem:04}]
Let $(c^{\mathrm{lin}},\psi)$ be a solution as in \Cref{theorem:04}, and set $g:=c^{\mathrm{lin}}(0)\in\mathcal H$.
By the uniqueness in \Cref{lemma:5.05}(c), we have $c^{\mathrm{lin}}(t)=e^{t\mathcal A}g$ and $\psi(t)=\psi[c^{\mathrm{lin}}(t)]$ for $t\geq0$.
For each fixed $\epsilon>0$, \Cref{lemma:4.01} and the weak Poisson equation \eqref{eq:5.04} show that $h\mapsto\psi[h]$ is a bounded linear map from $\mathcal H$ into $H^1(\Omega)$.
Hence \Cref{lemma:5.05}(a) gives
\begin{align}\label{eq:5.14}
\psi\in\mathcal C([0,\infty);H^1(\Omega))\cap\mathcal C^1((0,\infty);H^1(\Omega)).
\end{align}
Moreover, $\mathcal E^{\mathrm{lin}}(t)=\frac12\|e^{t\mathcal A}g\|_{\mathcal H}^2$ is continuous on $[0,\infty)$ by the strong continuity of the semigroup.
For $t>0$, \Cref{lemma:5.05}(a) and the identity $\langle-\mathcal Ah,h\rangle_{\mathcal H}=\mathcal D^{\mathrm{lin}}(h)$ for $h\in\operatorname{dom}(\mathcal A)$ give
\begin{align}\label{eq:5.15}
\frac{\mathrm d}{\mathrm dt}\mathcal E^{\mathrm{lin}}(t)=\langle\partial_tc^{\mathrm{lin}}(t),c^{\mathrm{lin}}(t)\rangle_{\mathcal H}=\langle\mathcal Ac^{\mathrm{lin}}(t),c^{\mathrm{lin}}(t)\rangle_{\mathcal H}=-\mathcal D^{\mathrm{lin}}(t).
\end{align}

To prove \eqref{eq:1.42}, we combine the following variance identity with the weighted Poincar\'e inequality in \Cref{lemma:5.02}.
\begin{claim}\label{claim:07}
For $h\in\mathcal H$, we have $\langle\mu_i^{\mathrm{lin}}[h]\rangle_{i,\epsilon}=z_i\langle\psi[h]\rangle_{i,\epsilon}$ for $i=1,\dots,I$.
The weighted variance
\[\mathcal X^{\mathrm{lin}}(h):=\sum_{i=1}^I\int_\Omega\!c_{i,\epsilon}\left(\mu_i^{\mathrm{lin}}[h]-z_i\langle\psi[h]\rangle_{i,\epsilon}\right)^2\,\mathrm dx\]
satisfies
\begin{align}\label{eq:5.16}
\mathcal X^{\mathrm{lin}}(h)=\|h\|_{\mathcal H}^2+Q_\epsilon[\psi[h]]=2\mathcal E^{\mathrm{lin}}(h)+Q_\epsilon[\psi[h]].
\end{align}
\end{claim}
\begin{proof}[Proof of \Cref{claim:07}]
Fix $h\in\mathcal H$.
By the definition of $\mathcal H$ and \eqref{eq:5.02}, we have $\langle\sigma_i[h]\rangle_{i,\epsilon}=m_i^{-1}\int_\Omega h_i\,\mathrm dx=0$, and hence $\langle\mu_i^{\mathrm{lin}}[h]\rangle_{i,\epsilon}=z_i\langle\psi[h]\rangle_{i,\epsilon}$ for $i=1,\dots,I$.
Expanding the square in $\mathcal X^{\mathrm{lin}}(h)$ and using \eqref{eq:5.05}, we obtain
\[\mathcal X^{\mathrm{lin}}(h)=\sum_{i=1}^I\int_\Omega\!c_{i,\epsilon}\sigma_i[h]^2\,\mathrm dx+2\sum_{i=1}^Iz_i\int_\Omega\!h_i\psi[h]\,\mathrm dx+Q_\epsilon[\psi[h]]-a_\epsilon[\psi[h]].\]
Taking $v=\psi[h]$ in \eqref{eq:5.04} with $h$ in place of $c^{\mathrm{lin}}$ gives
\[\sum_{i=1}^Iz_i\int_\Omega\!h_i\psi[h]\,\mathrm dx=a_\epsilon[\psi[h]].\]
Substituting this identity and using the definition of $\|\cdot\|_{\mathcal H}$ and $\mathcal E^{\mathrm{lin}}(h)=\frac12\|h\|_{\mathcal H}^2$, we obtain \eqref{eq:5.16}.
This completes the proof of \Cref{claim:07}.
\end{proof}

Fix $h\in\mathcal V$.
By \Cref{claim:07}, the $c_{i,\epsilon}$-weighted mean of $\mu_i^{\mathrm{lin}}[h]$ is $z_i\langle\psi[h]\rangle_{i,\epsilon}$.
By \eqref{eq:1.32} and \eqref{eq:2.02}--\eqref{eq:2.03}, we have $\max\limits_{\overline\Omega}c_{i,\epsilon}/\min\limits_{\overline\Omega}c_{i,\epsilon}\leq\beta$ for each $i$.
Applying \Cref{lemma:5.02} with $w=c_{i,\epsilon}$ and $u=\mu_i^{\mathrm{lin}}[h]$ and summing over $i$ gives
\begin{equation}\label{eq:5.17}
\mathcal D^{\mathrm{lin}}(h)\geq\Lambda_{\mathrm{lin}}\mathcal X^{\mathrm{lin}}(h)
=\Lambda_{\mathrm{lin}}\bigl(\|h\|_{\mathcal H}^2+Q_\epsilon[\psi[h]]\bigr)\geq\Lambda_{\mathrm{lin}}\|h\|_{\mathcal H}^2,
\end{equation}
where we used \eqref{eq:5.16} and $Q_\epsilon\geq0$.
Since $-\mathcal A$ is the self-adjoint operator associated with $\mathcal D^{\mathrm{lin}}$, \eqref{eq:5.17} gives $-\mathcal A\geq\Lambda_{\mathrm{lin}}$ on $\mathcal H$.
For $t>0$, \Cref{lemma:5.05}(b) gives $c^{\mathrm{lin}}(t)\in\operatorname{dom}(\mathcal A)\subseteq\mathcal V$, so taking $h=c^{\mathrm{lin}}(t)$ in \eqref{eq:5.17} yields \eqref{eq:1.42}.
The same argument applies at $t=0$ if $c^{\mathrm{lin}}(0)\in\mathcal V$, and otherwise \eqref{eq:1.42} holds with $\mathcal D^{\mathrm{lin}}(0)=+\infty$.

Combining \eqref{eq:5.15} with \eqref{eq:1.42}, we obtain $\frac{\mathrm d}{\mathrm dt}\mathcal E^{\mathrm{lin}}\leq-2\Lambda_{\mathrm{lin}}\mathcal E^{\mathrm{lin}}-\Lambda_{\mathrm{lin}}Q_\epsilon[\psi]$ for $t>0$.
The continuity of $\mathcal E^{\mathrm{lin}}$ on $[0,\infty)$ and \eqref{eq:5.14} allow us to apply \Cref{lemma:5.04} with $y=\mathcal E^{\mathrm{lin}}$, $t_0=0$, $a=2\Lambda_{\mathrm{lin}}$ and $b=\Lambda_{\mathrm{lin}}$.
Estimate \eqref{eq:5.08} gives the energy decay in part~(i).
By \eqref{eq:1.33}, we have $(c_i^{\mathrm{lin}})^2=c_{i,\epsilon}^2\sigma_i^2\leq\overline c_ic_{i,\epsilon}\sigma_i^2$ in $\Omega$ for $i=1,\dots,I$.
Integrating over $\Omega$, summing over $i$ and using \eqref{eq:1.40}, we obtain
\[\sum_{i=1}^I\|c_i^{\mathrm{lin}}(t)\|_{L^2(\Omega)}^2\leq2\left(\max_{1\leq i\leq I}\overline c_i\right)\mathcal E^{\mathrm{lin}}(t),\qquad a_\epsilon[\psi(t)]\leq2\mathcal E^{\mathrm{lin}}(t).\]
These estimates, together with the energy decay, complete the proof of part~(i).

For part~(ii), dividing \eqref{eq:5.09} by $b=\Lambda_{\mathrm{lin}}$ gives \eqref{eq:1.43}.

For the pointwise estimate in part~(iii), fix $t_0\geq0$.
By \Cref{lemma:5.05}(b), we have $c^{\mathrm{lin}}(t)=e^{(t-t_0)\mathcal A}c^{\mathrm{lin}}(t_0)$ for $t\geq t_0$.
Let $\varsigma$ be the spectral measure of $-\mathcal A$ at $c^{\mathrm{lin}}(t_0)$ in $\mathcal H$.
By \eqref{eq:5.17}, $\varsigma$ is supported on $[\Lambda_{\mathrm{lin}},\infty)$, and the spectral theorem applied to the semigroup representation gives
\begin{equation}\label{eq:5.18}
2\mathcal E^{\mathrm{lin}}(t)=\bigl\|e^{(t-t_0)\mathcal A}c^{\mathrm{lin}}(t_0)\bigr\|_{\mathcal H}^2=\int_{[\Lambda_{\mathrm{lin}},\infty)}e^{-2(t-t_0)\lambda}\,\mathrm d\varsigma(\lambda)\qquad\text{for }t\geq t_0.
\end{equation}
At $t=t_0$, this identity gives $\varsigma([\Lambda_{\mathrm{lin}},\infty))=2\mathcal E^{\mathrm{lin}}(t_0)$.
The second representation theorem (cf. \cite{1995kato}) gives $\mathcal V=\operatorname{dom}((-\mathcal A)^{1/2})$ and $\mathcal D^{\mathrm{lin}}(h)=\|(-\mathcal A)^{1/2}h\|_{\mathcal H}^2$ for $h\in\mathcal V$.
For $t>t_0$, the spectral theorem therefore gives
\[\mathcal D^{\mathrm{lin}}(t)=\int_{[\Lambda_{\mathrm{lin}},\infty)}\lambda e^{-2(t-t_0)\lambda}\,\mathrm d\varsigma(\lambda),\qquad\mathcal D^{\mathrm{lin}}(t_0)=\int_{[\Lambda_{\mathrm{lin}},\infty)}\lambda\,\mathrm d\varsigma(\lambda),\]
where the second integral may be infinite.
Since $\lambda e^{-2(t-t_0)\lambda}$ is nonincreasing in $t$ for each $\lambda>0$, $\mathcal D^{\mathrm{lin}}$ is nonincreasing, including the extended value at $t=t_0$.

Subtracting $\Lambda_{\mathrm{lin}}$ times \eqref{eq:5.18} from the spectral formula for $\mathcal D^{\mathrm{lin}}(t)$ and using \eqref{eq:1.42}, we obtain
\[\Lambda_{\mathrm{lin}}Q_\epsilon[\psi(t)]\leq\mathcal D^{\mathrm{lin}}(t)-2\Lambda_{\mathrm{lin}}\mathcal E^{\mathrm{lin}}(t)=\int_{[\Lambda_{\mathrm{lin}},\infty)}(\lambda-\Lambda_{\mathrm{lin}})e^{-2(t-t_0)\lambda}\,\mathrm d\varsigma(\lambda).\]
Factoring $e^{-2\Lambda_{\mathrm{lin}}(t-t_0)}$ out of the integral and using $\sup\limits_{x\geq0}xe^{-2(t-t_0)x}=1/(2e(t-t_0))$ and the total mass $2\mathcal E^{\mathrm{lin}}(t_0)$, we obtain
\[Q_\epsilon[\psi(t)]\leq\frac{e^{-2\Lambda_{\mathrm{lin}}(t-t_0)}}{e\Lambda_{\mathrm{lin}}(t-t_0)}\,\mathcal E^{\mathrm{lin}}(t_0).\]
Combining this estimate with \eqref{eq:5.06} gives \eqref{eq:1.44}.
Therefore, we complete the proof of \Cref{theorem:04}.
\end{proof}

\begin{remark}[Potential bounds at the initial time]\label{remark:03}
At $t=0$, neither $\|P\psi(0)\|_{L^2(\Omega)}^2$ nor $\|P^\perp\psi(0)\|_{L^2(\Omega)}^2$ is bounded by $M\mathcal E^{\mathrm{lin}}(0)$ for all mass-free initial data with $M$ independent of $\epsilon$.
Indeed, \Cref{sec:E} constructs a family of mass-free initial data with the same initial potential $\psi(0)=w$ for every $\epsilon$.
For these data, $\mathcal E^{\mathrm{lin}}(0)=\mathcal O(\epsilon)$ by \eqref{eq:E.03}, while the $L^2$-norms of $Pw$ and $P^\perp w$ tend to positive limits as $\epsilon\to0^+$ by \eqref{eq:E.02}.
By \eqref{eq:5.06} and \Cref{corollary:01}, $Q_\epsilon[w]\geq(\underline E/2)\|P^\perp w\|_{L^2(\Omega)}^2$ for all sufficiently small $\epsilon$.
Hence $Q_\epsilon[\psi(0)]/\mathcal E^{\mathrm{lin}}(0)\to\infty$ as $\epsilon\to0^+$ for these data.
For each fixed $\epsilon$, \eqref{eq:5.14} and the continuity of $Q_\epsilon$ on $H^1(\Omega)$ give $Q_\epsilon[\psi(t)]\to Q_\epsilon[w]$ as $t\to0^+$.
A bound $Q_\epsilon[\psi(t)]\leq C\mathcal E^{\mathrm{lin}}(0)$ with a common $C$ for all sufficiently small $t,\epsilon>0$ would therefore hold at $t=0$ as well, contradicting the divergence of $Q_\epsilon[\psi(0)]/\mathcal E^{\mathrm{lin}}(0)$.

For the corresponding solutions, \eqref{eq:1.44} with $t_0=0$ and \Cref{corollary:01} give $\|P^\perp\psi(t)\|_{L^2(\Omega)}^2\leq M\epsilon/t$ and $\|P\psi(t)\|_{L^2(\Omega)}^2\leq M\sqrt\epsilon/t$ for $t>0$ and all sufficiently small $\epsilon$, where $M$ may depend on the fixed function $w$ but is independent of $\epsilon$ and $t$.
For $t=t(\epsilon)>0$, the orthogonal component therefore tends to zero in $L^2(\Omega)$ as $\epsilon\to0^+$ whenever $t/\epsilon\to\infty$, and the soft component does so whenever $t/\sqrt\epsilon\to\infty$.
\end{remark}

\subsection{Proof of \texorpdfstring{\Cref{theorem:05}}{Theorem 5}}\label{sec:5.4}
For the proof of \Cref{theorem:05}, let $(c,\phi)$ satisfy \ref{A1} with $\rho_{\mathrm f}=0$, and let $(c_\epsilon,\phi_\epsilon)$ be the corresponding equilibrium, with concentrations given by \eqref{eq:1.32}.

To compare $\mathcal E(t)$ for $t>0$ with $\mathcal E(0)$, let $\phi(0)$ be the unique weak solution of \eqref{eq:5.03} with datum $\rho(0)$.
Then
\begin{equation}\label{eq:5.19}
\lim_{t\to0^+}\mathcal E(t)=\mathcal E(0).
\end{equation}
Write $\Phi_i:=c_i\log(c_i/c_{i,\epsilon})-c_i+c_{i,\epsilon}$ for the entropy integrand of species $i$ in \eqref{eq:1.35}.
By \ref{A1}, $c(t)\to c(0)$ uniformly on $\overline\Omega$ as $t\to0^+$.
Since $\Phi_i$ extends continuously to $c_i=0$ with value $c_{i,\epsilon}$, the entropy part of $\mathcal E(t)$ converges to its value at $t=0$.
For the field part, testing the difference of \eqref{eq:5.03} at the times $t$ and $0$ with $v=\phi(t)-\phi(0)$ and using the Cauchy--Schwarz inequality and \Cref{lemma:4.01}, we obtain
\[a_\epsilon[\phi(t)-\phi(0)]\leq\lambda_1(A_\epsilon)^{-1}\|\rho(t)-\rho(0)\|_{L^2(\Omega)}^2\longrightarrow0\quad\text{as }t\to0^+,\]
since $\rho(t)\to\rho(0)$ uniformly on $\overline\Omega$.
Thus the field part also converges, which proves \eqref{eq:5.19}.

\begin{proposition}[Energy--dissipation identity and coercivity]\label{prop:5.06}
For $t>0$,
\begin{align}\label{eq:5.20}
\frac{\mathrm d}{\mathrm dt}\mathcal E(t)=-\mathcal D(t)\leq0.
\end{align}
Moreover,
\begin{align}\label{eq:5.21}
\left\|c_i(t)-c_{i,\epsilon}\right\|_{L^1(\Omega)}^2\leq4m_i\mathcal E(t)\leq4m_i\mathcal E(0)\quad\text{for}~t>0~\text{and}~i=1,\dots,I.
\end{align}
If, in addition, \ref{A2} holds, then
\begin{align}\label{eq:5.22}
\sum_{i=1}^I\left\|c_i(t)-c_{i,\epsilon}\right\|_{L^2(\Omega)}^2\leq2\overline c\,\mathcal E(t)\quad\text{for}~t\geq t_0.
\end{align}
\end{proposition}
\begin{proof}
To derive the dissipation identity for $\mathcal E$, we define the free energy by
\begin{equation}\label{eq:5.23}
\mathcal F(t):=\sum_{i=1}^I\int_\Omega c_i\log c_i\,\mathrm dx+\frac12a_\epsilon[\phi(t)]\quad\text{for }t>0,
\end{equation}
where the two terms are called the entropy and field parts of $\mathcal F$, respectively.
For the entropy part, since $\int_\Omega\partial_tc_i\,\mathrm dx=0$ by \eqref{eq:1.31}, we combine \eqref{eq:5.01} with $\nabla\log c_i=\nabla\mu_i-z_i\nabla\phi$ to obtain
\begin{align}\label{eq:5.24}
\frac{\mathrm d}{\mathrm dt}\sum_{i=1}^I\int_\Omega\!c_i\log c_i\,\mathrm dx=\sum_{i=1}^I\int_\Omega\!(\log c_i)\partial_tc_i\,\mathrm dx=-\sum_{i=1}^I\int_\Omega\!c_i\nabla\mu_i\cdot\nabla\log c_i\,\mathrm dx=-\mathcal D+\sum_{i=1}^Iz_i\int_\Omega\!c_i\nabla\mu_i\cdot\nabla\phi\,\mathrm dx.
\end{align}
For the field part, the regularity in \ref{A1} allows us to differentiate \eqref{eq:5.03} in time.
Since the Robin data are independent of time, we obtain $a_\epsilon[\partial_t\phi,v]=\langle\partial_t\rho,v\rangle_{L^2(\Omega)}$ for $v\in H^1(\Omega)$.
Taking $v=\phi$ and using the symmetry of $a_\epsilon$ and the boundary condition in \eqref{eq:5.01}, we obtain
\begin{align}\label{eq:5.25}
\frac{\mathrm d}{\mathrm dt}\frac12a_\epsilon[\phi]=a_\epsilon[\phi,\partial_t\phi]=\langle\partial_t\rho,\phi\rangle_{L^2(\Omega)}=\sum_{i=1}^Iz_i\int_\Omega\!\nabla\cdot\left(c_i\nabla\mu_i\right)\phi\,\mathrm dx=-\sum_{i=1}^Iz_i\int_\Omega\!c_i\nabla\mu_i\cdot\nabla\phi\,\mathrm dx.
\end{align}
Adding \eqref{eq:5.24} and \eqref{eq:5.25}, we obtain $\frac{\mathrm d}{\mathrm dt}\mathcal F=-\mathcal D$ for $t>0$.

Next, fix $t>0$ and write $c_i=c_i(t)$, $\phi=\phi(t)$ and $\rho=\rho(t)$.
Set $\displaystyle\rho_\epsilon:=\sum_{i=1}^Iz_ic_{i,\epsilon}$.
By \eqref{eq:1.32}, we have $\log c_{i,\epsilon}=\log(m_i/A_{i,\epsilon})-z_i\phi_\epsilon$ and $\displaystyle\int_\Omega c_{i,\epsilon}\,\mathrm dx=m_i$.
Since $\displaystyle\int_\Omega c_i\,\mathrm dx=m_i$ by \eqref{eq:1.31}, we obtain
\[\sum_{i=1}^I\int_\Omega\!c_i\log c_i\,\mathrm dx-\sum_{i=1}^I\int_\Omega\!c_{i,\epsilon}\log c_{i,\epsilon}\,\mathrm dx=\sum_{i=1}^I\int_\Omega\!\Phi_i\,\mathrm dx-\langle\rho-\rho_\epsilon,\phi_\epsilon\rangle_{L^2(\Omega)}.\]
By \eqref{eq:1.02} with $\rho_{\mathrm f}=0$, the equilibrium potential satisfies $\displaystyle-\epsilon\Delta\phi_\epsilon=\sum_{i=1}^Iz_ic_{i,\epsilon}=\rho_\epsilon$ in $\Omega$.
With the Robin condition \eqref{eq:1.03}, its weak form is \eqref{eq:5.03} with $\phi_\epsilon$ and $\rho_\epsilon$ in place of $\phi$ and $\rho$.
Subtracting it from \eqref{eq:5.03} gives
\begin{align}\label{eq:5.26}
a_\epsilon[\phi-\phi_\epsilon,v]=\langle\rho-\rho_\epsilon,v\rangle_{L^2(\Omega)}\quad\text{for}~v\in H^1(\Omega).
\end{align}
Taking $v=\phi_\epsilon$ in \eqref{eq:5.26} and expanding $a_\epsilon[\phi]$, we obtain
\[\frac12a_\epsilon[\phi]-\frac12a_\epsilon[\phi_\epsilon]-\langle\rho-\rho_\epsilon,\phi_\epsilon\rangle_{L^2(\Omega)}=\frac12a_\epsilon[\phi-\phi_\epsilon].\]
Adding the entropy and field parts, we obtain
\begin{equation}\label{eq:5.27}
\mathcal E(t)=\mathcal F(t)-\mathcal F[c_\epsilon],
\end{equation}
where $\mathcal F[c_\epsilon]$ denotes the value of \eqref{eq:5.23} at the equilibrium.
Since $\mathcal F[c_\epsilon]$ is independent of time, \eqref{eq:5.27} and $\frac{\mathrm d}{\mathrm dt}\mathcal F=-\mathcal D$ give \eqref{eq:5.20}.

For the concentration estimates, Taylor's formula with integral remainder, applied to $\Phi_i$ as a function of $c_i$ at $c_i=c_{i,\epsilon}$, gives
\begin{align}\label{eq:5.28}
\Phi_i=\int_{\min\{c_i,c_{i,\epsilon}\}}^{\max\{c_i,c_{i,\epsilon}\}}\frac{|c_i-\tau|}\tau\,\mathrm d\tau\geq\frac{(c_i-c_{i,\epsilon})^2}{2\max\{c_i,c_{i,\epsilon}\}}\quad\text{in }\Omega,\quad i=1,\dots,I,
\end{align}
where we used $\tau^{-1}\geq\max\{c_i,c_{i,\epsilon}\}^{-1}$ on the interval of integration.
Since $\max\{c_i,c_{i,\epsilon}\}\leq c_i+c_{i,\epsilon}$ and $\displaystyle\int_\Omega c_i\,\mathrm dx=\int_\Omega c_{i,\epsilon}\,\mathrm dx=m_i$, the Cauchy--Schwarz inequality and \eqref{eq:5.28} give
\[\left\|c_i-c_{i,\epsilon}\right\|_{L^1(\Omega)}^2\leq\left(\int_\Omega\!2\max\{c_i,c_{i,\epsilon}\}\,\mathrm dx\right)\left(\int_\Omega\!\frac{(c_i-c_{i,\epsilon})^2}{2\max\{c_i,c_{i,\epsilon}\}}\,\mathrm dx\right)\leq4m_i\int_\Omega\!\Phi_i\,\mathrm dx\leq4m_i\mathcal E(t),\]
which implies \eqref{eq:5.21} by the monotonicity of $\mathcal E$ on $(0,\infty)$ and \eqref{eq:5.19}.
The bound \eqref{eq:5.22} follows from \eqref{eq:5.28}, since $c_i\leq\overline c$ for $t\geq t_0$ by \ref{A2} and $c_{i,\epsilon}\leq\overline c$ by \eqref{eq:1.45}.
This completes the proof of \Cref{prop:5.06}.
\end{proof}

We next derive two lower bounds for the nonlinear entropy production.
The energy bound \eqref{eq:1.46} yields the decay in \Cref{theorem:05}(i), and the averaged bound \eqref{eq:5.30} gives the weighted time-integrated estimate in part~(ii).
\begin{lemma}[Nonlinear entropy-production inequalities]\label{lemma:5.07}
Assume \ref{A1} and \ref{A2}, and let $\Lambda_{\mathrm{nl}}$ and $\Lambda_Q$ be as in \Cref{theorem:05}.
For every $t\geq t_0$, the entropy production satisfies \eqref{eq:1.46} and
\begin{equation}\label{eq:5.29}
\mathcal D(t)\geq2\Lambda_Q Q_\epsilon[\psi(t)],
\end{equation}
where $\psi(t)=\phi(t)-\phi_\epsilon$.
Averaging these two bounds gives
\begin{equation}\label{eq:5.30}
\mathcal D(t)\geq\frac{\Lambda_{\mathrm{nl}}}2\mathcal E(t)+\Lambda_Q Q_\epsilon[\psi(t)].
\end{equation}
\end{lemma}
\begin{proof}
Fix $t\geq t_0$, write $c_i=c_i(t)$, $\phi=\phi(t)$, $\mu_i=\log c_i+z_i\phi$ and $\psi=\phi-\phi_\epsilon$, and set $r:=\underline c/\overline c$.
Let $\bar\mu_i$ be the $c_i$-weighted mean of $\mu_i$ for $i=1,\dots,I$, and let $\mathcal X:=\sum\limits_{i=1}^I\int_\Omega\!c_i(\mu_i-\bar\mu_i)^2\,\mathrm dx$ be the weighted variance of the electrochemical potentials.
We first establish
\begin{align}
&\mathcal D\geq\frac r{C_P}\mathcal X,\label{eq:5.31}\\
&\mathcal X\geq\frac r2\mathcal E,\label{eq:5.32}\\
&\mathcal X\geq\frac r2Q_\epsilon[\psi]-\left(r+2r^{-2}\right)\mathcal E.\label{eq:5.33}
\end{align}
Applying \Cref{lemma:5.02} with $w=c_i$ and $u=\mu_i$ and summing over $i$ gives \eqref{eq:5.31}, since $\underline c\leq c_i\leq\overline c$ by \ref{A2}.
To prove \eqref{eq:5.32}, set $\eta_i:=\log(c_i/c_{i,\epsilon})$.
The convexity of the relative entropy integrand gives $\Phi_i\leq\eta_i(c_i-c_{i,\epsilon})$.
Using $\mu_i=\eta_i+z_i\psi+\mu_i^\circ$ with $\mu_i^\circ$ constant, mass conservation and \eqref{eq:5.26} with $v=\psi$, we obtain
\begin{align}\label{eq:5.34}
\mathcal E+\tfrac12 a_\epsilon[\psi]\leq\sum_{i=1}^I\int_\Omega\!\eta_i(c_i-c_{i,\epsilon})\,\mathrm dx+a_\epsilon[\psi]=\sum_{i=1}^I\int_\Omega\!(\mu_i-\bar\mu_i)(c_i-c_{i,\epsilon})\,\mathrm dx.
\end{align}
Dropping the non-negative field term on the left of \eqref{eq:5.34} and applying the Cauchy--Schwarz inequality first in $L^2(c_i\,\mathrm dx)$ and then over $i=1,\dots,I$, we obtain
\[\mathcal E\leq\sum_{i=1}^I\left(\int_\Omega\!c_i(\mu_i-\bar\mu_i)^2\,\mathrm dx\right)^{1/2}\left(\int_\Omega\!\frac{(c_i-c_{i,\epsilon})^2}{c_i}\,\mathrm dx\right)^{1/2}\leq\mathcal X^{1/2}\left(\sum_{i=1}^I\int_\Omega\!\frac{(c_i-c_{i,\epsilon})^2}{c_i}\,\mathrm dx\right)^{1/2}.\]
By \ref{A2} and \eqref{eq:5.22}, the sum in the last factor is bounded by $\displaystyle\underline c^{-1}\sum_{i=1}^I\|c_i-c_{i,\epsilon}\|_{L^2(\Omega)}^2\leq2r^{-1}\mathcal E$.
Hence $\mathcal E^2\leq2r^{-1}\mathcal X\mathcal E$, which implies \eqref{eq:5.32}, including the case $\mathcal E=0$.

To prove \eqref{eq:5.33}, write $\mu_i-\bar\mu_i=(\eta_i-\bar\eta_i)+z_i(\psi-\bar\psi_i)$, where the bars denote $c_i$-weighted means.
By the inequality $(a+b)^2\geq b^2/2-a^2$,
\[\mathcal X\geq\frac12\sum_{i=1}^Iz_i^2\int_\Omega\!c_i\left(\psi-\bar\psi_i\right)^2\,\mathrm dx-\sum_{i=1}^I\int_\Omega\!c_i\left(\eta_i-\bar\eta_i\right)^2\,\mathrm dx.\]
For the first sum, we have $\underline c\leq c_i,c_{i,\epsilon}\leq\overline c$ by \ref{A2} and \eqref{eq:1.45}.
Since $\langle\psi\rangle_{i,\epsilon}$ minimizes $\kappa\mapsto\int_\Omega c_{i,\epsilon}(\psi-\kappa)^2\,\mathrm dx$, these bounds give
\[\int_\Omega\!c_{i,\epsilon}\left(\psi-\langle\psi\rangle_{i,\epsilon}\right)^2\,\mathrm dx\leq\int_\Omega\!c_{i,\epsilon}\left(\psi-\bar\psi_i\right)^2\,\mathrm dx\leq\frac1r\int_\Omega\!c_i\left(\psi-\bar\psi_i\right)^2\,\mathrm dx\quad\text{for}~i=1,\dots,I.\]
Multiplying by $z_i^2$, summing over $i$ and using \eqref{eq:5.05}, we obtain $\displaystyle \sum_{i=1}^Iz_i^2\int_\Omega c_i(\psi-\bar\psi_i)^2\,\mathrm dx\geq r(Q_\epsilon[\psi]-a_\epsilon[\psi])$.
For the second sum, the pointwise bound $|\eta_i|\leq|c_i-c_{i,\epsilon}|/\min\{c_i,c_{i,\epsilon}\}\leq|c_i-c_{i,\epsilon}|/\underline c$, the minimality of the weighted mean and \eqref{eq:5.22} give
\[\sum_{i=1}^I\int_\Omega\!c_i\left(\eta_i-\bar\eta_i\right)^2\,\mathrm dx\leq\sum_{i=1}^I\int_\Omega\!c_i\eta_i^2\,\mathrm dx\leq\frac{\overline c}{\underline c^2}\sum_{i=1}^I\left\|c_i-c_{i,\epsilon}\right\|_{L^2(\Omega)}^2\leq\frac{2\overline c^2}{\underline c^2}\mathcal E=2r^{-2}\mathcal E.\]
Combining the two estimates with $a_\epsilon[\psi]\leq2\mathcal E$, we obtain \eqref{eq:5.33}.

Finally, \eqref{eq:5.31} and \eqref{eq:5.32} give $\mathcal D\geq\frac{r^2}{2C_P}\mathcal E=\Lambda_{\mathrm{nl}}\mathcal E$, which is \eqref{eq:1.46}.
Since \eqref{eq:5.32} gives $\mathcal E\leq2\mathcal X/r$, \eqref{eq:5.33} yields
\[\frac r2Q_\epsilon[\psi]\leq\mathcal X+(r+2r^{-2})\mathcal E\leq(3+4r^{-3})\mathcal X.\]
Hence \eqref{eq:5.31} gives
\[\mathcal D\geq\frac r{C_P}\mathcal X\geq\frac{r^5}{2C_P(3r^3+4)}Q_\epsilon[\psi]=2\Lambda_Q Q_\epsilon[\psi],\]
which proves \eqref{eq:5.29}.
This completes the proof of \Cref{lemma:5.07}.
\end{proof}

\begin{proof}[Proof of \Cref{theorem:05}]
By \eqref{eq:1.35} and \eqref{eq:5.20}, $\mathcal E$ is non-negative and differentiable on $(0,\infty)$ with $\frac{\mathrm d}{\mathrm dt}\mathcal E=-\mathcal D$.
Moreover, \ref{A1} gives $\psi=\phi-\phi_\epsilon\in\mathcal C((0,\infty);H^1(\Omega))$.

For part~(i), the entropy-production bound \eqref{eq:1.46} follows from \Cref{lemma:5.07}.
Combining \eqref{eq:1.46} with \eqref{eq:5.20}, we apply \Cref{lemma:5.04} with $y=\mathcal E$, $a=\Lambda_{\mathrm{nl}}$, $b=0$ and the time $t_0$ of \ref{A2}.
Estimate \eqref{eq:5.08} gives $\mathcal E(t)\leq e^{-\Lambda_{\mathrm{nl}}(t-t_0)}\mathcal E(t_0)$ for $t\geq t_0$.
Substituting this bound into \eqref{eq:5.22}, we obtain
\[\sum_{i=1}^I\|c_i(t)-c_{i,\epsilon}\|_{L^2(\Omega)}^2\leq2\overline c\,\mathcal E(t)\leq2\overline c\,e^{-\Lambda_{\mathrm{nl}}(t-t_0)}\mathcal E(t_0),\]
which proves \eqref{eq:1.47}.
For the potential estimates, $\Phi_i\geq0$ by \eqref{eq:5.28}, so the definition \eqref{eq:1.35} and \Cref{lemma:4.01} give
\[\lambda_1(A_\epsilon)\|\psi(t)\|_{L^2(\Omega)}^2\leq a_\epsilon[\psi(t)]\leq2\mathcal E(t)\leq2e^{-\Lambda_{\mathrm{nl}}(t-t_0)}\mathcal E(t_0),\]
which gives \eqref{eq:1.48}.

For part~(ii), we integrate the lower bound for the entropy production in \eqref{eq:5.30} using the energy identity \eqref{eq:5.20}.
Multiplying by $e^{\Lambda_{\mathrm{nl}}(t-t_0)/2}$ gives
\[\frac{\mathrm d}{\mathrm dt}\left(e^{\Lambda_{\mathrm{nl}}(t-t_0)/2}\mathcal E(t)\right)+\Lambda_Qe^{\Lambda_{\mathrm{nl}}(t-t_0)/2}Q_\epsilon[\psi(t)]\leq0\quad\text{for }t>t_0.\]
Integrating from $t_0$ to $T>t_0$, discarding the non-negative terminal energy and letting $T\to\infty$, we obtain
\[\int_{t_0}^\infty\!e^{\Lambda_{\mathrm{nl}}(s-t_0)/2}Q_\epsilon[\psi(s)]\,\mathrm ds\leq\frac{\mathcal E(t_0)}{\Lambda_Q}.\]
The projection estimate \eqref{eq:5.06} then gives \eqref{eq:1.49}.
Hence we finish the proof of \Cref{theorem:05}.
\end{proof}

\begin{remark}[Small initial perturbations]\label{remark:04}
Fix $\epsilon>0$ and $d<p<\infty$.
We indicate why \ref{A1} and \ref{A2} hold for initial data with the prescribed masses, $\partial_\nu\mu_i(0)=0$ and $\mu(0)$ sufficiently close to the equilibrium vector $\mu^\circ:=(\log c_{i,\epsilon}+z_i\phi_\epsilon)_{i=1}^I$ in $(W^{2,p}(\Omega))^{I}$.
Substituting $c_i=e^{\mu_i-z_i\phi}$ into \eqref{eq:1.29} gives a Robin problem with coercive linearization in $\phi$, so $\phi$ and hence $c=(c_1,\dots,c_I)$ depend analytically on $\mu$ near $\mu^\circ$.
In these variables, \eqref{eq:5.01} has homogeneous Neumann conditions and an analytic right-hand side from $W^{2,p}$ to $L^p$.
By Robin regularity, the linearization is a relatively compact perturbation of the Neumann Laplacian.
Thus H\"older maximal regularity on finite intervals \cite[Section~2, Example~3]{2009pruess} and the implicit function theorem give a local $\mathcal C^1$ semiflow on the Neumann $W^{2,p}$ domain.

By \Cref{prop:5.01}(b), no nonzero constant perturbation of $\mu$ preserves all species masses to first order.
The prescribed masses therefore define a local manifold, invariant by \eqref{eq:1.31}.
On this manifold, the linearized flow is precisely \eqref{eq:1.36}--\eqref{eq:1.39} on mass-free concentration perturbations.
Since its generator has compact resolvent, \Cref{theorem:04}(i) applied to the eigenmodes gives a strictly negative spectral bound also in $L^p$.
The standard principle of linearized stability thus gives global solutions that remain close to equilibrium.
Time rescaling as in \cite{2003escher} and elliptic Schauder estimates \cite[Section~6.7]{1977gilbarg} yield the regularity in \ref{A1}.
By Sobolev embedding and \eqref{eq:1.33}, the bounds in \ref{A2} are uniform in $\epsilon$, although the smallness threshold may depend on $\epsilon$.
\end{remark}

\section{Conclusions and further remarks}\label{sec:6}

In dimensions $d\geq2$, the CCPB linearization has two spectral scales: $\lambda_1(\epsilon)\sim\Lambda_1\sqrt\epsilon$, while every higher eigenvalue of fixed index converges to the positive limit $\underline E$.
For non-neutral mass perturbations and constant permanent charges, $\sqrt\epsilon$ is the critical scale separating bounded responses from boundary-potential blow-up.
At this scale, the limiting compatibility law selects the critical bulk value, and the slope $G'(\phi_0^*)=|\Omega|\Lambda_1$ of the total boundary-flux function $G$ shows that the same coefficient $\Lambda_1$ governs the linear response of this value to the total charge.
The second-order expansions of the first eigenpair and of the perturbed equilibria at the critical scale describe the effects of mean curvature and the nonlocal normalization factors.
For the no-flux PNP flow about the electroneutral equilibrium with $\rho_{\mathrm f}=0$, the linearized and nonlinear relative free energies decay at $\epsilon$-independent exponential rates, with the nonlinear estimate valid for $t\geq t_0$ under \ref{A1} and \ref{A2}.
In the time-integrated estimates for both flows, the two spectral scales enter as the factors $\lambda_1(\epsilon)^{-1}$ and $\lambda_2(\epsilon)^{-1}$ in the bounds on the squared $L^2$-norms of the soft and orthogonal components of the potential perturbation.

The following two remarks explain why the potential bound in \Cref{theorem:05}(i) requires a factor of order $\epsilon^{-1/2}$ when only the energy of the same state is used and compare CCPB with PB-type models without a mass conservation law.

\begin{remark}[Sharpness of the factor $\lambda_1(A_\epsilon)^{-1/2}$ in the energy bound]\label{remark:05}
By \eqref{eq:E.05}, the factor $\lambda_1(A_\epsilon)^{-1/2}$ in the bound for $\|\phi-\phi_\epsilon\|_{L^2(\Omega)}$ given by \eqref{eq:1.48} is of exact order $\epsilon^{-1/2}$.
This order is sharp for bounds on $\|\phi-\phi_\epsilon\|_{L^2(\Omega)}$ in terms of $\mathcal E^{1/2}$ alone.
Indeed, \Cref{sec:E} constructs positive concentrations with the prescribed masses for which $\phi-\phi_\epsilon$ is a fixed nonzero function, while $\mathcal E$ is of order $\epsilon$ by \eqref{eq:E.04}.
Thus $\|\phi-\phi_\epsilon\|_{L^2(\Omega)}/\mathcal E^{1/2}$ attains this order, as does the corresponding ratio for each component by \eqref{eq:E.02}.

For the evolving potential, the time-integrated estimates in \Cref{theorem:05}(ii) give spectral factors $\lambda_1(\epsilon)^{-1/2}=\mathcal O(\epsilon^{-1/4})$ and $\lambda_2(\epsilon)^{-1/2}=\mathcal O(1)$ in the norm bounds for the soft and orthogonal components, respectively, by \Cref{corollary:01}.
\end{remark}

\begin{remark}[Comparison with PB-type models without a mass conservation law]\label{remark:06}
Consider PB-type models $-\epsilon\Delta\phi-f(\phi)=0$ in $\Omega$ with the Robin condition \eqref{eq:1.03}, where $f\in\mathcal C^1(\R)$ is fixed, $f(\phi^*)=0$ and $f'\leq-\omega^2$ for some $\omega>0$.
The first eigenvalue of the linearization $-\epsilon\Delta-f'(\phi)$ is at least $\omega^2$ uniformly in $\epsilon$, whereas the first CCPB eigenvalue is of order $\sqrt\epsilon$ by \Cref{theorem:01}(i).
The maximum principle implies that $\min\{\phi^*,\underline{\phi_{bd}}\}\leq\phi(x)\leq\max\{\phi^*,\overline{\phi_{bd}}\}$ for $x\in\overline\Omega$.
Thus for $w=\phi-\phi^*$ the coefficient $c(x)=-\int_0^1 f'(\phi^*+\tau w(x))\,\mathrm d\tau$ is bounded above independently of $\epsilon$ and satisfies $c(x)\geq\omega^2$.
Applying \Cref{lemma:A.02} to $-\epsilon\Delta w+cw=0$ with Robin data $\phi_{bd,k}-\phi^*$ gives $\phi\to\phi^*$ and hence $f'(\phi)\to f'(\phi^*)$ locally uniformly in $\Omega$.
If an eigenvalue of this linearization stays a fixed distance below the bulk threshold $-f'(\phi^*)$, the interior cutoff argument used for \Cref{theorem:01}(v) applies without the nonlocal term.
It gives $\|u\|_{L^2(\Omega')}=\mathcal O(\sqrt\epsilon)$ for every corresponding $L^2(\Omega)$-normalized eigenfunction $u$ and each fixed open set $\Omega'\subset\subset\Omega$, compared with the CCPB bound of $\mathcal O(\epsilon^{1/4})$ in \Cref{theorem:01}(v) for each fixed $j\geq2$ when $\underline E<\omega_0^2$.
\end{remark}

\appendix
\crefalias{section}{appendix}

\section{Auxiliary results}\label{sec:A}

This appendix collects the Robin maximum principle, the exponential estimates for a function and its full gradient used in \Cref{theorem:01}(ii), \Cref{theorem:02}(i) and \Cref{theorem:03}(i), and the layer-cake estimate used in \Cref{sec:3,sec:4} (cf. \Cref{lemma:A.01,lemma:A.02,lemma:A.03}).
It also treats the half-line Robin problems governing the layer profile $\mathscr U_k$ of \eqref{eq:3.19}, the profiles in the second-order expansions of \Cref{theorem:01}(iii), and the corresponding profiles for the shifted critical layers of \Cref{theorem:02}(i) and \Cref{theorem:03}(i) (cf. \Cref{lemma:A.04}).

\begin{lemma}[Robin maximum principle]\label{lemma:A.01}
Let $\epsilon>0$ and $c_{\min}>0$.
\begin{enumerate}[label=\normalfont(\alph*)]
\item Let $c\in\mathcal C(\overline\Omega)$ satisfy $c\geq c_{\min}$ in $\overline\Omega$.
If $w\in\mathcal C^2(\Omega)\cap\mathcal C^1(\overline\Omega)$ satisfies $-\epsilon\Delta w+cw\geq0$ in $\Omega$ and $w+\gamma_k\sqrt\epsilon\,\partial_\nu w\geq0$ on $\partial\Omega_k$ for $k=0,1,\dots,K$, then $w\geq0$ in $\overline\Omega$.
\item Let $c\in L^\infty(\Omega)$ satisfy $c\geq c_{\min}$ almost everywhere in $\Omega$.
If $w\in H^1(\Omega)$ satisfies $\epsilon\int_\Omega\!\nabla w\cdot\nabla v\,\mathrm dx+\int_\Omega\!cwv\,\mathrm dx+\sum_{k=0}^K\sqrt\epsilon\,\gamma_k^{-1}\int_{\partial\Omega_k}\!wv\,\mathrm dS\geq0$ for $v\in H^1(\Omega)$ with $v\geq0$, then $w\geq0$ almost everywhere in $\Omega$.
\item Fix $k\in\{0,1,\dots,K\}$ and let $c\in\mathcal C(\overline{\mathcal T_k(2\delta_\Omega)})$ satisfy $c\geq c_{\min}$ in $\overline{\mathcal T_k(2\delta_\Omega)}$.
If $w\in\mathcal C^2(\mathcal T_k(2\delta_\Omega))\cap\mathcal C^1(\overline{\mathcal T_k(2\delta_\Omega)})$ satisfies $-\epsilon\Delta w+cw\geq0$ in $\mathcal T_k(2\delta_\Omega)$, $w+\gamma_k\sqrt\epsilon\,\partial_\nu w\geq0$ on $\partial\Omega_k$, and $w\geq0$ on $\{\delta_k=2\delta_\Omega\}$, then $w\geq0$ in $\overline{\mathcal T_k(2\delta_\Omega)}$.
\end{enumerate}
\end{lemma}
Part~(a) is the maximum principle for the Robin boundary value problem (cf. \cite[Chapter~2, Section~4]{1984protter} and \cite[Lemma~3.4, Theorem~3.5 and Problem~3.1]{1977gilbarg}).
Part~(b) follows by testing the variational inequality with the negative part of $w$ (cf. \cite[pp.~215--216]{1977gilbarg}).
The same minimum argument as in part~(a) proves part~(c), since the Dirichlet inequality excludes a negative minimum on the artificial boundary.

\begin{lemma}[Exponential estimates for the function and its gradient]
\label{lemma:A.02}
Let $0<c_{\min}\leq c_{\max}$ and $B>0$.
Suppose that $0<\epsilon\leq1$, $A,D\geq0$,
$c\in\mathcal C(\overline\Omega)$ with
$c_{\min}\leq c\leq c_{\max}$, and
$w\in\mathcal C^2(\Omega)\cap\mathcal C^1(\overline\Omega)$ satisfies
\[|{-\epsilon\Delta w+cw}|\leq Ae^{-B\delta(x)/\sqrt\epsilon}\quad\text{in }\Omega.\]
Assume that
$g_k:=w+\gamma_k\sqrt\epsilon\,\partial_\nu w
\in\mathcal C^1(\partial\Omega_k)$ and
\[\|g_k\|_{L^\infty(\partial\Omega_k)}\leq D,\qquad
\sqrt\epsilon\,\|\nabla_\tau g_k\|_{L^\infty(\partial\Omega_k)}\leq D\quad\text{for }k=0,\dots,K,\]
where $\nabla_\tau$ denotes the tangential gradient.
Then there exist $B_*=B_*(c_{\min},B,\Omega)\in(0,B]$ and
$C>0$, depending only on $c_{\min},c_{\max},B,\Omega$
and $\gamma_0,\dots,\gamma_K$, such that
\[|w(x)|+\sqrt\epsilon\,|\nabla w(x)|\leq C\left(D+\frac{2A}{c_{\min}}\right)e^{-B_*\delta(x)/\sqrt\epsilon}\quad\text{for }x\in\overline\Omega.\]
The tangential derivative condition is automatic when each
$g_k$ is constant on its boundary component.
\end{lemma}
Choose a smooth function $\widetilde\delta$ equal to $\delta$ near $\partial\Omega$ and satisfying $\eta\delta\leq\widetilde\delta\leq\delta$ for some $\eta>0$.
For $b\in(0,B]$ sufficiently small, $Z=e^{-b\widetilde\delta/\sqrt\epsilon}$ satisfies $(-\epsilon\Delta+c)Z\geq(c_{\min}/2)Z$ in $\Omega$ and $Z+\gamma_k\sqrt\epsilon\,\partial_\nu Z=1+\gamma_k b$ on $\partial\Omega_k$.
Applying \Cref{lemma:A.01}(a) to $(D+2A/c_{\min})Z\pm w$ gives the estimate for $w$ with $B_*=\eta b$.
The gradient estimate with the same exponential rate follows from local interior and Robin boundary $W^{2,r}$ estimates, $r>d$, at scale $\sqrt\epsilon$, together with Sobolev embedding (cf. \cite[Theorems~6.23 and~6.26]{2013lieberman}).
Here we use the fact that $\delta$ is $1$-Lipschitz, so the ratio of the weights $e^{-B_*\delta/\sqrt\epsilon}$ at any two points at distance at most $\sqrt\epsilon$ is bounded by $e^{B_*}$.
For $\epsilon$ bounded away from zero, the usual global Robin estimates give the same conclusion.

\begin{lemma}[Layer-cake estimate]\label{lemma:A.03}
There exists a constant $C_\Omega>0$ depending only on $\Omega$ such that
\[\int_\Omega\!e^{-B\delta(x)/\sqrt\epsilon}\,\mathrm dx\leq\frac{C_\Omega\sqrt\epsilon}{B}\quad\text{for}~B>0~\text{and}~0<\epsilon\leq1.\]
In particular, $\|e^{-B\delta(x)/\sqrt\epsilon}\|_{L^p(\Omega)}=\mathcal O(\epsilon^{1/(2p)})$ as $\epsilon\to0^+$ for every $B>0$ and $p\in[1,\infty)$.
\end{lemma}
Tubular coordinates (cf. \cite[Section~14.6]{1977gilbarg}) give $|\{x\in\Omega:\delta(x)<t\}|\leq C_\Omega t$ for sufficiently small $t>0$, and the same bound holds for all $t>0$ after enlarging $C_\Omega$, since $|\{x\in\Omega:\delta(x)<t\}|\leq|\Omega|$.
The layer-cake representation (cf. \cite[Theorem~1.13]{2001lieb}) then gives the first estimate.
Applying the first estimate with $pB$ in place of $B$ and taking the $p$th root gives the stated $L^p$ bound.

\begin{lemma}[The half-line Robin problem]\label{lemma:A.04}
Let $\gamma>0$ and $0<c_{\min}\leq c_{\max}$, and let $c\in\mathcal C([0,\infty))$ satisfy $c_{\min}\leq c(t)\leq c_{\max}$ for $t\geq0$.
Then the following statements hold.
\begin{enumerate}[label=\normalfont(\alph*)]
\item For every bounded $S\in\mathcal C([0,\infty))$, the problem
\begin{align}\label{eq:A.01}
y''-c\,y=S\quad\text{in }(0,\infty),\qquad y(0)-\gamma y'(0)=0
\end{align}
has a unique bounded solution $y\in\mathcal C^2([0,\infty))$.
It satisfies
$\|y\|_{L^\infty(0,\infty)}\leq c_{\min}^{-1}\|S\|_{L^\infty(0,\infty)}$, and $y'$ is bounded.
\item If $S(t)=-\ell c(t)+R(t)$ with $\ell\in\R$ and $|R(t)|\leq C_Re^{-\sigma t}$ for some $C_R\geq0$ and $\sigma>0$, then, for every $0<\mu<\min\{\sqrt{c_{\min}},\sigma\}$,
\[|y(t)-\ell|+|y'(t)|\leq C_\mu e^{-\mu t}\quad\text{for }t\geq0,\]
where $C_\mu$ depends only on $\mu$, $\ell$, $C_R$, $\sigma$, $c_{\min}$, $c_{\max}$ and $\gamma$.
Moreover, the bounded solution $\Theta$ of \eqref{eq:A.01} with $S=-c$ satisfies $0<\Theta(t)<1$, $\Theta'(0)>0$ and $|\Theta(t)-1|+|\Theta'(t)|\leq Ce^{-\sqrt{c_{\min}}\,t}$ for $t\geq0$, where $C>0$ depends only on $c_{\min}$, $c_{\max}$ and $\gamma$.
\item The bounded solution of part~(a) satisfies the absolutely convergent trace identity
\begin{equation}\label{eq:A.02}
\frac{y(0)}{\gamma}=y'(0)=\int_0^\infty S(\tau)\bigl(\Theta(\tau)-1\bigr)\,\mathrm d\tau.
\end{equation}
\end{enumerate}
\end{lemma}
Every solution of the homogeneous equation satisfying the Robin condition is a multiple of the solution $h$ with $h(0)=1$ and $h'(0)=1/\gamma$.
Since $h''=ch$, the function $h$ stays positive and convex, so $h(t)\geq1+t/\gamma$ for $t\geq0$.
Thus there is at most one bounded solution on the half-line, and on $[0,T]$ we can add a multiple of $h$ to a particular solution satisfying the Robin condition to obtain $y_T(T)=0$.
Comparison with the constants $\pm\|S\|_{L^\infty}/c_{\min}$ bounds $y_T$ uniformly in $T$, and the equation and the Robin condition give local $\mathcal C^1$ compactness, yielding a bounded solution as $T\to\infty$.
For part~(b), take $y_T(T)=\ell$ and set $z_T=y_T-\ell$, so that $z_T''-cz_T=R$, $z_T(0)-\gamma z_T'(0)=-\ell$ and $z_T(T)=0$.
For $\mu$ as in part~(b), choose $K>0$ so that $K(c_{\min}-\mu^2)\geq C_R$ and $K(1+\gamma\mu)\geq|\ell|$.
Since $(-\partial_t^2+c)e^{-\mu t}=(c-\mu^2)e^{-\mu t}$ and $\mu<\sigma$, comparison gives $|z_T(t)|\leq Ke^{-\mu t}$, and passing to the limit gives the same bound for $|y(t)-\ell|$.
For $\Theta$, we have $\ell=1$ and $R=0$, so the comparison only requires $c_{\min}-\mu^2\geq0$ and allows $\mu=\sqrt{c_{\min}}$.
The strict bounds for $\Theta$ follow from the maximum principle, and the Robin condition then gives $\Theta'(0)=\Theta(0)/\gamma>0$.
The corresponding derivative bounds follow from the equation and one-dimensional local estimates.
The trace identity follows by integrating $((1-\Theta)y'+\Theta'y)'=(1-\Theta)S$ over $(0,\infty)$, using the Robin conditions at zero, the boundedness of $y,y'$ and the exponential decay of $1-\Theta,\Theta'$.

We conclude this appendix by comparing the nonsingular representation \eqref{eq:2.22} with the formula for $\phi_1^*$ in \cite[(1.30)]{2025lyu}.
When $\phi_{bd,k}\ne\phi_0^*$, $u_k'(0)$ and $f_0(u_k(0))$ have the same nonzero sign by \eqref{eq:2.16}, so that $u_k'(0)+\gamma_kf_0(u_k(0))\ne0$ has the sign of $f_0(u_k(0))$.
Then by the definition of $\Theta_k$ and \eqref{eq:3.20} and uniqueness, we have $\Theta_k=|\Omega|^{1/2}\mathscr U_k$, i.e.,
\[\Theta_k(t)=1-\frac{u_k'(t)}{u_k'(0)+\gamma_kf_0(u_k(0))}\quad\text{for }t\geq0\quad\text{and}\qquad\Theta_k'(0)=\frac{f_0(u_k(0))}{u_k'(0)+\gamma_kf_0(u_k(0))}>0.\]
Consequently,
\[\int_0^\infty\!u_k'(1-\Theta_k)\,\mathrm dt=\frac{\int_0^\infty\!(u_k')^2\,\mathrm dt}{u_k'(0)+\gamma_kf_0(u_k(0))},\qquad-\int_0^\infty\!\widehat f_1(u_k)(1-\Theta_k)\,\mathrm dt=\frac{\int_{\phi_0^*}^{u_k(0)}\!\widehat f_1(s)\,\mathrm ds}{u_k'(0)+\gamma_kf_0(u_k(0))}.\]
Substituting these identities into \eqref{eq:2.22} recovers \cite[(1.30)]{2025lyu} when all $u_k$ are nonconstant.
On the other hand, when $\phi_{bd,k}=\phi_0^*$ for some $k\in\{0,1,\dots,K\}$, we have $u_k\equiv\phi_0^*$.
Then \eqref{eq:3.20} gives
\[\Theta_k(t)=1-\frac{e^{-\omega_0t}}{1+\gamma_k\omega_0}\quad\text{for }t\geq0\quad\text{and}\qquad\Theta_k'(0)=\frac{\omega_0}{1+\gamma_k\omega_0}>0.\]
Since $u_k'\equiv0$ and $\widehat f_1(\phi_0^*)=0$, this boundary component contributes zero to the numerator of \eqref{eq:2.22} and $\frac{|\partial\Omega_k|\omega_0}{1+\gamma_k\omega_0}>0$ to its denominator.
Thus \eqref{eq:2.22} remains well-defined when some $u_k$ are constant.

\section{The Laplacian in boundary normal coordinates}\label{sec:B}

This appendix collects the identities in boundary normal coordinates from \Cref{sec:2.2} and establishes the expansion of $\Delta\delta_k$ used in \Cref{sec:3.3,sec:4.3}.
For $k\in\{0,1,\dots,K\}$ and $p\in\partial\Omega_k$, rotate the coordinate system so that $p=(p',p^d)$ and $\nu_p=-e_d$.
Let $\mathfrak h_p$ be the smooth function whose graph describes $\partial\Omega_k$ near $p$, with $\mathfrak h_p(p')=p^d$ and $\nabla\mathfrak h_p(p')=0$.
Define $\Psi_p(y',0):=(p'+y',\mathfrak h_p(p'+y'))$ and extend this boundary parametrization using the tubular map $X_k$ of \Cref{sec:2.2}:
\begin{align}\label{eq:B.01}
\Psi_p(y):=X_k(\Psi_p(y',0),y^d)=\Psi_p(y',0)-y^d\nu(y')\quad\text{for }y=(y',y^d)\in\overline B_b^+.
\end{align}
Here $\nu(y'):=\nu_{\Psi_p(y',0)}$ is the unit outer normal at $\Psi_p(y',0)$, consistently with the notation in \eqref{eq:2.10}.
The graph function $\mathfrak h_p$ is denoted by $\psi_p$ in \cite[Section~2.1]{2025lyu}.
For the constant $b\in(0,\delta_\Omega]$ fixed in \Cref{sec:2.2}, $\Psi_p$ is a diffeomorphism from $\overline B_b^+$ onto a closed neighborhood of $p$ in $\overline\Omega$ and satisfies $\delta_k(\Psi_p(y))=y^d$ for $y\in\overline B_b^+$ (cf. \eqref{eq:2.08}).

\begin{lemma}\label{lemma:B.01}
Let $k\in\{0,1,\dots,K\}$, $p\in\partial\Omega_k$, $\epsilon>0$ and $\phi\in\mathcal C^2(\overline\Omega)$, and let $\Psi_p$ be as in \eqref{eq:B.01} with the constant $b$ fixed above.
Let $u_{p,\epsilon}(z):=\phi(\Psi_p(\sqrt\epsilon z))$ for $z\in\overline B_{b/\sqrt\epsilon}^+$, as in \Cref{sec:2.2}.
Then \eqref{eq:2.09} holds with the coefficients
\begin{equation}\label{eq:B.02}
\begin{aligned}
a_{ij}(z)&=\left(\nabla_x y^i\cdot\nabla_x y^j\right)\left(\Psi_p(\sqrt\epsilon z)\right),\\
b_j(z)&=\sqrt\epsilon\,\left(\Delta_x y^j\right)\left(\Psi_p(\sqrt\epsilon z)\right),
\end{aligned}
\end{equation}
for $z\in B_{b/\sqrt\epsilon}^+$, where $y^j$ denotes the $j$th component of $\Psi_p^{-1}$.
Moreover, the coefficients satisfy
\begin{align}\label{eq:B.03}
a_{dd}\equiv1
\qquad\text{and}\qquad
a_{id}=a_{di}\equiv0
\quad\text{for }1\leq i\leq d-1.
\end{align}
The normal first-order coefficient is given by
\[b_d(z)=\sqrt\epsilon\,\Delta\delta_k(\Psi_p(\sqrt\epsilon z)).\]
Moreover,
\[\Delta\delta_k(\Psi_p(\sqrt\epsilon z))=-(d-1)H(p)+\mathcal O(\sqrt\epsilon|z|),\]
uniformly for $p\in\partial\Omega_k$ and $z\in B_{b/\sqrt\epsilon}^+$, where $H(p)$ is the mean curvature of $\partial\Omega$ at $p$ with respect to $\Omega$, normalized so that $\Delta\delta_k(p)=-(d-1)H(p)$.
In addition, \eqref{eq:2.11} and \eqref{eq:2.12} hold uniformly for $p\in\partial\Omega$.
Finally, \eqref{eq:2.10} holds.
If $\phi+\gamma_k\sqrt\epsilon\,\partial_\nu\phi=0$ on $\partial\Omega_k$, then $u_{p,\epsilon}-\gamma_k\partial_{z^d}u_{p,\epsilon}=0$ on $\overline B^+_{b/\sqrt\epsilon}\cap\partial\R^d_+$.
\end{lemma}

\begin{proof}
The chain rule in the coordinates \eqref{eq:B.01} gives \eqref{eq:2.09} with the coefficients \eqref{eq:B.02}.
Since $y^d=\delta_k$ and the tangential coordinates $y^i$ are constant along normal lines, we have $|\nabla_x y^d|=1$ and $\nabla_x y^i\cdot\nabla_x y^d=0$ for $1\leq i\leq d-1$, which yields \eqref{eq:B.03}.
The normalization of the boundary parametrization, together with the smoothness and compactness of $\partial\Omega$, gives \eqref{eq:2.11}--\eqref{eq:2.12}.
Since $y^d=\delta_k$, formula \eqref{eq:B.02} gives $b_d=\sqrt\epsilon\,\Delta\delta_k\circ\Psi_p(\sqrt\epsilon\,\cdot)$.
Since $\nabla\delta_k=-\nu$ on $\partial\Omega_k$ and $\nabla\delta_k$ is constant along each normal ray, we have $\Delta\delta_k(p)=-\operatorname{div}_{\partial\Omega_k}\nu(p)=-(d-1)H(p)$.
The expansion follows from the smoothness of $\Delta\delta_k$ and the uniform bound $|\Psi_p(\sqrt\epsilon z)-p|\leq C\sqrt\epsilon|z|$ (cf. \cite[Lemma~14.17]{1977gilbarg}).
Finally, $\partial_{y^d}\Psi_p=-\nu(y')$ gives \eqref{eq:2.10} and the asserted transformation of the Robin condition (cf. \cite[(2.3)]{2025lyu}).
\end{proof}

Equation \eqref{eq:B.03} shows that the mixed tangential-normal coefficients vanish, in contrast to the generally nonzero mixed terms in \cite[Lemma~2.2, (2.5)]{2025lyu}.

\section{An explicit example with \texorpdfstring{$\underline E<\omega_0^2$}{E below omega0 squared}}\label{sec:C}

We construct an electroneutral binary electrolyte with $\sum_{i=1}^I m_i z_i^3\neq0$, together with annular geometry and boundary data, for which $\underline E<\omega_0^2$.
This realizes the attainment case of \Cref{remark:02}(a), where the limiting energy in \eqref{eq:1.15} is determined by a boundary-localized ground state rather than the bulk spectral threshold.

Consider $I=2$, $(z_1,z_2)=(2,-1)$ and $(m_1,m_2)=(1,2)$.
Let the domain $\Omega$ be the annulus
\[\Omega:=\left\{x\in\R^2\,:\,R_1<|x|<R_2\right\},\qquad R_2:=\frac3{\sqrt{\pi(9-4\sqrt3)}},\qquad R_1:=2\cdot3^{-3/4}R_2.\]
Its boundary components are $\partial\Omega_0=\{|x|=R_2\}$ and $\partial\Omega_1=\{|x|=R_1\}$, and we prescribe the boundary parameters by
\[\gamma_0:=1,\qquad\phi_{bd,0}:=-\ln2-2,\qquad\gamma_1:=4,\qquad\phi_{bd,1}:=\ln(1+\sqrt3)+4\cdot3^{3/4}.\]
We verify in turn that $|\Omega|=1$, $\phi_0^*=0$, $\omega_0^2=6$ and $\underline E=E_1<E_0=\omega_0^2$.

These data satisfy $\sum_{i=1}^I m_i z_i=0$ and $\sum_{i=1}^I m_i z_i^3=6\neq0$, while the radii give $|\Omega|=\pi(R_2^2-R_1^2)=1$.
The reference bulk potential $\phi_0^*$ is the unique zero of the compatibility function $G$ defined in \eqref{eq:4.05} (cf. \Cref{lemma:4.03}), so it suffices to verify that $G(0)=0$.
For $s=0$, \eqref{eq:4.03} gives $F_0(\phi)=2e^{-2\phi}-2e^\phi$.
Since $u_k(t;0),u_k'(t;0)\to0$ as $t\to\infty$, the first integral of \eqref{eq:4.04} at $s=0$ is
\[\frac12\bigl(u_k'(t;0)\bigr)^2=e^{-2u_k(t;0)}+2e^{u_k(t;0)}-3\quad\text{for }t>0.\]
By the monotonicity of the profiles, $u_k'(t;0)$ has the opposite sign to $u_k(t;0)$.
Writing $y_k=e^{u_k(0;0)}$, the first integral and Robin boundary condition yield
\[u_k'(0;0)=-\frac{y_k-1}{y_k}\sqrt{4y_k+2},\qquad\ln y_k+\gamma_k\frac{y_k-1}{y_k}\sqrt{4y_k+2}=\phi_{bd,k}.\]
The left-hand side of the second equation is strictly increasing in $y_k>0$, and direct substitution gives $y_0=1/2$ and $y_1=1+\sqrt3$.
Consequently, $u_0(0;0)=-\ln2$, $u_0'(0;0)=2$, $u_1(0;0)=\ln(1+\sqrt3)$ and $u_1'(0;0)=-3^{3/4}$.
Thus \eqref{eq:4.05} gives $G(0)=2\pi R_2\cdot2-2\pi R_1\cdot3^{3/4}=0$, and hence $\phi_0^*=0$.
In particular, $u_k(\cdot;0)=u_k$, $f_0=F_0$ and $\omega_0^2=-f_0'(0)=|\Omega|^{-1}\sum_{i=1}^I m_i z_i^2=6$.

By \Cref{remark:02}(d), it suffices to verify the integral condition for $k=1$.
For $t>0$, set $y=e^{u_1(t)}\in(1,1+\sqrt3)$, which decreases from $1+\sqrt3$ toward $1$ as $t\to\infty$.
Then
\[\omega_0^2+f_0'(u_1(t))=6-4y^{-2}-2y=\frac{2(y-1)[3-(y-1)^2]}{y^2}=\frac{2(y-1)(1+\sqrt3-y)(y+\sqrt3-1)}{y^2}>0.\]
Since $u_1'<0$, the first integral gives $u_1'=-\sqrt{2e^{-2u_1}+4e^{u_1}-6}=-\sqrt{4y-6+2y^{-2}}$, which implies $y'=yu_1'=-(y-1)\sqrt{4y+2}$.
Using $3-(y-1)^2\geq2$, $y^2\leq4$ and $\sqrt{4y+2}\leq\sqrt{10}$ for $1\leq y\leq2$, we obtain
\[\int_0^\infty\!\left(\omega_0^2+f_0'(u_1(t))\right)\,\mathrm dt
=\int_1^{1+\sqrt3}\!\frac{2(3-(y-1)^2)}{y^2\sqrt{4y+2}}\,\mathrm dy
>\int_1^2\!\frac{2(3-(y-1)^2)}{y^2\sqrt{4y+2}}\,\mathrm dy\geq\frac1{\sqrt{10}}>\frac14=\frac1{\gamma_1}.\]
It follows that $E_1<\omega_0^2=6$.
For the outer profile, $u_0(t)<0$ and $s\mapsto4e^{-2s}+2e^s$ is decreasing on $(-\infty,0]$, so $-f_0'(u_0(t))\geq6$ for $t\geq0$.
Thus \eqref{eq:3.55}--\eqref{eq:3.56} give $E_0\geq6$, and the upper bound in \eqref{eq:3.57} yields $\underline E=E_1<E_0=\omega_0^2$.

\section{Half-line profiles and the limiting compatibility law}\label{sec:D}

We prove \Cref{lemma:4.03} by first studying the half-line profiles and then the flux function $G$.
For part~(a), fix $k\in\{0,1,\dots,K\}$ and write $u_k(t;s)=s+U(t;\xi)$ with $\xi:=\phi_{bd,k}-s$.
By \eqref{eq:4.04} and $F_s(\phi)=F_0(\phi-s)$, the function $U$ satisfies
\[U''+F_0(U)=0\quad\text{in }(0,\infty),\qquad U(0)-\gamma_kU'(0)=\xi,\qquad\lim_{t\to\infty}U(t;\xi)=0.\]
Write $U_0(\xi):=U(0;\xi)$ and $V_0(\xi):=U'(0;\xi)$, and set
\[\widehat F_0(\phi):=\int_0^\phi F_0(t)\,\mathrm dt=\frac1{|\Omega|}\sum_{i=1}^Im_i\left(1-e^{-z_i\phi}\right)\quad\text{for }\phi\in\R.\]
Since $F_0(0)=0$ and $F_0'(\phi)<0$ for $\phi\in\R$ by \eqref{eq:4.03}, we have $\widehat F_0(0)=\widehat F_0'(0)=0$ and $\widehat F_0''(\phi)<0$ for $\phi\in\R$.
Consequently, $\widehat F_0(\phi)<0$ for $\phi\neq0$.

Suppose first that $\xi\neq0$.
With $f=F_0$, $\phi^*=0$, $\Phi_{bd}=\xi$ and $\gamma=\gamma_k$, the construction in \cite[(B.7)--(B.10)]{2025lyu} gives $U_0$ between $0$ and $\xi$, with $U_0\neq0$.
The endpoint data satisfy
\begin{align}
&U_0-\gamma_kV_0=\xi,\label{eq:D.01}\\
&V_0^2+2\widehat F_0(U_0)=0.\label{eq:D.02}
\end{align}
The identity \eqref{eq:D.02} implies $V_0\neq0$, and \eqref{eq:D.01} then gives $U_0\neq\xi$.
If $\xi>0$, then $V_0<0$ and $F_0(U_0)<0$, and these signs are reversed if $\xi<0$.
Thus $V_0+\gamma_kF_0(U_0)$ is nonzero and has the same sign as $V_0$.
Multiplying the equation for $U$ by $U'$ and using \eqref{eq:D.02} gives the first integral
\begin{align}\label{eq:D.03}
U'^2(t;\xi)=-2\widehat F_0(U(t;\xi))\quad\text{for }t\geq0.
\end{align}
If $U$ vanished at a finite time, this identity would give $U'=0$ there, and uniqueness for the initial-value problem would imply $U\equiv0$, contrary to $U_0\neq0$.
Hence neither $U$ nor $U'$ vanishes, and the limit at infinity shows that $|U|$ is strictly decreasing.
It follows that $u_k(\cdot;s)$ is strictly monotone and takes values strictly between $s$ and $\phi_{bd,k}$.
When $\xi=0$, the profile is $U\equiv0$, and \eqref{eq:D.01}--\eqref{eq:D.02} hold with $U_0=V_0=0$.
Thus, in both cases,
\begin{equation}\label{eq:D.04}
|U_0(\xi)|\leq|\xi|\quad\text{for }\xi\in\R.
\end{equation}

We next prove the uniform estimate \eqref{eq:4.09}.
Fix a compact interval $\mathcal I\subset\R$ and let $A_{\mathcal I}:=\max\limits_{0\leq k\leq K}\sup\limits_{s\in\mathcal I}|\phi_{bd,k}-s|$.
Since $u_k(\cdot;s)$ takes values between $s$ and $\phi_{bd,k}$, we have $|u_k(t;s)-s|\leq A_{\mathcal I}$.
On $[-A_{\mathcal I},A_{\mathcal I}]$, continuity and negativity of $\widehat F_0''$ give constants $c_{\mathcal I},M>0$, depending on $\mathcal I$, $\Omega$ and the physical data, such that
\[c_{\mathcal I}\phi^2\leq-2\widehat F_0(\phi)\leq M\phi^2,\qquad|F_0(\phi)|\leq M|\phi|.\]
For a nonconstant profile, \eqref{eq:D.03} and the opposite signs of $U$ and $U'$ yield
\[\frac{\mathrm d}{\mathrm dt}|U(t;\xi)|=-|U'(t;\xi)|\leq-\sqrt{c_{\mathcal I}}|U(t;\xi)|.\]
Thus $|U(t;\xi)|\leq A_{\mathcal I}e^{-\sqrt{c_{\mathcal I}}t}$, and the same bound holds for the constant profile.
Using \eqref{eq:D.03} and $U''=-F_0(U)$, we obtain, after enlarging $M$,
\[|U(t;\xi)|+|U'(t;\xi)|+|U''(t;\xi)|\leq MA_{\mathcal I}e^{-\sqrt{c_{\mathcal I}}t}\quad\text{for }t\geq0.\]
This proves \eqref{eq:4.09}, uniformly for $s\in\mathcal I$ and all $k$.

We now establish smooth dependence on $\xi$ away from $0$.
At each fixed $\xi\neq0$, the Jacobian determinant of \eqref{eq:D.01}--\eqref{eq:D.02} with respect to $(U_0,V_0)$ is $2(V_0+\gamma_kF_0(U_0))\neq0$.
The implicit function theorem gives a smooth local solution of \eqref{eq:D.01}--\eqref{eq:D.02} through the initial data.
Its components remain nonzero and have opposite signs, so \eqref{eq:D.01} places the first component strictly between $0$ and $\xi$.
The uniqueness established in \cite[discussion following (B.10)]{2025lyu} therefore identifies this solution with $(U_0(\xi),V_0(\xi))$.
Thus $U_0$ and $V_0$ depend smoothly on $\xi$ for $\xi\neq0$.
The corresponding ODE solution $U(t;\xi)$ therefore depends smoothly on $\xi$ for $\xi\neq0$ on every compact $t$-interval.
Differentiating \eqref{eq:D.01}--\eqref{eq:D.02} with respect to $\xi$ gives
\begin{equation}\label{eq:D.05}
\frac{\mathrm dU_0}{\mathrm d\xi}=\frac{V_0}{V_0+\gamma_kF_0(U_0)},\qquad\frac{\mathrm dV_0}{\mathrm d\xi}=-\frac{F_0(U_0)}{V_0+\gamma_kF_0(U_0)}\quad\text{for }\xi\neq0.
\end{equation}
Differentiating the equation for $U$ separately with respect to $\xi$ and $t$, and using \eqref{eq:D.05} together with $U''(0;\xi)=-F_0(U_0)$, we find that $\partial_\xi U$ and $U'/(V_0+\gamma_kF_0(U_0))$ both solve
\[Y''+F_0'(U)Y=0\quad\text{in }(0,\infty),\qquad Y(0)=\frac{\mathrm dU_0}{\mathrm d\xi},\qquad Y'(0)=\frac{\mathrm dV_0}{\mathrm d\xi}.\]
Hence uniqueness gives
\begin{equation}\label{eq:D.06}
\partial_\xi U(t;\xi)=\frac{U'(t;\xi)}{V_0+\gamma_kF_0(U_0)}\quad\text{for }\xi\neq0.
\end{equation}
Since $u_k(t;s)=s+U(t;\phi_{bd,k}-s)$ and $F_0(U_0)=F_s(u_k(0;s))$, the chain rule gives, for $s\neq\phi_{bd,k}$,
\begin{align}\label{eq:D.07}
\begin{aligned}
\partial_su_k(t;s)&=1-\frac{u_k'(t;s)}{u_k'(0;s)+\gamma_kF_s(u_k(0;s))},\\
\partial_su_k'(0;s)&=\frac{F_s(u_k(0;s))}{u_k'(0;s)+\gamma_kF_s(u_k(0;s))}>0.
\end{aligned}
\end{align}
The positivity follows from the common nonzero sign of $u_k'(0;s)$ and $F_s(u_k(0;s))$.

To prove smooth dependence through $\xi=0$, write $-2\widehat F_0(\phi)=\omega_0^2\phi^2g(\phi)^2$ near $\phi=0$, where $g$ is smooth and $g(0)=1$.
This factorization follows from $F_0(0)=0$ and $F_0'(0)=-\omega_0^2$, with $\omega_0$ defined in \eqref{eq:1.08}.
By \eqref{eq:D.02} and the sign of $V_0$, we have $V_0=-\omega_0U_0g(U_0)$.
Substituting this into \eqref{eq:D.01} gives $U_0(1+\gamma_k\omega_0g(U_0))=\xi$.
By the implicit function theorem, this equation has a unique smooth local solution through $(\xi,U_0)=(0,0)$.
By \eqref{eq:D.04}, $U_0(\xi)\to0$ as $\xi\to0$.
Since $U_0(\xi)$ satisfies this equation, local uniqueness identifies it with this solution for sufficiently small $|\xi|$.
Thus $U_0$ and $V_0=-\omega_0U_0g(U_0)$ depend smoothly on $\xi$ near $0$, with $U_0(0)=V_0(0)=0$ and
\[\left.\frac{\mathrm dU_0}{\mathrm d\xi}\right|_{\xi=0}=\frac1{1+\gamma_k\omega_0},\qquad\left.\frac{\mathrm dV_0}{\mathrm d\xi}\right|_{\xi=0}=-\frac{\omega_0}{1+\gamma_k\omega_0}.\]
Combining this with the case $\xi\neq0$ shows that both initial values depend smoothly on $\xi\in\R$.
Smooth dependence of ODE solutions on time and initial data then implies that $(t,\xi)\mapsto U(t;\xi)$ is smooth on $[0,\infty)\times\R$.
The relation $u_k(t;s)=s+U(t;\phi_{bd,k}-s)$ therefore gives the joint smoothness of $(t,s)\mapsto u_k(t;s)$ on $[0,\infty)\times\R$.
At $\xi=0$, differentiating the initial-value problem gives $\partial_\xi U(t;0)=e^{-\omega_0t}/(1+\gamma_k\omega_0)$ and hence
\begin{equation}\label{eq:D.08}
\partial_su_k(t;\phi_{bd,k})=1-\frac{e^{-\omega_0t}}{1+\gamma_k\omega_0},\qquad\partial_su_k'(0;\phi_{bd,k})
=\frac{\omega_0}{1+\gamma_k\omega_0}>0.
\end{equation}
This completes the proof of part~(a).

For part~(b), \eqref{eq:D.07} and \eqref{eq:4.09} show that $\partial_su_k(\cdot;s)$ is bounded on $[0,\infty)$ for $s\neq\phi_{bd,k}$, and \eqref{eq:D.08} gives the same conclusion for $s=\phi_{bd,k}$.
By part~(a), we may differentiate the equation and Robin condition in \eqref{eq:4.04} with respect to $s$.
Using $\partial_sF_s=-F_s'$ from \eqref{eq:4.03}, we find that $\partial_su_k(\cdot;s)$ solves the linear problem stated in part~(b).
This problem is \eqref{eq:A.01} with $\gamma_k$, $-F_s'(u_k(\cdot;s))$ and $F_s'(u_k(\cdot;s))$ in place of $\gamma$, $c$ and $S$.
The coefficient $-F_s'(u_k(\cdot;s))$ is continuous and lies between two positive constants, since $F_s'<0$ and $u_k(\cdot;s)$ takes values in the compact interval with endpoints $s$ and $\phi_{bd,k}$ by part~(a).
The uniqueness in \Cref{lemma:A.04}(a) therefore identifies $\partial_su_k(\cdot;s)$ with the function $\Theta$ of \Cref{lemma:A.04}(b), which is the unique bounded solution of this problem.
The strict bounds in \eqref{eq:4.10}, the inequality $\partial_su_k'(0;s)>0$ and the far-field limit then follow from \Cref{lemma:A.04}(b).
The proof of part~(b) is complete.

For part~(c), we combine parts~(a)--(b) with \eqref{eq:4.05} to conclude that $G$ is smooth and $G'(s)>0$ on $\R$.
Since $G$ is continuous and strictly increasing, it is a bijection of $\R$ onto $\R$ once $G(s)\to\pm\infty$ as $s\to\pm\infty$.
Since $\sgn(V_0)=-\sgn(U_0)$, \eqref{eq:D.01}--\eqref{eq:D.02} give
\begin{align}\label{eq:D.09}
U_0+\gamma_k\sgn(U_0)\sqrt{-2\widehat F_0(U_0)}=\xi.
\end{align}
We have $F_0(\phi)\leq F_0(1)<0$ for $\phi\geq1$ and $F_0(\phi)\geq F_0(-1)>0$ for $\phi\leq-1$, and hence $\widehat F_0(\phi)\to-\infty$ as $\phi\to\pm\infty$ by integration.
As $\xi\to+\infty$, \eqref{eq:D.09} implies $U_0\to+\infty$, and \eqref{eq:D.02} with $V_0<0$ gives $V_0\to-\infty$.
The same argument gives $V_0\to+\infty$ as $\xi\to-\infty$.
Since $V_0=u_k'(0;s)$ and $s=\phi_{bd,k}-\xi$, we have $u_k'(0;s)\to\pm\infty$ as $s\to\pm\infty$ for $k=0,\dots,K$, which implies $G(s)\to\pm\infty$ as $s\to\pm\infty$ by \eqref{eq:4.05}.
At $s=\phi_0^*$, we have $F_{\phi_0^*}=f_0$ and $u_k(\cdot;\phi_0^*)=u_k$.
For the unperturbed equilibrium, \eqref{eq:4.07} with $\widetilde m=m$ and $\rho_{\mathrm f}=0$ has zero right-hand side by \eqref{eq:1.04}.
Passing to the limit as $\epsilon\to0^+$, using the uniform boundary convergence \eqref{eq:2.19} at $t=0$ and the profile Robin condition in \eqref{eq:4.04}, gives
\[0=\sum_{k=0}^K\frac{|\partial\Omega_k|}{\gamma_k}\left(u_k(0;\phi_0^*)-\phi_{bd,k}\right)=G(\phi_0^*).\]
Moreover, comparing \eqref{eq:D.07} and \eqref{eq:D.08} with the respective cases in \eqref{eq:3.20} gives \eqref{eq:4.11}.
Differentiating \eqref{eq:4.11} in $t$ at $t=0$ and summing with the weights $|\partial\Omega_k|$, we obtain \eqref{eq:4.12} from the definition \eqref{eq:4.05} of $G$, the Robin condition in \eqref{eq:3.19} and the definition \eqref{eq:3.22} of $\Lambda_1$.
Hence we complete the proof of part~(c).

For part~(d), the first $K+1$ equations in \eqref{eq:4.13} are precisely \eqref{eq:D.09} with $U_0=b_k-s$ and $\xi=\phi_{bd,k}-s$.
The function $\phi\mapsto\sgn(\phi)\sqrt{-2\widehat F_0(\phi)}$ is continuous on $\R$ and has derivative $-\sgn(\phi)F_0(\phi)/\sqrt{-2\widehat F_0(\phi)}>0$ for $\phi\neq0$.
It is therefore strictly increasing on $\R$.
Consequently, the map $\phi\mapsto\phi+\gamma_k\sgn(\phi)\sqrt{-2\widehat F_0(\phi)}$ is a continuous, strictly increasing bijection of $\R$ onto $\R$.
Thus \eqref{eq:D.09} determines $U_0$ uniquely for each $\xi\in\R$.
Hence $b_k=u_k(0;s)$ for each fixed $s$ and $k=0,\dots,K$.
The Robin condition in \eqref{eq:4.04} then turns the last equation into $G(s)=c$, so part~(c) gives the asserted unique solution.
Therefore, we finish the proof of \Cref{lemma:4.03}.

\section{Initial potential bounds and sharpness of the energy estimate}\label{sec:E}

To construct the states used in \Cref{remark:03,remark:05}, fix $w\in\mathcal C_c^\infty(\Omega)$, independent of $\epsilon$, with $\int_\Omega w\,\mathrm dx\neq0$ and set $h_1:=-\epsilon\Delta w/z_1$ and $h_i:=0$ for $i=2,\dots,I$.
Since $w$ vanishes near $\partial\Omega$, we have $\int_\Omega\Delta w\,\mathrm dx=0$, so $h=(h_1,\dots,h_I)$ belongs to the mass-free space $\mathcal H$ of \Cref{sec:5.3}.
Integration by parts also gives
\begin{equation}\label{eq:E.01}
a_\epsilon[w,v]=\epsilon\langle\nabla w,\nabla v\rangle_{L^2(\Omega)}=\langle z_1h_1,v\rangle_{L^2(\Omega)}\qquad\text{for }v\in H^1(\Omega).
\end{equation}
By \eqref{eq:3.16} with $p=2$, we have $\langle w,\psi_{1,\epsilon}\rangle_{L^2(\Omega)}\to|\Omega|^{-1/2}\int_\Omega w\,\mathrm dx$.
The definitions of $P$ and $P^\perp$ therefore give, as $\epsilon\to0^+$,
\begin{equation}\label{eq:E.02}
\begin{aligned}
\|Pw\|_{L^2(\Omega)}^2&\longrightarrow\frac1{|\Omega|}\left(\int_\Omega\!w\,\mathrm dx\right)^2,\\
\|P^\perp w\|_{L^2(\Omega)}^2&\longrightarrow\|w\|_{L^2(\Omega)}^2-\frac1{|\Omega|}\left(\int_\Omega\!w\,\mathrm dx\right)^2.
\end{aligned}
\end{equation}
Both limits are positive because $w$ has nonzero mean and is nonconstant.

For the linearized flow with initial datum $h$, \Cref{lemma:5.05}(c) gives $\psi(0)=\psi[h]$.
By \eqref{eq:E.01} and uniqueness in \eqref{eq:5.04}, we have $\psi[h]=w$.
Since $h_1=\mathcal O(\epsilon)$ in $L^\infty(\Omega)$, the lower bound in \eqref{eq:1.33} and the definition \eqref{eq:1.40} give
\begin{equation}\label{eq:E.03}
\mathcal E^{\mathrm{lin}}(0)=\frac12\int_\Omega\frac{h_1^2}{c_{1,\epsilon}}\,\mathrm dx+\frac12a_\epsilon[w]=\frac\epsilon2\|\nabla w\|_{L^2(\Omega)}^2+\mathcal O(\epsilon^2).
\end{equation}

For the nonlinear energy, take $c_i:=c_{i,\epsilon}+h_i$ for $i=1,\dots,I$.
These concentrations preserve the prescribed masses and are uniformly bounded away from zero for all sufficiently small $\epsilon$ by \eqref{eq:1.33}.
Let $\phi$ solve \eqref{eq:5.03} with $\rho=\sum_{i=1}^Iz_ic_i$.
Since $\rho-\rho_\epsilon=z_1h_1$, \eqref{eq:5.26} and \eqref{eq:E.01} give $a_\epsilon[\phi-\phi_\epsilon,v]=a_\epsilon[w,v]$ for all $v\in H^1(\Omega)$, so $\phi-\phi_\epsilon=w$ by \Cref{lemma:4.01}.
Since only the first species is perturbed and both $c_1$ and $c_{1,\epsilon}$ are uniformly bounded away from zero, the integral representation in \eqref{eq:5.28} shows that the entropy part of \eqref{eq:1.35} is $\mathcal O(\|h_1\|_{L^\infty(\Omega)}^2)=\mathcal O(\epsilon^2)$.
Thus
\begin{equation}\label{eq:E.04}
\mathcal E=\frac\epsilon2\|\nabla w\|_{L^2(\Omega)}^2+\mathcal O(\epsilon^2).
\end{equation}
Finally, combining the lower bound in \eqref{eq:4.06} with the Rayleigh quotient of the same $w$ gives
\begin{equation}\label{eq:E.05}
C_5\epsilon\leq\lambda_1(A_\epsilon)\leq\epsilon\,\frac{\|\nabla w\|_{L^2(\Omega)}^2}{\|w\|_{L^2(\Omega)}^2}\qquad\text{for }0<\epsilon\leq1.
\end{equation}

\end{document}